\documentclass[10pt,reqno]{amsart}
\usepackage[T1]{fontenc}
\usepackage{lmodern}
\usepackage[a4paper,hmargin=22.75mm,vmargin=22.75mm,headheight=14pt,headsep=15pt,footskip=20pt]{geometry}
\usepackage{amssymb,mathtools,mathrsfs,microtype}
\DeclareMicrotypeSet[expansion]{papertext}{encoding={T1,TS1},family={rm*,sf*}}
\UseMicrotypeSet[expansion]{papertext}
\usepackage{amsmath}
\usepackage{dsfont}
\usepackage{enumitem}
\usepackage[numbers,square,sort&compress]{natbib}
\usepackage[colorlinks=true,linkcolor=black,citecolor=black,urlcolor=black]{hyperref}
\usepackage{xcolor}
\usepackage{needspace}
\usepackage{tikz}
\usetikzlibrary{arrows.meta}
\definecolor{clockblue}{HTML}{174879}
\definecolor{clockgreen}{HTML}{006957}
\newtheorem{theorem}{Theorem}[section]

\newtheorem{proposition}[theorem]{Proposition}
\newtheorem{lemma}[theorem]{Lemma}
\newtheorem{corollary}[theorem]{Corollary}
\theoremstyle{definition}

\newtheorem{remark}[theorem]{Remark}
\newtheorem{example}[theorem]{Example}
\newcommand{\R}{\mathbb R}
\newcommand{\N}{\mathbb{N}}
\newcommand{\one}{\mathbf 1}
\newcommand{\TV}{\mathrm{TV}}
\newcommand{\Var}{\operatorname{Var}}
\newcommand{\supp}{\operatorname{supp}}

\makeatletter
\providecommand*{\sha}{%
  \mathbin{\mathpalette\sha@{}}%
}
\newcommand*{\sha@}[2]{%
  \sbox0{$#1\vcenter{}$}%
  \kern .15\ht0 % side bearing
  \rlap{\vrule height .25\ht0 depth 0pt width 2.5\ht0}%
  \raise.1\ht0\hbox to 2.5\ht0{%
    \vrule height 1.75\ht0 depth -.1\ht0 width .17\ht0 %
    \hfill
    \vrule height 1.75\ht0 depth -.1\ht0 width .17\ht0 %
    \hfill
    \vrule height 1.75\ht0 depth -.1\ht0 width .17\ht0 %
  }%
  \kern .15\ht0 % side bearing
}
\makeatother

\newcommand{\cM}{\mathcal M}
\newcommand{\cA}{\mathcal A}

\newcommand{\cL}{\mathcal L}

\newcommand{\sH}{\mathsf H}
\newcommand{\dx}{\mathrm{d}x}
\newcommand{\E}{\mathbb E}
\newcommand{\bmind}{\mathds{1}}

\mathtoolsset{showonlyrefs}
\usepackage{bm}
\usepackage{soul}

\newcommand{\bdiam}{\tikz[baseline={([yshift=-.9ex]current bounding box.center)}]{\node[fill=black,rotate=45,inner sep=.1ex, text height=0.75ex, text width=0.75ex] {};%
\node[ font=\color{white}] (wi) {};}}
\newcommand{\cG}{\mathcal G}
\newcommand{\dd}{\mathrm d}
\newcommand{\Lip}{\operatorname{Lip}}
\newcommand{\id}{\operatorname{id}}
\numberwithin{equation}{section}

\newcommand{\sgn}{\operatorname{sgn}}

\newcommand{\sn}{\mathbb S}

\newcommand{\dist}{\operatorname{dist}}
\definecolor{ADDED}{HTML}{144FBE}

\hypersetup{pdftitle={The Path Signature as a Vector Measure},pdfauthor={Alexander Schell}}
\title[The Signature as a Vector Measure]{The Path Signature as a Vector Measure}
\author[]{Alexander Schell}
\date{19 December 2026}
\begin{document}\raggedbottom
\begin{abstract}
The signature of a path, studied by Chen and central to rough path theory, is the sequence of its iterated integrals. For paths of bounded variation, we represent it by a single linear functional on continuous covector fields. Its moments are the iterated integrals, and its norm is the length of the reduced path, the shortest path with that signature. This functional-analytic view unites four questions: which series are signatures, when two paths share one, how to recover a path, and what finitely many levels determine. The functional integrates against a vector measure that records each increment at the signature of the path so far and depends only on the final signature. A group-like series is a signature if and only if, for some $L$ and all $n$, its $n$-th level has injective norm at most $L^n/n!$. The least such $L$ is the functional's norm. The norm of the running signature is the least admissible height, giving a self-contained proof of the Hambly-Lyons uniqueness theorem. Restricting the measure to signatures of norm at most $s$ gives the reduced path up to arclength $s$. Under a length bound, polynomial cutoffs yield linear maps that recover this path in variation from successive truncations. Without one, levels $n-1$ and $n$ suffice as $n\to\infty$. In dimension at least two, an arclength integral of a continuous function of the past and the unit tangent is uniformly recoverable from truncated signatures under a length bound exactly when the past enters only through its signature and the tangent enters linearly. These are precisely the values of the functional; the length is not among them. Given the length and a Lipschitz bound on the tangent, $N$ levels give the path with uniform error of optimal order $N^{-2}$. We also find all joint limits of running signature and direction along reduced paths of fixed length matching a shorter path's signature to ever higher levels.
\end{abstract}
\maketitle
\setlength{\abovedisplayskip}{4.2pt plus 3pt minus 1pt}
\setlength{\belowdisplayskip}{4.2pt plus 3pt minus 1pt}

\linepenalty=50 % Paragraph breaking through Section 2.

\section{Introduction}\label{sec:introduction}
\noindent
The signature of a path is the sequence of its iterated integrals \cite{chen1954iterated, chen1957integration}. For continuous paths of bounded variation (BV) with a fixed starting point, this sequence determines the path up to tree-like equivalence \cite{hambly2010uniqueness}, and it determines the solution of a controlled differential equation driven by the path, given the initial value and suitable vector fields \cite{lyons2007differential}. The latter fact is the starting point of rough path theory, which uses the concept of iterated integrals to extend controlled differential equations to irregular driving signals \cite{lyons1998differential}. In statistics and machine learning, (truncated) signatures of multivariate time series serve as feature vectors whose higher-order coordinates capture ordered interactions between the channels \cite{mcleod2026signature}. In mathematical finance, for example, linear functionals of time-augmented signatures can approximate continuous path-dependent payoffs \cite{lyons2020nonparametric,cuchiero2025universal} and help construct stopping rules for option pricing \cite{bayer2023optimal}. The coordinates of the signature are to paths what monomials are to vectors, and their expectations are to random paths what moments are to random vectors \cite{chevyrev2016signature}.\\[-0.5em]

\noindent
Implicit in the very recursion which defines the signature of a single path is a moment problem. Each iterated integral, taken up to a variable time, is itself an integrand (a test function) against the increments of the path. The whole signature thus appears as a countable record of the dual pairings (via their Stieltjes measures) of the coordinate increments of the path with test functions supplied by the path itself. 

This point of view was pursued in Section 2.2.2 of the author's PhD thesis \cite[pp.\,15-16 and 21-23]{schell2022nonlinear}, where the author asks how much of a path is preserved when its Stieltjes integration operator is restricted to the algebra spanned by these path-intrinsic test functions. The functional interpretation of the signature in terms of this restriction was, to the best of our knowledge, first made explicit in that thesis and is the starting point of this paper. With the test functions themselves depending on the very path at hand, the central question here is whether we can express the signature coordinates as moments in such a way that the test functions are common to all paths and only the measure depends on the path. If so, how and to what extent can we then recover the underlying path from this measure?\\[-0.5em]

\noindent
The key is to observe that the test functions of time generated by a path derive their \emph{structure} from an underlying universal (i.e., common to all paths) family of coordinate functions, with a given path $x : [0,1]\rightarrow V$ supplying merely the \emph{arguments} at which these coordinate functions are evaluated. (For convenience we take $V=\R^d$ and $x_0=0$, noting that our
functional interpretation extends without loss to continuous paths of bounded variation in any real Banach space.) Indeed, if we call the signature $P_x(t)\coloneqq S(x|_{[0,t]})$ of the path up to time $t$ its \emph{history} at $t$, then the iterated integral indexed by a word $w$ in the letters $1, \ldots, d$, taken up to time $t$, is simply the $w^{\mathrm{th}}$ coordinate of this history. For instance, the test function $t\mapsto x_t^j-x_0^j$, seen as a function of the history $q\coloneqq P_x(t)$, is simply the coordinate projection $q\mapsto q^j$, whichever path we started from. The same holds at every order. For each word $w$, let $p_w : q \mapsto q^w$ be the function which assigns to any history $q$ its $w^{\mathrm{th}}$ coordinate. The iterated integral indexed by $w$, taken up to time $t$, is then $p_w(P_x(t))$. Writing $wi$ for $w$ followed by the letter $i$, we have $p_{wi}(P_x(t)) = \int_0^t\!p_w(P_x(s))\,\mathrm{d}x^i_s$, with $p_\emptyset=1$. In particular, $p_{12}(P_x(t)) = \int_0^t\!x^1_s\,\mathrm{d}x^2_s$. Thus the whole family of test functions generated by $x$ is obtained by evaluating one and the same family $(p_w)$ of coordinate projections at the successive histories of $x$.\\[-0.5em]

Now in the dual pairings which give the signature, the path $x$ enters a second time, through its increments. To express these pairings in terms of the universal test functions $p_w$, note that the same history $P_x(t)$ which tells us where to evaluate $p_w$ can equally well tell us where to record the increment $\mathrm{d}x_t$. Recording each increment of $x$ at the history at which it occurs then gives us a vector measure, the \emph{history measure} $\nu_x$ of $x$. Its value $\nu_x(B)$ on a Borel set $B$ of histories is the net displacement accumulated by $x$ while $P_x(t)$ lies in $B$. In other words, $\nu_x$ is the pushforward $(P_x)_\#\mathrm d x$ of the increment measure under $P_x$. We then have
\begin{equation}\label{eq:separation-of-variables}
S(x)^{wi}=\langle\mathrm d x^i,p_w\circ P_x\rangle=\langle(P_x)_\#\mathrm d x^i,p_w\rangle=\langle\nu_x^i,p_w\rangle \qquad \text{for}\quad \langle\mu,f\rangle\coloneqq\int \!f\,\mathrm d\mu.
\end{equation}
If we pass from one path to another, both entries of the first pairing may change, while in the last pairing the test function $p_w$ is the same for every path and the measure $\nu_x$ gives zero mass to every set of histories which $x$ never visits. Thus the signature $S(x) = (S(x)^{wi})_{i,w}$ of $x$ is precisely the family of moments of $\nu_x$, and all path-dependence has passed to this measure. The moment representation \eqref{eq:separation-of-variables} places the universal hierarchy of these functions on one side of the pairing and all dependence on the path on the other.

\begin{figure}[!t]
\centering
\includegraphics[width=\linewidth]{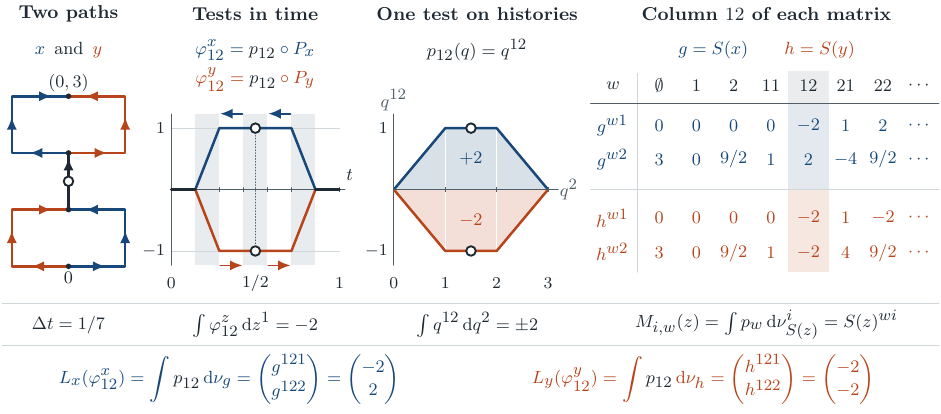}
\caption[One column of the signature]{\small\itshape For $z=x,y$ write $L_z(\varphi)\coloneqq\int\varphi(t)\,\mathrm{d}z_t$. The column indexed by the word $w$ in the signature matrix $(S(z)^{wi})_{i,w}$ is $L_z(\varphi_w^z)$, where $\varphi_w^z(t)\coloneqq S(z|_{[0,t]})^w$. Thus in this `path-functional representation' of the signature, both the integrand and the integrator depend on the path. To separate these two roles of $z$, we record each increment $\mathrm{d}z_t$ at the history $q=S(z|_{[0,t]})$, which gives the history measure $\nu_{S(z)}$ and expresses the same column as the moment $\int p_w\,\mathrm{d}\nu_{S(z)}$; see \eqref{eq:separation-of-variables}. The word alone now specifies the test $p_w(q)=q^w$, and the path supplies the measure. On the common ascent through the circled point, for instance, the paths $x$ and $y$ have identical increments, yet $p_{12}$ takes the values $1$ and $-1$ on their respective histories.}
\label{fig:word-column}
\end{figure}

With respect to the word basis $(p_w)_w$ of the polynomial functions on histories and the standard basis $(e_i)$ of $V$, by \eqref{eq:separation-of-variables} the signature of $x$ is simply the representation matrix $(S(x)^{wi})_{i,w}$ of the integration operator $f\mapsto\langle\nu_x, f\rangle$, where the choice of column $w$ alone specifies the test function as $i$ varies. See Figure \ref{fig:word-column} for an illustration (where the two paths give rise to different test functions of time, yet column $12$ of both matrices is obtained by integrating the same $p_{12}$ against their respective history measures).\\[-0.5em]

To define $\nu_x$ we have used the iterated integrals of $x$ up to every time $t$, and hence the entire running signature $t\mapsto P_x(t)$. Yet the measure $\nu_x$ is determined by the terminal signature $S(x)$ alone. Writing $g=S(x)$, we may therefore put $\nu_g=\nu_x$. Pairing $\nu_g$ with continuous covector fields on histories gives a single linear functional $I_g$ whose values $I_g(p_w e_i^\ast)=g^{wi}$ recover every nonempty signature coordinate. Here $e_i^\ast$ is the $i^{\mathrm{th}}$ coordinate covector.\\[-0.5em] 

Could we have recorded less of the past? On based $1$-Lipschitz paths on $[0,L]$, consider any continuous record whose terminal value determines the integral of each continuous function of its running value against $\dd x$. Starting with the constant function and integrating successively, we recover every signature coordinate. The signature itself is such a record, and every other such record determines it continuously (Proposition \ref{th:leastrecord}).\\[-0.5em]

% Conversely, we may ask how a history measure can be distinguished from an arbitrary vector measure. Recall for this that a tensor series with constant term $1$ is called \emph{group-like} if it satisfies the shuffle identities (which express the product of two signature coordinates as the sum over all shuffles of the corresponding words), and suppose that a finite $V$-valued measure $\mu$ has a compact support of group-like series in the topology of coordinatewise convergence. We show that if the series defined by $g^\emptyset=1$ and $g^{wi}=\int\!q^w\mu^i(\mathrm d q)$ is itself group-like, then $g$ is necessarily the signature of a BV path and $\mu$ is its history measure (Corollary \ref{cor:measure-rigidity}).\\[-0.5em]

% \noindent
% The problem of recognizing signatures among group-like series is thus reduced to a moment problem. We use this reduction to give a measure-theoretic proof of the following criterion: A group-like series $g$ is the signature of a path of length at most $L$ if and only if, for every $m\ge1$, its $m^{\mathrm{th}}$ tensor evaluated on any $m$ unit covectors has absolute value at most $L^m/m!$ (Theorem~\ref{th:wordimage}).\\[-0.5em]

\noindent
Moreover, the measure $\nu_x$ whose moments give $S(x)$ also encodes the geometry of the \emph{reduced path}, the shortest path with signature $S(x)$. Its variation measure $|\nu_x|$ records the arclength along this reduced path while the polar of $\nu_x$ records the unit tangent. Thus the length of the reduced path is the operator norm of $I_g$, the supremum of $I_g(F)$ over fields with $\|F\|_\infty\leq 1$. We use this relationship to recover the reduced path parametrized by arclength, with convergence in variation, via linear maps from successive truncations of the terminal signature.\\[-0.5em]

\noindent
Many quantities of interest (e.g.\ in mechanics) are accumulated in the course of a motion. The work done by a force field $F$ along a trajectory $z$, for instance, is $\int F(z_s)\cdot\mathrm d z_s$ and weights each displacement by the force acting at the time, while the distance travelled, $\int|\mathrm d z_s|$, adds up the magnitudes of the displacements. Since the signature coordinates are themselves also integrals along the path, it is thus natural to ask which \emph{other} integrals we can determine from them and to what accuracy.\\[-0.5em]

\noindent
Consider reduced paths $z$ in $\R^d$, $d\ge2$, starting at the origin, parametrized by arclength and of length at most $L>0$. The full signature determines $z$ and hence both of its above integrals. Suppose, however, that we are given only the first $N$ levels of its \emph{terminal} signature. At the first level, for instance, all we know is the net displacement of the path. For each fixed $z$, the length of our reconstruction converges to the length of $z$ as $N$ increases (Theorem \ref{thm:finite-inverse}). But can we tell from the levels already observed when this reconstruction is within a given accuracy? For example, if all $N$ observed levels vanish then our reconstruction has length zero, yet the unknown path may have any length between $0$ and $L$, however large $N$ may be (Proposition \ref{prop:compatible-lengths}). Hence in this case, no estimate of its length based on these observations alone can guarantee an absolute error smaller than $L/2$, which is attained by the constant estimate $L/2$.\\[-0.5em]

For work done along $z$, however, we can give just such a guarantee. Since the shuffle identity expresses the product of two signature coordinates as the sum over all shuffles on the corresponding words, the work done by a polynomial force field is, by the shuffle identity, a finite linear combination of signature coordinates. Approximating a continuous force field $F$ uniformly on the ball of radius $L$ to within $\varepsilon/L$ by a polynomial field thus allows us to determine the work to within $\varepsilon$ from finitely many signature levels. To see how far this property of work extends, write $\ell(z)$ for the length of $z$ and consider integrals of the form
\begin{equation}\label{eq:A_z}
A(z)=\int_0^{\ell(z)}\!\!\!\!\varphi(s,z|_{[0,s]},\dot z_s)\,\mathrm ds,
\end{equation}
where the contribution per unit of arclength may depend continuously on the distance already travelled, the full path so far and on the present direction of motion. We take the past $x$ to be any path starting at zero with Lipschitz constant at most one, extended constantly from $s$ to $L$; continuity is joint in $s$, the past (in the uniform norm) and the unit direction. 

The signatures of paths of length at most $L$ form a compact set in the topology of coordinatewise convergence, and by shuffle and Stone-Weierstrass the continuity of $A$ in the signature coordinates already suffices for a uniform approximation by finite linear combinations of them. Yet which continuous integrands $\varphi$ give $A$ this continuity, and can nonlinear approximation procedures recover any other functionals uniformly?\\[-0.5em]

For each fixed $z$ let $y$ range over all reduced paths of length at most $L$ whose signatures agree with $S(z)$ up to level $N$. Which such functionals are then `essentially' determined by finite signature truncations, i.e.\ for which $\varphi$ does the range of values $A(y)$ shrink to a point as $N\to\infty$, for every $z$? Using the history measure, we show that this happens precisely  when $A$ is continuous in the signature coordinates, and that this in turn holds if and only if
\begin{equation}\label{eq:A_z:2}
\varphi(s,z|_{[0,s]},u)=F(S(x))[u], \qquad\text{and hence}\qquad
A(z)=\int\!F(q)[\nu_z(\mathrm d q)],
\end{equation}
for some continuous covector field $F$ on the space of signatures of paths of length at most $L$ (Theorem \ref{th:whichintegrals}). Here the first equality must hold for every such past $x$, including those with waitings and retracings. Thus the dependence on the direction of motion must be linear, just as for work, but the force may now depend on the signature of the entire past. Moreover, although we allowed the number of levels needed to attain a given accuracy to depend on the individual path, we find that a single finite linear combination of signature coordinates achieves that accuracy for all these paths at once. Nonlinear reconstruction rules therefore do not enlarge this class.\\[-0.5em]

Having introduced the history measure to express the signature coordinates as integrals, we are thus led back to this measure by asking, conversely, which integrals we can determine to arbitrary accuracy from finitely many of these coordinates.

\subsection{The Story in a Nutshell}\label{subsec:nutshell}

\noindent
To recover a path $x$ from its history measure $\nu_x$ as announced, we will need to clarify how to tell from $\nu_x$ in which order to add up the increments it records: If $x$ starts at the origin, we can recover $x(t)$ from its increment measure $\mathrm{d}x$ simply by adding up the increments over $[0,t]$, but what is to take the place of the interval $[0,t]$ once the increments are recorded at histories? If we could tell from each history how far along the reduced path it occurs, we could recover the position of that path at arclength $s$ by adding up the increments recorded at all histories reached by arclength $s$. But how do we read this sum from the moments of the measure?\\[-0.5em]  

Consider first the case in which we manually provide the clock ourselves by adjoining time to the path. Among the coordinates of the resulting (`time-augmented') signature we then find the ordinary time moments of the increments, up to a factorial. Writing $\underline{x}(t)\coloneqq(t,x(t))\in \R\times V = \R^{1+d}$ for $0\le t\le 1$ and denoting the time letter by $0$ and a spatial letter by $i$, we have that
\begin{equation}\label{eq:first-moments}
S(\underline{x})^{0^ki}=\frac{1}{k!}\int_0^1\!\!t^k\,\mathrm d x_t^i \qquad(k\ge0,\ 1\le i\le d),
\end{equation}
where the one-letter word $0$ gives $t$ in the running signature. Since the polynomials $\R[t] = \operatorname{span}\{t^k\mid k\geq 0\}$ are dense in $C([0,1])$ (Stone-Weierstrass), the moments \eqref{eq:first-moments} determine each of the increment measures $\mathrm{d}x^i$ and hence, by integration over $[0,t]$, the path $x$. Suppose now that we are given only $S(x)$. \emph{Can we put time back into the signature?}\\[-0.5em]

\begin{figure}[!t]
\centering
\includegraphics[width=\linewidth]{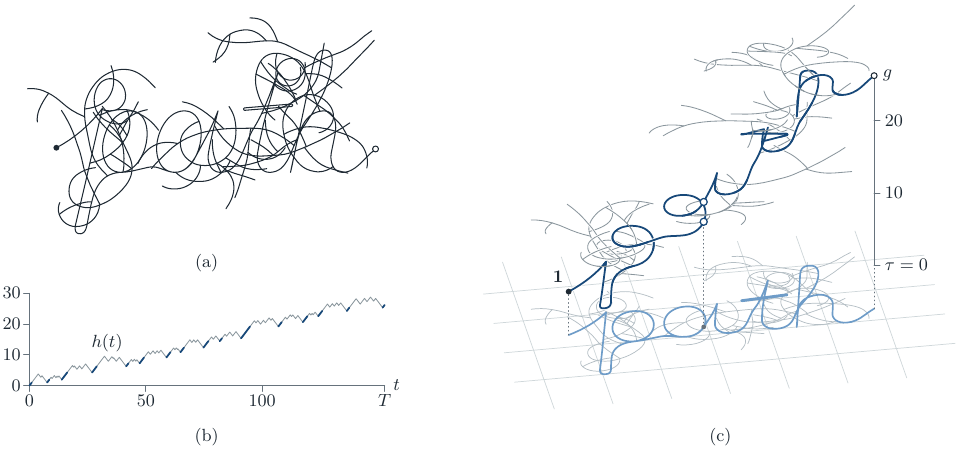}
\caption[Reading the reduced path from the history measure]{\small\itshape
The path $x$ in \emph{(a)} hides the word \texttt{path} among fifteen detours, each of which it retraces exactly.
In \emph{(b)} we plot $h(t)=\tau(P_x(t))$ against distance walked.
Each retracing turns the clock back. The distance walked is $T=\Var(h)(\approx152.62)$.
The final reading is $h(T)=\ell(g)(\approx26.22)$. Blue marks the last visit to each height up to $h(T)$.
In \emph{(c)} each history is drawn above its endpoint at its clock reading.
On the grey branches the outward and return increments cancel.
The last visits trace the blue arc $c_g$ from $\one$ to $g=S(x)$.
This arc carries $\nu_g$ and its projection onto the plane is precisely the reduced path $z_g$.
At height $\tau(c_g(s))=s$, the arc projects to $z_g(s)$, the point reached after spelling out the word up to arclength $s$.
A narrow loop preserves the bar of the \textup{t}. The two blue circles mark distinct histories with the same endpoint.}
\label{fig:intro-histories}
\end{figure}

It turns out that we can, and the `intrinsic' time we shall recover is a history-measure based representation of the arclength along the shortest representative of the given signature.\\[-0.5em]

Integrating $1$ successively $k$ times against $\mathrm{d}t$ gives the weight $t^k/k!$ in \eqref{eq:first-moments}. Starting again from $1$ and integrating instead against the $\mathrm d x^i$, we obtain the coordinates of $P_x(t)$. Setting apart the last integration as before, we have
\begin{equation}\label{eq:moments-history-measure}
g^{wi}=\int_0^1\!P_x(t)^w\,\mathrm{d}x_t^i =\int\!q^w\,\nu_g^i(\mathrm d q) \qquad \text{for}\quad \nu_g\coloneqq(P_x)_\#\mathrm d x .
\end{equation}
Why does \eqref{eq:moments-history-measure} determine $\nu_g$ from $g$ alone? On the union of the compact sets of histories visited by two paths, the $(p_w)$ separate points and span an algebra by shuffle, whence their moments determine the measure by the Stone-Weierstrass theorem (Proposition \ref{prop:boundaryDetermination}). 

Writing $K_L$ for the set of signatures of paths of length at most $L$, we then have for any such path $x$ with signature $g$ the \emph{integration functionals}
\begin{equation}\label{functional}
I_g : C(K_L;V^\ast) \rightarrow \R, \quad I_g(F)\coloneqq\int_0^1\!\!F(P_x(t))[\mathrm d x_t]=\int\!\!F(q)[\nu_g(\mathrm d q)].
\end{equation}
The advantage of representing\footnote{The correspondence $g\mapsto I_g$ between signatures and integration functionals is indeed injective: $I_g(p_w e_i^\ast)=g^{wi}$ recovers every nonempty coordinate of $g$, and conversely these coordinates determine $I_g$ on polynomial covector fields by linearity and hence on all of $C(K_L;V^\ast)$ by density.} the signature as the functional \eqref{functional} is that we can evaluate it on any polynomial covector field from finitely many signature coordinates. Indeed, the rule $I_g(p_we_i^\ast) = g^{wi}$ defines $I_g$ on polynomial covector fields by linearity even before we know whether the full sequence is the signature of a path. For a signature $g$, these coordinates determine $I_g$ on all of $C(K_L;V^\ast)$ by density.\\[-0.5em]

For constant fields $F\equiv\lambda$ we have $I_g(F)=\lambda(x_1-x_0)$ (i.e., these can only resolve endpoint information). The work of a force field $H$ along $x$, e.g., is $I_g(F)$ with $F(q) = H(q^{(1)})$, since $P_x(t)^{(1)} = x_t$. Allowing $F$ to vary with history enables recovery of the full geometry of the reduced path. We give the fields the supremum norm. With $\ell(g)$ denoting the length of the reduced path underlying $g$, we have in particular (Theorem \ref{thm:embedding})
\begin{equation}\label{eq:norm-intrinsic-clock}
\|I_g\| = \|\nu_g\|_{\mathrm{TV}}=\ell(g).
\end{equation}
The identity \eqref{eq:norm-intrinsic-clock} gives us the intrinsic clock of a signature that we announced above. Writing $z_g : [0,\ell(g)]\rightarrow V$ for the reduced path of signature $g$ parametrized by arclength and denoting $c_g\coloneqq P_{z_g}$, we see that each initial segment $z_g|_{[0,s]}$ has signature $c_g(s)$ and is itself reduced. In particular $\|\nu_{c_g(s)}\|_{\mathrm{TV}}= s$, whence the map 
\begin{equation}\label{eq:norm-intrinsic-clock:tau}
\tau(q)\coloneqq\|I_q\|=\|\nu_q\|_{\mathrm{TV}} \qquad\text{satisfies}\qquad \tau(c_g(s))=s\qquad(0\le s\le\ell(g)).
\end{equation}
What does this clock tell us along a path $x$ which is not necessarily reduced? Directly from the history measures we can show that $h(t)\coloneqq\tau(P_x(t))$ is the least admissible height in the sense of Hambly-Lyons \cite{hambly2010uniqueness}, which in particular yields a self-contained proof of their uniqueness theorem (Theorem \ref{thm:least-height} and Corollary \ref{cor:hambly2010uniqueness}). The length of $x$ is then the total variation of $h$, while the final value of $h$ is the reduced length of $x$ (Figure \ref{fig:intro-histories}).\\[-0.5em]

\noindent
Since $S(z_g)=g$ the moments in \eqref{eq:moments-history-measure} are the same for $z_g$ as for $x$, whence $(c_g)_\#\mathrm d z_g=\nu_g$ (Proposition  \ref{prop:boundaryDetermination}). From \eqref{eq:norm-intrinsic-clock:tau} we get that the history $c_g(t)$ belongs to $\{q\mid\tau(q)\le s\}$ if and only if $t\le s$, whence the sets $\{q\mid\tau(q)\le s\}$ therefore play precisely the role of the intervals $[0,s]$ on the space of histories. In particular,
\begin{equation}
\tau_\#\nu_g=\mathrm d z_g, \qquad\text{equivalently:}\qquad z_g(s)=\int_{[0,s]}\!\mathrm{d}z_g(t)=\nu_g(\{q\mid\tau(q)\le s\}) \quad (0\le s\le\ell(g)).
\end{equation}
In Figure \ref{fig:intro-histories}\,(c) the point on the blue arc at height $s$ projects to $z_g(s)$. The clock $\tau$ from \eqref{eq:norm-intrinsic-clock:tau} is common to all paths. Hence the single linear map $\nu\mapsto\tau_\#\nu$ recovers the increments of every reduced path in arclength. The history measure and its moment representation extend to paths in a real Banach space by testing the increments against continuous linear functionals.\\[-0.5em]

\noindent
We can now put time back into the signature: Writing $S^+(g)$ for the signature of $s\mapsto(s,z_g(s))$, we obtain
\begin{equation}\label{eq:intro-clock-moment}
S^+(g)^{0^ki}=\int_0^{\ell(g)}\!\frac{s^k}{k!}\,\mathrm{d} z_g^i(s)=\int\!\frac{\|I_q\|^k}{k!}\,\nu_g^i(\mathrm{d}q)
\end{equation}
from \eqref{eq:first-moments}. At the history $q=c_g(u)$ the weight $\|I_q\|^k/k!$ is precisely $u^k/k!$. Thus from $g$ alone we obtain the same time moments of the increments of $z_g$ as if we had recorded arclength as an extra coordinate from the outset. As in \eqref{eq:first-moments}, these moments determine each increment measure $\mathrm{d}z_g^i$ on $[0,\ell(g)]$, and hence $z_g$. It is in this sense that the signature supplies its own clock.\\[-0.5em]

How much of $g$ do we need to read this clock? By Theorem~\ref{th:paired}, one number per even level suffices. 

\noindent
In Euclidean coordinates we have
\begin{equation}
a_n(g)=\sum_{i_1,\ldots,i_n=1}^d g^{i_1i_1\cdots i_ni_n}\quad\text{and}\quad \ell(g)=\limsup_{n\to\infty}\big((2n)!\,|a_n(g)|\big)^{1/(2n)}.
\end{equation}
Can we also recognize a signature from these numbers? Recall for this that a tensor series with constant term $1$ is called \emph{group-like} if it satisfies the shuffle identities. For $d\ge2$ the paired sums alone cannot tell us whether a group-like series is a signature.\\[-0.5em]

By \eqref{eq:moments-history-measure}, if $g\in K_L$ then the $g^{wi}$ are the moments $\int p_w\,\dd\mu^i$ of a single finite $V$-valued measure $\mu$ on $K_L$. For group-like $g$ the converse holds as well (Proposition \ref{prop:mean-support}). The problem of recognizing signatures among group-like series is thus reduced to a moment problem. We use this formulation to give a measure-theoretic proof of the following criterion, which involves only the individual tensors of $g$. A group-like series $g$ is the signature of a path of length at most $L$ if and only if, for every $m\ge1$, its $m^{\mathrm{th}}$ tensor evaluated on any $m$ unit covectors has absolute value at most $L^m/m!$ (Theorem \ref{th:wordimage}). The least such $L$, when finite, is the length of the shortest path with signature $g$.\\[-0.5em]

This criterion also tells us how a history measure can be distinguished from an arbitrary vector measure. Suppose that a finite $V$-valued measure $\mu$ has compact support consisting of group-like series in the topology of coordinatewise convergence. We show that if the series defined by $g^\emptyset=1$ and $g^{wi}=\int\!q^w\mu^i(\mathrm d q)$ is itself group-like, then $g$ is necessarily the signature of a BV path and $\mu$ is its history measure (Corollary \ref{cor:measure-rigidity}).\\[-0.5em]

What if we cut the path at $t$ and start there? Recording each increment $\dd x_t$ at the signature of the path so rearranged gives a measure whose moments are the cyclic sums of signature coordinates. These sums separate conjugacy classes in the group of BV signatures. For two loops the sums agree precisely when the loops are tree-like equivalent after suitable choices of starting point (Theorem \ref{thm:cuts} and Corollary \ref{cor:cuts}), answering a question in \cite[Section 5]{diehl2024conjugation}.\\[-0.5em]

\noindent
Suppose now that we are given only the first $N$ levels of the signature, how well can we reconstruct a fixed reduced path as $N$ increases? And how different can another reduced path which agrees with the former on all $N$ levels still be? Figure \ref{fig:word-column} gives precisely the columns indexed by words of length less than $N=3$, with the last integration (the rows) accounting for the remaining spatial letter. What this gives of $I_g$ is its restriction
\begin{equation}\label{eq:intro-restricted-functional}
I_{g,N}\coloneqq I_g|_{\mathcal V_{N-1}} \qquad\text{for}\quad
\mathcal V_{N-1}\coloneqq\operatorname{span}\{p_w e_i^\ast\mid |w|<N,\ 1\le i\le d\}.
\end{equation}
With the operator norm \eqref{eq:norm-intrinsic-clock:tau} of $I_g$ returning the exact intrinsic clock, what time does the clock read if we take the norm $\tau_N(q)\coloneqq\|I_{q,N}\|$ of just this restriction? Here and below we keep the length bound $L$ fixed.\\[-0.5em] 

The first such clock, $\tau_1(q)\coloneqq\|I_{q,1}\|$, reads the distance from the starting point, $\tau_1(c_g(s))=\|z_g(s)\|$, and it may well run backwards when the path approaches its starting point. Since none of the clocks $\tau_N$ can advance by more than the travelled length, any time lost along the way is still missing at the endpoint (Lemma \ref{lem:clock-lag}),
\begin{equation}\label{eq:intro-clock-lag}
\sup_{0\le s\le\ell(g)}|s-\tau_N(c_g(s))|=\ell(g)-\tau_N(g)\longrightarrow0 \qquad (N\rightarrow\infty),
\end{equation}
where the convergence follows from the density of $\bigcup_{N\geq 1}\mathcal{V}_N$ in $(C(K_L;V^\ast), \|\cdot\|_\infty)$. How can we use \eqref{eq:intro-clock-lag} when the histories $c_g(u)$ at which to read the clock are themselves unknown? To recover $z_g(s)$, we have to add up the increments of $z_g$ up to arclength $s$, i.e.\ we count the increment $\mathrm{d}z_g(u)$ with weight $1$ if $u\le s$ and with weight $0$ otherwise. Since $u\le s$ if and only if $\tau(c_g(u))\le s$, this weighting transfers to history space via the test $\bmind_{\{\tau\le s\}}(q)$. Weighting the increments $\mathrm{d}z_g^i$ by $p_w$ gives us, more generally, column $w$ of the signature stopped at arclength $s$,
\begin{equation}\label{eq:intro-stopped-column}
c_g(s)^{wi}=\int_0^s\!p_w(c_g(u))\,\mathrm d z_g^i(u) =\int\!\bmind_{\{\tau(q)\le s\}}\,p_w(q)\,\nu_g^i(\mathrm d q)
\qquad(0\le s\le\ell(g)).
\end{equation}
The advantage of this last identity is that we know how to integrate any word polynomial against $\nu_g^i$ directly from the coordinates of $g$, see \eqref{eq:moments-history-measure}. Taking $w=\emptyset$ in \eqref{eq:intro-stopped-column} then allows us to recover the path itself by using polynomial clocks with the same control of the lag as $\tau_N$ (Lemma \ref{lem:explicit-clock}) to approximate the cutoff $\bmind_{\{\tau\le s\}}$ under the integral by word polynomials $R_{n,s}\equiv\sum_{|v|\le n}a_{n,v}(s)\,p_v$, chosen once for all paths of length at most $L$, giving us the approximation
\begin{equation}\label{eq:intro-linear-path}
z_{g,n}(s)\coloneqq\int\!R_{n,s}(q)\,\nu_g(\mathrm{d}q) =\sum_{|v|\le n}a_{n,v}(s)(g^{vi})_{i=1}^d
\end{equation}
of $z_g$. In Figure \ref{fig:word-column}, this amounts to pairing each row with the same coefficients $a_{n,v}(s)$, or equivalently to taking a single linear combination of the signature matrix columns. The history measure in \eqref{eq:moments-history-measure} allows us to control the approximation error directly via the cutoff error, as for each fixed $g\in K_L$ we will have
\begin{equation}\label{eq:intro-linear-path-error}
\|z_{g,n}(s)-z_g(s)\| \le\|R_{n,s}\nu_g-\nu_{c_g(s)}\|_{\mathrm{TV}}\longrightarrow0 \quad\text{uniformly in $0\le s\le\ell(g)$}.
\end{equation}
The same error bound extends from the position (level-$1$) to every higher coordinate of the running signature, with the total-variation bound \eqref{eq:intro-linear-path-error} multiplied only by a fixed word-dependent factor (Theorem \ref{thm:finite-inverse}).\\[-0.5em] 

\begin{figure}[!t]
\centering
\includegraphics[width=\linewidth]{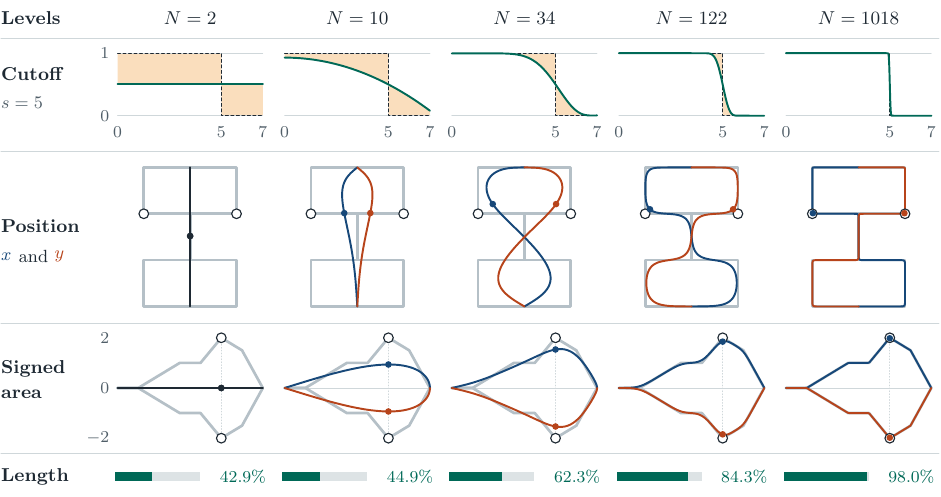}
\caption[Recovering position and signed area]{\small\itshape The two paths $z=x,y$ in Figure \ref{fig:word-column} run from $(0,0)$ to $(0,3)$ in seven unit steps, now parametrized by arclength $u\in[0,7]$. Let $A_z(s)$ denote the Lévy area of $z|_{[0,s]}$, i.e.\ the signed area of the initial arc of length $s$ closed by its chord. To stop at $s$ we give the increment $\mathrm{d}z_u$ at arclength $u$ the weight $\bmind_{\{u\le s\}}$. The top row shows this step (dashed) and its polynomial approximation $r_{N,s}^{\mathrm{fig}}(u)\coloneqq R_{N-2,s}(P_z(u))$ (green) for $s=5$ as constructed in Section \ref{sec:posArea}. The next two rows show, for $0\le s\le7$, the path- and area-approximants
\begin{equation}\setlength{\displaywidth}{\hsize}
\hat{z}_N(s)=\int_0^7\!r_{N,s}^{\mathrm{fig}}(u)\,\mathrm{d}z_u \qquad\text{and}\qquad
\hat{A}_{z,N}(s)=\tfrac12\int_0^7\!r^{\mathrm{fig}}_{N,s}(u)\bigl(z_u^1\,\mathrm d z_u^2-z_u^2\,\mathrm d z_u^1\bigr),
\end{equation}
respectively, cf.\ \eqref{eq:intro-linear-path} and paragraph thereafter. For both paths the same linear combination $Q$ in \eqref{eq:figure-clock} of the first four levels of the running signature $P_z(u)$ equals $u\mapsto u^2$, and so we write $\bmind_{\{u\le s\}}=\bmind_{\{u^2\le s^2\}}$ and take $r^{\mathrm{fig}}_{N,s}(u)$ to be a polynomial of degree at most $k$ in $u^2$. By the shuffle identity, $4k+1$ terminal signature levels suffice for position and $N=4k+2$ for signed area. Open circles mark the true values at $s=5$ and dots the estimates. At this time point we have $A_x(5)=2$ and $A_y(5)=-2$, although both paths finish with zero Lévy area. As in \eqref{eq:intro-linear-path-error} the shaded area bounds the position error at $s=5$, and as $N\to\infty$ even the largest such area over all times $0\le s\le7$ goes to zero. Thus both position and Lévy area are recovered uniformly in arclength. The bars show the fraction of the original length recovered at each step, $\operatorname{Var}_{[0,7]}(\hat{z}_N)/7$, which is the same for both paths.}
\label{fig:stopping-pair}
\end{figure}

\noindent
If, for instance, we wish to follow the signed area traced out by the first two coordinates of $z_g$, we could first reconstruct the path as above and then integrate along it. But since the area up to arclength $s$ is simply $\tfrac12(c_g(s)^{12}-c_g(s)^{21})$, we may as well use \eqref{eq:intro-stopped-column} again to approximate its entire evolution by linear operations on the terminal data alone. Figure \ref{fig:stopping-pair} illustrates this for the two paths of Figure \ref{fig:word-column}. More generally, any linear combination of signature coordinates which approximates a function on $K_L$ to a given accuracy does so with the same accuracy throughout the evolution of the path, since $c_g(s)\in K_L$ for every $s$. As we refine this approximation, we may need higher levels of the signature. This prompts the question how many levels of the running signature we can recover from the terminal signature.\\[-0.5em]

\noindent
The advantage of recovering whole levels of the signature is that it frees us from having to choose a fixed linear combination. Recovering the first $m$ signature levels at arclength $s$ amounts to recovering the restriction $I_{c_g(s), m}$. Now if $F\in\mathcal V_{m-1}$, then $R_{n,s}F\in\mathcal V_{n+m-1}$ by the shuffle identity, so that we can evaluate $I_g(R_{n,s}F)$ for every such $F$ from the first $N=n+m$ levels of $g$ (in \eqref{eq:intro-linear-path} we used $F\equiv e_i^\ast$ only). The total variation bound in \eqref{eq:intro-linear-path-error} then affords us a control of all these approximations at once, however large our $m$ may be. For a suitable choice of the polynomials, we may then let $n\equiv n(N)$ go to infinity as slowly as we like and, taking $n=o(N)$ and $m=N-n$, obtain
\begin{equation}
\sup_{0\le s\le\ell(g)}\ \sup_{\substack{F\in\mathcal V_{m-1}\,:\,\|F\|_\infty\le1}} \big|I_g(R_{n,s}F)-I_{c_g(s)}(F)\big|\longrightarrow0 \qquad (N\to\infty),
\end{equation}
for each fixed $g\in K_L$. Thus from $N$ levels of the terminal signature we can recover $N-o(N)$ levels of the running signature uniformly in arclength, and at every fixed level we obtain convergence not just uniformly but even in variation (Theorem \ref{thm:finite-inverse}). In particular, one and the same sequence of linear maps recovers in variation every reduced path of length at most $L$ which is parametrized by arclength and extended constantly to $[0,L]$. Since the maps $I_{g,N}\mapsto z_{g,n(N)}$ are in fact contractions from the operator norm defining the approximate clock to the variation norm on paths, our reconstruction is stable in variation uniformly in $N$ even for inexact data, provided the error in $I_{g,N}$ goes to zero in operator norm as $N\rightarrow\infty$.\\[-0.5em]

For a random path of length at most $L$, applying these same maps to the expected signature recovers the mean reduced path in variation (Section \ref{sec:two-main}).\\[-0.5em]

We can dispense with the length bound. For each nontrivial signature $g$ we need only levels $n-1$ and $n$ at the $n^{\mathrm{th}}$ step, which are nonzero for all sufficiently large $n$ (Corollary \ref{cor:length-limit}). At each position we then choose the vector whose insertion into $g^{(n-1)}$ best approximates $ng^{(n)}$ in the least-squares sense. These vectors give the successive velocities of a polygon, and as $n\to\infty$ these polygons converge in variation to the reduced path at constant speed on $[0,1]$, while $n\|g^{(n)}\|/\|g^{(n-1)}\|\to\ell(g)$ in Euclidean tensor norms. Both conclusions remain valid if the relative errors in the two tensors go to zero (Theorem \ref{th:two}).\\[-0.5em]

For unit-speed paths on $[0,1]$ with a common $\alpha$-Hölder bound on the unit tangent we also give rates for linear reconstruction from the odd levels through $N$. In dimension at least two the optimal uniform errors are of order $N^{-\alpha}$ for velocity when $\alpha>1/4$ and $N^{-1-\alpha}$ for position when $\alpha\ge1/3$ (Theorem \ref{thm:short-rates}).\\[-0.5em]

If we assume only a length bound $L$, how different can two reduced paths still be when their signatures agree through level $N$? Write for this $K_{L,N}(g)\coloneqq\{h\in K_L\mid I_{h,N}=I_{g,N}\}$ for the set of signatures that agree with $g$ through level $N$. The functionals in $\{I_h\mid h\in K_{L,N}(g)\}$ then agree on $\mathcal V_{N-1}$, but how closely must they agree on a given field $F\in C(K_L;V^\ast)$, and how closely must their norms agree? Writing $\operatorname{osc}$ for the diameter of the corresponding range, we have in dimension at least two that
\begin{equation}
\operatorname{osc}_{h\in K_{L,N}(g)} I_h(F)\longrightarrow 0, \qquad\text{while}\qquad \operatorname{osc}_{h\in K_{L,N}(g)} \|I_h\|\longrightarrow L-\ell(g) \qquad (N\to\infty).
\end{equation}
The first limit follows by the same argument as in the work example above, while for taking the norm we have to involve a supremum over the entire unit ball of covector fields, and the fields needed to detect the length may vary with the path. Indeed, the least length that is consistent with the observations lies between $\tau_N(g)$ and $\ell(g)$, while every length between $\ell(g)$ and $L$ is attained, however large $N$ may be (Proposition \ref{prop:compatible-lengths}).\\[-0.5em]

\noindent
Both $I_g(F)$ and $\|I_g\|$ are integrals along $z_g$ (the latter is the integral of $1$ against arclength), and so we return to our question about the functionals $A_\varphi(g)\coloneqq A(z_g)$ from \eqref{eq:A_z}. For each fixed $g$ we can recover $A_\varphi(g)$ from successive truncations for every such $\varphi$ (Lemma \ref{lem:pointwise-recovery}). Why does the stronger requirement that the range shrink to a point imply \eqref{eq:A_z:2}?\\[-0.5em]

We show that if the range always shrinks to a point, then the integral is left unchanged by replacing a path by the shortest path with the same signature. Section \ref{sec:integrals} establishes this also for pasts with waits or speed less than one, by averaging the integrand at each instant over unit directions whose mean is the velocity.\\[-0.5em]

Append the same short straight segment to two pasts with the same signature. The two extended paths again have the same signature, so the increments of the integral agree. Dividing by the length of the segment and letting it go to zero shows that the past enters the integrand only through its signature. If either past already has duration $L$, scale both pasts in space and time by the same factor $0<\lambda<1$ and then let $\lambda\uparrow1$.

\begin{figure}[!t]
\centering
\includegraphics[width=\linewidth]{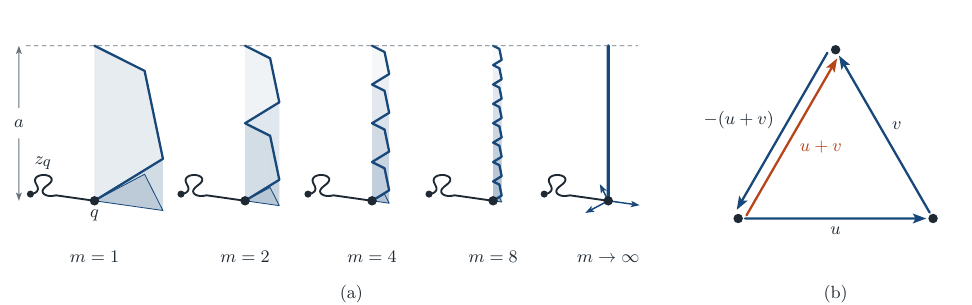}\par
\caption[Cancellation at a fixed history]{\small\itshape \emph{(a)} After reaching history $q$, walk $m$ times around a triangle of perimeter $a/m$. The vertical axis records the arclength travelled since reaching $q$. The distance added remains $a$, while the signed area goes to zero but is nonzero for every finite $m$. For fixed $N$ we reserve an arbitrarily short part of $a$ to correct the first $N$ levels exactly (Lemma \ref{lem:correct-levels}). \emph{(b)} The oriented sides are proportional to $u,v,-(u+v)$. Each direction contributes in proportion to the length of its side.}
\label{fig:triangles}
\end{figure}

To see why the direction of the segment must enter linearly, fix a history $q$ and $0<a<L-\ell(q)$ and imagine that, on reaching the end of $z_q$, we keep walking $m$ times around a triangle of perimeter $a/m$ (Figure \ref{fig:triangles}). Then as $m$ increases, the total distance added by the triangle traversal remains $a$, yet the running signature stays ever closer to $q$ throughout this whole evolution. In the limit the history is fixed at $q$ and each direction is weighted by the length of its side. For each fixed $N$, Lemma \ref{lem:correct-levels} realizes this limiting distribution along a sequence of reduced paths of length $\ell(q)+a$ whose first $N$ levels agree \emph{exactly} with those of $q$. No rule using just these levels can distinguish the paths from $z_q$. Since the range of possible integral values shrinks to a point as $N$ increases, the contributions of the three sides, evaluated at their common history $q$, must add to zero. A trip along a segment and back likewise shows that reversing a displacement reverses its contribution. Comparing the two ways of getting from one vertex to another, directly or via the third, we hence find that at a fixed history two displacements contribute just as much as their sum.

Together these two observations give precisely \eqref{eq:A_z:2}. The resulting covector field is continuous because the signature map from the compact space of pasts onto $K_L$ is a quotient map. In this case the oscillation of $A_\varphi$ on $K_{L,N}(g)$ goes to zero uniformly in $g$. Thus the uniformly recoverable path integrals \eqref{eq:A_z} are precisely the integrals of continuous covector fields against the very measure whose moments are the signature coordinates. 

The same criterion governs uniform recovery of $\E[A_\varphi]$ from expected signature levels (Proposition \ref{prop:mean-signature-recovery}).

\noindent
Linearity in the present direction alone does not suffice for uniform recovery. For $\varphi(s,x,u)=su^i$, for instance, we obtain the first time moment in \eqref{eq:intro-clock-moment}. When the first $N$ spatial levels vanish, its range is $(-L^2/4,L^2/4)$ for every $N\ge1$ (see \eqref{eq:time-uncertainty}).\\[-0.5em]

Suppose finally that we fix both $g$ and a length $L>\ell(g)$. For a continuous integrand $f(q,u)$ depending on the past through its history $q$, which integrals are then independent of the representative? This happens precisely when, for a single constant $c$, the function $f(q,\cdot)-c$ is odd at every accessible history $q$, i.e.\ whenever $\ell(q)+\ell(q^{-1}g)\le L$. For the oscillation over reduced paths of length $L$ that agree with $g$ through successively higher levels to vanish, $f(q,\cdot)-c$ must instead be linear at each such $q$, and this is sufficient. We deduce both criteria from a description of the possible joint limits of history and direction in which the approximating reduced paths may even be taken real analytic (Theorem \ref{th:joint} and Corollary \ref{th:onecost}).

\subsection{Related Works}
After Chen \cite{chen1958integration} proved that the signature determines an irreducible piecewise regular continuous path up to translation and continuous increasing reparametrization, Hambly and Lyons \cite{hambly2010uniqueness} proved uniqueness up to tree-like equivalence for continuous BV paths. Boedihardjo, Geng, Lyons and Yang \cite{boedihardjo2016signature} then extended uniqueness to weakly geometric rough paths. In their proof, \cite{boedihardjo2016signature} show that the terminal signature determines the integrals of smooth compactly supported one-forms along the truncated running signature. Most recently, Schachermayer, Teichmann and Tissot-Daguette \cite{schachermayer2026elementary} gave an elementary proof of signature uniqueness using planar winding numbers. For planar loops of finite $p$-variation with $p<2$, Boedihardjo, Ni and Qian \cite{boedihardjo2014uniqueness} identified certain log-signature coefficients with the moments of the winding number.

In our present paper, we represent every nonempty signature coordinate of a continuous BV path as a moment of its history measure and show that the least admissible height is the norm of the running integration functional (Theorem \ref{thm:least-height}); this identification in particular yields a self-contained proof of the Hambly-Lyons uniqueness theorem (Corollary \ref{cor:hambly2010uniqueness}). The same norm measures how far two reduced paths agree and determines the length of their longest common initial segment; if this length is $r$, then $\|I_g-I_h\|=\ell(g)+\ell(h)-2r$ (Proposition \ref{cor:signatureTree}).\\[-0.5em]

For the image of the signature, Le Donne and Züst \cite{ledonne2021space} gave a criterion in terms of distances in free nilpotent groups. The question of a factorial bound appears in \cite{boedihardjo2025cartan,medwed2026metric}. In a seminar abstract, Medwed \cite{medwed2026full} announced a characterization by factorial growth with the optimal bound giving reduced length. Our proof of Theorem \ref{th:wordimage} uses insertions into words of unit covectors to construct the increment measure of a BV path realizing the given series. Medwed \cite{medwed2026recovering} also recently proved the tree-reduced form of the length conjecture of Chang, Lyons and Ni \cite{chang2018supermultiplicativity} for reasonable tensor algebra norms in real Banach spaces. In Corollary \ref{cor:length-limit} we give an alternative proof of the length formula using the intrinsic clock identity \eqref{eq:two-clock-readings} obtained in our analysis of the image of the signature. The paired sums in Theorem \ref{th:paired} already occur in the hyperbolic development used by Lyons and Xu \cite{lyons2017hyperbolic} to recover the length of $C^2$ paths parametrized by arclength.\\[-0.5em]

Geng \cite{geng2017reconstruction} gave a reconstruction procedure for rough paths from the full signature, and Lyons and Xu \cite{lyons2018inverting} recovered regular paths by symmetrization. Our linear reconstruction maps in Theorem \ref{thm:finite-inverse} act on the whole space of observations, including data that no path realizes. The insertion method goes back to Chang and Lyons \cite{chang2018thesis,chang2019insertion}. We use the least-squares rule of Fermanian, Chang, Lyons and Biau \cite{fermanian2024insertion} and prove convergence in variation along the full sequence for every nonconstant reduced BV path (Theorem \ref{th:two}).\\[-0.5em]

Signature-based approximation theorems for continuous path functionals often include time as an extra coordinate \cite{cuchiero2025universal}. On compact sets of paths modulo tree-like equivalence, continuity in the spatial signature coordinates already suffices for uniform approximation by linear combinations of these coordinates \cite[Theorem 4.1]{cass2024topologies}. Theorem \ref{th:whichintegrals} identifies exactly which continuous integrands in \eqref{eq:A_z} give rise to this continuity. It also shows that allowing nonlinear reconstruction rules cannot recover a larger class of these integrals uniformly on $K_L$.

\subsection{Structure of the Paper} 
Section \ref{sec:functionalFoundation} constructs the functionals $I_g$ and proves the minimality of the signature among records of the past closed under integration. Section \ref{sec:dualMass} identifies $\|I_g\|$ with the reduced length and uses the resulting intrinsic clock to recover the reduced path linearly from the history measure $\nu_g$. Section \ref{sec:image} characterizes signatures among group-like series by a sharp factorial bound. It also characterizes the measures arising from a single path or by averaging over paths, and the weights that correspond to stopping at a fixed or random arclength. Section \ref{sec:inversion} recovers the reduced path in variation in two ways, linearly from successive signature truncations given a length bound, and from two consecutive levels of increasing order without such a bound. It also gives sharp rates for linear reconstruction of regular paths. Section \ref{sec:allpast} shows that the uniformly recoverable path integrals of the form \eqref{eq:A_z} are precisely the evaluations $I_g(F)$ at fixed continuous covector fields $F$, and gives sharp error bounds for length and stopping.

\section{The Signature as an Integration Functional} \label{sec:functionalFoundation}
\noindent
We first justify the notation $\nu_g$ in \eqref{eq:moments-history-measure}. How can the terminal signature $g=S(x)$ determine the history measure of $x$ when, even on a line (Example \ref{ex:kx_segment}), it need not determine the set of histories $K_x\coloneqq\{S(x|_{[0,t]})\mid 0\leq t\leq 1\}$ visited by $x$?

\subsection{The Stieltjes Measure and Integration Operator}
Equip $V=\R^d$ with its Euclidean norm. Fix a continuous bounded-variation path $x : [0,1]\rightarrow V$ based at $x_0=0$, and denote its variation by
\begin{equation}
\Var(x;[s,t])\coloneqq\sup_{s=t_0<\cdots<t_m=t}\sum_{j=1}^m\|x_{t_j}-x_{t_{j-1}}\|_V,\quad\text{with}\quad \Var(x)\coloneqq\Var(x;[0,1]),
\end{equation}
where the supremum runs over all (finite) partitions of $[s,t]$. The increments $\dx((s,t])\coloneqq x_t - x_s$ and $\dx(\{0\})\coloneqq 0$ satisfy $\|\dx((s,t])\|_V\leq \Var(x;[s,t])$, so they extend by continuity with respect to the Lebesgue-Stieltjes measure of $t\mapsto \Var(x;[0,t])$ to an atomless $V$-valued Radon measure $\dx : \mathcal{B}([0,1])\rightarrow V$. With $a(t)\coloneqq\Var(x;[0,t])$, the Stieltjes measure $\d a$ dominates $|\dx|$ on each interval, and taking the supremum of the sums of increment norms over interval partitions implies the reverse inequality, so $\|\dx\|_{\mathrm{TV}}=\Var(x)$.\\[-0.5em]

Integration against $\dx$ defines the scalar-test Stieltjes operator of \cite[Section 2.2.2]{schell2022nonlinear}, used also in Figure \ref{fig:word-column},
\begin{equation}\label{eq:stieltjes-op}
L_x:C([0,1])\to V,\qquad L_x(\varphi)\coloneqq\int_0^1\!\varphi(t)\,\dx_t,
\end{equation}
and the estimate $\|L_x(\varphi)\|_V\le\|\varphi\|_\infty\!\Var(x)$ makes $L_x$ a bounded linear map. The same notation is used on any compact time interval.

\subsection{The History Measure and its Moments}
With standard basis $e_1,\ldots,e_d$ of $V$, dual basis $e_1^*,\ldots,e_d^*$ and a formal tensor series $q\equiv(q^{(n)})_{n\ge0}\in E\coloneqq\prod_{n\ge0}V^{\otimes n}$\label{def:tensor-series}, write $p_w(q)\coloneqq q^w$ for the coordinate of $q^{(n)}$ indexed by the word $w=i_1\cdots i_n$ in the letters $1,\ldots,d$, that is $w\in[d]^\ast$ for $[d] \coloneqq \{1,\ldots,d\}$. We endow $E$ with the topology of coordinatewise convergence. The empty word $\emptyset$ has length zero and gives $q^\emptyset=q^{(0)}$, and $wi$ appends $i$ to $w$. Define the running signature $P_x : [0,1]\rightarrow E$ by $P_x(t)^\emptyset\coloneqq 1$ and the recursion
\begin{equation}\label{eq:sig-recursion-def}
P_x(t)^{wi}=\int_0^t\!P_x(s)^w\,\dx_s^i,
\end{equation}
and write $g\coloneqq S(x) \coloneqq P_x(1)$ for the terminal signature and $S^{(n)}(x)\coloneqq g^{(n)}$. Equivalently, for $n\ge1$,
\begin{equation}\label{eq:sig-simplex-def}
P_x(t)^{(n)}=\int_{0<t_1<\cdots<t_n<t}\dx_{t_1}\otimes\cdots\otimes\dx_{t_n} = \int_0^t\!P_x(s)^{(n-1)}\otimes\mathrm{d}x_s.
\end{equation}
By induction in \eqref{eq:sig-recursion-def}, each coordinate of $P_x$ is continuous and of bounded variation, whence in particular the above trace $K_x=P_x([0,1])$ is compact.\\[-0.5em] 

Write $\mathcal G_\infty$ for the set of \emph{group-like} series, i.e.\ those $q\in E$ with $q^\emptyset=1$ that satisfy the shuffle identities
\begin{equation}\label{eq:shuffle}
p_u(q)p_v(q)=\sum_{w\in u\sha v}p_w(q),
\end{equation}
with $u\sha v$ the multiset of interleavings of $u$ and $v$ (see, e.g., \cite[$\S$ 1.4]{reutenauer1993free}). To obtain \eqref{eq:shuffle} for $q=P_x(t)$ we can simply split the product of the ordered simplices $\{t_1<\cdots<t_{|u|}\}$ and $\{s_1<\cdots < s_{|v|}\}$ in $(0,t)$ according to the interleavings of the integration times, noting that the diagonals are null for the product of the variation measures since $|\dx|$ is atomless. Thus $K_x\subset\mathcal G_\infty$.\\[-0.5em] 

The pushforward of $\dx$ along $P_x$ places each path increment at the signature history where it occurs. Set
\begin{equation}\label{eq:history-measure_g}
\nu_x\coloneqq(P_x)_\#\dx : \mathcal{B}(G_\infty)\rightarrow V,\qquad \nu_x(B)=\dx(P_x^{-1}(B))=\int_0^1\!\bmind_B(P_x(t))\,\dx_t.
\end{equation}
Pulling back Borel partitions gives $|\nu_x|\le(P_x)_\#|\dx|$, so $\nu_x$ is finite and supported on $K_x$. 

\begin{example}\label{ex:kx_segment} Let $x_t=a(t)e_1$ traverse a unit segment and then retrace it. Then $P_x(t)^{1^k}=a(t)^k/k!$ (chain rule), and all words containing any other letter give zero. On its way back $x$ visits the same histories in reverse order, whence $S(x)=\one=(1,0,0,\ldots)$ and $\nu_x=0$ as for the constant path, yet $K_x$ is not a singleton. \hfill $\bdiam$
\end{example}

As mentioned in the introduction, the signature $g$ is precisely the family of `last-letter moments' of $\nu_x$ (apart from its constant term). Indeed, for the tests $\varphi_w^x\coloneqq p_w\circ P_x$ of Figure \ref{fig:word-column}, \eqref{eq:stieltjes-op}, \eqref{eq:sig-recursion-def} and \eqref{eq:history-measure_g} give
\begin{equation}\label{eq:history-column}
\big(S(x)^{w1}, \ldots, S(x)^{wd}\big) = \int p_w\,\mathrm d\nu_x=L_x(\varphi_w^x)=\sum_{i=1}^d g^{wi}e_i,
\end{equation}
with $\nu_x^i\coloneqq e_i^\ast\circ\nu_x$ for each $i=1,\ldots, d$, cf.\ \eqref{eq:separation-of-variables}. For integration along the running signature see \cite{boedihardjo2016signature}.\\[-0.5em]

The following shows that the history measure $\nu_x$ is fully determined by the terminal signature $g$ of $x$. 
\begin{proposition}\label{prop:boundaryDetermination}
Every compactly supported finite $V$-valued Borel measure $\mu : \mathcal{B}(\mathcal{G}_\infty)\rightarrow V$ is uniquely determined by its word moments $(\int p_w\,\mathrm{d}\mu)_{w\in[d]^\ast}$. In particular, $\nu_g\coloneqq\nu_x$ is independent of the representative $x$ of $g$ and \mbox{is the unique such measure satisfying $\int p_w\,\mathrm d\nu_g^i=g^{wi}$ for every word $w\in[d]^\ast$ and every letter $i\in[d]$.}
\end{proposition}
\begin{proof}
Let $\mu$ and $\tilde\mu$ have the same moments and let $K\coloneqq \supp(\mu)\cup\supp(\tilde\mu)$ be the union of the supports of the two measures. By \eqref{eq:shuffle} the span of the $p_w$ on $K$ is a point-separating unital subalgebra of $C(K;\R)$, hence uniformly dense therein by Stone-Weierstrass. Thus $\mu$ and $\tilde\mu$ agree on $C(K;\R)$, whence $\mu=\tilde\mu$. For any other representative $y$ of $g$, \eqref{eq:history-column} gives the same moments for $\nu_x$ and $\nu_y$, so uniqueness gives $\nu_y=\nu_x$.
\end{proof}

For a representative $x$ of $g$ and coordinates $\varphi_w^x:t\mapsto p_w(P_x(t))$, consider the history-test space $\mathcal D_x\coloneqq\operatorname{span}\{\varphi_w^x\mid w\in [d]^\ast\}\subset C([0,1])$. This is a unital algebra by \eqref{eq:shuffle}, and since tensor coordinates separate $K_x$,
\begin{equation}\label{eq:stieltjes-history-completion}
\overline{\mathcal D_x}^{\,\|\cdot\|_\infty}\!=\{f\circ P_x\mid f\in C(K_x)\}
\quad\text{and}\quad \int_{K_x}\!f\,\mathrm{d}\nu_g = L_x(f\circ P_x)
  \quad(f\in C(K_x))
\end{equation}
by Stone-Weierstrass and pushforward integration, where $\nu_g=\nu_x$ by Proposition~\ref{prop:boundaryDetermination} and pullback by $P_x$ is isometric. Thus the completed restriction of the Stieltjes operator $L_x$ from \eqref{eq:stieltjes-op} acts precisely on continuous functions of signature history. Since $P_x\colon[0,1]\to K_x$ is a quotient map, these are just the continuous functions of time taking the same value at any two visits to the same history. On the retraced segment of Example \ref{ex:kx_segment} above, every such test integrates to zero against $\dx$. 

\subsection{A Common Space of Histories}
Concatenation of tensor series is given by $(gh)^w=\sum_{uv=w}g^u h^v$, i.e.\ the Cauchy product, with unit $\one$ and inverses determined recursively for series with constant term one. Moreover, the product of two group-like series is again group-like, see e.g.\ \cite[Proposition 1.8]{reutenauer1993free}.\\[-0.5em]  

\noindent
For based $BV$ paths $x$ and $y$, let $x\ast y$ traverse $x$ and then $x_1+y$, rescaled to $[0,1]$, and let $\overleftarrow{x}(t)\coloneqq x(1-t) - x(1)$ denote the based time-reversal of $x$. By Chen's identity \cite{chen1957integration} and reversal, we have that
\begin{equation}\label{eq:chen}
P_{x\ast y}=P_x\ast(S(x)P_y)\qquad\text{and}\qquad S(x\ast y)=S(x)S(y)\qquad\text{and}\qquad S(\overleftarrow x)=S(x)^{-1},
\end{equation}
where $P_x\ast(S(x)P_y)$ runs first through $P_x$ and then through the left translate $S(x)P_y$. The first two identities follow by splitting the ordered simplex in \eqref{eq:sig-simplex-def} at the joining time; for the third, $S(x)P_{\overleftarrow x}(t)$ and $P_x(1-t)$ start at $S(x)$ and satisfy the same recursion in the increments of $\overleftarrow x$ by \eqref{eq:sig-recursion-def}. Thus the signatures form a group $G$, and $K_x\subset G$ because $P_x(t)$ is the signature of $x|_{[0,t]}$. A segment of increment $v$ has signature $\exp(v)\coloneqq(v^{\otimes n}/n!)_{n\ge0}$, and dilating a path by a factor $a$ multiplies the $n^{\mathrm{th}}$ level of its signature by $a^n$.\\[-0.5em]

For $g,h\in G$ and the left translation $\tilde L_g\colon q\mapsto gq$ we have
\begin{equation}\label{eq:between}
\nu_{gh}=\nu_g+(\tilde L_g)_\#\nu_h \qquad\text{and}\qquad \|\nu_h-\nu_g\|_{\TV}=\|\nu_{g^{-1}h}\|_{\TV}.
\end{equation}
The first identity follows by pushing forward the increments in \eqref{eq:chen}, and applying this identity to $g$ and $g^{-1}h$ yields $\nu_h-\nu_g=(\tilde L_g)_\#\nu_{g^{-1}h}$, which implies the second identity in \eqref{eq:between} since $\tilde L_g$ is a homeomorphism of $\mathcal G_\infty$ with inverse $\tilde L_{g^{-1}}$ (whence its pushforward preserves variation).\\[-0.5em] 

For $L>0$ put $K_L\coloneqq\{S(x)\mid\Var(x)\le L\}$, so $\Var(x)\le L$ implies $K_x\subset K_L$, giving the chain of inclusions
\begin{equation}
K_x\subseteq K_L\subseteq G\subseteq\mathcal G_\infty \qquad\text{whenever}\quad \Var(x)\leq L.
\end{equation}
We refer to $K_L$ as `a common space of histories' for all paths of length at most $L$. 
\begin{lemma}\label{lem:gl-is-compact}
Let $x_j,x\colon[0,T]\to V$ be based continuous paths.
If $x_j\to x$ uniformly and $\sup_j\Var(x_j)<\infty$,
then $P_{x_j}\to P_x$ uniformly on $[0,T]$ in each word coordinate.
In particular, $K_L$ is compact in the topology of coordinatewise convergence.
\end{lemma}
\begin{proof}
The first assertion follows from \cite[Proposition  7.15]{friz2010multidimensional} by taking the truncation level to be the length of the word in question (and rescaling time to $[0,1]$). The set $\mathfrak L_1$ of all based $1$-Lipschitz paths on $[0,L]$ is guaranteed compact in the uniform topology by Arzelà-Ascoli, and the first assertion yields that $S : \mathfrak L_1\rightarrow E$ is continuous. Since signatures are invariant under reparametrization, parametrizing by arclength and extending constantly to $[0,L]$ then gives $S(\mathfrak L_1)=K_L$. Hence $K_L$ is compact.
\end{proof}

Write $\mathcal{A}\coloneqq\operatorname{span}\{p_w\mid w\in[d]^\ast\}$ for the algebra of word polynomials on $\mathcal G_\infty$.

\begin{remark}\label{rem:word-basis} Note that the tests $\varphi_w^x$ in \eqref{eq:stieltjes-history-completion} are not linearly independent in general. On $K_L$, however, the system $(p_w\,|\,w\in[d]^\ast)$ is a basis of the algebra of polynomials in finitely many signature coordinates. Indeed: they are generating by \eqref{eq:shuffle}, and for linear independence suppose that a finite sum $\zeta\coloneqq \sum_w a_w p_w$ vanishes on $K_L$. Then $a_\emptyset = \zeta(\bm{1})=0$. Fix any nonempty word $w_0 \coloneqq i_1\cdots i_k$ in this sum, and let $q_{w_0}(t)$ be the signature of the piecewise-linear path starting at $0$ with successive increments $t_1e_{i_1}, \ldots, t_ke_{i_k}$, for $t = (t_1, \ldots, t_k)\in\R^k$. By \eqref{eq:chen} then $q_{w_0}(t)=\exp(t_1e_{i_1})\cdots\exp(t_ke_{i_k})$, whence $\mathfrak{p}_{w_0}\coloneqq\zeta(q_{w_0})$ is a polynomial in $t_1,\ldots,t_k$ with coefficient $a_{w_0}$ at $t_1\cdots t_k$, since this monomial takes the linear term from each of the $k$ exponentials. Now choosing $\sum_j|t_j|<L$ gives $q_{w_0}(t)\in K_L$, whence $\mathfrak{p}_{w_0}$ vanishes on a whole neighbourhood of the origin, implying that $a_{w_0}=0$. \hfill $\bdiam$
\end{remark} 

\subsection{Polynomial Fields and the Intrinsic Integration Functional}
As per \eqref{eq:history-column}, the matrix $(g^{wi})_{i,w}$ thus represents the functional $f\mapsto\int f\,\dd\nu_g$ on scalar polynomials. To obtain $\|\nu_g\|_{\TV}$ as an operator norm, we let the testing covector vary with the history.\\[-0.5em]

For a compact Hausdorff space $K$, let $\cM(K;V)$ denote the Banach space of countably additive $V$-valued Radon measures of finite variation. A continuous covector field $F\in C(K;V^\ast)$ is paired with $\mu\in\cM(K;V)$ via $\mu(F)\coloneqq\int_K F(q)[\mu(\dd q)]$, and the space $\cM(K;V)$ is normed by continuous covector fields. Indeed, we have
\begin{equation}\label{eq:measureFunctionalNorm}
\|\mu\|_{\TV}=\sup\bigl\{|\mu(F)| \mid F\in C(K;V^\ast),\ \|F\|_\infty\le1\bigr\}
\end{equation}
by Singer's representation theorem; see e.g.\ \cite{hensgen1996simple} with $\Omega=K$ and $X=V^\ast$, and canonically identifying $V^{\ast\ast}\cong V$, yielding the total variation norm of $\mu$
as precisely the operator norm of $F\mapsto\mu(F)$ on $C(K;V^\ast)$.

\begin{proposition}[The Signature as a Continuous Integration Functional]\label{prop:fvFixedDomainDetermination}
For every $g\in K_L$, the prescription $I_g(p_w e_i^\ast)=g^{wi}$ admits a unique continuous linear extension to $C(K_L;V^\ast)$, given by
\begin{equation}\label{eq:fvIntrinsicIntegrationFunctional}
I_g(F)=\int_{K_L}\!F(q)[\nu_g(\dd q)]=\int_0^T\!F(P_x(t))[\dx_t], \qquad \|I_g\|=\|\nu_g\|_{\TV}\le L,
\end{equation}
where $x\colon[0,T]\to V$ is any representative of $g$ of length at most $L$. The map $g\mapsto\nu_g$ is weak-$\ast$ continuous against $C(K_L;V^\ast)$ and $\tau(g)\coloneqq\|\nu_g\|_{\TV}$ is lower semicontinuous on $K_L$.
\end{proposition}

\begin{proof}
Integration against $\nu_g$ gives the prescribed values by \eqref{eq:history-column}. The change of variables in \eqref{eq:fvIntrinsicIntegrationFunctional} holds for simple fields by definition and in general by uniform approximation on $K_x$. The norm assertion follows from \eqref{eq:measureFunctionalNorm} and $|\nu_x|\le(P_x)_\#|\dx|$. Applying the density argument of Proposition~\ref{prop:boundaryDetermination} componentwise gives uniqueness. To prove continuity, take a history $q$ and append to it a segment of increment $tv$, for any $v\in V$. For polynomials $f$ on $\mathcal G_\infty$ the resulting \emph{horizontal derivative} then satisfies
\begin{equation}\label{eq:horizontal}
(\sH f)(q)[v]\coloneqq\left.\frac{\dd}{\dd t}\right|_{t=0} f(q\exp(tv))
\qquad\text{with}\qquad \sH p_\emptyset=0 \quad\text{and}\quad \sH p_{wi}=p_w e_i^\ast .
\end{equation}
On running signatures, \eqref{eq:horizontal} coincides with the vertical derivative of the path functional $(t,x)\mapsto f(P_x(t))$ in \cite[Proposition  3.24(ii)]{cuchiero2025functional}.
After expanding monomial products by shuffle, we obtain a primitive of any polynomial field by appending $i$ to each word in component $i$ and summing over $i$. By \eqref{eq:sig-recursion-def}, we then have
\begin{equation}\label{eq:polynomialPrimitive}
f(P_x(t))-f(P_x(s))=\int_s^t\!(\sH f)(P_x(u))[\dx_u] \qquad\text{and}
\qquad I_g(\sH f)=f(g)-f(\one).
\end{equation}
For each $F\in C(K_L;V^\ast)$ choose polynomials $(f_n)$ with $\sH f_n\to F$ uniformly on $K_L$. Then by \eqref{eq:polynomialPrimitive},
\begin{equation}
\sup_{g\in K_L} \bigl|\nu_g(F)-f_n(g)+f_n(\one)\bigr| = \sup_{g\in K_L} \bigl|\nu_g(F - \sH f_n)\bigr| \,\leq\, L\|F-\sH f_n\|_\infty\longrightarrow0,
\end{equation}
whence $g\mapsto\nu_g(F)$ is continuous on $K_L$. Hence $\tau$ is lower semicontinuous by \eqref{eq:measureFunctionalNorm}, as desired.
\end{proof}

Appending the last letter gave an antiderivative for each polynomial field, and the same operation extends to continuous fields on $K_L$. 

\begin{proposition}\label{prop:primitive}
For each $F\in C(K_L;V^\ast)$ there is exactly one $f\in C(K_L)$ with $f(\one)=0$ such that
\begin{equation}\label{eq:primitive}
f(P_x(t))-f(P_x(s))=\int_s^t\!F(P_x(u))[\dx_u]\qquad(0\le s\le t\le T)
\end{equation}
for all based continuous BV paths $x\colon[0,T]\to V$ of length at most $L$, namely $f(g)=I_g(F)$. Conversely, $f$ determines $F$, and
\begin{equation}\label{eq:primitive-norm}
\|F\|_\infty = \sup_{g, h\in K_L : g\neq h}\frac{|f(g)-f(h)|}{\|\nu_g-\nu_h\|_{\TV}}.
\end{equation}
\end{proposition}
\begin{proof}
The formula $f(\cdot) = I_{\cdot}(F)$ for $f$ follows by taking $s=0$ in \eqref{eq:primitive}. This function is continuous by Proposition~\ref{prop:fvFixedDomainDetermination} and satisfies \eqref{eq:primitive} by subtraction. The quotient in \eqref{eq:primitive-norm} is well defined by \eqref{eq:history-column} and upper-bounded by $\|F\|_\infty$. For the reverse bound, let $q=S(x)$ with $\Var(x)<L$ and append a segment of increment $rv$, for some $v\in V$ with $\|v\|_V=1$. By \eqref{eq:between} and \eqref{eq:primitive}, we have $\|\nu_{q\exp(rv)}-\nu_q\|_{\TV}\le r$ and 
\begin{equation}
\frac{f(q\exp(rv))-f(q)}r=\frac1r\int_0^r\!F(q\exp(uv))[v]\,\dd u\longrightarrow F(q)[v] \qquad\text{as $r\downarrow0$};
\end{equation}
such $q$ are dense in $K_L$ since $S(\alpha x)\to S(x)$ as $\alpha\uparrow1$.
\end{proof}

Accordingly, we write $\sH f=F$ whenever \eqref{eq:primitive} holds, allowing for an arbitrary additive constant in $f$. For functions with values in a finite-dimensional space $W$, we use this notation and $I_g$ componentwise.

\begin{remark}[One Solution Map for All Controls]\label{rem:controleq:rem1} Note as a consequence that, for $y_0\in W$ and $A\colon K_L\times W\to\cL(V;W)$
continuous and uniformly $\Lambda$-Lipschitz in its second argument, the controlled equation 
\begin{equation}\label{rem:controleq:rem1:eq1}
\dd y_t=A(P_x(t),y_t)\,\dx_t,\  y(0)=y_0,
\end{equation} 
can be solved simultaneously for all controls $x$ as in Proposition  \ref{prop:primitive}. Indeed: Let $Y_0\equiv y_0$ and $Y_{n+1}(g)\coloneqq y_0+I_g(A(\cdot,Y_n))$. With $\theta(t)=\Var(x;[0,t])$ and $M\coloneqq\sup_q\|A(q,y_0)\|$, induction in \eqref{eq:primitive} then gives
\begin{equation}
\|(Y_{n+1}-Y_n)(P_x(t))\|\le M\Lambda^n\theta(t)^{n+1}/(n+1)!,
\end{equation}
which implies that $Y_n$ converges uniformly on $K_L$ to a solution of $\sH Y=A(\cdot,Y)$ with $Y(\one)=y_0$. (Indeed, by $\|I_g\|\le L$ and the Lipschitz bound on $A$, we have $\sup_{g\in K_L} \bigl\|Y_{n+1}(g)-y_0 -I_g(A(\cdot,Y))\bigr\|\le L\Lambda\|Y_n-Y\|_\infty \longrightarrow 0$ and hence $Y(g)=y_0+I_g(A(\cdot,Y))$, whence $\sH Y=A(\cdot,Y)$ and $Y(\one)=y_0$
by Proposition  \ref{prop:primitive}.) Along each $x$, $y_t=Y(P_x(t))$ solves \eqref{rem:controleq:rem1:eq1} and is unique by Gronwall's inequality, which also gives uniqueness of $Y$. \hfill $\bdiam$
\end{remark}

\begin{example}[Developments]\label{ex:development}
Let $\mathbb{A}$ be a finite-dimensional unital normed algebra with submultiplicative norm and $\|1\|=1$, and let $a\colon V\to\mathbb A$ be linear. Taking $W=\mathbb{A}$, $y_0=1$ and $A(q,y)[v]\coloneqq y\,a(v)$ in Remark \ref{rem:controleq:rem1} gives the equation $\dd y_t=y_t\,a(\dx_t)$. For $q=S(x)$ with $\Var(x)\le L$, the Picard iteration of that remark reads
\begin{equation}
Y_0\equiv1 \quad\text{and}\quad  Y_{n+1}(q)=1+\int_0^T\!Y_n(P_x(t))\,a(\dx_t).
\end{equation}
On assigning to each letter $i$ the element $a_i\coloneqq a(e_i)$ and to each word $w=i_1\cdots i_m$ the ordered product $a_w\coloneqq a_{i_1}\cdots a_{i_m}$, with $a_\emptyset=1$, note that integrating a single term gives $\int_0^T P_x(t)^w a_w\,a(\dx_t) =\sum_{i=1}^d q^{wi}a_w a_i =\sum_{i=1}^d q^{wi}a_{wi}$ by \eqref{eq:sig-recursion-def}.  Thus $Y_n(q)=\sum_{|w|\le n}q^w a_w$ by induction, and their limit, the terminal value of the solution to \eqref{rem:controleq:rem1:eq1} here, is called the \emph{development} of $q$ under $a$ and is given by
\begin{equation}\label{eq:development}
U_q(a)=\sum_{m=0}^\infty\sum_{|w|=m}q^w a_w.
\end{equation}
By \eqref{eq:sig-simplex-def} the sum at level $m$ has norm
at most $(L\|a\|)^m/m!$ on $K_L$, so $z\mapsto U_q(za)$
is entire for complex $\mathbb A$. By \eqref{eq:chen},
$U_{gh}(a)=U_g(a)U_h(a)$. Note that for $q=S(x)$ with $\Var(x)\leq L$, \eqref{eq:development} is the classical signature expansion of the solution of a linear controlled equation (e.g.\ \cite[\S\,4.2, eq.\,(1)]{lyons2014rough}). Our representation here also gives the optimal Lipschitz constant of the development map $q\mapsto U_q(a)$. Indeed: for the general solution map $Y$ of Remark \ref{rem:controleq:rem1}, applying \eqref{eq:primitive-norm} to $\lambda\circ(Y-y_0)$ and taking the supremum over all $\lambda\in W^\ast$ with $\|\lambda\|\le1$ gives
\begin{equation}\label{eq:development:eq2}
\sup_{\substack{g,h\in K_L:g\ne h}}\frac{\|Y(g)-Y(h)\|_W}{\|\nu_g-\nu_h\|_{\TV}}=\sup_{\substack{q\in K_L:\|v\|_V\le1}}\|A(q,Y(q))[v]\|_W,
\end{equation}
where for \eqref{eq:development} the RHS of \eqref{eq:development:eq2} is $\sup_{q\in K_L,\,\|v\|_V\le1}\|U_q(a)\,a(v)\|_{\mathbb A}$. Thus the largest response to an infinitesimal unit-speed step gives the exact Lipschitz constant with respect to what Proposition  \ref{cor:signatureTree} identifies as the distance on the signature tree. \hfill $\bdiam$
\end{example}

In the recursion \eqref{eq:sig-recursion-def}, each coordinate of the running signature $P_x$ serves in turn as an integrand against $\dx$, and the terminal signature $S(x)$ retains all the resulting integrals. The next subsection turns this observation around: if from the terminal value of a continuous record we can integrate every continuous function of its running value against
$\dx$, must we then be able to recover $S(x)$ from that same terminal value?

\subsection{The Least Record Closed under Integration}\label{sec:records}
How much of the past of a path $x$ must we `remember' if, from its terminal record alone, we are to integrate every continuous function of the path's running record against $\dx$?\\[-0.5em]

\noindent
To make this precise, recall from the proof of Lemma \ref{lem:gl-is-compact} 
that the set $\mathfrak{L}_1$ of all based $1$-Lipschitz paths $x\colon[0,L]\to V$ is compact in the uniform topology and that $S\colon\mathfrak{L}_1\to K_L$ is a continuous surjection. We call \emph{record} any continuous surjection $R\colon\mathfrak L_1\to H$ onto a Hausdorff space $H$ (which is then compact), and for $x\in\mathfrak L_1$ and $x^t\coloneqq x(\,\cdot\wedge t)$ we call $R(x)$ the \emph{terminal record} and the continuous curve $t\mapsto R(x^t)$ the \emph{running record} of $x$; for $R=S$ these are $S(x)$ and $P_x$, respectively. 

At time $t$ we may use the record $R(x^t)$ of the path thus far to weight the increment $\dx_t$ by $F(R(x^t))$, for any $F\in C(H;V^\ast)$. The resulting integrals then are, for all $F$, integrals against the same single vector measure, which places each increment $\dx_t$ at the record $R(x^t)$ where it occurs; this measure is
\begin{equation}\label{eq:record-measure}
\rho^R_x\coloneqq(t\mapsto R(x^t))_\#\dx\in\cM(H;V),\qquad\rho^R_x(F)=\int_0^L\!F(R(x^t))[\dx_t]\quad(F\in C(H;V^\ast)).
\end{equation}
\begin{figure}[!t]
\centering
\IfFileExists{./Records.pdf}{\includegraphics[width=\linewidth]{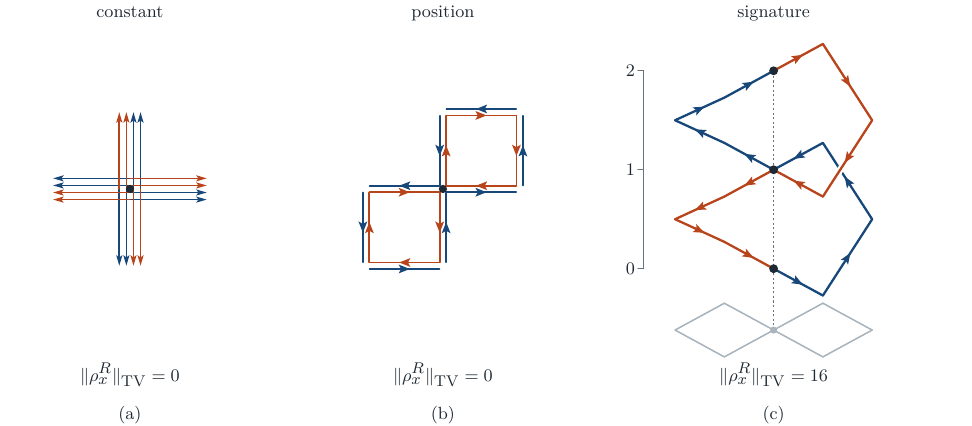}}{}
\caption[One path under three records]{\small\itshape
One path under three records. Starting at the origin, $x$ goes anticlockwise around $[0,1]^2$ and then $[-1,0]^2$ (blue); it then goes clockwise around both squares in the same order (red).
\emph{(a)} With a constant record, $R(x^t)\equiv \mathrm{const.}$, all increments cancel at one point.
\emph{(b)} With position as the record, $R(x^t) = x_t$, they cancel edge by edge.
In both panels the arrows are offset for clarity.
\emph{(c)} We visualize the running signature, $R(x^t)=P_x(t)$, by plotting $x_t$ at a height equal to the signed area accumulated up to time $t$.
The five visits to the origin have heights $0,1,2,1,0$.
Over each open edge the two passes differ in height by one, so even this projection distinguishes them. No edge cancels, so $\|\nu_{S(x)}\|_{\TV}=16$.}
\label{fig:three-records}
\end{figure}
If we are to compute the integral in \eqref{eq:record-measure} from $R(x)$ alone, any two paths with the same terminal record must give the same integral for every continuous covector field $F$ on $H$. Since these fields distinguish measures by \eqref{eq:measureFunctionalNorm}, this amounts precisely to requiring that $R(x)=R(y)$ implies $\rho_x^R=\rho_y^R$; a record with this property we call \emph{closed under integration}. By Proposition  \ref{prop:boundaryDetermination}, $S(x)$ determines $\rho_x^S=\nu_{S(x)}$, so the signature has this property. On the other hand, for $d\ge2$ the displacement $R(x)=x(L)$ is not closer under integration: its running record is the path $x$ itself, and the work $\int_0^L\!F(x(t))[\dx_t]$ along $x$ done by a force field $F$ is in general not determined by the endpoint of $x$.\footnote{For instance, stopped at the circled point (and dilated if $L<\tfrac72$), the two paths in Figure \ref{fig:word-column} have the same endpoint, yet the work done along them by the force field $F : v\mapsto v^1e_2^\ast$ is positive for one path and negative for the other.} Could a record that retains less of the past than the signature be closed under integration, too?

\begin{proposition}\label{th:leastrecord}
Let $R : \mathfrak{L}_1\rightarrow H$ be a record closed under integration. Then there exists a unique continuous map $\Phi:H\to K_L$ such that $S=\Phi\circ R$. Moreover, $\nu_{S(x)}=\Phi_\#\rho^R_x$ for every $x\in\mathfrak{L}_1$.
\end{proposition}
\begin{proof}
We inductively construct continuous maps $\Phi_n\colon H\to V^{\otimes n}$ with $S^{(n)}=\Phi_n\circ R$, for each $n\geq 0$. Take $\Phi_0\equiv1$. Given $\Phi_n$, then $P_x(t)^{(n)}=S^{(n)}(x^t)=\Phi_n(R(x^t))$ for every $t$, so the signature recursion \eqref{eq:sig-simplex-def} gives
\begin{equation}\label{eq:record-recursion}
S^{(n+1)}(x)=\int_0^L\!\Phi_n(R(x^t))\otimes\dx_t=\int_H\!\Phi_n(q)\otimes\rho_x^R(\dd q).
\end{equation}
By assumption on $R$, the last integral depends on $x$ only through $R(x)$. Thus $S^{(n+1)}$ is constant on the fibres of $R$, and it is continuous by Lemma \ref{lem:gl-is-compact}. Since $R$ is a quotient map (as a continuous surjection from a compact space onto a Hausdorff space), we have $S^{(n+1)}=\Phi_{n+1}\circ R$ for a unique continuous $\Phi_{n+1}\colon H\to V^{\otimes(n+1)}$. Induction gives $\Phi\coloneqq(\Phi_n)_{n\ge0}$, continuous for the product topology, with values in $S(\mathfrak L_1)=K_L$ and unique by surjectivity of $R$. Since $\Phi(R(x^t))=P_x(t)$, the measure identity follows from \eqref{eq:record-measure}.
\end{proof}

The signature is thus, up to homeomorphism, the \emph{least} record closed under integration: it has this property itself, and every other record with this property determines the signature continuously. To construct this least record by successive integration, start with $R_0\equiv0$ and let $R_{j+1}(x)\coloneqq\rho_x^{R_j}$, with the weak-$\ast$ topology on each measure space. By induction, $S(x)$ determines each $R_j(x)$ continuously by Proposition~\ref{prop:fvFixedDomainDetermination}, while $R_j(x)$ in turn determines $S^{(j)}(x)$ continuously by \eqref{eq:record-recursion}.\\[-0.5em]

Since $R_0$ is constant, we may identify $R_1(x)$ with the displacement of $x$. Then for the example path $x$ in Figure \ref{fig:three-records}, both $R_1(x)$ and $R_2(x)$ vanish. Yet $R_2(x^t)$ gives $x_t^i$ when tested against the constant field $e_i^\ast$ and gives the signed area up to time $t$ when tested against $v\mapsto\tfrac12(v^1e_2^\ast-v^2e_1^\ast)$, thus $R_2(x^t)$ already distinguishes the two passes over each open edge in the figure's panel (c), whence $\|R_3(x)\|_{\TV}=16$.\\[-0.5em]

\noindent
While the signature does not generally determine the length of a path (Example \ref{ex:kx_segment}), we know that if $S(x)=g$, then $\|\nu_g\|_{\mathrm{TV}}\leq\Var(x)$ (since $|\nu_g|\le(P_x)_\#|\dx|$), so that $\|\nu_g\|_{\TV}$ is always a lower bound to the length of every representing path of $g$. The next section we show that this bound is always attained and recover the shortest representative of $g$, parametrized by arclength, from $\nu_g$ alone. 

\section{From the History Measure to the Reduced Path}\label{sec:dualMass}
\noindent
If we know $\dx$ and want to recover $x_t$, we simply evaluate $x_t = \dx((0,t]) + x_0$ by adding up the increments over $[0,t]$. But if we know $\nu_g$ instead, which increments do we add up then, and in what order, to get to $x$?\\[-0.5em]

The segment of Example \ref{ex:kx_segment} illustrates the idea, now parametrized at constant speed for convenience:
\begin{example}\label{ex:kx_segment-2} We go from $0$ to $e_1$ during $[0,\tfrac12]$, turn at $t=\tfrac12$ and retrace the segment, reaching $0$ again at $t=1$. By then the history measure is zero and tells us nothing about where we turned around. Suppose, however, that we stop at time $t\in[\tfrac12,1]$, when we have come back as far as $x_t=2(1-t)e_1$. On the segment between $x_t$ and $e_1$ we will have visited the same histories twice, but with opposite increments; their contributions cancel, leaving us with precisely the history measure of the straight path from $0$ to $x_t$. The total variation of this straight is $2(1-t)$, the shortest distance we could have walked to reach $x_t$. \hfill $\bdiam$
\end{example}

For $g\in G$ let $\ell(g)\coloneqq\inf_{S(x)=g}\Var(x)$ denote its \emph{reduced length}. We will see in this section that the observation of Example \ref{ex:kx_segment-2} holds for every path, namely that for every $g\in G$ we have $\|\nu_g\|_{\TV}=\ell(g)$. 

Moreover, we will see that if $z_g$ is a shortest representative of $g$ parametrized by arclength, then each history $q=P_{z_g}(s)$ tells us how far we have travelled along $z_g$, since $\tau(q)\coloneqq\|\nu_q\|_{\TV}=s$. Hence to recover $z_g(s)$ from $\nu_g$, we only need to add up the increments recorded at histories $q$ for which $\tau(q)\le s$. The sets $\{q\in G\mid\tau(q)\le s\}$ therefore play the same role for $\nu_g$ as the time intervals $[0,t]$ do for $\dx$.

\subsection{Intrinsic Recovery in Arclength}
On a shortest path parametrized by arclength, the simple observation that no two different instants can have the same history will tell us both how much mass the history measure has and in which order to read it. Existence and uniqueness of the shortest representative go back to \cite[Corollary 1.6]{hambly2010uniqueness}, and for the characterization by injectivity of the running signature we refer to \cite[Lemma4.6 and Remark 4.1]{boedihardjo2016signature}. Recall that $\tau$ is lower semicontinuous on each $K_n$, hence Borel on $G=\bigcup_{n\ge1}K_n$.

\begin{theorem}[Mass-Length Identity and Intrinsic Recovery]\label{thm:embedding}
Every $g\in G$ has a unique based arclength minimizer $z_g:[0,\ell(g)]\to V$, called the \emph{reduced path}, and we have that
\begin{equation}\label{thm:embedding:eq1}
 \ell(g)=\|\nu_g\|_{\mathrm{TV}}.
\end{equation}
For $c_g\coloneqq P_{z_g}$ and $C_g\coloneqq\{\one\}\cup\supp|\nu_g|$, then $c_g:[0,\ell(g)]\to C_g$ is a homeomorphism with inverse $\tau|_{C_g}$, and
\begin{equation}\label{thm:embedding:eq2}
|\nu_g|=(c_g)_\#\dd s \quad\text{and}\quad \frac{\dd\nu_g}{\dd|\nu_g|}(c_g(s))=\dot z_g(s)\quad\text{for a.e. }s\in[0,\ell(g)].
\end{equation}
The prefix measures and minimal representing path are recovered intrinsically from $\nu_g$ by
\begin{equation}\label{thm:embedding:eq4}
\nu_{c_g(s)}=\bmind_{\{\tau\le s\}}\nu_g\quad\text{and}\quad z_g(s)=\nu_g(\{\tau\le s\})\qquad (0\le s\le\ell(g)),
\end{equation}
respectively. A based path in arclength is reduced if and only if its running signature is injective.
\end{theorem}

\begin{proof}
Fix $g\in G$. We first show that among all based paths with signature $g$ there is one of least length. By definition of $\ell(g)$, for each $n\ge1$ we can choose a based path $x_n$ with $S(x_n)=g$ and $\Var(x_n)\le\ell(g)+1/n$. Parametrizing each $x_n$ at constant speed on $[0,1]$, the paths then start at the origin and have a common Lipschitz bound $\ell(g)+1$, whence by Arzelà-Ascoli a subsequence of $(x_n)$ converges uniformly to a path $x$. Then $S(x)=g$ by Lemma\ref{lem:gl-is-compact}, and $\Var(x)\le\ell(g)$ by lower semicontinuity of variation; since $x$ itself has signature $g$, equality holds. We parametrize $x$ by arclength and call the resulting path $z$.

Put $c\coloneqq P_z$ and suppose that $c(s)=c(t)$ for some $0\le s<t\le\ell(g)$. Then $S(z|_{[s,t]})=c(s)^{-1}c(t)=\one$ by \eqref{eq:chen}, which at the first level gives $z_t-z_s=0$, so deleting the arc $z|_{[s,t]}$ from $z$ leaves a continuous path. By \eqref{eq:chen} its signature is still $g$, since the deleted arc contributes only the unit to the product. As $z$ is parametrized by arclength, the remaining path has length $\ell(g)-(t-s)<\ell(g)$, contrary to the definition of $\ell(g)$. Thus $c$ is injective, and hence no two increments are superposed when we pass to the history measure. Indeed, $c$ is a homeomorphism onto its image, and so Borel partitions correspond under $c$ whence we have
\begin{equation}\label{thm:embedding:aux1}
|\nu_g|=\bigl|c_\#\mathrm{d}z\bigr|=c_\#|\mathrm{d}z|=c_\#\mathrm{d}s,
\end{equation}
where he first equality follows from \eqref{eq:history-measure_g} and Proposition  \ref{prop:boundaryDetermination} (since $S(z)=g$ and $c=P_z$), and the last equality follows from $|\dd z|((s,t])=\Var(z;[s,t])=t-s$, since $z$ is parametrized by arclength. Evaluating at $\mathcal{G}_\infty$ gives \eqref{thm:embedding:eq1}, since $c^{-1}(\mathcal G_\infty)=[0,\ell(g)]$. The same calculation shows that any path in arclength with injective running signature is shortest. If $\ell(g)>0$, then $\supp|\nu_g|=c([0,\ell(g)])$ via \eqref{thm:embedding:aux1}, since this image is closed and every neighbourhood of $c(s)$ has preimage containing a relative neighbourhood of $s$ of positive Lebesgue measure. If $\ell(g)=0$, then $|\nu_g|=0$ and the image of $c$ is $\{c(0)\}=\{\one\}$. Since $c$ is a homeomorphism onto its image, pushing forward $\dd z=\dot z\,\dd s$ by $c$ gives $\nu_g=(\dot z\circ c^{-1})\,c_\#\dd s=(\dot z\circ c^{-1})\,|\nu_g|$, hence \eqref{thm:embedding:eq2}.

Now consider $z^s = z(\cdot\wedge s)$, for any fixed $0\leq s\leq \ell(g)$. Its running signature is still injective, whence applying the very same calculation to $z^s$ gives
\begin{equation}
\tau(c(s))=\|\nu_{c(s)}\|_{\TV}=s .
\end{equation}
Consequently, $c(r)\in\{\tau\le s\}$ if and only if $r\le s$, whence $c^{-1}(\{\tau\le s\})=[0,s]$. Restricting $\nu_g=c_\#\dd z$ to $\{\tau\le s\}$ and then taking total vector masses thus gives, successively,
\begin{equation}
\bmind_{\{\tau\le s\}}\nu_g=c_\#(\dd z|_{[0,s]})=\nu_{c(s)} \quad\text{and}\quad \nu_g(\{\tau\le s\})=\dd z([0,s])=z(s),
\end{equation}
since $z|_{[0,s]}$ has running signature $c|_{[0,s]}$, terminal signature $c(s)$, and initial point $0$. The last identity specifies $z(s)$ from $g$ alone for every $s$, which proves uniqueness and \eqref{thm:embedding:eq4}.
\end{proof}

\begin{corollary}[A Common Arclength Clock]
The linear map $\nu\mapsto\tau_\#\nu$ recovers the increments of every reduced path in arclength. More precisely, for each $g\in G$ we have that
\begin{equation}\label{rem:sigclock:eq1}
\tau_\#\nu_g=\dd z_g \quad\text{and}\quad\tau_\#|\nu_g|=\bmind_{[0,\ell(g)]}\,\dd s.
\end{equation}
In particular, for $g,h\in K_L$ and on extending $z_g,z_h$ constantly to $[0,L]$, we have that
\begin{equation}\label{rem:sigclock:eq2}
\|z_g-z_h\|_\infty\le\Var(z_g-z_h)=\|\tau_\#(\nu_g-\nu_h)\|_{\TV}\le\|\nu_g-\nu_h\|_{\TV}.
\end{equation}
\end{corollary}
\begin{proof}
Pushing $\nu_g=(c_g)_\#\dd z_g$ and $|\nu_g|=(c_g)_\#\dd s$ forward by $\tau$ gives \eqref{rem:sigclock:eq1}, since $\tau\circ c_g = \mathrm{id}_{[0,\ell(g)]}$. The inequalities \eqref{rem:sigclock:eq2} follow since both paths start at $0$ and pushforwards cannot increase total variation.
\end{proof}

We can now put time back into the signature, with the time we recover being arclength along $z_g$. Write $S^+(g)$ for the signature of $\underline{z}_g : [0,\ell(g)]\ni s\mapsto(s,z_g(s))$, denoting $0$ for the time letter. Testing the first identity in \eqref{rem:sigclock:eq1} against $s^k/k!$ then gives \eqref{eq:intro-clock-moment},
\begin{equation}
S^+(g)^{0^ki}=\int_0^{\ell(g)}\!\frac{s^k}{k!}\,\dd z_g^i(s) =\int_{C_g}\!\frac{\tau(q)^k}{k!}\,\nu_g^i(\dd q)\,;
\end{equation}
here, all time letters precede the spatial letter. How do we read a time letter in the middle of a word?

\begin{proposition}
Let $g\in G$ and put $\nu_g^0\coloneqq|\nu_g|$. For every word $w$ in $0,\ldots,d$ and every $0\le j\le d$, we have
\begin{equation}\label{eq:all-time-letters}
 S^+(g)^{wj}=\int_{C_g}\!S^+(q)^w\,\nu_g^j(\dd q).
\end{equation}
More generally, we can mark any occurrence of a letter $j$ in a word $ujv$: if $u$ and $v$ are spatial words, then
\begin{equation}\label{eq:heat-mark}
 S^+(g)^{ujv}=\int_{C_g}\!p_u(q)\,p_v(q^{-1}g)\,\nu_g^j(\dd q).
\end{equation}
\end{proposition}
\begin{proof}
At fixed arclength $0\leq s\leq \ell(g)$, set $q=c_g(s)$. Since $z_g|_{[0,s]}=z_q$, the signature of the time-augmented path up to $s$ is $S(\underline{z}_g^s) = S^+(q)$. The recursion \eqref{eq:sig-recursion-def} therefore gives \eqref{eq:all-time-letters} upon pushing $\dd z_g^j$ for $j\ge1$, or $\dd s$ for $j=0$, forward by $c_g$. For \eqref{eq:heat-mark}, we can split the ordered simplex at the integration variable $s$ that corresponds to the marked letter $j$, so that the remaining variables range over the product of the ordered simplices for $u$ on $[0,s]$ and $v$ on $[s,\ell(g)]$. The corresponding spatial signatures before and after $s$ are then $q$ and $q^{-1}g$, respectively, $g=c_g(s)S(z_g|_{[s,\ell(g)]})$ by \eqref{eq:chen}, whence for $\dd z_g^0(s)\coloneqq\dd s$ we obtain by Fubini that
\begin{equation}
\begin{aligned}
S^+(g)^{ujv} 
&= \int_0^{\ell(g)}
\!\left[\int_{0<t_1<\cdots<t_m<s}\prod_{a=1}^m\dd z_g^{i_a}(t_a)\right]
\!\!\left[\int_{s<r_1<\cdots<r_n<\ell(g)}\prod_{b=1}^n\dd z_g^{k_b}(r_b)\right]
\!\dd z_g^j(s)\\ &=\int_0^{\ell(g)}\!\!p_u(c_g(s))\,p_v\bigl(S(z_g|_{[s,\ell(g)]})\bigr)\,\dd z_g^j(s) = \int_0^{\ell(g)}\!\!p_u(c_g(s))\,p_v(c_g(s)^{-1}g)\,\dd z_g^j(s).
\end{aligned}
\end{equation}
Since $(c_g)_\#\dd z_g^j=\nu_g^j$ for $0\le j\le d$, this gives \eqref{eq:heat-mark}.
\end{proof}

For instance, in $0i$, marking $i$ in \eqref{eq:heat-mark} weights each increment $\dd z_g^i(s)$ by the traversed arclength $s$, while marking $0$ instead weights the arclength element $\dd r$ by the remaining displacement in the $i$th coordinate,
\begin{equation}
S^+(g)^{0i}
=\int_0^{\ell(g)}\!\!\!s\,\dd z_g^i(s) =\int_0^{\ell(g)}\!\!\left[\int_r^{\ell(g)}\!\!\dd z_g^i(s)\right]\!\dd r =\int_0^{\ell(g)}\!\!\!z_g^i(\ell(g))-z_g^i(r)\,\dd r;
\end{equation}
both readings will be used in Section \ref{sec:allpast}.\\[-0.5em]

\noindent
We can now stop all columns of Figure \ref{fig:word-column} at the same arclength $s$, for which it suffices to restrict $\nu_g$ to $\{\tau\le s\}$. In Figure \ref{fig:intro-histories}\,(c), this restriction keeps just the part of the blue arc up to height $s$.
\begin{remark}For $g\in K_L$, extend $I_g$ by integration to $L^1(|\nu_g|;V^\ast)$. By \eqref{thm:embedding:eq4}, we then have
\begin{equation}\label{eq:exact-stopping}
I_{c_g(s)}(F)=I_g(\bmind_{\{\tau\le s\}}F) \qquad\text{and}\qquad c_g(s)^{wi}=\int_{\{\tau\le s\}}\!p_w(q)\,\nu_g^i(\dd q)
\end{equation}
for each $0\le s\le\ell(g)$, so the same cutoff stops every column of Figure~\ref{fig:word-column}. At the circled point both paths have travelled a distance $7/2$, and to recover the work done so far by the field $v\mapsto v^1e_2^\ast$, we integrate $p_1$ against the second component of each history measure over $\{\tau\le7/2\}$; this gives $1$ for one path and $-1$ for the other. Integrating over all heights gives zero in both cases. \hfill $\bdiam$ 
\end{remark}

\subsection{Mass at Each Height}\label{sec:returns}
What does the same clock read on a non-reduced path? The outward trip in Example~\ref{ex:kx_segment} takes the clock from zero to one and the return takes it back to zero. At the end no increment survives, although the clock has moved through a total distance of two. We will recover both lengths in this way for every path. For a based continuous BV path $x:[0,T]\to V$ write $P_t\coloneqq P_x(t)$ and $K\coloneqq K_x$ and let
\begin{equation}\label{eq:running-measure}
M_t\coloneqq\nu_{P_t}=P_\#(\dx|_{[0,t]}) \qquad\text{and}\qquad h(t)\coloneqq\|M_t\|_{\TV}=\tau(P_t)\,;
\end{equation}
we call $h : [0,T]\ni t\mapsto h(t)$ the \emph{height}. As we move along $x$, the only part of $M_t$ which can change is at the histories through which $P$ is then moving, and the same holds for $|M_t|$. Thus both gains and losses in the total variation $h(t)$ of $M(t)$ should be recorded at $P_t$. We first make this observation precise; it will tell us how much of $M_s$ must still be available at $t$ if the height has never fallen below $m$ in the meantime.

\begin{lemma}\label{lem:mass-at-height}
The function $h$ is continuous and of bounded variation, and for each $t\in[0,T]$ we have
\begin{equation}\label{eq:height-distribution}
|M_t|=P_\#(\dd h|_{[0,t]})\quad\text{and}\quad\tau_\#|M_t|=\bmind_{[0,h(t)]}\,\dd r .
\end{equation}
For $0\le s\le t\le T$ and $m\coloneqq\min_{r\in[s,t]}h(r)$, the measures $M_s$ and $M_t$ agree on $\{\tau\le m\}$, and the total variation of their common restriction to $\{\tau\le m\}$ is $|M_s|(\{\tau\le m\})=|M_t|(\{\tau\le m\})=m$.
\end{lemma}
\begin{proof}
For $0\le u\le v\le T$, the measure $M_v-M_u=P_\#(\dx|_{(u,v]})$ has total vector mass $(M_v-M_u)(K)=\dx\bigl((u,v]\cap P^{-1}(K)\bigr)=\dx((u,v])=x_v-x_u$, since $K=P([0,T])$ and hence $P^{-1}(K)=[0,T]$. Consequently,
\begin{equation}\label{eq:measureLiftSandwich}
 \|x_v-x_u\|_V\le\|M_v-M_u\|_{\TV}\le\Var(x;[u,v])
\end{equation}
and thus $|h(v)-h(u)|\le\|M_v-M_u\|_{\TV}\le\Var(x;[u,v])=|\dx|((u,v])$, so $h$ is continuous and of bounded variation. The map $\tau$ is continuous on $K$ since $h=\tau\circ P$ and $P$ is a quotient map.

Next we determine how the change $h(v)-h(u)$ in the total mass of $|M_t|$ is distributed over the histories that are visited during $[u,v]$. For tests $f$ that are constant on $P([u,v])$, we can simply multiply this change by $f(P_u)$, while for a general test this incurs an error that we need to estimate. Let for this $\lambda_t\coloneqq|M_t|$ and note that $|\lambda_v-\lambda_u|\le |M_v-M_u|\le P_\#\bigl(|\dx|\big|_{(u,v]}\bigr)$ by the triangle inequality for variation on each Borel set. The signed measure $\lambda_v-\lambda_u$ has mass $(\lambda_v-\lambda_u)(K)=|M_v|(K)-|M_u|(K)=h(v)-h(u)$, whence for $f\in C(K)$,
\begin{equation}
\begin{aligned}
\left|\int_K\!f\,\dd(\lambda_v-\lambda_u)-f(P_u)(h(v)-h(u))\right|&=\left|\int_K\!f(q)-f(P_u)\,(\lambda_v-\lambda_u)(\dd q)\right|\\
&\hspace{-5em}\le\int_{(u,v]}\!|f(P_r)-f(P_u)|\,|\dx|(\dd r) 
\le\operatorname{osc}_{[u,v]}(f\circ P)\,|\dx|((u,v]),
\end{aligned}
\end{equation}
where $\operatorname{osc}_{[u,v]}(f\circ P)\coloneqq\sup_{r,s\in[u,v]}|f(P_r)-f(P_s)|$. Summing over a partition of $[0,t]$ and letting the mesh go to zero then gives $\int_K f\,\dd\lambda_t=\int_0^t f(P_u)\,\mathrm{d}h(u)$, since $\lambda_0=0$ and $f\circ P$ is uniformly continuous.

In other words, the signed Stieltjes measure $\mathrm{d}h$ becomes the positive measure $|M_t|$ upon restriction to $[0,t]$ and passing to histories. To determine how the mass of $|M_t|$ is distributed over the heights, we compute its pushforward under $\tau$ by testing against functions of the form $f=\varphi\circ\tau$, with $\varphi$ continuous, which gives
\begin{equation}\label{lem:mass-at-height:aux1}
\int_K\varphi(\tau(q))\,\lambda_t(\dd q)=\int_0^t\!\varphi(h(u))\,\dd h(u)= \Phi(h(t))-\Phi(h(0)) =\int_0^{h(t)}\!\!\varphi(r)\,\dd r
\end{equation}
by the chain rule $\dd(\Phi\circ h)=\varphi(h)\,\dd h$ for continuous BV maps, applied to the antiderivative $\Phi(r)\coloneqq\int_0^r\varphi(a)\,\dd a$ of $\varphi$. Since \eqref{lem:mass-at-height:aux1} holds for every continuous $\varphi$, we conclude $\tau_\#|M_t|=\bmind_{[0,h(t)]}\,\dd r$, as claimed in \eqref{eq:height-distribution}.

Since $\tau(P_u)=h(u)\ge m$ for every $u\in[s,t]$, the measure $M_t-M_s=P_\#(\dx|_{(s,t]})$ is supported on $P([s,t])\subseteq\{\tau\ge m\}$, so $M_s$ and $M_t$ agree on $\{\tau<m\}$. Moreover, for $u\in\{s,t\}$ we have $h(u)\ge m$, so \eqref{eq:height-distribution} gives $|M_u|(\{\tau=m\})=(\tau_\#|M_u|)(\{m\})=0$ and $|M_u|(\{\tau\le m\})=(\tau_\#|M_u|)([0,m])=\int_0^m\dd r=m$.
So both measures vanish on every Borel subset of $\{\tau=m\}$, and since they already agree on $\{\tau<m\}$ they thus agree on $\{\tau\le m\}$, and their common restriction has total variation $m$.
\end{proof}

Notice that we have proved continuity of $\tau$ on each visited set $K_x$. Indeed: $P_x\colon[0,T]\to K_x$ is a continuous surjection from a compact space onto a Hausdorff space, hence a quotient map, and since $\tau\circ P_x=h$ is continuous so is $\tau|_{K_x}$. For $d\ge2$ and $L>0$ the clock on $K_L$ is discontinuous even at $\one$, as we see in Section \ref{sec:integrals}.

\subsection{The Least Admissible Height}
\begin{figure}[!t]
\centering
\includegraphics[width=\linewidth]{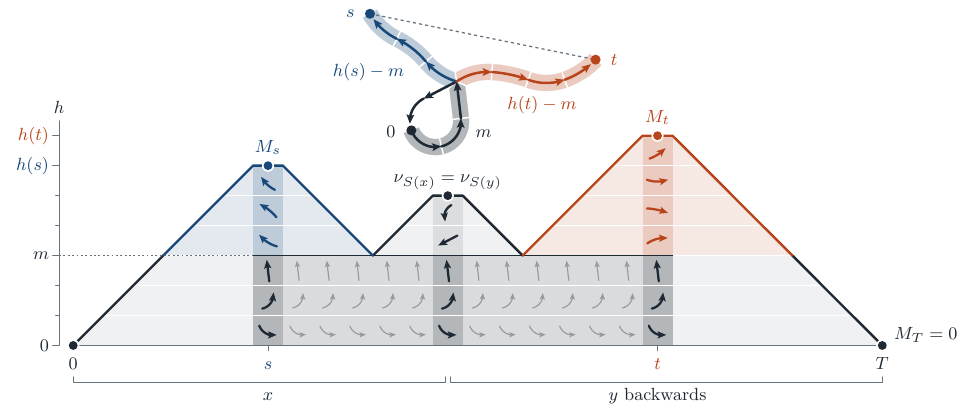}
\caption[From equal signatures to a tree-like path]{\small\itshape
From equal signatures to a tree-like path. Both $x$ and $y$ follow the black loop. The path $x$ takes the blue detour out and back, and $y$ instead takes the red one. Below, the stacks show the running measure $M_v$ along $z=x\ast\overleftarrow y$, one arrow per unit of variation. Changes occur at the current history $P_v$, at the top since $\tau(P_v)=h(v)=\|M_v\|_{\TV}$. Retracing a piece at the same histories erases it. By Lemma \ref{lem:mass-at-height}, $M_s$ and $M_t$ agree up to height $m=\min_{[s,t]}h$. Here $m=3$. At either minimum $u$, the entire stack $M_u$ is the common grey part and cancels in $M_t-M_s$. Follow blue backwards and red forwards to bound the dashed chord by $(6-3)+(7-3)=7$. For any $s<t$, the same subtraction gives $\|z_t-z_s\|_V=\|(M_t-M_s)(K)\|_V\le\|M_t-M_s\|_{\TV}\le h(s)+h(t)-2m$, so $h$ is admissible. At the join, $z$ is back at the origin with height $5$. Since $S(x)=S(y)$, running $y$ backwards cancels the middle stack. Thus $h(T)=0$ and $z$ is tree-like.}
\label{fig:uniqueness}
\end{figure}

By Lemma\ref{lem:mass-at-height}, the restrictions of $M_s$ and $M_t$ to $\{\tau\le m\coloneqq\min_{r\in[s,t]}h(r)\}$ coincide and have total variation $m$. Restricting instead to $\{\tau>m\}$ therefore leaves total variations $h(s)-m$ and $h(t)-m$, respectively, and the sum of these two total variations is exactly the expression in the height criterion of Hambly-Lyons \cite{hambly2010uniqueness}. Figure \ref{fig:uniqueness} shows the common restriction in grey and the two remaining parts in blue and red.\\[-0.5em]

We call a continuous function $k:[0,T]\to[0,\infty)$ with $k(0)=0$ an \emph{admissible height} for $x$ if
\begin{equation}\label{eq:height}
\|x_t-x_s\|_V\le d_k(s,t)\coloneqq k(s)+k(t)-2\min_{u\in[s,t]}k(u)\qquad(0\le s\le t\le T).
\end{equation}
For instance $k(t)=\Var(x;[0,t])$ is admissible, though an admissible height $k$ does not need to be nondecreasing and its value at time $t$ can be strictly smaller than $\Var(x;[0,t])$. We will prove that nevertheless $\ell(P_t)\le k(t)$ for every $t\in[0,T]$. To this end, note first that whenever $s<t$ satisfy $k(s)=k(t)=\min_{r\in[s,t]}k(r)$, then we have $d_k(s,t)=0$ and hence $x_s=x_t$ by \eqref{eq:height}. A main step will be to show that under the same hypothesis the \emph{histories} of $x$ also coincide, i.e.\ $P_s=P_t$.\\[-0.5em]

The definition of admissibility leaves the terminal height $k(T)$ unspecified. Following \cite[Definition  1.3]{hambly2010uniqueness}, we call path $x : [0,T]\rightarrow V$ \emph{tree-like} if it admits an admissible height $k$ with $k(T)=0$.\\[-0.5em]

The total variation $t\mapsto \|M_t\|_{\mathrm{TV}}$ of the running history measure provides the least admissible height for $x$.

\begin{theorem}\label{thm:least-height}
The function $h$ in \eqref{eq:running-measure} is the pointwise smallest admissible height for $x$. Moreover,
\begin{equation}\label{eq:height-loss}
|\dd h|=|\dx| \qquad\text{and}\qquad P_\#|\dx|-|\nu_{S(x)}|=2P_\#\bigl((\dd h)^-\bigr),
\end{equation}
where $(\dd h)^-$ denotes the negative part of $\dd h$.
\end{theorem}

\begin{proof}
Let us first prove that $h$ is an admissible height: for $m=\min_{[s,t]}h$, Lemma\ref{lem:mass-at-height} and \eqref{eq:measureLiftSandwich} give
\begin{equation}
\|x_t-x_s\|_V\le\|M_t-M_s\|_{\TV}\le(h(t)-m)+(h(s)-m),
\end{equation}
satisfying \eqref{eq:height} as required. Since $d_h(s,t)\le\Var(h;[s,t])$, summing over partitions of any subinterval gives $|\dx|\le|\dd h|$, and the reverse bound follows from \eqref{eq:measureLiftSandwich}. The second identity in \eqref{eq:height-loss} now follows from \eqref{eq:height-distribution} at $t=T$ and $|\dd h|-\dd h=2(\dd h)^-$. It remains to show that $h(t)\le k(t)$ for every admissible height $k$ for $x$ and every $t\in[0,T]$. Since $h(t)=\|\nu_{P_t}\|_{\TV}=\ell(P_t)$ by \eqref{thm:embedding:eq1}, it suffices for this to construct a based path $y$ with $S(y)=P_t$ and $\Var(y)\le k(t)$. To this end, for a fixed admissible height $k$ define $ y : [0,k(t)]\rightarrow V$ by setting 
\begin{equation}\label{thm:least-height:aux0} 
y(r)\coloneqq x_{u(r)}, \qquad\text{where}\quad u(r)\coloneqq\max\{s\in[0,t]\mid k(s)=r\} 
\end{equation} 
(note that this maximum exists since the set in question is compact by continuity of $k$ and nonempty by the intermediate value theorem, as $k(0)=0$). To justify this construction we first show that certain subintervals that are omitted in passing from $x$ to $y$ do not contribute to the signature:

For a continuous function $k$ on $[0,T]$ call an interval $[a,b]\subseteq[0,T]$ a `return' if $k(a)=k(b)=\min_{[a,b]}k$. Here we require only that $x_a=x_b$ on every return, a condition satisfied by every admissible $k$ by \eqref{eq:height}. We now claim that $P_a=P_b$ on every return, or equivalently, by \eqref{eq:chen}, that $S(x|_{[a,b]})=\one$.

We will prove this claim by showing, by induction on the word length, that $P_a^w=P_b^w$ for every $w\in[d]^\ast$ and every return $[a,b]$. The case $w=\emptyset$ is clear since $P^\emptyset\equiv1$, so suppose that it holds for sime word $w$, define $f(u)\coloneqq P_u^w$ and fix a return $[a,b]$. Since $P_b^{wi}-P_a^{wi}=\int_a^b f(u)\,\dd x_u^i$ $(i=1,\ldots,d)$ by \eqref{eq:sig-recursion-def}, it suffices to show 
\begin{equation}\label{thm:least-height:aux1}
\int_a^b\!f\,\dx=0.
\end{equation}
If $f|_{[a,b]}$ was constant this would follow from $x_a=x_b$, inspiring our strategy to partition $[a,b]$ into finitely many Borel sets $B$ on each of which $f$ has arbitrarily small oscillation and $\dx(B)=0$.

For $r>k(a)$ let $(\alpha,\beta)$ be a connected component of $\{u\in[a,b]\mid k(u)>r\}$. By continuity of $k$ and since $k(a)=k(b)<r$, we have $k(\alpha)=k(\beta)=r$, so $[\alpha,\beta]$ is a return. Hence, and since $\dx$ has no atoms, we have $\dx((\alpha,\beta))=x_\beta-x_\alpha=0$. 
Note that any two such intervals, which may correspond to different levels, are either nested or disjoint, since for $r\le r'$ each component of $\{k>r'\}$ lies in a single component of $\{k>r\}$. 

Now fix $\varepsilon>0$ and consider the compact set
\begin{equation}
E_\varepsilon\coloneqq\{(u,v)\in[a,b]^2\mid u\le v,\ |f(u)-f(v)|\ge\varepsilon\}.
\end{equation}
By the induction hypothesis, for $(u,v)\in E_\varepsilon$ the interval $[u,v]$ is not a return. Hence at least one endpoint $p\in\{u,v\}$ satisfies $k(p)>\min_{[u,v]}k\ge k(a)$. Choose $r\in (\min_{[u,v]}k, k(p))$ and let $I$ be the component of $\{k>r\}$ containing $p$. If $\overline{I}$ contained both $u$ and $v$, it would contain $[u,v]$, since it is an interval; but as $\overline I\subseteq\{k\ge r\}$ by continuity of $k$, this would contradict $\min_{[u,v]}k<r$, so one endpoint lies in $I$ and the other in $J\coloneqq[a,b]\setminus\overline I$. We say that $I$ `separates' a pair $(u',v')$ if exactly one of $u',v'$ belongs to $I$. Since $I$ and $J$ are disjoint and relatively open in $[a,b]$, the set $E_\varepsilon\cap\bigl((I\times J)\cup(J\times I)\bigr)$ is a relative neighbourhood of $(u,v)$ in $E_\varepsilon$ that consists only of pairs separated by $I$. Now by compactness, there are finitely many such intervals $I_1,\ldots,I_n$ that separate every pair in $E_\varepsilon$. We now partition $[a,b]$ into the nonempty Borel sets
\begin{equation}\label{thm:least-height:aux2} 
B_J\coloneqq\bigcap_{j\in J}I_j\cap\bigcap_{j\notin J}([a,b]\setminus I_j) \qquad \big(J\subseteq[n]\big),
\end{equation}
so that $B_J$ consists precisely of those points which belong to $I_j$ iff $j\in J$ (i.e.\ $u\in B_J$ iff $\{j\in[n]\mid u\in I_j\}=J$); note that the set of all nonempty $B_J$ in \eqref{thm:least-height:aux2} forms a finite Borel partition of $[a,b]$, since each $u\in[a,b]$ determines exactly one such index set $J$. Furthermore, each of the cells $B$ in \eqref{thm:least-height:aux2} satisfies $\dx(B)=0$, as is easy to see by inclusion-exclusion since $\dx([a,b])=0$ and every nonempty intersection of the $I_j$ coincides with the smallest of the intersected intervals. Moreover, if $u<v$ belong to the same cell $B=B_J$, then $u\in I_j$ iff $v\in I_j$ for all $j=1,\ldots,n$. Thus no $I_j$ separates $(u,v)$, whence $(u,v)\notin E_\varepsilon$ and therefore $|f(u)-f(v)|<\varepsilon$. Since the same bound holds trivially for $u=v$ and by symmetry for $u>v$, we obtain $\operatorname{osc}_B(f)\coloneqq\sup_{u,v\in B}|f(u)-f(v)|\le\varepsilon$. Choosing any $u_B\in B$ for each non-empty cell, we therefore get 
\begin{equation}
\begin{aligned}
\left\|\int_a^b\!f(u)\,\dx_u\right\|_V=\left\|\sum_B\int_B\!f(u)-f(u_B)\,\dx_u\right\|_V \!\le\sum_B\operatorname{osc}_B(f)\,|\dx|(B) \le\varepsilon\,|\dx|([a,b])\,;
\end{aligned}
\end{equation}
letting $\varepsilon$ go to zero proves our induction step \eqref{thm:least-height:aux1}. 

Let us now return to our construction \eqref{thm:least-height:aux0}. For $r<r'\le k(t)$ we have $k(s)>r$ for every $s\in(u(r),t]$; indeed: if otherwise $k(s)\le r$ for some such $s$, then $k(s)\le r<k(t)$, so by continuity there would exist $v\in[s,t)$ with $k(v)=r$, contradicting the maximality of $u(r)$ since $v\ge s>u(r)$. Fix now any two levels $0\le r<r'\le k(t)$ and note that, since $k(u(r))=r<r'\le k(t)$, the intermediate value theorem gives some $s\in(u(r),t]$ with $k(s)=r'$. By definition of $u(r')$ we therefore have $u(r)<s\le u(r')$ and, thus, $u(r)<u(r')$ and $\min_{[u(r),u(r')]}k=r$, whence by \eqref{eq:height} we get that
\begin{equation}
\|y(r')-y(r)\|_V\le k(u(r))+k(u(r'))-2r=r'-r.
\end{equation}
Consequently, even though $u$ may be discontinuous, the path $y$ in \eqref{thm:least-height:aux0} is $1$-Lipschitz. Moreover, we have $y(k(t))=x_t$ since $u(k(t))=t$, and $y(0)=x_{u(0)}=x_0=0$ since $[0,u(0)]$ is a return. 

To now prove that $S(y)=P_t$ as desired, we append the reversal of $y$ to $x|_{[0,t]}$ and extend $k|_{[0,t]}$ linearly from $k(t)$ to zero with slope $-1$. More precisely, define the path $(\tilde x,\tilde k) : [0,t+k(t)] \rightarrow V\times \R$ by
\begin{equation} 
(\tilde x_s,\tilde k(s))\coloneqq
\begin{cases}
(x_s,k(s)),&0\le s\le t,\\
(y(t+k(t)-s),t+k(t)-s),&t\le s\le t+k(t),
\end{cases}
\end{equation}
noting that both functions in this definition are continuous at the joining time since $y(k(t))=x_t$. To apply the above cancellation argument around \eqref{thm:least-height:aux1}, let us verify that for every $0\le a\le b\le t+k(t)$, we have that
\begin{equation}\label{thm:least-height:aux3}
\tilde k(a)=\tilde k(b)=\min_{s\in[a,b]}\tilde k(s)
\quad \text{implies}\quad \tilde x_a=\tilde x_b.
\end{equation}
Indeed: For $b\le t$ this follows from the admissibility \eqref{eq:height} of $k$. For $a\ge t$ the equality $\tilde k(a)=\tilde k(b)$ implies $a=b$, since $\tilde k$ is strictly decreasing on $[t,t+k(t)]$. It remains to consider a return $[a,b]$ with $a<t<b$, for which we set $r\coloneqq\tilde k(a)=\tilde k(b)$. Since $\tilde k(s)\ge r$ throughout $[a,b]$, we have $k(a)=r=\min_{[a,t]}k$ and in particular $r\le k(t)$. Moreover,$r=\tilde k(b)=t+k(t)-b$ and $\tilde x_b=y(t+k(t)-b)=y(r)$ by construction, and since $k(a)=r$ the maximality of $u(r)$ gives $a\le u(r)\le t$. Consequently $k(a)=k(u(r))=r=\min_{[a,u(r)]}k$, so $[a,u(r)]$ is itself a return of $k$. By admissibility of $k$ and \eqref{thm:least-height:aux0} we therefore obtain
\begin{equation}
\tilde x_a=x_a=x_{u(r)}=y(r)=\tilde x_b,
\end{equation}
which proves \eqref{thm:least-height:aux3} as desired. 
Now since $\tilde k$ is nonnegative and vanishes at both endpoints, the entire interval $[0,t+k(t)]$ is a return of $\tilde k$, whence the cancellation on returns result from above thus gives $S(\tilde x)=\one$. Since $\tilde x = x|_{[0,t]}\ast\overleftarrow{y}$ up to reparametrization, we can conclude by \eqref{eq:chen} that
\begin{equation}\label{thm:least-height:aux4}
\one=S(\tilde x)=S(x|_{[0,t]})S(\overleftarrow y)=P_t S(y)^{-1}, \quad\text{whence}\quad S(y)=P_t.
\end{equation}
Consequently, since $y$ is $1$-Lipschitz on $[0,k(t)]$, we have that
\begin{equation}
h(t)=\|\nu_{P_t}\|_{\TV}=\|\nu_{S(y)}\|_{\TV}\le\Var(y)\le k(t),
\end{equation}
which proves the pointwise minimality of $h$ as $k$ and $t$ were arbitrary. This concludes the proof.
\end{proof}

\begin{remark}
The `last visits' construction of $y$ in \eqref{thm:least-height:aux0} also identifies the running signature of $y$. Indeed, for $0\le r\le k(t)$ we may apply the same construction with $u(r)$ in place of $t$. Since $k(u(r))=r$ and $u(r')\le u(r)$ for every $0\le r'\le r$, we then have $\max\{s\in[0,u(r)]\mid k(s)=r'\}=\max\{s\in[0,t]\mid k(s)=r'\}=u(r')$ Thus the resulting path is precisely $r'\mapsto x_{u(r')}=y(r')$ on $[0,r]$. Applying \eqref{thm:least-height:aux4} to this path gives
\begin{equation}
 P_y(r)=S(y|_{[0,r]})=P_{u(r)}.
\end{equation}
For the particular choices $k=h$ and $t=T$, the preceding bounds give $h(T)\le\Var(y)\le h(T)$, whence $\Var(y)=h(T)=\ell(S(x))$ by \eqref{thm:embedding:eq1}. Since $y$ is $1$-Lipschitz on $[0,h(T)]$, its variation on every subinterval is bounded by the length of that subinterval, whence and by additivity of variation, equality on the whole interval thus implies equality on each subinterval. Hence $y$ is parametrized by arclength, and by uniqueness in Theorem \ref{thm:embedding} we have $y=z_{S(x)}$. Consequently, setting $g=S(x)$ we have $P_{u(r)}=c_g(r)$ and hence by \eqref{thm:embedding:eq4}
\begin{equation}
 M_{u(r)}=\nu_{c_g(r)}=\bmind_{\{\tau\le r\}}\nu_g\qquad(0\le r\le\ell(g)).
\end{equation}
Note that the time $u(r)$ of the last visit to height $r$ may depend on the representative $x$, while the history and its measure at that time are determined by $g$ and $r$ only. \hfill $\bdiam$
\end{remark}

The length of $x$ is thus $\Var(x)=|\dx|([0,T])=|\dd h|([0,T])=\Var(h)$ by \eqref{eq:height-loss}, and its reduced length is $\ell(S(x))=\|\nu_{P_T}\|_{\TV}=h(T)$ by \eqref{thm:embedding:eq1}. Since $h(0)=0$, we have $\dd h([0,T])=h(T)$ and hence the defect identity
\begin{equation}
\Var(x)-\ell(S(x))=(|\dd h|-\dd h)([0,T])=2(\dd h)^-([0,T]),
\end{equation} 
where the last equality follows by the Jordan decomposition of $\dd h$.\\[-0.5em] 

Since $h$ is the least admissible height for $x$, the path $x$ is tree-like precisely when $h(T)=\ell(S(x))=0$. 

In Figure \ref{fig:uniqueness}, $S(x)=S(y)$ gives $S(x\ast\overleftarrow y)=\one$ by \eqref{eq:chen}, hence $M_T=\nu_{\one}=0$.

\begin{corollary}[Hambly-Lyons {\cite{hambly2010uniqueness}}]\label{cor:hambly2010uniqueness}
For based continuous BV paths $x,y$, we have that
\begin{equation}\label{cor:hambly2010uniqueness:eq1}
S(x)=S(y)\qquad\text{if and only if}\qquad x\ast\overleftarrow{y}\ \text{is tree-like}.
\end{equation}
\end{corollary}
\begin{proof}
By Theorem~\ref{thm:least-height}, the height $h$ in \eqref{eq:running-measure} is admissible and satisfies $0\le h(T)\le k(T)$ for every admissible height $k$ for $x$. Thus $x$ is tree-like precisely when $h(T)=\|\nu_{S(x)}\|_{\TV}=0$, i.e.\ $\nu_{S(x)}=0$. By \eqref{eq:history-column} this implies $S(x)^{wi}=0$ for each $w\in[d]^\ast$ and every $i\in[d]$, whence $S(x)=\one$. Conversely, $S(x)=\one$ implies $\nu_{S(x)}=\nu_{\one}=0$. On applying this equivalence to $x\ast\overleftarrow y$, we obtain \eqref{cor:hambly2010uniqueness:eq1} by \eqref{eq:chen}.
\end{proof}

\begin{remark}
To deduce tree-likeness from $S(x)=\one$, Hambly and Lyons \cite[\S\,8]{hambly2010uniqueness} approximate $x$ by `weakly piecewise linear paths' with trivial signature. In the rough path setting, Boedihardjo, Geng, Lyons and Yang \cite[Proposition  4.1 and Lemma4.9]{boedihardjo2016signature} endow the space of signatures with an $\R$-tree metric for which the running signature is continuous, so that for a based BV path $x$ with $S(x)=\one$ the running signature $P_x$ is then a continuous loop in this tree and $x$ is tree-like as the first-level projection of that loop. Most recently, Schachermayer, Teichmann and Tissot-Daguette \cite{schachermayer2026elementary} use a planar winding-number argument to prove their sub-interval lemma, from which they deduce that the trace of the running signature is a tree.

In our proof the running signature $P_t$ determines the integration functional $I_{P_t}$, whose representing measure is $M_t$ and whose operator norm is $h(t)$ by \eqref{eq:fvIntrinsicIntegrationFunctional}. The key to the height inequality \eqref{eq:height} is then that we can subtract the same functional from $I_{P_s}$ and $I_{P_t}$ and determine both remaining norms exactly. Indeed, for each $u\in[s,t]$ with $h(u)=m\coloneqq\min_{[s,t]}h$, the full measure $M_u$ is the common restriction of $M_s$ and $M_t$ to $\{\tau\le m\}$ (Lemma\ref{lem:mass-at-height}), whence $\|I_{P_v}-I_{P_u}\|=h(v)-m$ for $v\in\{s,t\}$, giving the $-2m$ in \eqref{eq:height}. This gives us an admissible height without first constructing a tree, and $S(x)=\one$ gives $h(T)=0$. The converse follows from cancellation on returns, proved above by an elementary induction on word length. \hfill $\bdiam$
\end{remark}

\subsection{Common Prefixes and the Signature Tree}
The two paths in Figure \ref{fig:word-column} have a whole segment in common, yet share no initial segment of positive length; in fact, their first steps are in opposite directions. Here we study how we can read off the length of the longest common initial segment of the reduced paths from the two history measures.\\[-0.5em] 

By \eqref{thm:embedding:eq4}, if two reduced paths $z_g$ and $z_h$ reach the same history $q$ at arclengths $s$ and $t$, respectively, then their initial segments $z_g|_{[0,s]}$ and $z_h|_{[0,t]}$ have accumulated the exact same measure $\nu_q$. Since $s=\tau(q)=t$, a further application of \eqref{thm:embedding:eq4} implies $\bmind_{\{\tau\le s\}}\nu_g=\nu_q=\bmind_{\{\tau\le s\}}\nu_h$ and hence $z_g(r)=\nu_g(\{\tau\le r\}) = \nu_q(\{\tau\le r\})=\nu_h(\{\tau\le r\})=z_h(r)$ for each $0\le r\le s$, whence two reduced paths that reach the same history must coincide up to that history. In particular, once their running signatures have separated, they can never meet again. This gives the following measure-theoretic description of the signature tree of \cite{boedihardjo2016signature}, where the arclength along the arc that joins $g$ to $h$ is given by $|\nu_h-\nu_g|$.\\[-0.5em]

Recall that $c_g=P_{z_g}$ is the running signature of the reduced path $z_g$ and that its image is $C_g=c_g([0,\ell(g)])=\{\one\}\cup\supp|\nu_g|$ (Theorem \ref{thm:embedding}). Recall further that an $\R$-tree is a metric space $(T,d)$ in which any two distinct points $a,b\in T$ are joined by a unique simple arc (the image of an injective continuous path), and that this arc is isometric to $[0,d(a,b)]$; see e.g.\ \cite[\S\,2]{hambly2008some}. Here we measure distances in the tree by the metric $d_\nu$ below. For supports, compactness of the sets $K_L$ and Borel measurability on $G$, we continue to use the topology induced by coordinatewise convergence.  

\begin{proposition}[Measure Representation of the Signature Tree]\label{cor:signatureTree}
For $g,h\in G$ let $d_\nu(g,h)\coloneqq\|\nu_g-\nu_h\|_{\TV}$. Then $(G,d_\nu)$ is an $\R$-tree rooted at $\one$, and $c_g:[0,\ell(g)]\to(C_g,d_\nu)$ is an isometry. Further, for every $g,h\in G$ there is a unique $b\in G$ such that
\begin{equation}\label{cor:signatureTree:eq2}
C_g\cap C_h=C_b\quad\text{and}\quad d_\nu(g,h)=\ell(g^{-1}h)=\ell(g)+\ell(h)-2\ell(b).
\end{equation}
Moreover, the reduced path $z_b$ is the longest common initial segment of $z_g$ and $z_h$, that is: $\ell(b)$ is the largest $r\in[0,\min\{\ell(g),\ell(h)\}]$ such that $z_g(s)=z_h(s)$ for every $s\in[0,r]$, and $z_b=z_g|_{[0,\ell(b)]}=z_h|_{[0,\ell(b)]}$.

Finally, the map $\gamma_{g,h} : [0,d_\nu(g,h)]\ni s\mapsto g\,c_{g^{-1}h}(s)$ parametrizes the arc from $g$ to $h$ by arclength, and
\begin{equation}\label{cor:signatureTree:eq3}
|\nu_h-\nu_g|=(\gamma_{g,h})_\#\mathrm{d}s.
\end{equation}
\end{proposition}

\begin{proof}
The moment identity \eqref{eq:history-column} makes $d_\nu$ a metric on $G$. For $0\le u\le v\le\ell(g)$, \eqref{thm:embedding:eq4} and \eqref{rem:sigclock:eq1} give
\begin{equation}\label{eq:prefix-isometry}
d_\nu(c_g(u),c_g(v)) = \|\bmind_{\{u<\tau\le v\}}\nu_g\|_{\TV} =|\nu_g|(\{u<\tau\le v\}) = (\tau_\#|\nu_g|)((u,v]) =v-u.
\end{equation}
Every prefix $z_g|_{[0,t]}$ is itself shortest since $\ell(c_g(t))=t$, whence if $q=c_g(t)=c_h(s)$ then $s=\tau(q)=t$ and both prefixes equal $z_q$ by uniqueness. Conversely, coinciding prefixes have the same signature.

By continuity of $c_g$ and compactness of $C_h$ in the coordinate topology, $A\coloneqq c_g^{-1}(C_h)$ is compact with $0\in A$. For $t\in A$ we have $c_g([0,t])=C_{c_g(t)}=c_h([0,t])\subseteq C_h$, hence $[0,t]\subseteq A$. Therefore $A=[0,r]$ for $r=\max A$, and consequently $C_g\cap C_h=c_g(A)=c_g([0,r])=C_b$ for $b=c_g(r)$. Thus $z_b=z_g|_{[0,r]}$ is the longest common initial segment of $z_g$ and $z_h$, and $b$ is unique since it is the only point of $C_b$ at which $\tau$ attains its maximum.

Combined with \eqref{thm:embedding:eq4} this gives $\nu_b=\nu_g|_{C_b}=\nu_h|_{C_b}$. Since $\nu_q - \nu_b = \bmind_{C_q\setminus C_b}\nu_q$ for $q = g,h$, the measures $|\nu_g-\nu_b|$ and $|\nu_h-\nu_b|$ are supported on the disjoint sets $C_g\setminus C_b$ and $C_h\setminus C_b$, respectively, and thus mutually singular, whence
\begin{equation}
\|\nu_g-\nu_h\|_{\TV}=\|\nu_g-\nu_b\|_{\TV}+\|\nu_h-\nu_b\|_{\TV}=\ell(g)+\ell(h)-2\ell(b),
\end{equation}
since for $q\in\{g,h\}$ we have $\nu_b=\nu_q|_{C_b}$ and thus $\|\nu_q-\nu_b\|_{\TV} =|\nu_q|(G\setminus C_b) =\|\nu_q\|_{\TV}-\|\nu_b\|_{\TV} =\ell(q)-\ell(b)$ by additivity of $|\nu_q|$ and \eqref{thm:embedding:eq1}. The remaining equality in \eqref{cor:signatureTree:eq2} follows from \eqref{eq:between} and \eqref{thm:embedding:eq1}.

The left translation $\tilde L_g$ is a homeomorphism for coordinatewise convergence and an isometry for $d_\nu$ by \eqref{eq:between}. Since pushforward by a homeomorphism commutes with taking variation measures, \eqref{eq:between} and \eqref{thm:embedding:eq2} give
\begin{equation}
|\nu_h-\nu_g|=\bigl|(\tilde L_g)_\#\nu_{g^{-1}h}\bigr|=(\tilde L_g)_\#|\nu_{g^{-1}h}|=(\tilde L_g\circ c_{g^{-1}h})_\#\dd s=(\gamma_{g,h})_\#\dd s,
\end{equation}
as asserted in \eqref{cor:signatureTree:eq3}. In the coordinate topology, $\tilde L_g$ thus maps $\supp|\nu_{g^{-1}h}|$ onto $\supp|\nu_h-\nu_g|$. Recalling that $\tilde L_g(\one)=g$, we claim that the set
\begin{equation}
J(g,h)\coloneqq gC_{g^{-1}h}=\{g\}\cup\supp|\nu_h-\nu_g|
\end{equation}
is an isometric copy of the real interval $[0,d_\nu(g,h)]$ joining $g$ to $h$. Indeed: For $D\coloneqq d_\nu(g,h)=\ell(g^{-1}h)$, the map $\gamma_{g,h}\coloneqq\tilde L_g\circ c_{g^{-1}h}$ sends $[0,D]$ onto $J(g,h)$, with $\gamma_{g,h}(0)=g$ and $\gamma_{g,h}(D)=h$, and since both maps in the composition are distance-preserving by \eqref{eq:between} and then \eqref{eq:prefix-isometry} (with $g^{-1}h$ in place of $g$), we have that 
\begin{equation}
d_\nu\bigl(\gamma_{g,h}(u),\gamma_{g,h}(v)\bigr) = d_\nu\bigl(c_{g^{-1}h}(u),c_{g^{-1}h}(v)\bigr) =|u-v|
\end{equation}
for each $u,v\in[0,D]$, implying that $\gamma_{g,h}$ is distance-preserving in particular injective; the claim follows via $\gamma_{g,h}([0,D])=J(g,h)$. Now let $\eta\colon[0,1]\to(G,d_\nu)$ be any continuous path from $g$ to $h$. Given $\varepsilon>0$, uniform continuity of $\eta$ then yields a partition $0=t_0<\cdots<t_m=1$ such that each $\eta([t_{j-1},t_j])$ has $d_\nu$-diameter \begin{equation}
\operatorname{diam}_{d_\nu}\!\bigl(\eta([t_{j-1},t_j])\bigr) \equiv \sup_{s,t\in[t_{j-1},t_j]}d_\nu\bigl(\eta(s),\eta(t)\bigr) < \varepsilon \qquad\text{for each \ $j=1,\ldots,m$}.
\end{equation} 
Set $g_j\coloneqq\eta(t_j)$ and $F\coloneqq\bigcup_{j=1}^m\supp|\nu_{g_j}-\nu_{g_{j-1}}|$, where $F$ is closed (as a finite union of closed sets) and 
\begin{equation}
|\nu_h-\nu_g|(G\setminus F)\le\sum_{j=1}^m|\nu_{g_j}-\nu_{g_{j-1}}|(G\setminus F)=0,
\end{equation}
since $\nu_h-\nu_g=\sum_{j=1}^m\nu_{g_j}-\nu_{g_{j-1}}$ (valid by construction) implies $|\nu_h-\nu_g|\le\sum_{j=1}^m|\nu_{g_j}-\nu_{g_{j-1}}|$ via the triangle inequality for variation measures. Thus every point of $G\setminus F$ has an open neighbourhood of zero $|\nu_h-\nu_g|$-measure, namely $G\setminus F$ itself, and hence $\supp|\nu_h-\nu_g|\subseteq F$. As $g=g_0\in J(g_0,g_1)$, it follows that
\begin{equation}
J(g,h)\subseteq\bigcup_{j=1}^m J(g_{j-1},g_j).
\end{equation}
Thus for each $q\in J(g,h)$ there is some $j$ with $q\in J(g_{j-1},g_j)$, and since this interval is isometric to $[0,d_\nu(g_{j-1},g_j)]$ (with $g_{j-1}$ corresponding to $0$) we have $q=\gamma_{g_{j-1},g_j}(s)$ for some $s\in[0,d_\nu(g_{j-1},g_j)]$ and thus
\begin{equation}
d_\nu(q,\eta(t_{j-1}))=d_\nu\bigl(\gamma_{g_{j-1},g_j}(s),\gamma_{g_{j-1},g_j}(0)\bigr)=s \le d_\nu(g_{j-1},g_j)
 \le\operatorname{diam}_{d_\nu}\!\bigl(\eta([t_{j-1},t_j])\bigr)<\varepsilon.
\end{equation}
As $\varepsilon>0$ was arbitrary, $q$ belongs to the $d_\nu$-closure of $\eta([0,1])$, which is equal to $\eta([0,1])$ by compactness.

If $\eta$ is injective, then $\eta$ is a homeomorphism onto its image, hence $A\coloneqq \eta^{-1}(J(g,h))$ is a connected subset of $[0,1]$ which contains both $0$ and $1$, whence $A=[0,1]$. This shows that $\eta([0,1])=J(g,h)$, Thus $\eta([0,1])=J(g,h)$, proving that for $g\ne h$ the set $J(g,h)$ is the unique simple arc joining $g$ to $h$. Since this arc is isometric to $[0,d_\nu(g,h)]$, it follows that $(G,d_\nu)$ is an $\R$-tree.
\end{proof}

\begin{remark}
Let $x$ be a based continuous path of bounded variation. As observed immediately after Definition~1.1 in \cite{boedihardjo2016signature}, $x$ admits an admissible height $k$ with $k(T)=0$ if and only if $x=\psi\circ p$ for some continuous loop $p\colon[0,T]\to\mathcal T$ in an $\R$-tree $\mathcal T$ and some map $\psi\colon\mathcal T\to V$. In this case one may take $(G,d_\nu)$ of Proposition~\ref{cor:signatureTree} as that tree and $P_x$ as the loop and $\pi_1(q)=q^{(1)}$ as the map, as in \cite[Remark~1.1]{boedihardjo2016signature}. \hfill $\bdiam$
\end{remark}

\begin{example}
The paths $x,y$ in Figure~\ref{fig:word-column} each have length $7$, and their running signatures $P_x,P_y$ are injective since their first levels $x,y$ are injective. Consequently, parametrized by arclength, both paths are reduced by Theorem \ref{thm:embedding}, and their longest common initial segment has length zero since their first steps are in opposite directions. Hence \eqref{cor:signatureTree:eq2} gives $\|\nu_{S(x)}-\nu_{S(y)}\|_{\TV}=7+7=14$. Since $p_{12}(P_x(t))=1$ and $p_{12}(P_y(t))=-1$ for $3\le t\le4$, the histories of the paths differ even along their joint vertical segment. \hfill $\bdiam$
\end{example}

The proof of Theorem \ref{th:whichintegrals} below will consider two paths whose signatures are close up to some fixed level $N$, and we can extend one of them by a short path so that their signatures agree exactly up to level $N$ (Lemma\ref{lem:correct-levels}). To see how much such an extension can change the reduced path, let $h$ be the signature obtained by appending a length-$\eta$ path to $z_g$. The appended path then has signature $g^{-1}h$ by \eqref{eq:chen}, so $\ell(g^{-1}h)\le\eta$, and if $z_b$ is the longest common initial segment of $z_g$ and $z_h$ then by \eqref{cor:signatureTree:eq2} the combined length of the two remaining pieces is $\bigl(\ell(g)-\ell(b)\bigr)+\bigl(\ell(h)-\ell(b)\bigr)=\ell(g^{-1}h)\le\eta$.

\subsection{The Direction of Arrival}\label{sec:direction}
Let $g\in G$ and $q=c_g(t)$ for some $t\in[0,\ell(g)]$. By Theorem \ref{thm:embedding}, $t=\tau(q)=\ell(q)$ and $z_g|_{[0,t]}=z_q$, and so for $t>0$ the left derivative of $z_g$ at $t$, whenever it exists, depends only on $q$. For $q\ne\one$ we accordingly define the \emph{arrival direction} at $q$ by
\begin{equation}\label{eq:unit-tangent}
\sigma(q)\coloneqq\lim_{s\downarrow0}\frac{z_q(\ell(q))-z_q(\ell(q)-s)}{s}
=\lim_{s\downarrow0}\frac{\nu_q(\{\ell(q)-s<\tau\le\ell(q)\})}{s}
\end{equation}
whenever the limit exists;\footnote{The second equality in \eqref{eq:unit-tangent} follows by subtracting the two instances of \eqref{thm:embedding:eq4} at $\ell(q)$ and $\ell(q)-s$.} we set $\sigma(q)\coloneqq0$ at the root $q=\bm{1}$ and wherever the limit fails to exist.

\begin{remark}
Since $z_q=\pi_1\circ c_q$, the first limit in \eqref{eq:unit-tangent} can be contextualized in the literature as Godard's derivative of the first-level projection $\pi_1$ along this arc, taken coordinatewise \cite[Definition 2.4]{godard2010tree}. \hfill $\bdiam$
\end{remark}

By Proposition  \ref{cor:signatureTree}, $c_q$ parametrizes the arc from $\one$ to $q$ by arclength. For $g\in G$ we extend $c_g$ and $z_g$ constantly beyond $\ell(g)$ by setting $\bar c_g(t)\coloneqq c_g(t\wedge\ell(g))$ and $\bar z_g(t)\coloneqq z_g(t\wedge\ell(g))$ for $t\ge0$.

\begin{proposition}\label{prop:direction}
Let $\sigma\colon G\to V$ be the arrival direction map defined by \eqref{eq:unit-tangent}. For every $g\in G$ we have
\begin{equation}\label{eq:direction}
\nu_g=\sigma\,|\nu_g| \qquad\text{and}\qquad \|\sigma\|_V=1\quad|\nu_g|\text{-almost everywhere}.
\end{equation}
Moreover, along \emph{any} representative $x$ of $g$ with height $h=\tau\circ P_x$ we have
\begin{equation}\label{eq:signed-direction}
\dx=\sigma(P_x)\,\dd h .
\end{equation}
Finally, the maps $(g,t)\mapsto\bar c_g(t)$, $(g,t)\mapsto\bar z_g(t)$ and $\sigma:G\to V$ are Borel for the coordinate topology on $G$.
\end{proposition}
\begin{proof}
Fix $n\in\N$ and $i\in[d]$. Then for each $f\in C(K_n)$, the map $K_n \ni g\mapsto\int f\,\dd\nu_g^i$ is continuous by weak-$\ast$ continuity (Proposition  \ref{prop:fvFixedDomainDetermination}), and by a standard monotone class argument it is Borel for every bounded Borel function $f : K_n\rightarrow\R$. Fix $t\ge0$ and $w\in[d]^\ast$. Since $\tau$ is lower semicontinuous on $K_n$ (Proposition  \ref{prop:fvFixedDomainDetermination}) and $p_w$ is continuous there, $\bmind_{\{\tau\le t\}}p_w$ is a bounded Borel function on the compact set $K_n$, and so by \eqref{eq:exact-stopping} we have
\begin{equation}\label{prop:direction:aux1}
\bar c_g(t)^{wi}=\int_{K_n}\!\!\bmind_{\{\tau\le t\}}p_w\,\dd\nu_g^i .
\end{equation}
for every $g\in K_n$. 
Indeed: For $t\ge\ell(g)$ the integral in \eqref{prop:direction:aux1} equals $g^{wi}$ since $\tau(c_g(s))=s$ for $0\le s\le\ell(g)$ and $|\nu_g|$ is supported on $C_g$. Thus $g\mapsto\bar c_g(t)^{wi}$ is Borel on $K_n$. Since $n$ and $i$ were arbitrary and $G$ is the countable union of the compact sets $K_n$, the map $g\mapsto\bar c_g(t)$ is then Borel on $G$ for the coordinate topology.

For each $m\ge1$ let $t_m\coloneqq 2^{-m}\lfloor 2^m t\rfloor$. Then the map $\varphi_m : (g,t)\mapsto\bar c_g(t_m)$ is Borel since $t\mapsto t_m$ is Borel and takes only countably many values. By continuity of $\bar c_g$, the maps $(\varphi_m)$ converge pointwise to $(g,t)\mapsto\bar c_g(t)$ as $m\rightarrow\infty$, which is therefore Borel. Taking the first level gives the same conclusion for $(g,t)\mapsto\bar z_g(t)$. Set
\begin{equation}
G\times\R_{>0}\ni (g,s) \,\longmapsto\, D_s(q)\coloneqq\frac{\bar z_q(\ell(q))-\bar z_q((\ell(q)-s)^+)}{s}.
\end{equation}
Since $\ell=\tau$ is Borel, the map $D_s(\cdot)$ is Borel for each $s>0$, and the map $D_{\cdot}(q)$ is continuous for each $q\in G$, so the existence of the  $\lim_{s\downarrow0}D_s(q)$ $(q\in G)$ can be tested by the Cauchy criterion with $s$ restricted to $\mathbb{Q}_{>0}$, implying that the set $\mathcal{D}_\sigma$ of all $q\in G$ for which these limit exists is Borel. Then 
\begin{equation}\label{prop:direction:aux2}
\sigma = \lim_{m\rightarrow\infty}D_{1/m}\quad\text{pointwise on }\ \mathcal{D}_\sigma,
\end{equation} 
and $\sigma=0$ elsewhere, proving $\sigma$ to be Borel. Moreover, since each $\bar z_q$ is $1$-Lipschitz (Thm.\,\ref{thm:embedding}), we have $\|D_s(q)\|_V\le1$ and thus $\|\sigma(q)\|_V\le1$. Now fix $g\in G$. The reduced path with signature $c_g(t)$ is $z_g|_{[0,t]}$, thus
\begin{equation}\label{prop:direction:aux3}
D_s(c_g(t))=\frac{z_g(t)-z_g(t-s)}{s} \qquad\text{for}\quad 0<s<t\le\ell(g)
\end{equation}
and, consequently by \eqref{prop:direction:aux2} and \eqref{prop:direction:aux3}, $\sigma(c_g(t))=\dot z_g(t)$ at every interior differentiability point of $z_g$. Since $z_g$ is parametrized by arclength we have $\|\dot z_g(t)\|_V=1$ for a.e.\ $t$, so both claims in \eqref{eq:direction} now follow from \eqref{thm:embedding:eq2}.

Finally, let $x\colon[0,T]\to V$ be any representative of $g$ and put $h=\tau\circ P_x$. By \eqref{eq:history-column} with $w=\emptyset$, \eqref{eq:direction} and \eqref{eq:height-distribution}, respectively, we have for every $t\in[0,T]$ that
\begin{equation}
x_t-x_0=\nu_{P_x(t)}(G)=\int_G\!\sigma\,\dd|\nu_{P_x(t)}|=\int_0^t\!\sigma(P_x(u))\,\dd h(u).
\end{equation}
Thus $\dx([0,t])=(\sigma(P_x)\,\dd h)([0,t])$ for all $0\leq t\leq T$ and hence $\dx = \sigma(P_x)\,\dd h$ on $\mathcal{B}([0,T])$, proving \eqref{eq:signed-direction}.
\end{proof}

\begin{corollary}[Arrival Direction Along the Reduced Path]\label{cor:arrival-tangent}
For every $g\in G$ we have
\begin{equation}
\dot z_g(u)=\sigma(c_g(u))\quad\text{for a.e. }u\in[0,\ell(g)].
\end{equation}
\end{corollary}
\begin{proof}
For $x=z_g$ the height is $h=\tau\circ c_g=\mathrm{id}_{[0,\ell(g)]}$ by Theorem \ref{thm:embedding}. Since $z_g$ is Lipschitz, \eqref{eq:signed-direction} gives
\begin{equation}
\dot z_g(u)\,\dd u=\dd z_g(u)=\sigma(c_g(u))\,\dd u,
\end{equation}
so that the assertion follows by uniqueness of the Radon-Nikodym derivative.
\end{proof}

Taking variations in \eqref{eq:signed-direction} and using $|\dd h|=|\dx|$ from \eqref{eq:height-loss} gives $\|\sigma(P_x)\|_V=1$ for $|\dx|$-a.e.\ time, even on retraced segments. The sign $\dd h/\dd|\dx|\in\{+1,-1\}$ tells us whether we follow this direction or retrace it. On the blue detour in Figure \ref{fig:uniqueness}, for instance, the height rises as we follow the arrows and falls as we retrace the same arc.

\Needspace{6\baselineskip}
\subsection{Changing the Starting Point}\label{sec:cuts}
Changing the starting point of a closed path may change its signature. This subsection uses the history measure to identify what remains independent of this choice.\\[-0.5em]

Let $x\colon[0,T]\to V$ be a based continuous BV path with signature $g$. For $t\in[0,T]$ define the \emph{cut of $x$ at $t$} to be the path $\theta_t x\coloneqq x|_{[t,T]}\ast x|_{[0,t]}$ (i.e.\ we traverse first $x|_{[t,T]}$ and then $x|_{[0,t]}$).\footnote{As per the definition of concatenation $\ast$ of continuous paths, this construction applies to open paths as stated by translating the second piece to start where the first piece ends.} Denoting $q\coloneqq P_x(t)$, then by \eqref{eq:chen} we have $S(x|_{[t,T]}) = q^{-1}g$ and $S(x|_{[0,t]}) = q$, so the path cut at $t$ has signature $S(\theta_t x) = q^{-1}gq$.\\[-0.5em]

\begin{figure}[!t]
\centering
\includegraphics[width=\linewidth]{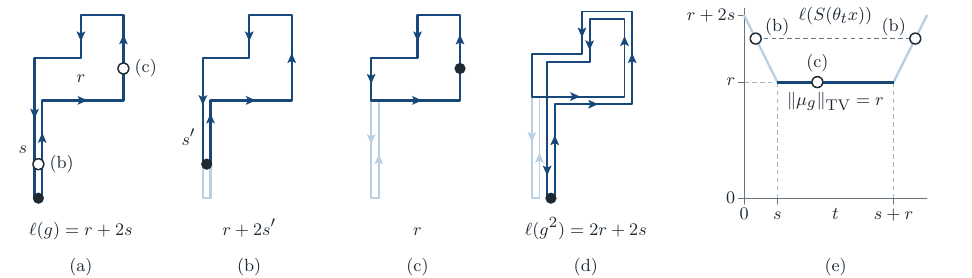}
\caption[Cutting a closed path]{\small\itshape
Cutting a closed path.
\emph{(a)} From the dot, the reduced path $x$ follows a stem of length $s$, goes around a simple loop of length $r$ and returns along the stem. Write $g=S(x)$. Repeated passes are drawn side by side. Pale segments cancel on reduction.
\emph{(b)} Cutting at either visit to the lower ring leaves the same reduced path, with a shorter stem of length $s'$. Thus the two opposite increments at each point of the stem have the same cut signature and cancel in $\mu_g$.
\emph{(c)} Cutting anywhere on the loop removes the whole stem and gives a shortest conjugate of $g$.
\emph{(d)} In two traversals the middle two passes along the stem cancel.
\emph{(e)} At unit speed, $\ell(S(\theta_t x))$ attains its minimum $\|\mu_g\|_{\TV}=\ell(g^2)-\ell(g)=r$ exactly on $[s,s+r]$.}
\label{fig:cuts}
\end{figure}

Recording each increment $\dx_t$ at the signature of $\theta_t x$, the resulting \emph{cut measure} is defined as
\begin{equation}\label{eq:cut-measure}
\mu_g\coloneqq(q\mapsto q^{-1}gq)_\#\nu_g
\end{equation}
(recalling $\nu_g=(P_x)_\#\dx$). As in \eqref{eq:history-column}, we write $\mu_g^i\coloneqq e_i^\ast\circ\mu_g$ for the $i^{\mathrm{th}}$ component of $\mu_g$, where $e_i^\ast$ is the $i^{\mathrm{th}}$ dual basis covector in $V$. For each nonempty word $b\in[d]^\ast$, let $g^{\circ b}$ denote the \emph{cyclic sum} of the coordinates $g^{b'}$ over the $|b|$ cyclic shifts $b'$ of $b$, counted with multiplicity\footnote{In other words, each proper prefix $u$ of $b$, including the empty word, contributes one term, even if distinct prefixes yield the same cyclic shift.}:
\begin{equation}
g^{\circ b}\coloneqq\sum_{\substack{uv=b\,:\,v\ne\emptyset}}g^{vu}.
\end{equation}
For $w\in[d]^\ast$ and $i\in[d]$, Chen's identity \eqref{eq:chen} and the marked-letter formula \eqref{eq:heat-mark} then give
\begin{equation}\label{eq:cut-moments}
\int_G p_w\,\dd\mu_g^i =\sum_{uv=w}\int_G\!p_u(q^{-1}g)\,p_v(q)\,\nu_g^i(\dd q) =\sum_{uv=w}g^{viu} =g^{\circ wi}.
\end{equation}
Indeed, as $w=uv$ ranges over all splittings, moving the prefix $u$ of $wi$ to the end gives each cyclic shift $viu$ once, counted with multiplicity. Figure \ref{fig:cuts} illustrates the cancellation in \eqref{eq:cut-measure}; the two passes along the stem have different running signatures but the same cut signature at each interior point, whence they contribute $2s$ to $\|\nu_g\|_{\TV}=\ell(g)$ but cancel in $\mu_g$.

\begin{remark}
The marked integral in \eqref{eq:cut-moments} appears, in reverse word order, for analytic differentials in \cite[Section II, p.\,179]{pohlmeyer1988invariant} and for string currents in \cite[(2.1)-(2.2)]{bahns2004invariant}. For smooth loops the above formula \eqref{eq:cut-moments} also follows by taking coordinate one-forms in the proof of \cite[Theorem 2.1]{getzler1991differential}. Together with the constants, the cyclic sums span the linear combinations of signature coordinates that are invariant under conjugation \cite[Theorem 2.11]{diehl2024conjugation} More can be said for signatures with non-vanishing first level. Suppose $g,h\in G$ have the same cyclic sums, then $g$ and $h$ agree in each degree modulo the linear span of commutators, since the relations $uv-vu=0$ identify exactly the cyclic shifts of a word. If their common first level is nonzero, applying \cite[Theorem 3.4]{alekseev2020goldman} to $\log(g)$ and $\log(h)$ gives $h=a^{-1}ga$ for some formal group-like series $a$. \hfill $\bdiam$
\end{remark}

We now show that any two signatures with the same cyclic sums are conjugate in $G$ even when their common first level component (`displacement') is zero.

\begin{theorem}[Paths Without a Starting Point]\label{thm:cuts}
Two signatures $g,h\in G$ have the same cyclic sums if and only if $h=a^{-1}ga$ for some $a\in G$. For every $g\in G$ we have
\begin{equation}\label{eq:cut-norm}
 \|\mu_g\|_{\TV}=\min_{a\in G}\ell(a^{-1}ga)=\ell(g^2)-\ell(g).
\end{equation}
If $g\ne\one$, the support of $|\mu_g|$ consists of precisely the conjugates of $g$ whose reduced length equals this minimum. For any two such shortest conjugates $b,b'\in G$, the path $z_{b'}$ is obtained by cutting $z_b$ at some $t\in[0,\ell(b)]$ and parametrizing the resulting path by arclength.
\end{theorem}
\begin{proof}
Note first that, for each $g\in G$, the measure $\mu_g$ has compact support since $\nu_g$ has compact support and $q\mapsto q^{-1}gq$ is continuous in the coordinate topology. By \eqref{eq:cut-moments} and Proposition  \ref{prop:boundaryDetermination}, two signatures have the same cyclic sums if and only if their cut measures agree. Since every cyclic sum is invariant under conjugation by \cite[Proposition  2.8]{diehl2024conjugation}, we then have $\mu_{a^{-1}ga}=\mu_g$ for all $a,g\in G$.

Fix now $g\neq\one$, since for $g=\one$ we have $\mu_g=0$ and \eqref{eq:cut-norm} is immediate. By Proposition  \ref{cor:signatureTree} and \eqref{cor:signatureTree:eq2}, left translation $\tilde{L}_g$ by $g$ is a fixed-point-free isometry of the $\R$-tree $(G,d_\nu)$ with displacement $d_\nu(a,ga)=\ell(a^{-1}ga)$, for all $a\in G$.
Now by \cite[1.3\,(i)-(ii), p.\,576]{culler1987group}, the displacement function $a\mapsto d_\nu(a,ga)$ of $\tilde L_g$ attains a strictly positive minimum $r$ on $G$, and its set of minimizers is a line $A\subseteq G$ on which $\tilde L_g$ acts as a translation through distance $r$. For each $n\ge1$ then, the powers $g^n$ each have the same axis and translate along this axis through distance $nr$. Applying the displacement formula \cite[1.3(iii), p.\,576]{culler1987group} to $\tilde L_{g^n}$ at $\one$ then gives
\begin{equation}\label{thm:cuts:aux1}
\ell(g^n)=d_\nu(\one,g^n)=nr+2d_\nu(\one,A), \quad\text{in particular:}\quad \ell(g^2)-\ell(g)=r.
\end{equation}
Let $b$ be any shortest conjugate of $g$. Then for $t\in[0,r]$ the cut of $z_b$ at $t$ has length $r$ and signature $Q(t)\coloneqq S(\theta_t z_b) = c_b(t)^{-1}b\,c_b(t)$, cf.\ the beginning of this subsection.
Since $Q(t)$ and $g$ are conjugated, the minimality of $r$ gives $\ell(Q(t))\ge r$, while conversely $\theta_tz_b$ has signature $Q(t)$ and length $r$ and hence $\ell(Q(t))\le r$. Thus $\theta_tz_b$ is a shortest representative of $Q(t)$ and equals $z_{Q(t)}$ when parametrized by arclength (Theorem \ref{thm:embedding}).

To show that there is no cancellation when pushing $\dd z_b$ forward by $Q$, let us express $\dot z_b(t)$ in terms of $Q(t)$: For $q\in G$ set $\sigma_+(q)\coloneqq-\sigma(q^{-1})$, which defines a Borel field by Proposition  \ref{prop:direction} and continuity (in the coordinate topology) of inversion. Since time-reversal is both length-preserving and inverts the signature by \eqref{eq:chen}, we have that $z_{q^{-1}}(s)=\overleftarrow{z_q}(s)
=z_q(\ell(q)-s)-z_q(\ell(q))$ for each $0\le s\le\ell(q)$ by Theorem \ref{thm:embedding}, i.e.\ the based time-reversal of $z_q$ is the reduced path $z_{q^{-1}}$. Thus, and since $z_q(0)=0$ and $\ell(q^{-1}) = \ell(q)$, we have that 
\begin{equation}
z_{q^{-1}}(\ell(q))-z_{q^{-1}}(\ell(q)-s)=-z_q(s) \qquad\text{for all}\quad 0<s\le\ell(q).
\end{equation}
Hence and by \eqref{eq:unit-tangent}, the quantity $\sigma_+(q)$ is therefore the right-derivative of $z_q$ at zero whenever this derivative exists. Now for $0<t<r$, the cut $\theta_tz_b$ begins with the restriction $z_b|_{[t,r]}$ (translated to the origin), and hence at every $t$ at which $z_b$ is differentiable, we have that
\begin{equation}
\sigma_+(Q(t)) =\lim_{s\downarrow0}\frac{z_{Q(t)}(s)}{s} =\lim_{s\downarrow0}\frac{z_b(t+s)-z_b(t)}{s} =\dot z_b(t).
\end{equation}
Now since $\nu_b=(c_b)_\#\dd z_b$ by \eqref{eq:history-measure_g} and $\dd z_b(t)=\sigma_+(Q(t))\,\dd t$, we obtain from \eqref{eq:cut-measure} that
\begin{equation}\label{thm:cuts:aux2}
\mu_g=\mu_b=Q_\#\dd z_b=\sigma_+\lambda \qquad\text{for}\quad \lambda\coloneqq Q_\#(\dd t|_{[0,r]})\,;
\end{equation}
but since $\|\sigma_+(Q(t))\|_V=\|\dot z_b(t)\|_V=1$ for a.e.\ $t\in[0,r]$, we have $\|\sigma_+\|_V=1$ $\lambda$-a.e., which implies $|\mu_g|=\lambda$ and $\|\mu_g\|_{\TV}=\lambda(G)=r$ and, thus, proves \eqref{eq:cut-norm}. Write now $Q\equiv Q_b$ to indicate the $b$-dependence of $Q$. 

Since $Q_b$ is continuous, $Q_b([0,r])$ is compact and hence closed in $G$. Moreover, for every open $U\subseteq G$ we have $|\mu_g|(U)=\int_{Q_b^{-1}(U)}\dd t$, which is strictly positive iff $U\cap Q_b([0,r])\neq\emptyset$, since every nonempty relatively open subset of $[0,r]$ has positive Lebesgue measure. Both combined implies that
\begin{equation}\label{thm:cuts:aux3}
\supp|\mu_g|=Q_b([0,r]).
\end{equation}
For each $t\in[0,r]$, the signature $Q_b(t)=c_b(t)^{-1}b\,c_b(t)$ is conjugate to $b$ and, hence, to $g$. But since $\theta_tz_b$ has signature $S(\theta_tz_b) = Q_b(t)$ and length $\Var(\theta_t z_b) =\Var(z_b;[t,r])+\Var(z_b;[0,t])=(r-t)+t=r$, i.e.\ the minimum length in the conjugacy class of $g$, it follows that $Q_b(t)$ is a shortest conjugate of $g$. Conversely, \eqref{thm:cuts:aux3} holds for every shortest conjugate $b$ of $g$, and $Q_b(0)=b$, thus for any two shortest conjugates $b,b'$ of $g$,
\begin{equation}
b'=Q_{b'}(0)\in\supp|\mu_g|=Q_b([0,r]).
\end{equation}
Choose $t\in[0,r]$ such that $Q_b(t)=b'$, then the cut of $z_b$ at $t$, parametrized by arclength, is $z_{b'}$ by Theorem \ref{thm:embedding} (and since $S(\theta_t z_b)=Q_b(t)=b'$ and $\Var(\theta_t z_b)=r=\ell(b')$).

Finally, let $g,h\in G$ have the same cyclic sums, so that $\mu_g=\mu_h$. If $\mu_g=0$, then $g=h=\one$ by \eqref{eq:cut-norm} and the strict positivity of the minimum displacement of every nontrivial left translation. Otherwise, choose $b\in\supp|\mu_g|=\supp|\mu_h|$ and note that since $b$ is conjugate to both $g$ and $h$, the latter are conjugate in $G$.
\end{proof}

A \emph{loop invariant} is a linear combination of signature coordinates whose value on smooth loops is independent of the starting point \cite[Definition 3.1]{diehl2024conjugation}. The following corollary answers the question posed in \cite[Section 5]{diehl2024conjugation}.

\begin{corollary}\label{cor:cuts}
Let $x\colon[0,T]\to V$ and $y\colon[0,U]\to V$ be continuous BV loops with signatures $g$ and $h$, respectively. The following assertions are equivalent.
\begin{enumerate}[label=\textup{(\roman*)}]
\item\label{cor:cuts:it1} Every loop invariant takes the same value on $g$ and $h$.
\item\label{cor:cuts:it2} $g^{\circ b}=h^{\circ b}$ for every nonempty word $b\in[d]^\ast$.
\item\label{cor:cuts:it3} There exist $s\in[0,T]$ and $t\in[0,U]$ such that the based cuts $\theta_s x$ and $\theta_t y$ are tree-like equivalent.
\end{enumerate}
\end{corollary}
\begin{proof}
Since changing the starting point of a loop conjugates its signature, every cyclic sum is a loop invariant by Theorem \ref{thm:cuts}, which proves that \ref{cor:cuts:it1} implies \ref{cor:cuts:it2}. 

If \ref{cor:cuts:it2} holds, then $\mu_g=\mu_h\eqqcolon\mu$ by \eqref{eq:cut-moments} and Proposition  \ref{prop:boundaryDetermination}. If $\mu=0$, then $g=h=\one$ by Theorem \ref{thm:cuts}; otherwise we can find $b\in\supp|\mu_g|=\supp|\mu_h|$ and set $[0,T]\ni s \mapsto Q_x(s)\coloneqq S(\theta_s x)=P_x(s)^{-1}gP_x(s)$. Then $\mu_g=(Q_x)_\#\dx$ by \eqref{eq:history-measure_g}, Proposition  \ref{prop:boundaryDetermination} and \eqref{eq:cut-measure}, and thus $\supp|\mu_g|\subseteq Q_x([0,T])$ since $Q_x$ is continuous. This implies $S(\theta_s x)=b$ for some $s\in[0,T]$, and likewise $S(\theta_t y)=b$ for some $t\in[0,U]$. Thus in either case both $x$ and $y$ admit cuts with equal signatures (at $s=t=0$ for $\mu=0$), which proves \ref{cor:cuts:it3} via Corollary \ref{cor:hambly2010uniqueness}.

Assume \ref{cor:cuts:it3}. The two cuts then have the same signature $q$ (Corollary \ref{cor:hambly2010uniqueness}), and $q$ is conjugate to both $g$ and $h$, so $g$ and $h$ are conjugate in $G$. Since $g^{(1)}=h^{(1)}=0$, \cite[Proposition  3.3\,(ii)]{diehl2024conjugation} then gives \ref{cor:cuts:it1}.
\end{proof}

\subsection{Reduced Length from One Number per Even Level}\label{sec:paired}
The formula in \eqref{eq:cut-norm} expressed the total variation norm of $\mu_g$ as the difference of the reduced lengths $\ell(g^2)$ and $\ell(g)$. Recalling that $\ell(g)=\|I_g\|$ (Proposition  \ref{prop:fvFixedDomainDetermination} and Theorem \ref{thm:embedding}), we will see below that this norm is already determined by the values of $I_g$ on a single fixed polynomial field for each even signature level.\\[-0.5em] 

Fix an orthonormal basis of $V$ and, for each $n\ge1$ define the polynomial
\begin{equation}
a_n\coloneqq\sum_{i_1,\ldots,i_n=1}^d p_{i_1i_1\cdots i_ni_n} \,:\, \mathcal{G}_\infty \longrightarrow \R,
\end{equation}
i.e., $a_n(g)$ is given by contracting successive pairs of tensor factors of $g^{(2n)}$ against the inner product of $V$. In particular, $a_1(g)=\|g^{(1)}\|_V^2/2$ by the shuffle identity. Since $a_n(\one)=0$, \eqref{eq:horizontal} and \eqref{eq:polynomialPrimitive} give, for $g\in K_L$,
\begin{equation} 
a_n(g)=I_g(\sH a_n)\qquad\text{and}\qquad(\sH a_n)(q)=\sum_{i_1,\ldots,i_n=1}^d
  p_{i_1i_1\cdots i_{n-1}i_{n-1}i_n}(q)e_{i_n}^\ast .
\end{equation}

The following theorem shows that even an arbitrary tail of the sequence $(a_n(g))_{n\ge1}$ already determines the reduced length of $g$.

\begin{theorem}[Reduced Length from Paired Letters]\label{th:paired}
For $g\in G$ and any $K_L$ containing $g$ we have that
\begin{equation}\label{eq:paired}
\|I_g\|=\ell(g)=\sup_{n\ge1}\big((2n)!\,|a_n(g)|\big)^{1/(2n)}
=\limsup_{n\to\infty}\big((2n)!\,|a_n(g)|\big)^{1/(2n)}.
\end{equation}
In particular, a continuous BV path $x$ is tree-like if and only if $a_n(S(x))=0$ for every $n\ge1$.
\end{theorem}

\begin{remark}
Lyons and Xu \cite[Remark 3.1, (3.5)-(3.6)]{lyons2017hyperbolic} express the radial component of the hyperbolic development in terms of the paired sums $a_n$ and deduce a length formula for $C^2$ paths in arclength parametrization; see also \cite[Section 4.1]{boedihardjo2019tail}. Cass and Turner \cite[proof of Lemma2.14]{cass2024topologies} then use the same contraction for polygonal paths with mutually orthogonal consecutive increments. Boedihardjo and Geng \cite[Theorem 2.6]{boedihardjo2023developments} use an $\mathrm{SL}_2(\R)$-development to recover the length of strongly tree-reduced planar paths from the asymptotics of the projective norms of their signature levels; they ask whether their approach extends to higher dimensions \cite[Question\,7.1]{boedihardjo2023developments}. Our proof of Theorem \ref{th:paired} combines hyperbolic development with the least admissible height of Theorem \ref{thm:least-height} to recover the reduced length of every continuous BV path in arbitrary dimension. \hfill $\bdiam$
\end{remark}

We prepare the proof of Theorem \ref{th:paired} by reducing \eqref{eq:paired} to the construction of an admissible height.\\[-0.5em]

\noindent
Fix $g\in G$. For each $n\ge1$ and $\langle\cdot,\cdot\rangle$ the inner product on $V$, the signature recursion \eqref{eq:sig-simplex-def} gives
\begin{equation}\label{eq:paired-sums}
a_n(g)=\int_{0<t_1<\cdots<t_{2n}<\ell(g)}\prod_{j=1}^n\langle\dot z_g(t_{2j-1}),\dot z_g(t_{2j})\rangle\,\dd t_1\cdots\dd t_{2n},
\end{equation}
where the integrand has absolute value at most one a.e.\ since $z_g$ is parametrized by arclength. The volume of the simplex therefore gives
\begin{equation}\label{eq:paired-simplex}
(2n)!\,|a_n(g)|\le\ell(g)^{2n}.
\end{equation}
To obtain the corresponding lower bound on the limsup in \eqref{eq:paired}, let $x\colon[0,T]\to V$ be parametrized by arclength with $S(x)=g$, and write $P_t\coloneqq P_x(t)$ and $q_{s,t}\coloneqq P_s^{-1}P_t$ for $0\le s\le t\le T$. By Theorem \ref{thm:least-height} and \eqref{thm:embedding:eq1}, every admissible height $k$ for $x$ satisfies $\ell(g)\le k(T)$. It thus suffices to construct one such $k$ for which
\begin{equation}\label{eq:paired-terminal}
k(T)\le\limsup_{n\to\infty}\bigl((2n)!\,|a_n(g)|\bigr)^{1/(2n)}.
\end{equation}
We use hyperbolic development as in \cite{hambly2010uniqueness,lyons2017hyperbolic}, with the distinguished coordinate first and the matrix factors in chronological order. For $d'\coloneqq d+1$ and $q\in G$, define $A : V \rightarrow \R^{d'\times d'}$ and $M_q : \mathbb{C}\rightarrow\mathbb{C}^{d'\times d'}$ by
\begin{equation}\label{eq:hyperbolic-matrices}
A(v)\coloneqq\begin{pmatrix}
0&v^\top\\
v&0
\end{pmatrix}
\qquad\text{and}\qquad
M_q(z)\coloneqq I+\sum_{j\ge1}z^j\!\!\!\!\!\sum_{i_1,\ldots,i_j=1}^d q^{i_1\cdots i_j}A(e_{i_1})\cdots A(e_{i_j}) \eqqcolon \sum_{j\ge0}z^j M_{q,j},
\end{equation}
where $M_{q,0}=I\equiv I_{d'\times d'}$. For each $j\geq 1$, \eqref{eq:sig-simplex-def} gives that the coefficient of $z^j$ in $M_q(z)$ is 
\begin{equation}\label{eq:paired-coefficient-integral}
M_{q,j} = \int_{0<t_1<\cdots<t_j<\ell(q)}A(\dot z_q(t_1))\cdots A(\dot z_q(t_j))\,\dd t_1\cdots\dd t_j,
\end{equation}
and since $\|A(v)\|=\|v\|_V$ in the (Euclidean) operator norm and $z_q$ is parametrized by arclength, the norm of the integrand is bound by one a.e.\ via submultiplicativity. Hence the norm of \eqref{eq:paired-coefficient-integral} is at most $\ell(q)^j/j!$. Thus $M_q$ is an entire function and $\|M_q(z)\|\le e^{|z|\ell(q)}$. Note further $M_{pq}(z)=M_p(z)M_q(z)$ for $p,q\in G$, by \eqref{eq:chen}.\\[-0.5em]

Let $e_0\coloneqq(1,0)\in\R\oplus V$. Since $A(e_i)A(e_j)e_0=\delta_{ij}e_0$ and $A(e_i)e_0\perp e_0$, successively pairing the factors in each of the matrix products $A(e_{i_1})\cdots A(e_{i_j})$ from right to left defines a function $B_q : \mathbb{C}\rightarrow\mathbb{C}$ given by
\begin{equation}\label{eq:paired-generating-series} 
B_q(z)\coloneqq e_0^\top M_q(z)e_0 =1+\sum\nolimits_{n\ge1}\!a_n(q)z^{2n}.
\end{equation}
For any continuous BV path $\gamma\colon[0,T]\to V$ and fixed $z\in\mathbb{C}$, the recursion in \eqref{eq:sig-simplex-def} implies that the matrix-valued function $[0,T]\ni t\mapsto M_t\coloneqq M_{P_\gamma(t)}(z)$ satisfies the controlled differental equation
\begin{equation}\label{eq:hyperbolic-cde} 
\dd M_t=zM_t A(\dd\gamma_t),\quad M_0=I_{D'} \qquad (t\in[0,T]).
\end{equation}
Since $A(v)$ is real and symmetric, the Stieltjes product rule for continuous BV paths, applied entrywise, gives
\begin{equation} 
\dd(M_tM_t^\ast)=(z+\bar z)M_t A(\dd\gamma_t)M_t^\ast
\end{equation}
on $[0,T]$. Thus, for $z\in i\R$, we have $M_tM_t^\ast=I_{D'}$, so $M_t$ is unitary.\\[-0.5em]

For $z\in\R$, let $J\coloneqq\operatorname{diag}(1,-I_d)$ and note that since $A(v)J+JA(v)^\top=0$ for every $v\in V$, the same product rule likewise gives $\dd(M_tJM_t^\top)=0$. Hence $M_tJM_t^\top=J$, or equivalently (since $J^{-1}=J$), $M_t^\top JM_t=J$.\\[-0.5em]

By continuity from $M_0=I$, for $z\in\R$ and each $t\in[0,T]$ we have $M_t(\mathbb H^d)=\mathbb H^d$ for the upper sheet
\begin{equation}
\mathbb H^d\coloneqq\{u\in\R\oplus V \mid u^\top Ju=1,\ u_0>0\}.
\end{equation}
We give $\mathbb H^d$ the Riemannian metric induced by the restriction of the bilinear form $\langle v,w\rangle_u\coloneqq-v^\top Jw$ to its tangent spaces, and write $\dist$ for the associated distance. Again by $M_t^\top JM_t=J$, each $M_t$ acts isometrically on $\mathbb H^d$. In the polar coordinates $u=(\cosh (r),\sinh(r)\theta)$, with $r>0$ and $\|\theta\|_V=1$, we have
\begin{equation}\label{eq:polar-metric}
\mathrm{d}s^2 = -\dd u^\top J\,\dd u=\dd r^2+\sinh(r)^2\,\dd\theta^2 \geq \mathrm{d}r^2,
\end{equation}
where $\dd\theta^2$ denotes the standard metric on the unit sphere of $V$. Thus $\dist(e_0,u)=r$, with equality attained by the radial curve $[0,r]\ni s\mapsto(\cosh(s),\sinh(s)\theta)$.\\[-0.5em]

For $q\in G$ and $\lambda>0$, set $r_q(\lambda)\coloneqq\dist(e_0,M_q(\lambda)e_0)$. We then claim that
\begin{equation}\label{eq:paired-radial}
B_q(\lambda)=\cosh(r_q(\lambda)) \quad\text{and}\quad \|M_q(\lambda)\|=e^{r_q(\lambda)}.
\end{equation}
Indeed, write $u=M_q(\lambda)e_0=(\cosh(r),\theta\sinh(r))$ with $r=r_q(\lambda)$. The first identity in \eqref{eq:paired-radial} then follows by taking the first coordinate of $u$. For the second, let $H$ act on the plane $E\coloneqq \mathrm{span}\{e_0, (0,\theta)\}$ by the matrix
\begin{equation}\label{eq:hyperbolic-boost}
\begin{pmatrix}
\cosh(r)&\sinh(r)\\ 
\sinh(r)&\cosh(r)
\end{pmatrix}
\end{equation}
in the ordered ONB $(e_0,(0,\theta))$ and act as the identity on $E^\perp$. Then $H^\top JH=J$ and $He_0=u$. Hence the map $H^{-1}M_q(\lambda)$ preserves the Lorentz form $\langle\cdot,\cdot\rangle_u$ and fixes $e_0$, so it acts orthogonally on $e_0^\perp$ and is therefore orthogonal. Thus $\|M_q(\lambda)\|=\|H\|=e^r$, since the matrix \eqref{eq:hyperbolic-boost} has eigenvalues $e^{\pm r}$. Next, define
\begin{equation}
b(q)\coloneqq\limsup_{\lambda\to\infty}\frac{r_q(\lambda)}{\lambda}\qquad\text{and}\qquad k(t)\coloneqq b(P_t).
\end{equation}
Note that by \eqref{eq:paired-radial} and the bound on $\|M_q(\lambda)\|$ we have $0\le b(q)\le\ell(q)$, and to bound $k(T)=b(g)$ choose $c>0$ greater than the limsup in \eqref{eq:paired}. Then $(2n)!\,|a_n(g)|\le c^{2n}$ for all sufficiently large $n$, and bounding the remaining terms by a polynomial $P$ gives $\tfrac12 e^{r_g(\lambda)}\le B_g(\lambda)\le P(\lambda)+\cosh(c\lambda)$.
Taking logarithms, dividing by $\lambda$ and passing to the upper limit gives $b(g)\le c$. Since $c$ was arbitrary, $k(T)$ satisfies the required \eqref{eq:paired-terminal}.

It remains to prove that $k$ is admissible. For $\lambda>0$ put $y_t=M_{P_t}(\lambda)e_0$, and note that applying the isometry $M_{P_s}(\lambda)^{-1}$ and using $P_t=P_s q_{s,t}$ then gives $\dist(y_s,y_t)=r_{q_{s,t}}(\lambda)$ and $\dist(e_0,y_t)=r_{P_t}(\lambda)$. 
To pass to the minimum in \eqref{eq:height}, we will choose a single sequence of scales $\lambda_j\to\infty$ along which the rescaled distances converge uniformly in $(s,t)$. The following lemma permits this choice and yields $\|x_t-x_s\|_V=\|q_{s,t}^{(1)}\|_V\le b(q_{s,t})$.

\begin{lemma}\label{lem:paired-scale}
For $R>0$, equip $[R,2R]$ with the normalized Lebesgue measure $\dd\lambda/R$. Then for every $q\in G$, we have $\|q^{(1)}\|_V\le b(q)$ and that $r_q(\lambda)/\lambda\rightarrow b(q)$ in measure on $[R,2R]$ as $R\to\infty$.
\end{lemma}
\begin{proof}
Fix $q\in G$ and set $u(z)\coloneqq\log(\|M_q(z)\|)$ for $z\in\mathbb C$. Since $M_q$ is entire and $M_q(z)^{-1}=M_{q^{-1}}(z)$, the function $u$ is continuous. To see that $u$ is also subharmonic, fix $z_0\in\mathbb C$ and choose unit vectors $v,w\in\mathbb C^{D'}$ such that $|w^\ast M_q(z_0)v|=\|M_q(z_0)\|$.
The subharmonic function $z\mapsto\log(|w^\ast M_q(z)v|)$ is then bounded above by $u$ and coincides with $u$ at $z_0$, whence $u$ satisfies the submean inequality at $z_0$. Moreover, $u|_{i\R}\equiv 0$ by unitarity. Fix now $z\in\mathbb{C}$ with $\operatorname{Re}z>0$ and let $M_t\coloneqq M_{c_q(t)}(z)$ for $t\in[0,\ell(q)]$, and for each $v\in\mathbb C^{D'}$ define the function $\xi : [0,\ell(q)]\ni t \mapsto \xi_t\coloneqq M_t^\ast v$. Taking adjoints in $\left.\eqref{eq:hyperbolic-cde}\right|_{\gamma=z_q}$ and using the symmetry of $A(\dot z_q(t))$ gives that $\xi_0=v$ and $\dot w_t=\bar z A(\dot z_q(t))w_t$ for a.e.\ $t$.  Since $A(\dot z_q(t))$ is symmetric of operator norm one a.e., then
\begin{equation}
\frac{\dd}{\dd t}\|\xi_t\|^2=2\operatorname{Re}(z)\,\xi_t^\ast A(\dot z_q(t))\xi_t\le 2\operatorname{Re}(z)\,\|\xi_t\|^2\quad\text{for a.e. }t\in[0,\ell(q)].
\end{equation}
Then $\|M_q(z)^\ast v\|\le e^{\ell(q)\operatorname{Re}z}\|v\|$ by Gronwall, and taking the supremum over all unit vectors $v$ yields that
\begin{equation}
\alpha\coloneqq\sup_{\operatorname{Re}z>0}\frac{u(z)}{\operatorname{Re}z}\,\le\,\ell(q).
\end{equation}
Now by the Ahlfors-Heins theorem in the form given in \cite[Section 4, Theorem B and Lemma2]{jackson1970thin}, we are guaranteed the existence of a measurable set $E\in\mathcal{B}([1,\infty))$ such that
\begin{equation}
\int_E\!\frac{\dd\lambda}{\lambda}<\infty \quad\text{and}\quad
\lim_{\substack{\lambda\to\infty\\\lambda\notin E}}\frac{r_q(\lambda)}{\lambda} =\lim_{\substack{\lambda\to\infty\\\lambda\notin E}}\frac{u(\lambda)}{\lambda}=\alpha,
\end{equation}
where the first of the above equalities holds by \eqref{eq:paired-radial}. Since $u(\lambda)/\lambda\le\alpha$ for every $\lambda>0$ and $[1,\infty)\setminus E$ is unbounded, we have $b(q)=\alpha$. Moreover $\frac1R\int_{E\cap[R,2R]}\dd\lambda\le 2\int_{E\cap[R,2R]}\frac{\dd\lambda}{\lambda}\rightarrow0$ as $R\to\infty$, which proves the asserted convergence in measure. It remains to show the asserted bound on $\|q^{(1)}\|_V$.

Note for this that since $M_{q,1}=A(q^{(1)})$ by \eqref{eq:hyperbolic-matrices} and $M_q$ is entire, its Taylor expansion at zero gives that
\begin{equation}\label{lem:paired-scale:aux1}
M_q(\lambda)=I_{D'}+\lambda A(q^{(1)})+O(\lambda^2)\qquad(\lambda\downarrow0).
\end{equation}
Choosing a unit vector $\theta\in V$ such that $q^{(1)}=\|q^{(1)}\|_V\theta$, then $v\coloneqq(1,\theta)/\sqrt2$ is a unit eigenvector of $A(q^{(1)})$ with eigenvalue $\|q^{(1)}\|_V$. Hence $\|M_q(\lambda)\|\ge\|M_q(\lambda)v\| =1+\lambda\|q^{(1)}\|_V+O(\lambda^2)$ from \eqref{lem:paired-scale:aux1}, 
and consequently
\begin{equation} 
\|q^{(1)}\|_V =\lim_{\lambda\downarrow0}\frac{\log(\|M_q(\lambda)v\|)}{\lambda} \le\liminf_{\lambda\downarrow0}\frac{u(\lambda)}{\lambda} \le\alpha=b(q),
\end{equation}
where the first equality uses that $\log(1+x)=x+O(x^2)$ as $x\to0$. This concludes the proof.
\end{proof}

\begin{proof}[Proof of Theorem \ref{th:paired}]
It remains to show that $k(t)=b(P_t)$ is an admissible height for $x$. Recall for this that $x\colon[0,T]\to V$ is parametrized by arclength, and that $S(x)=g$, $P_t=P_x(t)$ and $q_{s,t}=P_s^{-1}P_t$.

For $\lambda>0$, write $y_t^\lambda\coloneqq M_{P_t}(\lambda)e_0$ and note that, by \eqref{eq:hyperbolic-cde} and $A(v)e_0=(0,v)$, we have 
\begin{equation}
  \dot y_t^\lambda=\lambda M_{P_t}(\lambda)(0,\dot x_t)
  \qquad\text{for a.e. }t\in[0,T].
\end{equation}
Since $M_{P_t}(\lambda)$ preserves the Lorentz form $\langle\cdot,\cdot\rangle_u$, the squared hyperbolic speed of $y^\lambda$ satisfies
\begin{equation}
\|\dot y_t^\lambda\|_{y_t^\lambda}^2 =-(\dot y_t^\lambda)^\top J\dot y_t^\lambda =\lambda^2\|\dot x_t\|_V^2=\lambda^2 \quad\text{for a.e. }t\in[0,T],
\end{equation}
implying that $y^\lambda|_{[s,t]}$ has length $\lambda(t-s)$. Applying the isometry $M_{P_s}(\lambda)^{-1}$ to its endpoints and using \eqref{eq:chen},
\begin{equation}
\dist(y_s^\lambda,y_t^\lambda) =\dist(e_0,M_{q_{s,t}}(\lambda)e_0) =r_{q_{s,t}}(\lambda).
\end{equation}
On $\Delta_T\coloneqq\{(s,t)\in[0,T]^2:s\le t\}$, set $D_\lambda(s,t)\coloneqq\dist(y_s^\lambda,y_t^\lambda)/\lambda$ and $D(s,t)\coloneqq\limsup_{\lambda\to\infty}D_\lambda(s,t)=b(q_{s,t})$. 
By the triangle inequality and the preceding length calculation, we have for all $(s,t),(s',t')\in\Delta_T$ that
\begin{equation}\label{th:paired:aux1}
|D_\lambda(s,t)-D_\lambda(s',t')|\le |s-s'|+|t-t'|,
\end{equation}
using that $\dist(y_u^\lambda,y_v^\lambda) \le\int_u^v\|\dot y_r^\lambda\|_{y_r^\lambda}\,\dd r =\lambda(v-u)$; passing to limsup gives the same estimate for $D$.

For each $j\ge1$, choose a finite $1/j$-net\footnote{That is, a finite set $F_j$ such that for each $(s,t)\in\Delta_T$ there is $(s',t')\in F_j$ with $|s-s'|+|t-t'|\le 1/j$; see e.g.\ \cite[Definition 5.1]{vershynin2012introduction} for reference. Such a set exists by compactness of $\Delta_T$.} $F_j\subseteq\Delta_T$ with respect to the metric $|s-s'|+|t-t'|$. By Lemma\ref{lem:paired-scale} and the finiteness of $F_j$, for all sufficiently large $R$ the Lebesgue measure of the set
\begin{equation}
\left\{\lambda\in[R,2R]\ \middle|\,\max_{(s,t)\in F_j}|D_\lambda(s,t)-D(s,t)|>\frac1j\right\}
\end{equation}
is strictly less than $R$. Taking such an $R\ge j$, choose $\lambda_j\in[R,2R]$ outside this set. Then $\lim_{j\rightarrow\infty}\lambda_j=\infty$, and for each $(s,t)\in\Delta_T$ choose $(s',t')\in F_j$ with $|s-s'|+|t-t'|\le 1/j$. Then by \eqref{th:paired:aux1} and the choice of $\lambda_j$,
\begin{equation}
|D_{\lambda_j}(s,t)-D(s,t)| \le |D_{\lambda_j}(s,t)-D_{\lambda_j}(s',t')| +|D_{\lambda_j}(s',t')-D(s',t')| +|D(s',t')-D(s,t)| \le \frac1j+\frac1j+\frac1j,
\end{equation}
giving that $\sup_{(s,t)\in\Delta_T}|D_{\lambda_j}(s,t)-D(s,t)|\le\frac3j$. In particular, since $y_0^\lambda=e_0$ and $q_{0,t}=P_t$, we find that
\begin{equation}\label{th:paired:aux2}
\lim_{j\rightarrow\infty}\frac{\dist(e_0,y_t^{\lambda_j})}{\lambda_j}= D(0,t)=k(t)\qquad\text{uniformly in }t\in[0,T],
\end{equation}
implying that $k$ is continuous, nonneg.\ and $k(0)=0$. For $0\le s\le t\le T$ and $m\coloneqq\min_{u\in[s,t]}k(u)$, we claim
\begin{equation}\label{eq:paired-height-bound}
D(s,t)\le k(s)+k(t)-2m.
\end{equation}
If $m=0$, this holds by the triangle inequality $D_\lambda(s,t)\le D_\lambda(0,s)+D_\lambda(0,t)$ by passing to the limit along $(\lambda_j)_{j\ge1}$, so suppose $m>0$ and fix $0<\varepsilon<m/2$. For $\lambda=\lambda_j$ with $j$ suff.\ large, the convergence \eqref{th:paired:aux2} gives
\begin{equation}
\rho_\lambda(u)\coloneqq\dist(e_0,y_u^\lambda)\ge\lambda(m-\varepsilon)\qquad(u\in[s,t]).
\end{equation}
Next we radially project the restriction $y^\lambda|_{[s,t]}$ onto the sphere of radius $a_\lambda\coloneqq\lambda(m-2\varepsilon)$ about $e_0$, which in polar coordinates amounts to replacing $(\rho_\lambda(u),\theta_\lambda(u))$ by $(a_\lambda,\theta_\lambda(u))$. By the polar expression \eqref{eq:polar-metric} for the hyperbolic metric, the length $L_\lambda$ of the projected curve then satisfies
\begin{equation}
L_\lambda=\sinh(a_\lambda)\int_s^t\|\dot\theta_\lambda(u)\|_V\,\dd u \le\lambda(t-s) \frac{\sinh(\lambda(m-2\varepsilon))}{\sinh(\lambda(m-\varepsilon))}=o(\lambda),
\end{equation}
and joining each endpoint of the original curve $y^\lambda|_{[s,t]}$ to its radial projection gives $\dist(y_s^\lambda,y_t^\lambda) \le\rho_\lambda(s)-a_\lambda+L_\lambda +\rho_\lambda(t)-a_\lambda$. Dividing both sides of this inequality by $\lambda$ and letting $j\to\infty$ yields $D(s,t)\le k(s)+k(t)-2(m-2\varepsilon)$, and letting $\varepsilon\downarrow0$ proves \eqref{eq:paired-height-bound}.

That $k$ is admissible holds by \eqref{eq:height} and since, by Lemma\ref{lem:paired-scale} and \eqref{eq:paired-height-bound}, we have
\begin{equation}
\|x_t-x_s\|_V=\|q_{s,t}^{(1)}\|_V\le b(q_{s,t})=D(s,t)\le k(s)+k(t)-2\min_{u\in[s,t]}k(u).
\end{equation}
Combining Theorems \ref{thm:embedding} and\,\ref{thm:least-height} with the terminal-height and simplex estimates \eqref{eq:paired-simplex} and \eqref{eq:paired-terminal} gives
\begin{equation}
\ell(g)=\tau(g)\le k(T)=b(g) \le\limsup_{n\to\infty}\bigl((2n)!\,|a_n(g)|\bigr)^{1/(2n)}\le\sup_{n\ge1}\bigl((2n)!\,|a_n(g)|\bigr)^{1/(2n)}\le\ell(g),
\end{equation}
which proves \eqref{eq:paired}. The theorem's final assertion follows from Corollary \ref{cor:hambly2010uniqueness}, since $\ell(g)=0$ iff $g=\one$.
\end{proof}

\begin{figure}[!t]
\centering
\includegraphics[width=\linewidth]{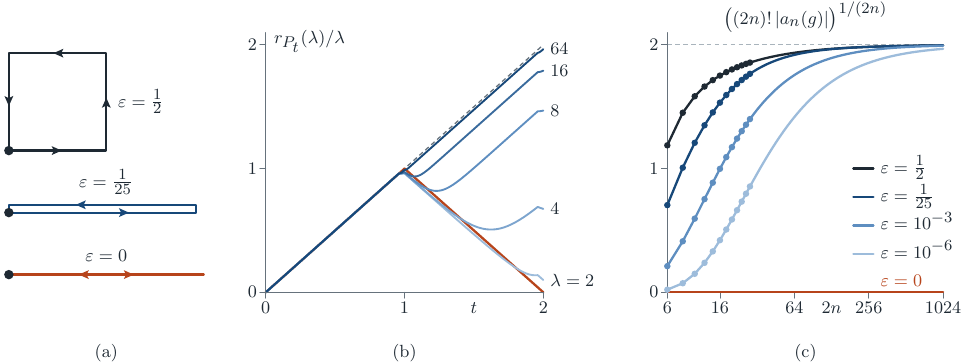}
\caption[A narrow loop and a retraced segment]{\small\itshape
\emph{(a)} Starting at the dot, the path $x$ traces a rectangle of sides $1-\varepsilon$ and $\varepsilon$ at unit speed, with $0\le\varepsilon\le\tfrac12$.
Write $P_t=P_x(t)$ and $g=g_\varepsilon=S(x)$.
\emph{(b)} For $\varepsilon=1/25$ (blue), the rescaled hyperbolic distance $r_{P_t}(\lambda)/\lambda$ approaches the least admissible height $h(t)=t$ (dashed) as $\lambda$ increases.
For $\varepsilon=0$ (red) it equals $h(t)=\min\{t,2-t\}$ for every $\lambda>0$.
\emph{(c)} The lower bounds in \eqref{eq:paired} at even levels $6$ to $1024$; levels $2$ and $4$ give zero.
For every positive width the supremum over all levels is $2$ (dashed), yet the maximum over any fixed finite set of levels tends to zero as $\varepsilon\downarrow0$. For the retraced segment all bounds vanish.}
\label{fig:narrow-loops}
\end{figure}

\begin{example}
Let $g$ be the signature of the polygonal loop with successive increments $e_1,e_2,-e_1,-e_2$ (i.e.\ the positively oriented boundary of the unit square). Since $M_{\exp(v)}(\lambda)=e^{\lambda A(v)}$ by \eqref{eq:hyperbolic-matrices}, \eqref{eq:chen} gives $M_g(\lambda)=e^{\lambda A(e_1)}e^{\lambda A(e_2)}e^{-\lambda A(e_1)}e^{-\lambda A(e_2)}$, and so taking the $(0,0)$-entry and writing $c\coloneqq\cosh(\lambda)$ gives
\begin{equation}
B_g(\lambda)=c^4-2c^3+2c =1+\tfrac14\lambda^6+O(\lambda^8)\qquad\text{as }\ \lambda\rightarrow 0.
\end{equation}
Thus $a_1(g)=a_2(g)=0$ and $a_3(g)=1/4$, and since $B_g(\lambda)\sim e^{4\lambda}/16$ as $\lambda\to\infty$ we obtain $\ell(g)=b(g)=4$ by \eqref{eq:paired-radial} and the proof of Theorem \ref{th:paired}. Note that the paired sums in \eqref{eq:paired-generating-series} need not be nonnegative. Indeed, prepending a segment of increment $e_1$ to the preceding loop gives a path of signature $h=\exp(e_1)g$ with
\begin{equation}
B_h(\lambda)=2c^5-4c^4-c^3+5c^2-1 =1+\tfrac12\lambda^2-\tfrac{11}{24}\lambda^4+O(\lambda^6) \qquad\text{as }\ \lambda\rightarrow 0.
\end{equation}
In particular, $a_2(h)=-11/24$. In Figure~\ref{fig:narrow-loops} we fix the perimeter at $2$ and let the rectangle narrow to a retraced segment.
For the signature $g_\varepsilon$ of the rectangle with sides $1-\varepsilon$ and $\varepsilon$, the same calculation then gives
\begin{equation}
B_{g_\varepsilon}(\lambda)=1+(c_1-1)(c_2-1)(c_1c_2-1)\qquad\text{with}\quad (c_1, c_2)=\big(\!\cosh((1-\varepsilon)\lambda), \cosh(\varepsilon\lambda)\big).
\end{equation}
Thus $a_n(g_\varepsilon)\to0$ for each fixed $n$ as $\varepsilon\downarrow0$, although $\ell(g_\varepsilon)=2$ for every $0<\varepsilon\le\tfrac12$. \hfill $\bdiam$
\end{example}

\section{Recognizing Path Signatures as a Moment Problem}\label{sec:image}
\noindent
By Theorem \ref{th:paired}, the paired sums $a_n(g)$ in \eqref{eq:paired-sums} determine $\ell(g)$ for every $g\in G$. For $d\ge2$, they do not determine, however, whether a given $g\in\cG_\infty$ belongs to $G$.\\[-0.5em]

Indeed: Abbreviating $e_{i_1}\otimes\cdots\otimes e_{i_j}$ by $i_1\cdots i_j$ and writing $[a,b]\coloneqq ab-ba$, denote
\begin{equation}
C\coloneqq[e_1,e_2] \qquad\text{and}\qquad
D\coloneqq[e_1,[e_2,C]]=2(1212-2121)-1122+2211.
\end{equation}
The exponential $g\coloneqq\exp(D)$ of this Lie polynomial is group-like by \cite[Def.\,2.2 and Thm.\,2.3]{boedihardjo2025cartan}, and at level $4k$ we have $g^{(4k)}=D^k/k!$. In each block of four letters, only $1122$ and $2211$ contribute to the paired sum, whence
\begin{equation}
a_{2k}(g)=\frac{(-1+1)^k}{k!}=0\quad\text{and}\quad a_{2k-1}(g)=0\qquad(k\ge1).
\end{equation}
Thus if $g\in G$ then Theorem \ref{th:paired} implies $\ell(g)=0$ and hence $g=\one$, contradicting $g^{1122}=-1$.\\[-0.5em]

More generally, fixing $h\in G$ and $N\ge1$, we construct a tensor series outside $G$ which agrees with $h$ up to level $N$ and has the same paired sums as $h$ under every linear map into a Euclidean space. To this end, let
\begin{equation}
D_0\coloneqq D \quad\text{and}\quad D_{k+1}\coloneqq[D_k,C]\qquad(k\ge0).
\end{equation}
Then each $D_k$ is a homogeneous Lie polynomial of degree $4+2k$, and the coefficient of $1122(12)^k$ in $D_k$ is $-1$ by induction since only $D_{k-1}C$ in $[D_{k-1},C]$ contributes to this word for $k\ge1$.

Let $U\colon V\to W$ be linear, with $W$ Euclidean, and write $u\coloneqq Ue_1$, $v\coloneqq Ue_2$. Introduce the substitution $\Phi_U : e_i\mapsto A(Ue_i)$, with $A$ defined on $W$ as in Section \ref{sec:paired}. Direct multiplication then gives
\begin{equation}
[A(v),[A(u),A(v)]]=A\bigl(\langle u,v\rangle v-\|v\|_W^2u\bigr) \quad\text{and}\quad \Phi_U(D)=\langle u,v\rangle\Phi_U(C),
\end{equation}
implying that $\Phi_U(D_k)=0$ for all $k\ge1$. Now choose $k\ge1$ with $4+2k>N$ and set $\tilde h\coloneqq h\exp D_k\in\cG_\infty$. For $q\in E$ (see p.\ \pageref{def:tensor-series}), writing $Uq$ for the series with levels $(U^{\otimes j}q^{(j)})$, we obtain the formal matrix series
\begin{equation}
\tilde h^{(j)}=h^{(j)}\quad(0\le j\le N) \qquad\text{and}\qquad M_{U\tilde h}(z)=M_{Uh}(z)\exp\bigl(z^{4+2k}\Phi_U(D_k)\bigr)=M_{Uh}(z).
\end{equation}
Comparing the $(0,0)$-entries of these series gives $a_n(U\tilde h)=a_n(Uh)$ for all $n\ge1$, and taking $U=\id_V$ in $\Phi_U(D_k)=0$ gives $M_{\exp D_k}(z)=I$ and hence $a_n(\exp D_k)=0$ for all $n\ge1$. As $\exp D_k\ne\one$, Theorem \ref{th:paired} implies $\exp D_k\notin G$, whence $\tilde h\notin G$ since $h^{-1}\tilde h=\exp D_k$ and $G$ is a group by \eqref{eq:chen}. (For the general obstruction to a polynomial log-signature, see \cite[Corollary 6.1]{friz2024rectifiable}.)\\[-0.5em]

Thus, for $d\ge2$, no finite truncation of a group-like series suffices to determine membership in $G$, even if the paired sums of all its linear images are known. In Figure \ref{fig:extremal-words}\,(b) we take $h$ as the signature in Figure \ref{fig:intro-histories}; then for each of $k=3,31$, a single word gives a lower bound exceeding the reduced length forced by the paired sums, ruling out $h\exp(D_k)$ as a signature.. Returning to the moment representation \eqref{eq:separation-of-variables} of the individual signature coordinates,  this section first characterizes the measures that arise as averages of history measures. We then characterize individual signatures by testing the tensor factors of each level against independently chosen covectors.

\subsection{From Measures to Paths}\label{sec:rigidity}
Let $\mu : \mathcal{B}(\mathcal{G}_\infty)\rightarrow V$ be a compactly supported finite $V$-valued Borel measure. We call the \emph{moment table} of $\mu$ the linear functional $\Lambda_\mu\colon\cA\to\R$ defined on the word basis by
\begin{equation}\label{eq:average-table}
\Lambda_\mu(1)\coloneqq1 \qquad\text{and}\qquad \Lambda_\mu(p_{wi})\coloneqq\int \!p_w\,\dd\mu^i \qquad(w\in[d]^\ast,\ i\in[d]).
\end{equation}
By \eqref{eq:horizontal} and \eqref{eq:polynomialPrimitive}, we have
\begin{equation}\label{eq:table-horizontal}
\Lambda_\mu(f)=f(\one)+\mu(\sH f)\quad\text{and}\quad\Lambda_{\nu_g}(f)=f(g)\qquad(f\in\cA,\ g\in G).
\end{equation}
We call a linear functional $\Lambda\colon\cA\to\R$ \emph{shuffle-positive} if $\Lambda(f^2)\ge0$ for every $f\in\cA$.\\[-0.5em]

For instance, let $x,y$ be the paths in Figure \ref{fig:word-column} and put $\mu=\tfrac12(\nu_{S(x)}+\nu_{S(y)})$. Since $p_{122}$ takes the values $2$ and $-2$ on their signatures, we in this case get $\Lambda_\mu(p_{122})=0$ and $\Lambda_\mu(p_{122}^2)=4\ne\Lambda_\mu(p_{122})^2$.
Thus $\mu$ is an average of two history measures but cannot itself be a history measure. 

The following proposition characterizes both cases.

\begin{proposition}[Averages of History Measures]\label{prop:mean-support}
Let $L>0$ and $\mu\in\cM(K_L;V)$. Then
\begin{equation}
\mu=\E\nu_\gamma\ \text{for some $K_L$-valued random variable $\gamma$}\quad\text{if and only if}\quad \Lambda_\mu\ \text{is shuffle-positive}.
\end{equation}
In this case the law of $\gamma$ is unique, is supported on $\{\one\}\cup\supp|\mu|$ and satisfies
\begin{equation}\label{eq:no-cancellation}
|\mu|=\E|\nu_\gamma| \quad\text{and}\quad \|\mu\|_{\TV}=\E\ell(\gamma).
\end{equation}
The law of $\gamma$ is a Dirac measure if and only if $\Lambda_\mu$ is multiplicative, or equivalently, if and only if its entries satisfy the shuffle identities.
\end{proposition}

\begin{proof}
Let $\gamma$ be a $K_L$-valued random variable. For $F\in C(K_L;V^\ast)$, the map $g\mapsto\nu_g(F)$ is continuous and bounded in absolute value by $L\|F\|_\infty$ by Proposition  \ref{prop:fvFixedDomainDetermination}, Applying Singer's representation theorem \cite{hensgen1996simple} with $\Omega=K_L$ and $X=V^\ast$ hence gives a unique measure $\E\nu_\gamma\in\cM(K_L;V)$ defined by $(\E\nu_\gamma)(F)\coloneqq\E[\nu_\gamma(F)]$. 

If $\mu=\E\nu_\gamma$, then \eqref{eq:table-horizontal} gives
\begin{equation}\label{eq:mean-evaluation}
\Lambda_\mu(f)=f(\one)+\E[\nu_\gamma(\sH f)]=\E f(\gamma)\qquad(f\in\cA),
\end{equation}
which proves positivity on squares and, by density of $\cA$ in $C(K_L)$, uniqueness of the law.

For each Borel set $B\in\mathcal{B}(K_L)$, the map $g\mapsto|\nu_g|(B)=\int_0^{\ell(g)}\bmind_B(c_g(s))\,\dd s$ is Borel by \eqref{thm:embedding:eq2} and Proposition  \ref{prop:direction}, implying that $\rho\coloneqq\E|\nu_\gamma|$ is well defined. Averaging \eqref{eq:direction} gives $\mu=\sigma\rho$ and $\|\sigma\|_V=1$ $\rho$-a.e. Hence $|\mu|=\rho$, and taking total masses gives \eqref{eq:no-cancellation} by \eqref{thm:embedding:eq1}. For the converse, suppose that $\Lambda_\mu$ is shuffle-positive. Set $K=\{\one\}\cup\supp|\mu|$ and fix $f\in\cA$. Applying positivity to $(f-\Lambda_\mu(f))^2$ gives $\Lambda_\mu(f)^2\le\Lambda_\mu(f^2)$, and iterating and using \eqref{eq:table-horizontal} with $m=2^k$, $k\ge1$, and $M\coloneqq\sup_K|f|$, yields that
\begin{equation}\label{eq:powers-bound}
|\Lambda_\mu(f)|^m\le\Lambda_\mu(f^m)=f(\one)^m+m\,\mu(f^{m-1}\sH f)\le M^m+mM^{m-1}\|\mu\|_{\TV}\sup_K\|\sH f\|\,;
\end{equation}
taking $m^{\mathrm{th}}$ roots and letting $k\to\infty$ gives $|\Lambda_\mu(f)|\le M$, also when $M=0$. Thus if $f,g\in\cA$ agree on $K$, then $|\Lambda_\mu(f)-\Lambda_\mu(g)|\le\sup_K|f-g|=0$. Thus $f|_K\mapsto\Lambda_\mu(f)$ is well defined on $\cA|_K$ and extends uniquely by density to a continuous linear functional on $C(K)$. The extension has norm one by the preceding bound and $\Lambda_\mu(1)=1$. By the Riesz representation theorem, the measure $\pi$ which represents this extension satisfies $\pi(K)=\Lambda_\mu(1)=1=\|\pi\|_{\TV}$ and is therefore a probability measure. Let $\gamma$ be a random variable with law $\pi$. Applying \eqref{eq:average-table} to $\mu$ and \eqref{eq:mean-evaluation} to $\E\nu_\gamma$ then gives $\int p_w\,\dd\mu^i=\E p_{wi}(\gamma)=\int p_w\,\dd(\E\nu_\gamma)^i$ and, hence, $\mu=\E\nu_\gamma$ by Proposition  \ref{prop:boundaryDetermination}.

Finally, by \eqref{eq:shuffle}, the shuffle identities for the entries of $\Lambda_\mu$ are equivalent to multiplicativity. In this case
\begin{equation}
\operatorname{Var}(p_w(\gamma))=\Lambda_\mu(p_w^2)-\Lambda_\mu(p_w)^2=0\qquad(w\in[d]^\ast),
\end{equation}
and since the word coordinates are countable and separate points, $\gamma$ is a.s.\ constant. Converse by \eqref{eq:mean-evaluation}.
\end{proof}

In the example of Figure \ref{fig:word-column}, \eqref{eq:no-cancellation} gives $\|\mu\|_{\TV}=(7+7)/2=7$.\\[-0.5em]

\noindent
Now let $\Lambda\colon\cA\to\R$ be linear with $\Lambda(1)=1$. For $L>0$, we call $\Lambda$ a \emph{mean table on $K_L$} if there exists a $K_L$-valued random variable $\gamma$ such that $\Lambda(f)=\E[f(\gamma)]$ for every $f\in\cA$. The assignment $I_\Lambda(p_we_i^\ast)=\Lambda(p_{wi})$ then defines a linear functional $I_\Lambda$ on polynomial covector fields by the basis property in Remark \ref{rem:word-basis}. 

If $\Lambda$ is nonnegative on squares, then we have that:
\begin{equation}\label{eq:recognise-tests}
\Lambda\ \text{is a mean table on }K_L
\quad\text{if and only if}\quad
C\coloneqq\!\!\sup_{\substack{F\ \mathrm{polynomial}\\\|F\|_{C(K_L;V^\ast)}\le1}}\!\!|I_\Lambda(F)|<\infty.
\end{equation}
Indeed: If $C<\infty$, density and Singer's representation theorem imply the existence of a measure $\mu\in\cM(K_L;V)$ with $\mu(F)=I_\Lambda(F)$ for every polynomial field $F$. Thus $\Lambda=\Lambda_\mu$ by \eqref{eq:average-table}, and Proposition  \ref{prop:mean-support} applies. Conversely, if $\Lambda(f)=\E [f(\gamma)]$, then $I_\Lambda(F)=(\E\nu_\gamma)(F)$ and, by density, \eqref{eq:measureFunctionalNorm} and \eqref{eq:no-cancellation}, we have $C=\|\E\nu_\gamma\|_{\TV}=\E[\ell(\gamma)]\le L$.
For $g\in\cG_\infty$, evaluation at $g$ is multiplicative, so any law on $K_L$ representing $f\mapsto f(g)$ is supported on $\{g\}$. Writing $I_g$ for $I_\Lambda$ with $\Lambda(f)=f(g)$, we conclude that:
\begin{equation}\label{eq:signature-field-test}
g\in K_L\quad\text{iff}\quad|I_g(F)|\le L\|F\|_{C(K_L;V^\ast)}\quad\text{for every polynomial field }F.
\end{equation}
The test in \eqref{eq:signature-field-test} assumes knowledge of $K_L$. In the following we will characterize membership in $K_L$ by bounds on the individual tensors of $g$.

\subsection{The Image of the Signature}\label{sec:wordimage}
The image problem is to determine which group-like series are signatures of continuous BV paths \cite[Problem\,1.12]{hambly2010uniqueness}. It was shown in \cite[Theorem 4.2]{ledonne2021space} that $g\in\cG_\infty$ belongs to $G$ if and only if the Carnot-Carath\'eodory distances of the truncations from the identity of $g$ are uniformly bounded. Following the suggestion in \cite[Section 1.3, Question\,4]{boedihardjo2025cartan}, we characterize membership in $K_L$ by factorial bounds on the individual tensors $g^{(n)}$, thus avoiding the supremum over $K_L$ in \eqref{eq:signature-field-test}.\\[-0.5em]

For $q\in\cG_\infty$, $n\ge1$ and $\lambda_1,\ldots,\lambda_n\in V^\ast$, denote
\begin{equation}
p_{\lambda_1\cdots\lambda_n}(q)\coloneqq
\langle\lambda_1\otimes\cdots\otimes\lambda_n,q^{(n)}\rangle \qquad\text{and}\qquad
a_n^\ast(q)\coloneqq\max_{\|\lambda_1\|=\cdots=\|\lambda_n\|=1}
|p_{\lambda_1\cdots\lambda_n}(q)|.
\end{equation}
So $a_n^\ast(q)$ is the injective tensor norm of $q^{(n)}$, and the covectors are chosen independently at each position. Let
\begin{equation}
  T(q)\coloneqq\sup_{n\ge1}\big(n!\,a_n^\ast(q)\big)^{1/n}\qquad(q\in\cG_\infty).
\end{equation}
For $q\in K_L$, the standard estimate from \eqref{eq:sig-simplex-def} gives $T(q)\le L$. The same bound also holds if evaluation at $q\in\cG_\infty$ admits a compactly supported representing measure of total variation less than $L$, even if its support is not contained in $G$. To prove this bound, we introduce a clock $q\mapsto\sup_{N\ge1,\,r>0}C_{N,r}(q)$ which, along the running signature of any reduced path, gives the arclength that the path has travelled so far (see \eqref{eq:two-clock-readings}).

\begin{lemma}[A Clock on Group-Like Series]\label{lem:formal-clock}
For $q\in\cG_\infty$, $N\ge1$ and $r>0$, denote
\begin{equation}\label{lem:formal-clock:eq1}
D_{N,r}(q)\coloneqq\sum_{j=0}^N r^{2j}\|q^{(j)}\|^2\qquad\text{and}\qquad C_{N,r}(q)\coloneqq\frac{1}{2r}\log(D_{N,r}(q)),
\end{equation}
where the tensor norms are Euclidean. If $r_N>0$, $r_N\to\infty$, and $N/r_N\to H\in(0,\infty]$, then we have
\begin{equation}\label{lem:formal-clock:eq2}
\liminf_{N\to\infty}C_{N,r_N}(q)\ge\min\{T(q),H\}.
\end{equation}
Thus $T(q)\le\sup_{N,r}C_{N,r}(q)$. If a compactly supported finite measure $\mu : \mathcal{B}(\cG_\infty)\rightarrow V$ satisfies $\Lambda_\mu(f)=f(q)$ for every $f\in\cA$, then
\begin{equation}\label{lem:formal-clock:eq3}
T(q)\le\sup_{N,r} C_{N,r}(q)\le\|\mu\|_{\TV}.
\end{equation}
\end{lemma}

\begin{proof}
Denote $A_j\coloneqq j!\,a_j^\ast(q)$ for $j\ge1$. Since the shuffle product of two maximizing words of lengths $i,j$ has $\binom{i+j}{i}$ terms, each bounded in modulus by $a_{i+j}^\ast(q)$, we have that $A_iA_j\le A_{i+j}$ for each $i,j\ge1$, cf.\ \cite[Corollary 2, first assertion]{chang2018supermultiplicativity}. The lower bound \eqref{lem:formal-clock:eq2} is immediate if $T(q)=0$. Otherwise fix $0<t<\min\{T(q),H\}$ and choose $k\ge1$ with $A_k>t^k$. Then for each positive multiple $j$ of $k$, we have
\begin{equation}
j!\,\|q^{(j)}\|\ge A_j\ge A_k^{j/k}>t^j.
\end{equation}
Let now $j_N\coloneqq k\lfloor r_Nt/k\rfloor$. Since $j_N/r_N\to t<H$, eventually $1\le j_N\le N$, and hence using only the term indexed by $j_N$ in $D_{N,r_N}(q)$ and applying Stirling's formula gives
\begin{equation}
C_{N,r_N}(q)\ge\frac{1}{r_N}\log\!\left(\frac{(r_Nt)^{j_N}}{j_N!}\right)=\frac{j_N}{r_N}\left(1+\log\!\left(\frac{r_Nt}{j_N}\right)\!\right)+o(1)\longrightarrow t,
\end{equation}
since $j_N/r_N\to t>0$. This proves the lower bound \eqref{lem:formal-clock:eq2}. Taking $r_N\coloneqq\sqrt N$ gives $T(q)\le\sup_{N,r}C_{N,r}(q)$.

For the upper bound \eqref{lem:formal-clock:eq3}, fix $N\geq 1$ and $r>0$. On $G$, note that $D_{N,r}$ is precisely the diagonal of the truncated weighted signature kernel \cite[eq.\,(4.1)]{cass2024weighted} with weights $r^{2j}$. For $p\in\cG_\infty$ write $b_j\coloneqq r^jp^{(j)}$. Then since
\begin{equation}
\left.\frac{\dd}{\dd s}\right|_{s=0}\!\!(p\exp(sv))^{(j)}=p^{(j-1)}\otimes v\qquad(j\ge1,\ v\in V),
\end{equation}
the chain rule and Cauchy-Schwarz (and $\|b_{j-1}\otimes v\|=\|b_{j-1}\|\|v\|_V$) give that
\begin{equation}\label{eq:adjacent-pairs}
(\sH C_{N,r})(p)[v]=\frac{(\sH D_{N,r})(p)[v]}{2rD_{N,r}(p)} =\frac{\sum_{j=1}^N\langle b_j,b_{j-1}\otimes v\rangle}{\sum_{j=0}^N\|b_j\|^2} \qquad\text{and}\qquad \|(\sH C_{N,r})(p)\|\le1.
\end{equation}
By \eqref{eq:table-horizontal}, $f(q)-f(\one)=\mu(\sH f)$ for every $f\in\cA$. To extend this identity to $C_{N,r}$, choose $M>1$ such that $D_{N,r}(\{\one,q\}\cup\supp|\mu|)\subseteq[1,M]$. Integrating polynomial approximations of $x\mapsto1/x$ from $1$ gives polynomials $(P_k)$ with $\log=\lim_{k\rightarrow\infty}P_k$ in $C^1([1,M])$. Applying \eqref{eq:table-horizontal} to $P_k(D_{N,r})/(2r)$ and using $D_{N,r}(\one)=1$, then
\begin{equation}
\begin{aligned}
\frac{P_k(D_{N,r}(q))-P_k(1)}{2r}=\mu(F_k),
\quad\text{for}\quad F_k&\coloneqq\frac{P_k'(D_{N,r})}{2r}\,\sH D_{N,r}
\xrightarrow{k\rightarrow\infty}\sH C_{N,r} \quad\text{uniformly on }\supp|\mu|,
\end{aligned}
\end{equation}
where the convergence follows from $P_k\to\log$ in $C^1([1,M])$ and the boundedness of $\sH D_{N,r}$ on $\supp|\mu|$. Since $\mu$ has finite total variation, we can pass to the limit under the integral and obtain, by \eqref{eq:adjacent-pairs}, that
\begin{equation}\label{lem:formal-clock:aux1}
C_{N,r}(q)=\lim_{k\to\infty}\mu(F_k)=\mu(\sH C_{N,r})\le\|\mu\|_{\TV}.
\end{equation}
Since taking $r_N=\sqrt N$ in \eqref{lem:formal-clock:eq3} gives $T(q)\le\sup_{N\ge1,\,r>0}C_{N,r}(q)$, the bound \eqref{lem:formal-clock:aux1} proves \eqref{lem:formal-clock:eq3}.
\end{proof}
For $g=\exp(D)$ at the beginning of Section \ref{sec:image}, all paired sums vanish, while
\begin{equation}
p_{(1122)^k}(g)=\frac{(-1)^k}{k!}\qquad\text{and}\qquad T(g)\ge\left(\frac{(4k)!}{k!}\right)^{\!1/(4k)}\longrightarrow\infty .
\end{equation}
We now show that a group-like series $g$ belongs to $G$ if and only if $T(g)<\infty$. For the injective tensor norm, this is the equivalence asked about in \cite[Remark 3.13]{medwed2026metric} for $p=1$. To prove sufficiency, we construct a continuous BV path $x$ such that $I_g(F)=\int F(P_x(t))\,\dd x_t$ for every polynomial covector field $F$.

\begin{theorem}[The Image of the Signature]\label{th:wordimage}
Let $g\in\cG_\infty$ and $L\ge0$. Then $g$ is the signature of a based continuous BV path of length at most $L$ if and only if
\begin{equation}\label{eq:wordtype}
|p_{\lambda_1\cdots\lambda_n}(g)|\le\frac{L^n}{n!} \qquad(n\ge1,\ \lambda_1,\ldots,\lambda_n\in V^\ast,\ \|\lambda_i\|=1).
\end{equation}
The least such $L$, when finite, is $T(g)=\ell(g)=\|\nu_g\|_{\TV}=\|I_g\|$. In particular, $g\in G$ if and only if $|g^w|\le C^{|w|}/|w|!$ for some $C>0$ and every $w\in[d]^\ast$.
\end{theorem}

\begin{proof}
Necessity follows from \eqref{eq:sig-simplex-def}. Conversely, suppose that \eqref{eq:wordtype} holds and denote $T_0\coloneqq T(g)\le L$. If $T_0=0$, then $g=\one$, so we may assume that $T_0>0$ without loss of generality.

By the standard simplex bound, all histories of a path of length at most $L$ are contained in the compact set
\begin{equation}\label{eq:history-box}
B_L\coloneqq\bigl\{q\in E\mid q^\emptyset=1,\ |q^w|\le L^{|w|}/|w|!\ \text{for all }w\in[d]^\ast\setminus\{\emptyset\}\bigr\}.
\end{equation}
For a polynomial field $F$ in finitely many word coordinates, define $I_g(F)$ by expanding products by shuffle and setting $I_g(p_we_i^\ast)\coloneqq g^{wi}$. We will construct a path of length at most $T_0$ and with signature $g$; integrating $F$ along the running signature of that path, as in \eqref{eq:separation-of-variables}, will then give
\begin{equation}\label{eq:box-integration}
|I_g(F)|\le L\max_{q\in B_L}\|F(q)\|.
\end{equation}
Note the maximum in \eqref{eq:box-integration} is taken before expanding products by shuffle, since in general $p_1^2\not\equiv 2p_{11}$ on $B_L$.\footnote{For example, $F=(1-(p_1/L)^2)^k e_1^\ast$ has supremum norm one on $B_L$, while applying the estimate \eqref{eq:wordtype} termwise gives only $|I_g(F)|\le L\sum_{j=0}^k\binom{k}{j}/(2j+1)$, and $L\sum_{j=0}^k\binom{k}{j}\frac{1}{2j+1}\ge\frac{2^k L}{2k+1}$.}

Hence to obtain \eqref{eq:box-integration} it suffices to construct a vector measure $\eta : \mathcal{B}((0,1])\rightarrow V$ such that
\begin{equation}
|\eta|\le\dd t \qquad\text{and}\qquad S(z)=g\quad\text{for}\quad z(t)\coloneqq T_0\eta((0,t]).
\end{equation}
Indeed, for $0\le s\le t\le1$ we have $\|z(t)-z(s)\|_V\le T_0|\eta|((s,t])\le T_0(t-s)$, and thus $\Var(z)\le T_0\le L$ and $P_z(t)\in B_L$ for every $t\in[0,1]$. With $S(z)=g$, the connection \eqref{eq:separation-of-variables} then gives
\begin{equation}
|I_g(F)|=\left|\int_0^1 F(P_z(t))\,\dd z(t)\right|\le\Var(z)\max_{q\in B_L}\|F(q)\|\le L\max_{q\in B_L}\|F(q)\|.
\end{equation}
Since $\dd z=T_0\,\dd\eta$, the recursion \eqref{eq:sig-simplex-def} requires the $w$-indexed iterated integral of $\eta$ to equal $T_0^{-|w|}g^w$. For a sequence of degrees $n\to\infty$ chosen below, we select words $w_n = \lambda_1\cdots\lambda_n$ of $n$ real unit covectors such that $|p_{w_n}(g)|=a_n^\ast(g)$; a letter inserted after the first $j$ letters of $w_n$ will be assigned the time $(j+1)/(n+1)$ for $0\le j\le n$. We use these insertions to construct a complex vector measure $\eta$ with the prescribed iterated integrals and $|\lambda\eta|\le\dd t$ for every real unit covector $\lambda$. For $0<s<1$, we will then mark the letter in position $\lceil ns\rceil$ of $w_n$ to show that the prescribed iterated integrals determine $\eta((0,s])$ uniquely among complex vector measures satisfying $|\lambda\eta|\le\dd t$ for every real unit covector $\lambda$. Since $g$ is real, the complex conjugate $\bar\eta$ has the same iterated integrals and satisfies the same bounds. Hence $\eta=\bar\eta$, and the scalar bounds give $|\eta|\le\dd t$.

To construct $\eta$, we first normalize $g$ by setting $h\coloneqq\delta_{1/T_0}g$, so $T(h)=1$. For any word $w$ in real unit covectors, write $g^w\coloneqq p_w(g)$ and $h^w\coloneqq p_w(h) = T_0^{-|w|}g^w$; we have $w\in[d]^\ast$ by identifying each $i\in[d]$ with coordinate covector $e^\ast_i$. The definition of $T$ and the shuffle estimate in the proof of Lemma \ref{lem:formal-clock} then imply that
\begin{equation}
A_n\coloneqq n!\,a_n^\ast(h)\le1 \quad\text{and}\quad
A_mA_n\le A_{m+n} \quad\text{and}\quad
\limsup_{n\to\infty}A_n^{1/n}=\sup_{n\ge1}A_n^{1/n}=T(h)=1,
\end{equation}
where the equality of the limsup and the supremum follows from $A_{jm}\geq A^j_m$ for $j,m\geq 1$. 

Next we can choose a subsequence of degrees $n\to\infty$ and numbers $\varepsilon_n\downarrow 0$ such that
\begin{equation}\label{eq:long-words}
A_n^{1/n}\rightarrow1 \qquad\text{and}\qquad
A_{n+k}\le(1+\varepsilon_n)^k A_n\quad(k\ge0) \quad\text{for}\quad
\varepsilon_n\downarrow0.
\end{equation}
Indeed: For $0<\varepsilon<1$ choose an arbitrarily large $m$ with $A_m^{1/m}>1-\varepsilon$. The sequence $A_j/(1+\varepsilon)^j$ is positive at $j=m$ and goes to zero since $0\le A_j\le1$. It therefore attains its maximum over $j\ge m$ at some $n\ge m$, and hence $\frac{A_j}{(1+\varepsilon)^j}\le\frac{A_n}{(1+\varepsilon)^n}$ for each $j\geq m$; taking $j=m$ and $j=n+k$ then gives, respectively, that
\begin{equation}\label{th:wordimage:aux1}
A_n\ge(1+\varepsilon)^{n-m}A_m\ge A_m>(1-\varepsilon)^m\ge(1-\varepsilon)^n
\quad\text{and}\quad A_{n+k} \le(1+\varepsilon)^k A_n,
\end{equation}
for each $k\ge0$. Set $n_0=0$, and for each $j\ge1$, apply the preceding argument with $\varepsilon=2^{-j}$ and $m>n_{j-1}$. Denote the resulting degree by $n_j$ and let $\varepsilon_{n_j}\coloneqq2^{-j}$. Since $n_j>n_{j-1}$ and $1-2^{-j}<A_{n_j}^{1/n_j}\le1$, the two bounds in \eqref{th:wordimage:aux1} then give \eqref{eq:long-words}.

For each such $n$, the continuous map $(\lambda_1,\ldots,\lambda_n)\mapsto|h^{\lambda_1\cdots\lambda_n}|$ attains its maximum on the $n$-fold product of the unit sphere of $V^\ast$. Choosing a maximizing tuple $(\tilde{\lambda}_1,\ldots,\tilde{\lambda}_n)$ and changing the sign of $\tilde{\lambda}_1$ if necessary, we obtain a word $w_n\coloneqq\tilde\lambda_1\cdots\tilde\lambda_n$ with $n!h^{w_n}=A_n>0$. 

For $k\ge1$, denote $\Delta_k\coloneqq\{(t_1,\ldots, t_k)\in\R^k\mid 0<t_1<\cdots<t_k\le1\}$ and refer to a \emph{timed test} of degree $k$ as any finite sum of terms $fw$, where $w=\lambda_1\cdots\lambda_k$ is identified with $\lambda_1\otimes\cdots\otimes\lambda_k$ and $f$ is a complex step function on $\Delta_k$. We require $f$ to be constant on each cell $\Delta_k\cap(J_1\times\cdots\times J_k)$, $J_1, \ldots, J_k\in\mathcal{P}$, for some finite partition $\mathcal{P}$ of $(0,1]$ into intervals $(a,b]$. For $k=0$, take $\Delta_0$ to be a singleton of mass one and the empty word $1$ ($\leftrightarrow$ $\emptyset$ in $[d]^\ast$) to be the unit. For each $k\ge0$, the complex vector space of timed tests of degree $k$ be denoted $\mathcal T_k$ (thus $\mathcal T_0=\mathbb C1$). Their direct sum $\mathcal T \coloneqq \bigoplus_{k\ge0}\mathcal T_k$ is a commutative complex algebra under $\sha$. 

Each shuffle $\iota$ of $u$ and $v$ contributes to $(fu)\sha(f'v)$ the word $u\circ_\iota v$ with weight $t\mapsto f(t_I)f'(t_J)$, where $I$ and $J$ list in increasing order the positions occupied by the letters of $u$ and $v$, respectively. 

We want to find a unital multiplicative linear functional $\chi:\mathcal T\rightarrow\mathbb C$ which, for every word $w$, satisfies
\begin{equation}\label{eq:timed-tests}
\chi(w)=h^w \qquad\text{and}\qquad |\chi(fw)|\le\int_{\Delta_{|w|}}\!|f(t)|\,\dd t.
\end{equation}
To this end, equip $\mathcal T$ with the norm $\|P\|_{\mathcal{T}}\coloneqq\inf_{P=\sum_\alpha f_\alpha w_\alpha}\sum_\alpha\int_{\Delta_{|w_\alpha|}}\!|f_\alpha(t)|\,\dd t$, 
where the letters of each $w_\alpha$ are real unit covectors in $V^\ast$. For $P=\sum_{k\ge0}P_k$ with $P_k\in\mathcal T_k$, writing $P_k^w$ for the coordinate of $P_k$ indexed by $w\in[d]^k$, then $\int_{\Delta_k}\!|P_k^w(t)|\,\dd t\le\|P\|_{\mathcal{T}}$ for each $k\ge0$ and $w\in[d]^k$. For $fu\in\mathcal T_j$ and $f'v\in\mathcal T_k$, summing over all shuffles $\iota=(I,J)$ gives $\|(fu)\sha(f'v)\|_{\mathcal{T}}\le\sum_{\iota=(I,J)}\int_{\Delta_{j+k}}|f(t_I)f'(t_J)|\,\dd t =\int_{\Delta_j}|f(s)|\,\dd s\int_{\Delta_k}|f'(t)|\,\dd t$, where the letters of $u$ and $v$ are real unit covectors. Taking infima over the representations of $P$ and $Q$ gives
\begin{equation}
\|P\sha Q\|_{\mathcal{T}}\le\|P\|_{\mathcal{T}}\,\|Q\|_{\mathcal{T}} \qquad(P,Q\in\mathcal T).
\end{equation}
Let $\mathcal I\coloneqq \operatorname{span}_{\mathbb C}\left\{P\sha(v-h^v1)\,\middle|\,P\in\mathcal T,\ v=\lambda_1\cdots\lambda_k,\ k\ge1,\ \lambda_i\in V^\ast\right\}$ be the ideal generated by $v-h^v1$ over all words $v$ of constant weight one. To obtain \eqref{eq:timed-tests}, it suffices to show that
\begin{equation}\label{eq:timed-ideal-distance}
\inf_{R\in\mathcal I}\|1+R\|=1.
\end{equation}
Indeed: Let $A$ be the completion of $\mathcal T/\overline{\mathcal I}$ and $\pi\colon\mathcal T\to A$ the canonical map. Then $\|\pi(1)\|_A=1$ by \eqref{eq:timed-ideal-distance}, so $A$ is a nonzero commutative complex Banach algebra and $1\in\sigma_A(\pi(1))$. By \cite[Theorem 3.1\,(2)-(3)]{williams2018spectral}, there exists a character $\varphi\colon A\to\mathbb C$ with $\varphi(\pi(1))=1$ and $\|\varphi\|=1$. But since $\pi(w)=h^w e$ and $\pi$ is contractive, the function $\chi\coloneqq\varphi\circ\pi$ satisfies $\chi(w)=h^w$ and $|\chi(fw)|\le\|fw\|_{\mathcal T}\le\int_{\Delta_k}|f(t)|\,\dd t$ for each $w$, as required.

Fix $n$ as in \eqref{eq:long-words} and let $|w|=k\ge1$, with $f:\Delta_k\to\mathbb C$ a step function s.t.\ $fw\in\mathcal T_k$. For each shuffle $\iota=(I,J)$ of $w_n$ and $w$, write $J=(j_1<\cdots<j_k)$ and define \mbox{the tuple $t_\iota$ of insertion times of the letters of $w$ by}
\begin{equation}
t_\iota\coloneqq\left(\frac{1+\#\{i\in I\mid i<j_\ell\}}{n+1}\right)_{\ell=1}^k =\left(\frac{j_\ell-\ell+1}{n+1}\right)_{\ell=1}^k.
\end{equation}
E.g., if $w_2=ab$ and $w=\lambda$, then the three shuffles $\iota=(I,J)$, where $I=(i_1,i_2)$ captures the positions of $a$ resp.\ $b$ and $J=(j_1)$ the position of $\lambda$, give $t_\iota = (j_1/3)$, that is: $t_\iota = (1/3)$ for $\iota = ((2,3),(1))$ and $w_2\circ_\iota w = \lambda a b$, $t_\iota = (2/3)$ for $\iota = ((1,3),(2))$ and $w_2\circ_\iota w = a\lambda b$, and $t_\iota = (1)$ for $\iota = ((1,2),(3))$ and $w_2\circ_\iota w = ab\lambda$.

Write $t_\iota=(t_1,\ldots,t_k)$ and let $B_\ell$ be the interval of the $f$-defining partition that contains $t_\ell$. If some entries of $t_\iota$ coincide, set $f(t_\iota)\coloneqq f(s)$ for any $s\in C_\iota\coloneqq\Delta_k\cap(B_1\times\cdots\times B_k)$; note that $C_\iota\neq\varnothing$ since $0<t_1\le\cdots\le t_k\le1$ and each $B_\ell$ is leftopen. Refinement replaces $C_\iota$ by a nonempty subset, so passage to a common refinement shows that the value is independent of the partition. Now define
\begin{equation}\label{eq:insert-time}
\Lambda_n(fw)\coloneqq\frac{1}{h^{w_n}}\sum_{\iota\in\operatorname{Sh}(n,k)} f(t_\iota)\,h^{w_n\circ_\iota w},
\end{equation}
where $\operatorname{Sh}(n,k)\coloneqq\{(I,J)\mid I\sqcup J=[n+k],\ |I|=n,\ |J|=k\}$ denotes the set of all shuffles of $w_n$ and $w$. The assignment \eqref{eq:insert-time} extends to a well-defined and linear functional $\Lambda_n\colon\mathcal T\to\mathbb C$, since, on a common partition, each summand in \eqref{eq:insert-time} depends linearly on the tensor value of the test on the corresponding cell.

Let $|w|=k$ and $|v|=\ell$, with $v$ of constant weight one. Grouping the shuffles of $w_n,w,v$ according to the order of the three factors defines a bijection $\operatorname{Sh}(k,\ell)\times\operatorname{Sh}(n,k+\ell)\rightarrow\operatorname{Sh}(n,k)\times\operatorname{Sh}(n+k,\ell)$ via $(\alpha,\beta)\mapsto(\iota,\kappa)$, 
where both sides give the same ordering of the labelled letters,
\begin{equation}
w_n\circ_\beta(w\circ_\alpha v) =(w_n\circ_\iota w)\circ_\kappa v.
\end{equation}
Since the insertion times of $w$ depend only on its positions relative to $w_n$, summing first over $\kappa$ gives
\begin{equation}
\Lambda_n((fw)\sha v) =\frac{1}{h^{w_n}}\sum_\iota f(t_\iota)\sum_\kappa h^{(w_n\circ_\iota w)\circ_\kappa v} =\frac{1}{h^{w_n}}\sum_\iota f(t_\iota)\,h^{w_n\circ_\iota w}h^v=h^v\Lambda_n(fw),
\end{equation}
where the second equality uses the shuffle identity for $h$. Hence $\Lambda_n|_{\mathcal I}=0$, and $\eqref{eq:insert-time}|_{w=\emptyset}$ gives $\Lambda_n(1)=1$.

For fixed $k=|w|\ge1$ and $\iota=(I,J)\in\operatorname{Sh}(n,k)$ with $J=(j_1,\ldots,j_k)$, let $\tilde{m}_\ell\coloneqq j_\ell-\ell$ count the letters of $w_n$ which precede the $\ell^{\mathrm{th}}$ letter of $w$. Then $\phi_{n,k} : \operatorname{Sh}(n,k)\ni \iota\mapsto(\tilde{m}_1,\ldots,\tilde{m}_k)\in\{(m_1,\ldots,m_k)\in\mathbb Z^k\mid 0\le m_1\le\cdots\le m_k\le n\}$ is a bijection. For $w$ in real unit covectors, we have $|h^{w_n\circ_\iota w}|\le A_{n+k}/(n+k)!$ and $h^{w_n}=A_n/n!$. Thus \eqref{eq:insert-time}, the bijection $\phi_{n,k}$ and \eqref{eq:long-words} give
\begin{equation}
|\Lambda_n(fw)| \le \frac{n!}{(n+k)!}\frac{A_{n+k}}{A_n}\sum_{\iota\in\operatorname{Sh}(n,k)}|f(t_\iota)| \le (1+\varepsilon_n)^k\frac{n!}{(n+k)!}\sum_{0\le m_1\le\cdots\le m_k\le n}\left|f\!\left(\frac{m_1+1}{n+1},\ldots,\frac{m_k+1}{n+1}\right)\right|.
\end{equation}
The $O_k(n^{k-1})$ tuples with repeated entries contribute $o(1)$, since $n!/(n+k)!\sim n^{-k}$. The remaining Riemann sum converges to $\int_{\Delta_k}|f(t)|\,\dd t$. Summing over any representation of $P$ and taking the infimum then gives
\begin{equation}
\limsup_n|\Lambda_n(P)|\le\|P\| \quad\text{and}\quad 1=\limsup_n|\Lambda_n(1+R)|\le\|1+R\| \quad(R\in\mathcal I).
\end{equation}
Since $0\in\mathcal{I}$ and $\|1\|=1$, this proves \eqref{eq:timed-ideal-distance}. Hence a character $\chi$ as in \eqref{eq:timed-tests} exists, so let us fix one.

Then for each interval $J=(a,b]\subseteq(0,1]$, define $\eta(J)\in\mathbb C^d$ via
\begin{equation}\label{th:wordimage:aux2}
\lambda(\eta(J))\coloneqq\chi(\bmind_J\lambda) \quad\text{for each } \ \lambda\in V^\ast,
\end{equation}
extending real covectors complex linearly. The increments $\eta(J)$ thus defined are additive, and \eqref{eq:timed-tests} makes $t\mapsto\lambda(\eta((0,t]))$ $1$-Lipschitz for each real unit covector $\lambda$. Thus the coordinates $\eqref{th:wordimage:aux2}|_{\lambda = e_i^\ast}$ extend to absolutely continuous measures, with $|\lambda\eta|\le\dd t$. For $w=\lambda_1\cdots\lambda_k$, let $\dd\eta^w(t)=\prod_{i=1}^k\lambda_i(\eta(\dd t_i))$ on $\Delta_k$ and note then
\begin{equation}\label{eq:time-measure}
  \chi(fw)=\int_{\Delta_k}\!f(t)\,\dd\eta^w(t).
\end{equation}
Indeed: On a cell $J_1\times\cdots\times J_k$ with $J_1<\cdots<J_k$, only one shuffle of the single-letter tests contributes, so
\begin{equation}
\chi(\bmind_{J_1\times\cdots\times J_k}w) =\prod_{i=1}^k\chi(\bmind_{J_i}\lambda_i) =\prod_{i=1}^k\lambda_i(\eta(J_i)).
\end{equation}
Refining the $f$-defining partition so that its mesh $\delta$ goes to zero, then the cells with two times in the same interval have total volume at most $\binom{k}{2}\sum_J |J|^2\le\binom{k}{2}\delta$, where $J$ ranges over the partition intervals. Their contribution on either side of \eqref{eq:time-measure} is bounded by this volume times $\|f\|_\infty$, by \eqref{eq:timed-tests} and $|\dd\eta^w|\le\dd t$.

Taking $f=1$ in \eqref{eq:time-measure} and using \eqref{eq:timed-tests}, we thus obtain that
\begin{equation}\label{eq:normalized-increments}
|\lambda\eta|\le\dd t \quad\text{and}\quad \int_{\Delta_k}\!\dd\eta^w=h^w
\end{equation}
for every real unit covector $\lambda$ and every nonempty length-$k$ word in such covectors. As the vector $(1,\mathrm i)\in\mathbb C^2$ shows, real unit covectors alone do not control the complex Euclidean norm with constant one. We prove that \eqref{eq:normalized-increments} determines $\eta$ uniquely among all $\mathbb C^d$-valued Borel measures $\tilde\eta$ on $(0,1]$ satisfying $|\lambda\tilde\eta|\le\dd t$ for every real unit covector $\lambda$, which will imply $\eta=\bar\eta$.

So to this end, let $\tilde\eta$ also satisfy \eqref{eq:normalized-increments}, and for a fixed a real unit covector $\lambda$ and $0<s<1$, define
\begin{equation}\label{eq:time-evaluations}
(X(t), Y(t))\coloneqq\big(\lambda(\eta((0,t])), \lambda(\tilde\eta((0,t]))\big)\quad\text{and}\quad (x,y)\coloneqq (X(s),Y(s)).
\end{equation}
For each $n$ in the subsequence chosen in \eqref{eq:long-words}, put $j\coloneqq\lceil ns\rceil$ and write $w_n=uv$ with $|u|=j-1$ (thus the $j^{\mathrm{th}}$ letter of $w_n$ is the first letter of $v$), and for each $P\in\mathbb C[z]$ define
\begin{equation}\label{eq:rank-moment}
J_n(P)\coloneqq n!\int_{\Delta_n}\!P(X(t_j))\,\eta^{w_n}(\dd t).
\end{equation}
Since $|\lambda\eta|\le\dd t$, the measure $\lambda\eta$ has no atoms, whence $X(t_j)^k=k!\int_{0<r_1<\cdots<r_k<t_j}\!\prod_{\ell=1}^k(\lambda\eta)(\dd r_\ell)$ for $k\ge1$.
Ordering $r_1,\ldots,r_k$ together with $t_1,\ldots,t_{j-1}$ and applying \eqref{eq:normalized-increments} then gives
\begin{equation}\label{th:wordimage:aux3}
J_n(z^k)=n!k!\sum_{\iota\in\operatorname{Sh}(j-1,k)}h^{(u\circ_\iota\lambda^k)v}
\quad\text{and}\quad J_n(1)=n!h^{w_n}=A_n,
\end{equation}
where $\lambda^k$ denotes the word consisting of $k$ copies of $\lambda$; the right-hand sides depend only on $h$ and the chosen words. Hence by linearity, replacing $(\eta,X)$ by $(\tilde\eta,Y)$ in \eqref{th:wordimage:aux3} leaves $J_n(P)$ unchanged for every $P\in\mathbb C[z]$.

Evaluating $J_n(x-z)$ with $\eta$ and $J_n(z-y)$ with $\tilde\eta$ gives
\begin{equation}
A_n|x-y|=\big|J_n(x-z)+J_n(z-y)\big|\le 2n!\int_{\Delta_n}\!|t_j-s|\,\dd t.
\end{equation}
To conclude from this that $x=y$, we would need the RHS to be $o(A_n)$. Yet while $A_n^{1/n}\to1$ \eqref{eq:long-words}, the numbers $A_n$ might go to zero. Hence we estimate $A_n|x-y|^{2m}$ and choose $m=m(n)$ so that $A_n^{1/m}\to1$. For $m\ge1$, applying $J_n$ to both sides of the binomial identity $(x-y)^{2m}=\sum_{\ell=0}^{2m}\binom{2m}{\ell}(x-z)^\ell(z-y)^{2m-\ell}$ yields
\begin{equation}
A_n(x-y)^{2m}=\sum_{l=0}^{2m}\binom{2m}{l}J_n\bigl((x-z)^l(z-y)^{2m-l}\bigr).
\end{equation}
Using $\eta$ for $l\ge m$ and $\tilde\eta$ for $l<m$ in \eqref{eq:rank-moment}, then since $X,Y$ are $1$-Lipschitz and vanish at zero,
\begin{equation}
\begin{aligned}
|x-X(t_j)|^l|X(t_j)-y|^{2m-l}&\le |s-t_j|^l\,2^{2m-l} &&(l\ge m),\\
\text{and}\qquad |x-Y(t_j)|^l|Y(t_j)-y|^{2m-l}&\le 2^l\,|t_j-s|^{2m-l} &&(l<m).
\end{aligned}
\end{equation}
Both of these bounds are at most $2^m|t_j-s|^m$, and since $|\eta^{w_n}|\le\dd t$ and $|\tilde\eta^{w_n}|\le\dd t$ on $\Delta_n$, \eqref{eq:rank-moment} gives
\begin{equation}\label{eq:time-agreement}
A_n|x-y|^{2m}\le 8^m\,n!\int_{\Delta_n}|t_j-s|^m\,\dd t \qquad\big(m\in\N,\, n\in\{n_\ell\,|\,\ell\geq 1\}\big).
\end{equation}
Now observe that under the probability measure $\mathbb P_n(\dd t)\coloneqq n!\,\dd t$ on $\Delta_n$, the $t_i$ are the order statistics of $n$ independent uniform points in $[0,1]$. Fix $0<\delta<\min(s,1-s)$. If $t_j<s-\delta$ then the proportion of points below $s-\delta$ is at least $j/n\ge s$, and if $t_j>s+\delta$ then the proportion above $s+\delta$ is at least $(n-j+1)/n>1-s$. By uniformity, the expected proportions equal the lengths of the two intervals, namely $s-\delta$ and $1-s-\delta$, respectively. Thus on each event the corresponding proportion exceeds its mean by at least $\delta$. Hoeffding's inequality \cite[Theorem 1, eq.\,(2.3)]{hoeffding1963probability} then bounds each tail probability by $e^{-2n\delta^2}$. Hence and since $|t_j-s|\le1$,
\begin{equation}
n!\int_{\Delta_n}\!|t_j-s|^m\,\dd t \le\delta^m+\mathbb P_n(|t_j-s|>\delta) \le\delta^m+2e^{-2n\delta^2}.
\end{equation}
Now $-\log(A_n)=o(n)$ by \eqref{eq:long-words}, and choosing $m=\lceil\sqrt{n(1-\log A_n)}\rceil$ ensures that both $m\to\infty$ and $m=o(n)$ and $A_n^{1/m}\rightarrow 1$. Taking $m^{\mathrm{th}}$ roots under this choice in \eqref{eq:time-agreement} then yields
\begin{equation}
|x-y|^2\le 8\limsup_{n\rightarrow\infty}\bigl(\delta^m+2e^{-2n\delta^2}\bigr)^{1/m} =8\delta,
\end{equation}
which implies $X(s)=Y(s)$ on letting $\delta\downarrow0$ (recall \eqref{eq:time-evaluations}). Since $\lambda$ and $s$ were chosen arbitrary, continuity at $1$ gives $\eta=\tilde\eta$ on all initial intervals and hence on all Borel sets. By \eqref{eq:time-measure}, $\chi$ is unique as well.

Since $h$ is real, $\bar\eta$ satisfies \eqref{eq:normalized-increments}, so $\eta$ is real as well. Testing its density on a countable dense subset of the real unit sphere of $V^\ast$ now gives $|\eta|\le\dd t$. Next, define $q\colon[0,1]\to\cG_\infty$ by $q_s^\emptyset=1$ and
\begin{equation}
q_s^w\coloneqq\chi(\bmind_{\{t_k\le s\}}w) =\int_{\Delta_k\cap\{t_k\le s\}}\dd\eta^w(t) \qquad(|w|=k\ge1).
\end{equation}
Then $q_s$ is the running signature of $u\mapsto\eta((0,u])$ at $s$ by \eqref{eq:sig-simplex-def}, and $q_1=h$. To undo the normalization $h=\delta_{1/T_0}g$, set $z(s)\coloneqq T_0\eta((0,s])$ for $0\le s\le1$, and note that then
\begin{equation}
\Var(z)\le T_0 \quad\text{and}\quad P_z(s)=\delta_{T_0}q_s \quad\text{and}\quad S(z)=\delta_{T_0}h=g,
\end{equation}
since $|\eta|\le\dd t$ and each iterated integral of order $k$ is multiplied by $T_0^k$; in particular $g\in G$. Substituting $P_z=\delta_{T_0}\circ q$ and $\dd z=T_0\,\dd\eta$ into the signature recursion \eqref{eq:sig-simplex-def} and the definition of the history measure gives
\begin{equation}
g^{wi}=\int_0^1\!p_w(P_z(s))\,\dd z^i(s)=T_0^{|w|+1}\int_0^1\!q_s^w\,\eta^i(\dd s)
\quad\text{and}\quad
\nu_g=(P_z)_\#\dd z=T_0(\delta_{T_0})_\#(q_\#\eta),
\end{equation}
for each $w\in[d]^\ast$ and every $i\in[d]$. Separating the last letter in \eqref{eq:time-measure} then yields
\begin{equation}
g^{wi}=T_0^{|w|+1}\int_0^1\!q_s^w\,\eta^i(\dd s)\quad\text{and}\quad \nu_g=T_0(\delta_{T_0})_\#(q_\#\eta).
\end{equation}
Thus $\nu_g$ is supported on $B_{T_0}\cap\cG_\infty$ and $\|\nu_g\|_{\TV}\le T_0$. Since the shuffle identity holds throughout the support,
\begin{equation}
|I_g(F)|=\left|\int\!F\,\dd\nu_g\right|\le T_0\max_{q\in B_{T_0}\cap\cG_\infty}\|F(q)\| \le L\max_{q\in B_L}\|F(q)\|,
\end{equation}
which proves \eqref{eq:box-integration}. Applying the standard bound $T(S(x))\le\Var(x)$ to the shortest representative $z_g$ gives $T_0\le\ell(g)\le\Var(z)\le T_0$, thus the smallest admissible $L$ in \eqref{eq:wordtype} is $T(g)=\ell(g)=\|\nu_g\|_{\TV}=\|I_g\|$ by Theorem \ref{thm:embedding} and Proposition  \ref{prop:fvFixedDomainDetermination}. Finally, if $|g^w|\le C^{|w|}/|w|!$ for every $w\in[d]^\ast$, then for unit covectors $\lambda_1,\ldots,\lambda_n\in V^\ast$ multilinearity and Cauchy-Schwarz give $|p_{\lambda_1\cdots\lambda_n}(g)|\le\frac{C^n}{n!}\prod_{j=1}^n\sum_{i=1}^d|\lambda_j(e_i)|\le\frac{(\sqrt d\,C)^n}{n!}$,
proving that \eqref{eq:wordtype} holds with $L=\sqrt{d}\,C$.
\end{proof}

\begin{figure}[!t]
\centering
\includegraphics[width=\linewidth]{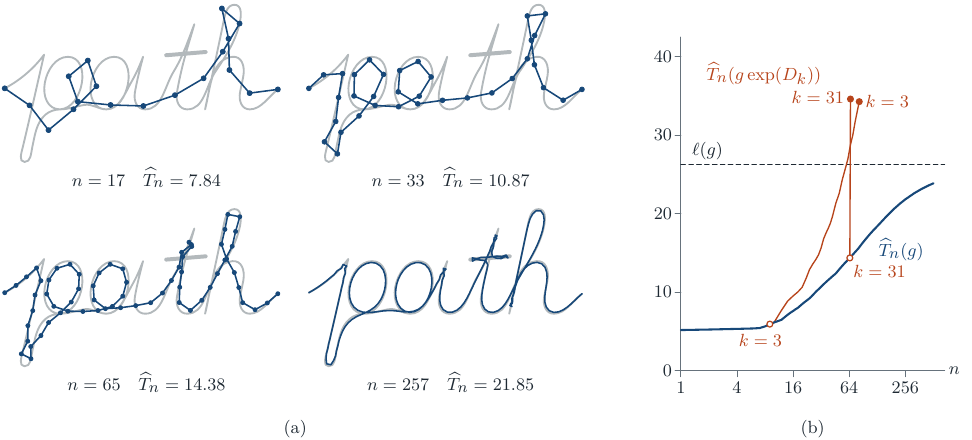}
\caption[Drawing a path from two consecutive levels]{\small\itshape
Drawing the word \texttt{path} from two consecutive levels.
Let $g$ be the signature of the path in Figure \ref{fig:intro-histories}.
For each $q$ and $n$ we search numerically for a word $w_n$ of $n$ unit covectors with large $|p_{w_n}(q)|$.
This gives a lower bound $\hat T_n(q)=(n!\,|p_{w_n}(q)|)^{1/n}\le T(q)$.
\emph{(a)} For $q=g$, each of the $n+1$ possible positions for the inserted letter gives one side of the blue polygon.
The grey curve is the reduced path $z_g$.
\emph{(b)} For $k=3,31$, the series $q_k=g\exp(D_k)$ (red) agrees with $g$ (blue) through level $3+2k$ (open circles) and in every paired sum.
If $q_k$ were a signature, Theorems~\ref{th:paired} and~\ref{th:wordimage} would give $\hat T_n(q_k)\le\ell(q_k)=\ell(g)\approx26.22$ (dashed).
Interval arithmetic gives $\hat T_{82}(q_3)>34$ and $\hat T_{66}(q_{31})>34$ (solid dots).
Thus neither series is a signature.}
\label{fig:extremal-words}
\end{figure}

Figure \ref{fig:extremal-words}\,(a) applies the one-letter insertions of \eqref{eq:insert-time} directly to $g$, before normalization. For a single word $w=\lambda_1\cdots\lambda_n$ with $p_w(g)\ne0$, this yields a polygonal path starting at $y_0=0$ with successive increments $y_{j+1}-y_j=\frac{1}{p_w(g)}\sum_{i=1}^d p_{\lambda_1\cdots\lambda_j\,e_i^\ast\,\lambda_{j+1}\cdots\lambda_n}(g)\,e_i$ $(0\le j\le n)$; shuffling each $e_i^\ast$ with $w$ gives $y_{n+1}=g^{(1)}$. Section \ref{sec:two-main} proves convergence for the polygons obtained by combining the insertions over all coordinate words of a given length.\\[-0.5em]

We can use Theorem \ref{th:wordimage} to characterize the compactly supported $V$-valued measures on $\cG_\infty$ that arise as history measures.
\begin{corollary}[Rigidity]\label{cor:measure-rigidity}
Let $\mu:\mathcal{B}(\cG_\infty)\rightarrow V$ be a compactly supported Borel measure. If $g\in E$ defined by
\begin{equation}
g^\emptyset=1\qquad\text{and}\qquad g^{wi}=\int\!p_w\,\dd\mu^i\quad(w\in[d]^\ast,\ i\in[d])
\end{equation}
is group-like, then $g\in G$ and $\mu=\nu_g$ and $\|\mu\|_{\TV}=\ell(g)$.
\end{corollary}
\begin{proof}
By Lemma \ref{lem:formal-clock}, $T(g)\le\|\mu\|_{\TV}<\infty$, whence $g\in G$ by Theorem \ref{th:wordimage}. Since $\mu$ and $\nu_g$ have the same word moments, Proposition  \ref{prop:boundaryDetermination} gives $\mu=\nu_g$.  The norm identity holds by Theorem \ref{thm:embedding}.
\end{proof}

Let $g\in G$ and $T=T(g)=\ell(g)>0$. The above proof of Theorem \ref{th:wordimage} gives, by \eqref{eq:normalized-increments} and \eqref{eq:time-agreement}, a unique complex vector measure $\eta : \mathcal{B}((0,1])\rightarrow V$ with iterated integrals $\delta_{1/T}g$ and $|\lambda\eta|\le\dd s$ for every real unit $\lambda\in V^\ast$. The increment measure of $s\mapsto z_g(Ts)/T$ satisfies both conditions. Hence, with $q_s$ as in that proof,
\begin{equation}
T\eta((0,s])=z_g(Ts) \quad\text{and}\quad \delta_T q_s=c_g(Ts) \quad\text{and}\quad \tau(\delta_T q_s)=Ts\qquad(0\le s\le1).
\end{equation}
Thus, for $0<s<1$, marking the letter at position $j=\lceil ns\rceil$ in $w_n$ as in \eqref{eq:rank-moment} recovers the point $z_g(Ts)$ at arclength $Ts=\tau(c_g(Ts))$, as measured by the clock of Section \ref{sec:dualMass}. This same arclength can be read off directly from the tensor levels of $c_g(Ts)$. More generally, Lemma\ref{lem:formal-clock} and Theorem \ref{th:wordimage} give two formulas for the clock at any $q\in G$, namely
\begin{equation}\label{eq:two-clock-readings}
\tau(q)=\|\nu_q\|_{\TV}=\sup_{N\ge1,\,r>0} C_{N,r}(q) =\sup_{n\ge1}\big(n!\,a_n^\ast(q)\big)^{1/n},
\end{equation}
where for $q\in\cG_\infty\setminus G$ both suprema are infinite. In Section \ref{sec:inversion} we use the functions $C_{N,r}$ -- each of which depend only on the first $N$ levels -- to approximate stopping at a given arclength.\\[-0.5em]

The uniqueness argument for the increment measure $\eta$ in the proof of Theorem \ref{th:wordimage} also applies to complex data. Equipping $V_{\mathbb C}=\mathbb C^d$ and its tensor powers with their Euclidean norms, we call \emph{complex path} any based Lipschitz path in $V_{\mathbb C}$, with signature defined by \eqref{eq:sig-simplex-def}.

\begin{theorem}\label{thm:complex-path}
Let $g\in\prod_{n\ge0}V_{\mathbb C}^{\otimes n}$ with $g^\emptyset=1$ satisfy the shuffle identities \eqref{eq:shuffle}, and suppose that
\begin{equation}\label{eq:growth}
L\coloneqq\limsup_{n\to\infty}\big(n!\,\|g^{(n)}\|\big)^{1/n}<\infty .
\end{equation}
Then there is exactly one complex path $y\colon[0,L]\to V_{\mathbb C}$ with Lipschitz constant at most one and signature $g$. If all coordinates of $g$ are real, then $g\in G$ with $\ell(g)=L$, and $y=z_g$ is the reduced path of $g$.
\end{theorem}
\begin{proof}
For each $n\ge1$, set $A_n=n!\max_{\|\lambda_1\|=\cdots=\|\lambda_n\|=1}|p_{\lambda_1\cdots\lambda_n}(g)|$ and $T=\sup_{n\ge1} A_n^{1/n}$, where the $\lambda_i$ are complex linear covectors. The shuffle identity implies $A_mA_n\le A_{m+n}$, while taking multiples of each fixed degree and using $A_n\le n!\,\|g^{(n)}\|$ gives $T=\limsup_{n\to\infty}A_n^{1/n}\le L$. 

If $T=0$, then $g=\one$ and $L=0$, and so the only based path on $[0,L]$ is the zero path. Assume thus that $T>0$, and apply the construction in the proof of Theorem \ref{th:wordimage} to $\delta_{1/T}g$, using complex unit covectors throughout, including in the $\|P\|$-defining infimum; multiplying one letter of each maximizing word by a scalar of modulus one makes its value positive. As in \eqref{eq:time-measure} and \eqref{eq:time-agreement}, we then obtain a unique complex vector measure $\eta : \mathcal{B}((0,1])\rightarrow V$ with iterated integrals $\delta_{1/T}g$ and $|\lambda\eta|\le\dd s$ for every complex unit covector $\lambda\in V^\ast$, and testing the density on a countable dense subset of the complex dual unit sphere gives $|\eta|\le\dd s$.

Thus $y : [0,T]\ni t \mapsto T\eta((0,t/T])$ is $1$-Lipschitz with signature $g$, and by \eqref{eq:sig-simplex-def} we have $n!\,\|g^{(n)}\|\le\Var(y)^n\le T^n$ for $n\ge 1$ and, hence, $L=T$. Since for any other such path $\tilde y$, the increment measure of $s\mapsto\tilde y(Ts)/T$ satisfies the same conditions as $\eta$, we have $\tilde y=y$.

If $g$ is real, then $S(\bar y)=\bar g=g$, implying that $\bar y=y$ by uniqueness, while the standard simplex bound applied to $z_g$ yields $L\le\ell(g)\le\Var(y)\le L$. Thus $y$ is a unit speed (a.e.) shortest representative of $g$, implying that $y=z_g$ by Theorem \ref{thm:embedding}.
\end{proof}

\begin{remark}
For real $g$ the reduced path $z_g$ is thus the unique shortest representative in arclength even among complex paths.\hfill $\bdiam$
\end{remark}

The tree-reduced form of Chang, Lyons and Ni's length conjecture \cite[Conjecture\,1]{chang2018supermultiplicativity} was recently proved for real Banach spaces with reasonable tensor algebra norms \cite[Theorem 3 and Corollary 1]{medwed2026recovering}. For arclength-parametrized $C^1$ paths, the length formula for the Euclidean tensor norms follows by scaling from \cite[Theorem 7]{hambly2010uniqueness}, cf.\ also \cite[Theorem 2]{medwed2026recovering}. For paths in $V$, the functional approach developed here yields alternative proofs of both the length formula and the eventual nonvanishing theorem of \cite[Theorem 2]{boedihardjo2019nonvanishing}. We first deduce eventual nonvanishing from the uniqueness assertion for complex paths in Theorem \ref{thm:complex-path}. The length formula then follows from convergence along the nonzero levels and the clock identity \eqref{eq:two-clock-readings}.

\begin{corollary}[Length Formula]\label{cor:length-limit}
Let $g\in G$ with $g\ne\one$. Then $g^{(n)}\ne0$ for all sufficiently large $n$, and
\begin{equation}\label{eq:length-limit}
\lim_{n\to\infty}\big(n!\,\|g^{(n)}\|\big)^{1/n}=\sup_{n\ge1}\big(n!\,\|g^{(n)}\|\big)^{1/n}=\ell(g).
\end{equation}
This holds for any choice of norms between the injective and projective tensor norms, in particular for the Euclidean tensor norms. 
\end{corollary}
\begin{proof}
If infinitely many signature levels vanished, then all nonzero levels would have degrees divisible by some $k\ge2$ by \cite[Lemma 2]{boedihardjo2019nonvanishing}. Hence, for $\zeta=e^{2\pi\mathrm i/k}$, the path $\zeta z_g$ would have signature $(\zeta^ng^{(n)})_{n\ge0}=g$. Both paths are $1$-Lipschitz on $[0,\ell(g)]$, so Theorem \ref{thm:complex-path} gave $\zeta z_g=z_g$, which is impossible since $z_g$ is nonconstant.

Write $\|\cdot\|_\varepsilon$ and $\|\cdot\|_\pi$ for the injective and projective tensor norms, resp. By \cite[Theorem 1]{boedihardjo2019nonvanishing} and \eqref{eq:two-clock-readings},
\begin{equation}
\lim_{n\to\infty}(n!\,\|g^{(n)}\|_\varepsilon)^{1/n}=\sup_{n\ge1}(n!\,a_n^\ast(g))^{1/n}=\ell(g).
\end{equation}
To upper-bound the sup in \eqref{eq:length-limit}, identity \eqref{rem:sigclock:eq1} gives $g^{(n)}=\int_{\tau(q_1)<\cdots<\tau(q_n)}\nu_g(\dd q_1)\otimes\cdots\otimes\nu_g(\dd q_n)$, whence
\begin{equation}
\|g^{(n)}\|_\pi\le |\nu_g|^{\otimes n}\{(q_1,\ldots,q_n)\mid \tau(q_1)<\cdots<\tau(q_n)\}=\frac{\ell(g)^n}{n!},
\end{equation}
since the projective norm of a simple tensor is the product of the factor norms and $\tau_\#|\nu_g|$ is the Lebesgue measure on $[0,\ell(g)]$. This proves \eqref{eq:length-limit} for every intermediate norm by the sandwich lemma, including the Euclidean norm by Cauchy-Schwarz and the triangle inequality.
\end{proof}

Hence for every $q\in G$, including $q=\one$, the supremum in \eqref{eq:two-clock-readings} can be replaced by the limit as $n\to\infty$.

\subsection{Weights for Fixed and Random Stops}\label{sec:weights}
\begin{figure}[!t]
\centering
\includegraphics[width=\linewidth]{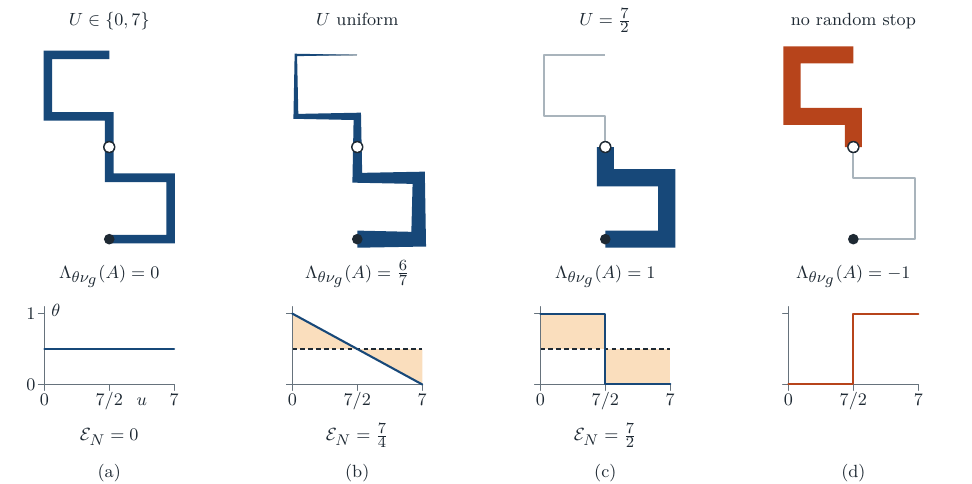}
\caption[Which weights come from stopping?]{\small\itshape
Which weights come from stopping? We follow $x$ in Figure \ref{fig:word-column} from the black dot and let $g=S(x)$. The band width at arclength $u$ is proportional to the weight $\theta(c_g(u))$ plotted below. All four weights give $\int\theta\,\dd|\nu_g|=\tfrac72$ and $\int\theta\,\dd\nu_g=(0,\tfrac32)$ (open circle), yet their tables differ on the signed area $A=\tfrac12(p_{12}-p_{21})$.
\emph{(a)--(c):} The weights are the survival probabilities in \eqref{eq:survival} for a fair choice of endpoints, a uniform stop on $[0,7]$ and a stop halfway. Thus $\Lambda_{\theta\nu_g}(A)=\E[A(c_g(U))]$. The shading shows the least area between the graph and a horizontal line (dashed).
By \eqref{eq:stop-risk} this is the optimal worst-case error $\mathcal E_N$ in estimating the mean stopped position $\E[\bar z_h(U)]$ from the first $N$ levels of an unknown $h\in K_7$.
\emph{(d)} The weight jumps up halfway, so it cannot be a survival probability.
Shuffle-positivity fails since $\Lambda_{\theta\nu_g}(A^2)=A(g)^2-A(c_g(\tfrac72))^2=-1$.}
\label{fig:four-weights}
\end{figure}

For $g\in G$ and $T=\ell(g)$, the identities in \eqref{thm:embedding:eq4} give
\begin{equation}
\bmind_{\{\tau\le T/2\}}\nu_g=\nu_{c_g(T/2)}\qquad\text{and}\qquad \tfrac12\nu_g=\tfrac12(\nu_{\one}+\nu_g).
\end{equation}
The first is the history measure of the reduced path $z_g$ stopped at $T/2$, the second is the expected history measure of $z_g$ stopped at $0$ or $T$ with equal probabilities. Both give mean reduced length $T/2$, but the least bounds in \eqref{eq:wordtype} are $T/2$ and $T$, respectively. For either path in Figure \ref{fig:word-column}, these two stops and a uniform stop on $[0,T]$ give the same mean position and three distinct expected areas (Section \ref{sec:posArea}). Figure \ref{fig:four-weights} shows these three stops for $x$ as well as a fourth weight that keeps only the second half of the path; this latter weight gives the same displacement as stopping halfway, yet cannot come from any random stop.\\[-0.5em]

The following corollary characterizes random stops of $z_g$ by shuffle-positivity of $\Lambda_{\theta\nu_g}$ on squares and fixed stops by the shuffle identities.

\begin{corollary}[Stopping at a Fixed or Random Time]\label{cor:stopping}
Let $g\in G$, $T=\ell(g)$ and $\theta\in L^1(|\nu_g|)$. The table $\Lambda_{\theta\nu_g}$ is shuffle-positive if and only if there exists a $[0,T]$-valued random variable $U$ such that
\begin{equation}\label{eq:survival}
 \theta(c_g(u))=\mathbb P\{U\ge u\}\quad\text{for a.e. }0<u<T .
\end{equation}
In this case $\Lambda_{\theta\nu_g}(f)=\E f(c_g(U))$ and the law of $U$ is unique. The entries of $\Lambda_{\theta\nu_g}$ satisfy the shuffle identities if and only if $\theta=\bmind_{\{\tau\le s\}}$ $|\nu_g|$-a.e.\ for some $s\in[0,T]$, in which case $\Lambda_{\theta\nu_g}(f)=f(c_g(s))$ for every $f\in\cA$.
\end{corollary}
\begin{proof}
Fix $L>T$. If $\Lambda_{\theta\nu_g}$ is shuffle-positive, Prop.\,\ref{prop:mean-support} gives a random signature $\gamma$ with unique law such that
\begin{equation}
\theta\nu_g=\E\nu_\gamma \qquad\text{and}\qquad
\gamma\in\{\one\}\cup\supp|\theta\nu_g|\subseteq C_g\subseteq K_L\quad\text{almost surely}.
\end{equation}
Thus $\gamma=c_g(U)$ for $U=\tau(\gamma)$ by Theorem \ref{thm:embedding}. For any $[0,T]$-valued $U$, \eqref{thm:embedding:eq4} and Fubini give that
\begin{equation}\label{eq:random-prefix}
\E\nu_{c_g(U)}=\E\big[\bmind_{\{\tau\le U\}}\nu_g\big]
 =\mathbb P(U\ge\tau(\cdot))\nu_g .
\end{equation}
Since $|\nu_g|=(c_g)_\#(\dd u|_{[0,T]})$, this measure equals $\theta\nu_g$ precisely under \eqref{eq:survival}. In this case $\Lambda_{\theta\nu_g}(f)=\E f(c_g(U))$ for every $f\in\cA$, which proves shuffle-positivity. By Proposition  \ref{prop:mean-support} the law of $c_g(U)$ is unique, hence also that of $U=\tau(c_g(U))$. Multiplicativity in turn implies shuffle positivity and, by Proposition  \ref{prop:mean-support}, a,s,\ constancy of $c_g(U)$, hence of $U$. Conversely, a fixed stop gives an evaluation functional, which is multiplicative.
\end{proof}

For a $[0,T]$-valued random variable $U$, let $H_U(u)\coloneqq\mathbb P(U\ge u)$. Then any two such variables $U,U'$ satisfy
\begin{equation}\label{eq:transport-stops}
\|\E\nu_{c_g(U)}-\E\nu_{c_g(U')}\|_{\TV}=\int_0^T\!|H_U(u)-H_{U'}(u)|\,\dd u =\min_{\pi\in\Pi(U,U')}\int_{[0,T]^2}\!|s-t|\,\pi(\dd s,\dd t)
\end{equation}
by \eqref{eq:random-prefix} and $|\nu_g|=(c_g)_\#(\dd u|_{[0,T]})$, where $\Pi(U,U')$ denotes the set of all couplings of the laws of $U$ and $U'$. Note that for $T>0$, the last equality is also the single-edge case of \cite[eqs.\,(4)-(5)]{evans2012phylogenetic}, with $[0,T]$ rooted at $0$, and that the minimum is attained at the common quantile coupling.\\[-0.5em]

By \eqref{eq:survival}, a fixed stop in $(0,T)$ cannot be represented by a continuous weight on $C_g$. We can approximate stopped integrals by polynomial weights common to all paths in $K_L$ (Section \ref{sec:inversion}), without requiring the resulting weighted measures to represent random stops.

\begin{remark}[Path-Independent Continuous Stopping Weights]
Let $d\ge2$ and $L>0$. A continuous weight $\theta : K_L\rightarrow\R$ represents a random stop for every $g\in K_L$ if and only if $\theta$ is constant with value in $[0,1]$.

Indeed: By \eqref{eq:survival} and continuity, $\theta$ takes values in $[0,1]$ and is nonincreasing along each arc $C_g$ from $\one$ to $g$. We claim that $\ell(q)+\|v\|_V\le L$ implies $\theta(q\exp(v))\le\theta(q)$: In the signature tree of Proposition  \ref{cor:signatureTree}, the arcs $[0,1]\ni t\mapsto q\exp(tv)$ in distinct directions $v\in V$ meet only at $q$, whence at most one direction shares a nontrivial initial arc with the arc from $q$ to $\one$ -- in every other direction we have $q\in C_{q\exp(v)}$, proving the claim; the remaining direction holds by continuity and $d\ge2$.

Applying this implication at $q\exp(v)$ with increment $-v$ gives equality whenever $\ell(q)+2\|v\|_V\le L$. Subdividing any polygon of length $a<L$ into steps of length at most $(L-a)/2$ thus yields $\theta=\theta(\one)$ at its signature. By polygonal approximation, Lemma\ref{lem:gl-is-compact} and continuity of $\theta$, we obtain $\theta(q)=\theta(\one)$ whenever $\ell(q)<L$. If $\ell(q)=L$, we can applies this equality to $\delta_c q$ for $0<c<1$ and let $c\uparrow1$. Conversely, for $\theta\equiv p\in[0,1]$ and $g\in K_L$, take $U=\ell(g)B$ with $B\sim\mathrm{Ber}(p)$. \hfill $\bdiam$
\end{remark}

\section{Reconstructing the Path from the Integration Functional}\label{sec:inversion}
\noindent
Fix $L>0$. By \eqref{eq:intro-restricted-functional}, the first $N$ levels of $g\in K_L$ give precisely the restricted integration functional $I_{g,N}=I_g|_{\mathcal V_{N-1}}$. We want to recover as much of $I_{\bar c_g(t)}$ as possible from $I_{g,N}$, where we recall $\bar c_g(t)=c_g(t\wedge\ell(g))$ to denote the constant extension of $c_g$. By \eqref{eq:exact-stopping}, with constant extension beyond $\ell(g)$, we have
\begin{equation}\label{sec:inversion:eq1}
I_{\bar c_g(t)}(F)=I_g(\bmind_{\{\tau\le t\}}F)\qquad(0\le t\le L,\ F\in C(K_L;V^\ast)).
\end{equation}
The idea is to replace the cutoff in \eqref{sec:inversion:eq1} by a word polynomial $R_{b,t}$ of degree at most $b$, chosen the same for all $g\in K_L$. By the shuffle identity, $b+m\le N$ ensures that $R_{b,t}\mathcal V_{m-1}\subseteq\mathcal V_{N-1}$, which allows us to approximate $I_{\bar c_g(t),m}$ by the functional $F\mapsto I_{g,N}(R_{b,t}F)$. The same polynomial serves every column $w$ with $|w|<m$. Taking constant fields gives the position. Indeed, for any word polynomial $R$ of degree less than $N$,
\begin{equation}\label{eq:cost-of-stopping}
\left\|\int\!R\,\dd\nu_g-\bar z_g(t)\right\|_V\le \int_0^{\ell(g)}\!\left|R(c_g(u))-\bmind_{\{u\le t\}}\right|\dd u
\end{equation}
by \eqref{thm:embedding:eq2} and $\tau(c_g(u))=u$. Figure \ref{fig:stopping-pair} shows the right-hand side of \eqref{eq:cost-of-stopping} as a shaded area. Note that we must choose the polynomial $R$ without knowing either the histories $c_g(u)$ or the length $\ell(g)$.\\[-0.5em]

We will choose the polynomials so that for each fixed $g\in K_L$ they allow us to recover $N-o(N)$ running levels from $N$ terminal signature levels, uniformly in arclength, and to recover the reduced path in variation (Theorem \ref{thm:finite-inverse}). The resulting maps are linear on the whole of $\mathcal V_{N-1}^\ast$, including non-path-realized observations.\\[-0.5em]

In this section, we thus address the reconstruction problem of Hambly and Lyons \cite[Problem\,1.11]{hambly2010uniqueness} using only finitely many signature levels at each step. A bound on the length suffices to fix our linear reconstruction maps in advance for the whole length ball. Without a given length bound, we can, for every $g\ne\one$, recover both the length and the reduced path at constant speed from levels $n-1$ and $n$ alone as $n\to\infty$ (Theorem \ref{th:two}). For paths of known unit length with a common $\alpha$-Hölder bound on the tangent, we offer uniform rates for linear recovery of position and velocity (Section \ref{sec:short-rates}).

\subsection{Clocks from Finitely Many Levels}\label{sec:levels}
Let us first estimate how much time is lost by restricting the integration functional. For $N\ge1$ define $\tau_N(g)\coloneqq\|I_{g,N}\|$. After walking a distance $s$ along $z_g$, we are at position $z_g(s)$; the first clock, $\tau_1$, reads our distance from the starting point, $\tau_1(c_g(s))=\|z_g(s)\|_V$. As we walk back towards the origin the clock runs backwards, and as we walk away it can advance by at most the distance we walk; thus any time lost on the first clock is still missing at the end. In fact, for every $N$ the lag $s-\tau_N(c_g(s))$ is nondecreasing in $s$. 

\begin{lemma}[Clock Lag]\label{lem:clock-lag}
Each $\tau_N : K_L\rightarrow[0,L]$ is continuous, and $\tau_N(g)\uparrow\tau(g)$ as $N\to\infty$ for all $g\in K_L$. For every $g\in K_L$ and every integer $N\ge1$, the lag function $[0,\ell(g)]\ni s\mapsto s-\tau_N(c_g(s))\in[0,\ell(g)]$ is nondecreasing and vanishes at $s=0$. Consequently, for each fixed $g\in K_L$ and $\delta_N(g)\coloneqq\ell(g)-\tau_N(g)$, we have
\begin{equation}\label{eq:clock-lag}
 \max_{0\le s\le\ell(g)}|s-\tau_N(c_g(s))|
 =\delta_N(g)\longrightarrow 0 \qquad\text{as}\quad N\rightarrow\infty.
\end{equation}
\end{lemma}
\begin{proof}
Since the map $(g,F)\mapsto I_g(F)$ is jointly continuous on $K_L\times C(K_L;V^\ast)$ by weak-$\ast$ continuity and the uniform bound $\|I_g\|\le L$ (cf.\ Proposition  \ref{prop:fvFixedDomainDetermination}), the maximum of $F \mapsto I_g(F)$ over the compact unit ball of $\mathcal V_{N-1}$ is continuous in $g$. Since these balls increase and their union is dense in the unit ball of $C(K_L;V^\ast)$ by polynomial approximation and rescaling, we find that $\tau_N(g)\uparrow\|I_g\|=\tau(g)$. Restriction to $\mathcal V_{N-1}$ gives $|\tau_N(g)-\tau_N(h)|\le \|I_{g,N}-I_{h,N}\|\le\|I_g-I_h\|= d_\nu(g,h)$. Since $c_g : [0, \ell(g)]\rightarrow (C_g, d_\nu)$ is an isometry by Proposition  \ref{cor:signatureTree}, \eqref{cor:signatureTree:eq2} gives that $\tau_N(c_g(t))-\tau_N(c_g(s))\le d_\nu(c_g(s),c_g(t)) = t-s$ for $s\le t$. Hence the lag is nondecreasing from zero to $\delta_N(g)$ (recalling that $c_g(\ell(g))=g$), which proves \eqref{eq:clock-lag}.
\end{proof}

\subsection{Stopping All Columns at Once}
To stop column $w$ of the signature table $(g^{wi})_{i,w}$ at arclength $t$, we replace $p_w$ by $R_{b,t}p_w$. By the shuffle identity, this product has word degree at most $b+|w|$. Integration appends one letter, so the first $N$ levels suffice whenever $b+|w|+1\le N$. Figure \ref{fig:one-cutoff} illustrates this for a path on which the clock itself is a word polynomial.\\[-0.5em]

\noindent
Recall that for $g\in K_L$ and $k\ge1$ the $k^{\mathrm{th}}$ \emph{running level} is the path $[0,L]\ni t\mapsto\bar c_g(t)^{(k)}$; its value at $t=L$ is the $k^{\mathrm{th}}$ \emph{terminal level} $g^{(k)}$. Thus replacing $\bmind_{\{\tau\le t\}}$ in \eqref{eq:exact-stopping} by a word polynomial $R_{b,t}$ of degree at most $b<N$ lets us use the first $N$ terminal levels to approximate the first $N-b$ running levels.\\[-0.5em]

To recover the path in variation rather than just uniformly, consider how a single increment $\dd z_g(u)$ contributes to the successive estimates of position. Its weight at time $t$ is $R_{b,t}(c_g(u))$, and we choose this weight to increase continuously from zero to one as $t$ runs from $0$ to $L$. For any partition $0=t_0<\cdots<t_k=L$, the increment $\dd z_g(u)$ contributes to the successive increments of the approximating path with weights $R_{b,t_j}(c_g(u))-R_{b,t_{j-1}}(c_g(u))$ $(1\le j\le k)$, which are nonnegative and sum to one.\\[-0.5em]

We now show that we can distribute the increments in this way by using the same polynomial weights for all $g\in K_L$ and still recover each $\bar z_g$ in variation.

\begin{theorem}[Linear Recovery from Finitely Many Levels]\label{thm:finite-inverse}
For each $L>0$ there is a family of word polynomials
$(R_{b,t})_{(b,t)\in\N_0\times[0,L]}$ with $\deg(R_{b,t})\le b$ and the following properties. For every $b\in\N_0$ and $q\in K_L$ the map $[0,L]\ni t\mapsto R_{b,t}(q)$ is continuous and nondecreasing, with $R_{b,0}(q)=0$ and $R_{b,L}(q)=1$.

For integers $N>b\ge0$ let $m\coloneqq N-b$, and equip each $\mathcal V_k$ with the supremum norm on $K_L$ and its dual with the corresponding operator norm. Fix $g\in K_L$. All limits below hold as $N\to\infty$ for any choice of $b=b_N<N$ with $b_N\to\infty$.

\begin{enumerate}[label=\textup{(\roman*)}]
\item\label{thm:finite-inverse:it1} The functional $F\mapsto I_{g,N}(R_{b,t}F)$ on $\mathcal V_{m-1}$ approximates $I_{\bar c_g(t),m}$ $[0,L]$-uniformly in operator norm,
\begin{equation}\label{eq:running-bound}
\sup_{0\le t\le L}\ \sup_{\substack{F\in\mathcal V_{m-1}:\, \|F\|_\infty\le1}}
|I_{g,N}(R_{b,t}F)-I_{\bar c_g(t),m}(F)|
\le\sup_{0\le t\le L}\|R_{b,t}\nu_g-\nu_{\bar c_g(t)}\|_{\TV}
\eqqcolon E_b(g)\longrightarrow0 .
\end{equation}
In particular, choosing $(b_N)\in o(N)$ recovers $N-o(N)$ running levels from $N$ terminal levels.

\item\label{thm:finite-inverse:it2} For each fixed $F\in C(K_L;V^\ast)$ define $e_{g,b,F}\colon[0,L]\ni t \mapsto I_g(R_{b,t}F)-I_{\bar c_g(t)}(F)\in\R$. Then $\Var(e_{g,b,F};[0,L])\to0$. In particular, taking constant fields gives that
\begin{equation}
\Var(z_{g,b}-\bar z_g;[0,L])\longrightarrow0 \qquad\text{for}\quad z_{g,b}(t)\coloneqq\int\!R_{b,t}\,\dd\nu_g \quad(0\le t\le L).
\end{equation}

\item\label{thm:finite-inverse:it3}
For fixed $N$ and $b$, associate to each $a\in\mathcal V_{N-1}^\ast$ the path $z_a\colon[0,L]\to V$ determined by
\begin{equation}\label{eq:observed-path}
\lambda(z_a(t))=a(R_{b,t}\lambda)\qquad(0\le t\le L,\ \lambda\in V^\ast).
\end{equation}
The map $a\mapsto z_a$ is linear, sends $I_{g,N}$ to $z_{g,b}$ and satisfies $\Var(z_a; [0,L])\le\|a\|$. Consequently, for any sequence $(a_N)_{N\ge1}$ with $a_N\in\mathcal V_{N-1}^\ast$, we have that
\begin{equation}
\|a_N-I_{g,N}\|\longrightarrow0 \quad\text{ implies}\quad \Var(z_{a_N}-\bar z_g;[0,L])\longrightarrow0 .
\end{equation}
\end{enumerate}
\end{theorem}

The estimate in \ref{thm:finite-inverse:it1} holds simultaneously for all $t\in[0,L]$ and all $F$ in the unit ball of $\mathcal V_{m-1}$. The resulting tables of approximate running levels need not themselves be truncated signatures. In \ref{thm:finite-inverse:it2} we fix a single field $F\in C(K_L;V^\ast)$ and control the variation of the error over $[0,L]$. For such an $F$ the first $N$ levels do not necessarily determine $I_g(R_{b,t}F)$. If in addition $m=N-b_N\to\infty$, we can choose $(F_m)\subset\mathcal V_{m-1}$ with $\|F_m-F\|_\infty\to0$ to the effect that the first $N$ terminal levels determine the path $t\mapsto I_{g,N}(R_{b,t}F_m)$, which then converges in variation on $[0,L]$ to $t\mapsto I_{\bar c_g(t)}(F)$.

The convergence in \eqref{eq:running-bound} is uniform in $t$ for each fixed $g\in K_L$, but for $d\ge2$ it cannot be uniform in $g$. Indeed, for any $1\le i\le d$ and any finite $N$, the smallest worst-case error over $K_L$ in estimating $\bar z_g^i(L/2)$ from the first $N$ levels is $L/2$, without assuming linearity (see Proposition  \ref{prop:time-uncertainty} in Section \ref{sec:compatible-lengths}).\\[-0.5em]

We construct the polynomial clock in Section \ref{subsec:polynomial-clock}, define the weights $R_{b,t}$ in Section \ref{subsec:random-stops_to_polynomial-cutoffs}, and prove Theorem \ref{thm:finite-inverse} in Section \ref{subsec:thm:finite-inverse:pf}.

\subsection{A Polynomial Clock}\label{subsec:polynomial-clock}
Fix $g\in K_L$ and $t\in[0,L]$. Then $u-\delta_n(g)\le\tau_n(c_g(u))\le u$ for $0\le u\le\ell(g)$, by Lemma\ref{lem:clock-lag}, and thus the cutoff $\bmind_{\{\tau_n(c_g(u))\le t\}}$ can differ from $\bmind_{\{u\le t\}}$ only for $t<u\le t+\delta_n(g)$. To obtain a word polynomial $R_{b,t}$ for use in \eqref{eq:exact-stopping}, we first approximate the clock $q\mapsto\tau(q)$ and then the step function $s\mapsto\bmind_{\{s\le t\}}$ by polynomials.\\[-0.5em]

To obtain an explicit bound on the word degree of the approximating
polynomials, we use the tensor representation of $\tau$ in
\eqref{eq:two-clock-readings}. In the notation of
Lemma \ref{lem:formal-clock}, set for each $n\ge1$
\begin{equation}\label{eq:tensor-clock}
r\coloneqq n/L \qquad\text{and}\qquad D_n\coloneqq D_{n,r} \qquad\text{and}\qquad C_n\coloneqq C_{n,r}=\frac{\log(D_n)}{2r}.
\end{equation}
Since $D_n\ge1$ and $C_n(\one)=0$ and $\|\sH C_n\|\le1$ by \eqref{eq:adjacent-pairs}, integration along $z_q$ gives $0\le C_n(q)\le\tau(q)$. Conversely, since $n/r=L$, Lemma \ref{lem:formal-clock} and \eqref{eq:two-clock-readings} give that
\begin{equation}
 \liminf_{n\to\infty} C_n(q)\ge\min\{T(q),L\}=\tau(q)
 \qquad(q\in K_L).
\end{equation}
Thus $C_n(q)\to\tau(q)$ for every $q\in K_L$. It remains to replace the logarithm in \eqref{eq:tensor-clock} by a polynomial so that the resulting word polynomial $P_n$ preserves the derivative norm bound of \eqref{eq:adjacent-pairs}.

\begin{lemma}[An explicit polynomial clock]\label{lem:explicit-clock}
Let $B\coloneqq e^{2n}$ and $K\coloneqq\lceil B\rceil$. The word polynomial
\begin{equation}\label{eq:log-clock}
P_n(q)\coloneqq \frac1{2r}\sum_{k=1}^{K}\frac{(1-1/B)^k-(1-D_n(q)/B)^k}{k}
\end{equation}
has degree $\le 2nK$, and on $K_L$ we have $0\le P_n\le C_n\le\tau$, $C_n-P_n\le L/(2n)$, $P_n(\one)=0$ and $\|\sH P_n\|\le1$.
\end{lemma}
\begin{proof}
Write $P_n\eqqcolon p(D_n)/(2r)$. By \eqref{eq:sig-simplex-def}, $1\le D_n\le(\sum_{j=0}^n n^j/j!)^2\le B$. Now $p(1)=0$ and $xp'(x)=1-(1-x/B)^K\in[0,1]$ on $[1,B]$, whence $0\le p(x)\le\log(x)$ there and the chain rule gives $\|\sH P_n\|\le\|\sH C_n\|\le1$. Moreover, integrating $1/y-p'(y)$ from $1$ to $x$ and using $p(1)=0$ gives
\begin{equation}
\log(x)-p(x)=\int_1^x\!\frac{(1-y/B)^K}{y}\,\dd y\,\le\,\frac{B}{K+1}\le1,
\end{equation}
whence $C_n-P_n\le1/(2r)=L/(2n)$. Finally $D_n(\one)=1$ and $D_n$ has word degree at most $2n$ by shuffle, and so $P_n(\one)=0$ as well as $\deg(P_n)\le2nK$.
\end{proof}

\noindent
The derivative bound ensures that the clock cannot gain time, in both constructions. Fix $g\in K_L$, let $T=\ell(g)$ and define $\theta_n\colon[0,T]\to[0,T]$ by
$\theta_n(u)\coloneqq P_n(c_g(u))$. Since $P_n(\one)=0$ and $\dd\theta_n=(\sH P_n)(c_g)[\dd z_g]$ with $\|\sH P_n\|\le1$, the lag $u-\theta_n(u)$ is nondecreasing from $0$. Thus $0\le T-P_n(g)\le T-C_n(g)+L/(2n)\to0$ gives
\begin{equation}\label{eq:clock-variation}
\Var_{[0,T]}(u\mapsto u-\theta_n(u))=T-P_n(g)\eqqcolon\Delta_n(g)\longrightarrow 0.
\end{equation}
There is also a geometric meaning to this loss of time: Identifying covectors with vectors, we have
\begin{equation}\label{eq:poly-direction}
\int_0^T\!\big\|(\sH P_n)(c_g(u))-\dot z_g(u)\big\|_V^2\,\dd u \le 2\int_0^T\!\!1-(\sH P_n)(c_g(u))[\dot z_g(u)]\,\dd u=2\Delta_n(g).
\end{equation}
Thus differentiation recovers the direction of arrival in mean square (cf.\ Corollary \ref{cor:arrival-tangent}). On the way back in Example \ref{ex:kx_segment} (i.e.\ as $x$ retraces the segment), the horizontal derivatives still recover the (`outward') direction from the origin to the turning point, while the clock $\tau\circ P_x$ runs backwards from one to zero.\\[-0.5em]

More generally, suppose that $F_n\in C(K_L;V^\ast)$, $\|F_n\|_\infty\le1$ and $I_q(F_n)\to\tau(q)$ for every $q\in K_L$. For any based path $x$ of length at most $L$, denote $P\coloneqq P_x$, $h\coloneqq\tau\circ P$ and $h_n(t)\coloneqq I_{P(t)}(F_n)$. Then
\begin{equation}\label{eq:all-clocks}
\tfrac12\int\!\|F_n(P)-\sigma(P)\|_V^2\,\dd|\dx|\le\Var(h-h_n)=\int\!1-F_n(P)[\sigma(P)]\,\dd|\dx|\longrightarrow0 .
\end{equation}
Indeed: Since $\dd h=\varepsilon|\dx|$ with $|\varepsilon|=1$ by \eqref{eq:height-loss} and, thus, $\dd h_n=F_n(P)[\sigma(P)]\,\dd h$ by \eqref{eq:signed-direction}, we get the equality and, by expanding the square, the inequality. Since $\dd h_n\to\dd h$ on intervals and $|\dd h_n|\le|\dx|$, approximating $\varepsilon$ by interval step functions in $L^1(|\dx|)$ gives $\int\varepsilon\,\dd h_n\to\int\varepsilon\,\dd h=\Var(x)$. For $F_n=\sH P_n$ we have $h_n=P_n\circ P$, so \eqref{eq:all-clocks} also includes \eqref{eq:poly-direction} on $x=z_g$.\\[-0.5em]

\begin{figure}[!t]
\centering
\includegraphics[width=\linewidth]{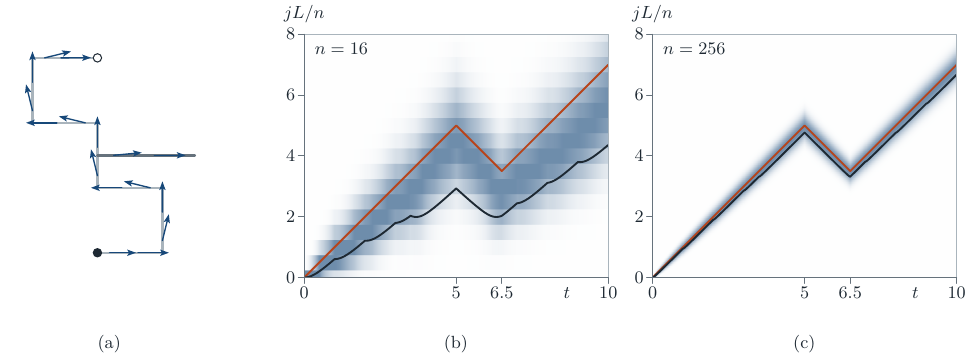}
\caption[Reading the clock from the signature levels]{\small\itshape
Reading the clock from the signature levels. \emph{(a)} Halfway along $x$ in Figure~\ref{fig:word-column}, we walk $\tfrac32$ units to the right and retrace the segment. The resulting path $\tilde x$ runs at unit speed from the dot to the circle in time $10$. Put $q_t=P_{\tilde x}(t)$. We may take $L=8$ since the reduced length $\tau(q_t)$ never exceeds $7$. The arrows show the horizontal derivative $(\sH C_{64})(q_t)$ at half scale. On the return we encounter the same histories in reverse order, so the arrows still point outwards. \emph{(b),\,(c):} In the column at time $t$, we plot each term $(n/L)^{2j}\|q_t^{(j)}\|^2$ of $D_n(q_t)$ at height $jL/n$. The larger the term relative to the maximum in its column, the darker the shading. From $n=16$ to $n=256$ the dark band narrows about $\tau(q_t)$ (red). On the return, as $t$ increases from $5$ to $\tfrac{13}2$, $\tau(q_t)$ falls from $5$ to $\tfrac72$. The clock $C_n(q_t)$ in \eqref{eq:tensor-clock} (black) never exceeds $\tau(q_t)$ and converges to it as $n\to\infty$.}
\label{fig:levels-tell-time}
\end{figure}

In Figure~\ref{fig:levels-tell-time} we take $L=8$ and $F_n=\sH C_n$, so $I_q(F_n)=C_n(q)$.
Although the path has length $10$, the mean square estimate \eqref{eq:all-clocks} applies separately to the original path of length $7$ and the path of length $5$ ending at the tip of the detour.
The return from the tip repeats the errors on the outward leg in reverse order.\\[-0.5em]

We use the polynomial clocks $P_n$ in \eqref{eq:log-clock} to reintroduce the time letter $0$. For $1\le i\le d$ we obtain the first time moment in \eqref{eq:intro-clock-moment} as a limit of linear combinations of terminal signature coordinates,
\begin{equation}\label{eq:time-example}
I_g(P_ne_i^\ast)\longrightarrow S^+(g)^{0i}=\int_0^T\!\!u\,\dd z_g^i(u) \qquad(n\rightarrow\infty).
\end{equation}
Indeed, by \eqref{eq:clock-variation} and $|\dd z_g^i|\le\dd u$, the error is at most $\int_0^T\!|u-\theta_n(u)|\,\dd u\le T\Delta_n(g)$. Now the same polynomials put time back at \emph{every} position in a word. Form the signature of $u\mapsto(\theta_n(u),z_g(u))$; no monotonicity of $\theta_n$ is needed. Starting with $1$, append a time or spatial letter by multiplying the previous polynomial by $\sH P_n$ or $e_i^\ast$, respectively, then taking the antiderivative in \eqref{eq:polynomialPrimitive}. This recursion captures in coordinates the ordered-shuffle formula for a linear image of the truncated running signature (see \cite[(4.5) with $s=0$ in the proof of Lemma4.2 and the proof of Lemma4.3]{boedihardjo2016signature}). For any positive integer bound $D$ on $\deg(P_n)$, a word with $a$ time letters and $b$ spatial letters thus uses levels through $aD+b$, linearly, since differentiation removes one letter and the antiderivative restores it. The augmented paths converge in variation to $u\mapsto(u,z_g(u))$ by \eqref{eq:clock-variation}, so each coordinate converges to the corresponding coordinate of $S^+(g)$ by Lemma\ref{lem:gl-is-compact}.

\subsection{From Random Stops to Polynomial Cutoffs}\label{subsec:random-stops_to_polynomial-cutoffs}
Fix $g\in K_L$ and let $T\coloneqq\ell(g)$. We first approximate the step function $u\mapsto\bmind_{\{u\le t\}}$ in \eqref{sec:inversion:eq1} by using the true clock $\tau(c_g(u))=u$. By Corollary \ref{cor:stopping}, stopping at a random arclength $U\wedge T$ gives each increment $\dd z_g(u)$ the mean weight $\mathbb P(U\ge u)$ for $0<u\le T$. We choose $U$ near $t$ to ensure that this weight is polynomial in $u$.

\subsubsection{Polynomial Weights from Order Statistics} For $n\ge1$, let us sample $n-1$ points independently and uniformly on $[0,L]$, write them in increasing order as $U_1,\ldots,U_{n-1}$, and put $U_0\coloneqq 0$, $U_n\coloneqq L$. At the grid point $t_j\coloneqq jL/n$ $(0\le j\le n)$, take $U=U_j$. For $0<u<L$ the number of sample points in $[0,u)$ has distribution $\mathrm{Bin}(n-1,u/L)$, and the event $\{U_j\ge u\}$ happens precisely when this number is less than $j$. Consequently,
\begin{equation}\label{eq:random-grid}
r_{n,t_j}(u)=\mathbb P(U_j\ge u) =\sum_{k=0}^{j-1}\binom{n-1}{k}(u/L)^k(1-u/L)^{n-1-k}.
\end{equation}
Extend these polynomials to $[0,L]$ and interpolate linearly in $t$: For $j=0,\ldots,n$ let $r_{n,t_j}\colon[0,L]\to[0,1]$ denote the continuous extension in $u$ of the polynomial in \eqref{eq:random-grid}; its endpoint values are
$r_{n,t_j}(0)=\bmind_{\{j\ge1\}}$ and $r_{n,t_j}(L)=\bmind_{\{j=n\}}$.
Then define $r_n\colon[0,L]^2\to[0,1]$ by linear interpolation in the first variable, i.e.\ set 
\begin{equation}\label{eq:random-grid:aux1}
r_{n,t}(u)\coloneqq r_n(t,u)\coloneqq \frac{t_{j+1}-t}{t_{j+1}-t_j}\,r_{n,t_j}(u) +\frac{t-t_j}{t_{j+1}-t_j}\,r_{n,t_{j+1}}(u)
\end{equation}
for $0\le j<n$ and $t_j\le t\le t_{j+1}$ and $0\le u\le L$.\\[-0.5em]

\noindent
Equivalently, for $t\in[t_j,t_{j+1}]$ choose $J\in\{j,j+1\}$ independently of the sample with $\E[t_J]=t$ and set $U\coloneqq U_J$, which then gives $r_{n,t}(u)=\mathbb P(U\ge u)$ for $0<u\le L$; note that at $u=0$ we have $r_{n,t}(0)=\mathbb P(U>0)$, which does not affect the integral obtained by averaging \eqref{eq:intro-stopped-column} at $s=U\wedge T$ since $\dd z_g$ has no atoms (see Section \ref{sec:functionalFoundation}, just before \eqref{eq:stieltjes-op}). We can therefore use $r_{n,t}(\tau)$ as the weight in \eqref{eq:random-prefix} for the stop $U\wedge T$. 

Since $c_g(U\wedge T)=\bar c_g(U)$, this gives
\begin{equation}\label{eq:mean-stop}
 r_{n,t}(\tau)\nu_g=\E[\nu_{\bar c_g(U)}];
\end{equation}
thus we average every running column over the same random stop. For $n=2$ and $t=L/2$ the stop $U=U_1$ is uniform on $[0,L]$, so we obtain the average of each running column over $[0,L]$. For $L=7$ this gives the weight in Figure \ref{fig:four-weights}\,(b).

\begin{figure}[!t]
\centering
\includegraphics[width=\linewidth]{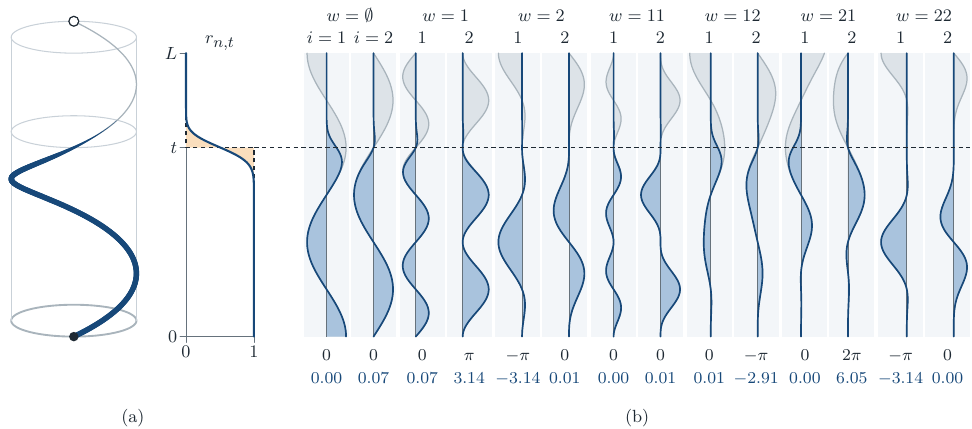}
\caption[One cutoff for all columns]{\small\itshape
One cutoff for all columns. The signature coordinate $212$ equals $2\pi$ after one turn and vanishes after one and a half turns. The polynomial cutoff at $t=2\pi$ gives $6.05$ for the former (see $w=21$, $i=2$). \emph{(a)} We plot each history $c_g(u)$ above its position $z_g(u)$ at height $u$. The two visits to $(1,1)$ lie on opposite sides of the cut (dashed). The width of the blue curve is proportional to $r_{129,t}(u)=\mathbb P(U_{86}\ge u)$, the probability that the path stopped at $U_{86}$ reaches arclength $u$. \emph{(b)} Reading upwards in $u$, we plot $p_w(c_g(u))\dot z_g^i(u)$ in grey and its product with the common weight $r_{129,t}(u)$ in blue. Each word $w$ has its own horizontal scale. Integrating the grey curves up to $t$ gives the entries $c_g(t)^{wi}$ in black. Integrating the blue curves up to $L=3\pi$ gives, by \eqref{eq:mean-stop}, the means $\E[c_g(U_{86})^{wi}]$ in blue, rounded to two decimals. Each approximation error is bounded by the shaded area in \emph{(a)} times the maximum of $|p_w|$ along the history arc.}
\label{fig:one-cutoff}
\end{figure}

In Figure \ref{fig:one-cutoff} we follow $z_g(u)=(\sin(u),1-\cos(u))$ for $0\le u\le L=3\pi$ and cut the path after one turn at $t=2\pi$. Along this path the clock then satisfies $(p_1+p_{12}-p_{21})(c_g(u))=\sin(u)+(u-\sin(u))=u$.
For $n=129$ we have $t=t_{86}$. Since \eqref{eq:random-grid} has degree $128$ in $u$, the weight has word degree at most $2\cdot128=256$. The first $259$ terminal levels therefore suffice for all fourteen entries through level three.

\begin{remark}[Binomial Moment Approximants] Let $\mu$ be a probability measure on $[0,L]$. For $1\le j<n$, the integral $\int_{[0,L]}r_{n,t_j}\,\dd\mu$ is the binomial moment approximant of order $n-1$ to the distribution function of $\mu$ at $t_j$, since $\lfloor(n-1)t_j/L\rfloor=j-1$ \cite[proof of Theorem 2, (13)-(14)]{mnatsakanov2008cdf}. After rescaling to $[0,1]$, the grid and endpoint values agree with \cite[Definition 1, (3), and \S III.A-B, (4)]{haenggi2018}. In \eqref{eq:mean-stop} we average the stopping indicator before integrating against $\nu_g$. \hfill $\bdiam$
\end{remark}

\subsubsection{Recovery in Variation with the True Clock} Fix any $u\in[0,L]$. The weight $t\mapsto r_{n,t}(u)$ is affine on each $[t_{i-1},t_i]$ $(1\le i\le n)$, and increasing $j$ from $i-1$ to $i$ in \eqref{eq:random-grid} adds exactly the term with $k=i-1$. Thus the slope of $r_{n,(\cdot)}(u)$ on this interval is given by the kernel
\begin{equation}\label{eq:binomial-weights}
k_n(t,u)\coloneqq\frac{r_{n,t_i}(u)-r_{n,t_{i-1}}(u)}{L/n}=\frac nL\binom{n-1}{i-1}\Big(\frac uL\Big)^{\!i-1}\Big(1-\frac uL\Big)^{\!n-i}\qquad(t_{i-1}<t\le t_i),
\end{equation} 
setting $k_n(0,u)\coloneqq k_n(t_1,u)$. Since $r_{n,0}(u)=0$ and $r_{n,L}(u)=1$, we then have that
\begin{equation}\label{eq:bernstein-operator:aux1}
r_{n,t}(u)=\int_0^t\!k_n(s,u)\,\dd s \qquad\text{and}\qquad k_n(t,u)\ge0 \quad\text{and}\quad \int_0^L\!\!k_n(s,u)\,\dd s=1,
\end{equation}
which shows that $k_n(t,u)\,\dd t$ distributes the increment at $u$ over the target times $t$.\\[-0.5em] 

For $f\in L^1([0,L])$ define $x(t)\coloneqq\int_0^t f(u)\,\dd u$ and $x_n(t)\coloneqq\int_0^L r_{n,t}(u)f(u)\,\dd u$. Then by Fubini we have that
\begin{equation}
x_n(t)=\int_0^t\!(T_nf)(s)\,\dd s \qquad\text{for}\quad (T_nf)(t)\coloneqq\int_0^L\!\!k_n(t,u)f(u)\,\dd u \qquad(n\in\N),
\end{equation}
thus $\dot{x}_n = T_nf$ a.e. Observe that for $t_{i-1}<t\le t_i$ (and also for $t=0$ if $i=1$), the function $[0,1]\ni \beta\mapsto Lk_n(t,L\beta)$ is precisely the $\mathrm{Beta}(i,n+1-i)$ density by \cite[Definition 2.3]{liuwang2026}, whence in particular $\int_0^L k_n(t,u)\,\dd u=1$. Consequently, by \eqref{eq:binomial-weights} the adjoint of $T_n\colon L^1([0,L])\to L^1([0,L])$ is precisely the Bern\-stein-Kantorovich operator $T_n^\ast\colon L^\infty([0,L])\to L^\infty([0,L])$ of order $n-1$, rescaled to $[0,L]$; cf.\ e.g.\ \cite[p.\,103]{altomare2010korovkin}. We now claim that
\begin{equation}\label{eq:bernstein-operator}
\|T_nf\|_{L^1}\le\|f\|_{L^1} \quad\text{and}\quad \Var(x_n-x;[0,L])=\|T_nf-f\|_{L^1}\longrightarrow0 \quad(n\rightarrow\infty).
\end{equation}
And indeed: The contraction property follows via \eqref{eq:bernstein-operator:aux1} by integrating first in $t$. For the $L^1$-convergence, note that since $r_{n,a} = T_n^\ast\chi_a$ with $\chi_a\coloneqq\bmind_{[0,a]}$ for each $0\le a\le L$, and since $\chi_a(u)-\chi_a(t)$ has constant sign when either variable is fixed, then by Fubini
\begin{equation}
\|T_n\chi_a-\chi_a\|_{L^1}=\int_0^L\!\!\!\int_0^L\!\!k_n(t,u)|\chi_a(u)-\chi_a(t)|\,\dd u\,\dd t=\|r_{n,a}-\chi_a\|_{L^1}.
\end{equation}
The last norm is at most $L/(2\sqrt n)$ by \eqref{eq:mean-miss}, as we prove independently below. Hence, and since $\operatorname{span}\{\chi_a:0\le a\le L\}$ is dense in $L^1([0,L])$, the contraction property of $T_n$ gives \eqref{eq:bernstein-operator} as desired.

\begin{remark}[Mean of the Random Lattice Path]
Throughout this remark set $L=1$ in \eqref{eq:binomial-weights}, so that $t_i=i/n$. Let $x\colon[0,1]\to V$ be coordinatewise nondecreasing and parametrized by $\ell^1$-arclength, and set $g=S(x)$. For each $n\ge1$, the construction of \cite[\S1.2 and \S2.1]{chang2017signature} associates to $g^{(n)}$ a random lattice path $X_n$. Let us recall this construction to show that the mean path converges to $x$ in variation: Fix $n\ge1$. Since the measures $\dd x^l$ are nonnegative and $\sum_{l=1}^d\dd x^l(u)=\dd u$, \eqref{eq:sig-simplex-def} gives $g^w\ge0$ for every $w\in[d]^n$ and $\sum_{w\in[d]^n}g^w=1/n!$. Hence we can take $[d]^n$ as sample space and assign to each word $w=w_1\cdots w_n$ the probability $\mathbb P_n(\{w\})=n!\,g^w$. For each such outcome $w$, let then $X_n(\,\cdot\,,w)\colon[0,1]\to V$ be the polygon starting at zero with velocity $e_{w_i}$ on $((i-1)/n,i/n)$, where $w_i$ is the $i$th letter of $w$ ($1\le i\le n$). Its mean $\E[X_n(t)]=n!\sum_{w\in[d]^n}g^w X_n(t,w)$ depends linearly on $g^{(n)}$.

To apply \eqref{eq:bernstein-operator} to the mean polygon, we identify its velocity. For $1\le i\le n$, $j\in[d]$ and $(i-1)/n<t<i/n$,
\begin{equation}
\begin{aligned}
\frac{\dd}{\dd t}\E[X_n^j(t)]=\mathbb P_n(w_i=j)&=n!\!\sum_{\substack{w\in[d]^n:\,w_i=j}}g^w=n!\int_0^1\!\frac{u^{i-1}}{(i-1)!}\frac{(1-u)^{n-i}}{(n-i)!}\,\dd x^j_u\\
&=\int_0^1\!k_n(t,u)\,\dd x^j_u =(T_n\dot x^j)(t),
\end{aligned}
\end{equation}
since fixing $u_i=u$ in \eqref{eq:sig-simplex-def} and summing over all letters except the $i^{\mathrm{th}}$ replaces each $\dd x^{w_l}_{u_l}$, $l\ne i$, by $\dd u_l$. The two factors multiplying $\dd x^j_u$ are the volumes of the simplices of ordered times before and after $u$, respectively. Thus the mean polygon has velocity $T_n\dot x$ almost everywhere. Applying \eqref{eq:bernstein-operator} coordinatewise gives
\begin{equation}
 \Var(\E[X_n]-x;[0,1])
 \le\sum_{j=1}^d\|T_n\dot x^j-\dot x^j\|_{L^1([0,1])}
 \longrightarrow0 .
 \tag*{\bdiam}
\end{equation}
\end{remark}

\subsubsection{Stopping with the Polynomial Clock} Returning to arbitrary $L>0$, let us replace $\tau$ by the polynomial clock $P_n$ of Lemma\ref{lem:explicit-clock}. For $g\in K_L$ the clock $u\mapsto P_n(c_g(u))$ may decrease, whence for fixed $t$ the weight $u\mapsto r_{n,t}(P_n(c_g(u)))$ need no longer be nonincreasing, as required for a random stop in \eqref{eq:mean-stop}. For each fixed $q\in K_L$, however, $P_n(q)\in[0,L]$, and so $t\mapsto r_{n,t}(P_n(q))$ is continuous and nondecreasing from zero to one, and affine on each grid interval.\\[-0.5em]

By \eqref{eq:random-grid} and linear interpolation in $t$, the degree of \eqref{eq:random-grid:aux1} is at most $n-1$. Thus by shuffle and Lemma\ref{lem:explicit-clock},
\begin{equation}\label{eq:cutoff-polynomials:exponential-degree-bound}
\deg(r_{n,t}\circ P_n)\le(n-1)\deg(P_n)\le 2n(n-1)\lceil e^{2n}\rceil\eqqcolon d_n .
\end{equation}
Since $d_1=0$, we can, for $b\in\N_0$ and $t\in[0,L]$, define
\begin{equation}\label{eq:cutoff-polynomials}
j(b)\coloneqq\max\{1\le n\le b+1\mid d_n\le b\} \quad\text{and}\quad R_{b,t}\coloneqq r_{j(b),t}\circ P_{j(b)}\,;
\end{equation}
thus $\deg(R_{b,t})\le b$ and $j(b)\to\infty$ as $b\to\infty$, independently of $g$. The exponential degree bound \eqref{eq:cutoff-polynomials:exponential-degree-bound} gives no rate for the convergence $\Delta_n(g)\to0$. For paths of known unit length, uniform rates can be obtained via a different clock under a common Hölder bound on the tangent, see Section \ref{sec:short-rates}.

\subsection{Proof of Theorem \ref{thm:finite-inverse}}\label{subsec:thm:finite-inverse:pf} We adopt the notation and terminology of Section \ref{subsec:random-stops_to_polynomial-cutoffs}.\\[-0.5em] 

\begingroup\pushQED{\qed}
\noindent\emph{The shaded area.} Write $n=j(b)$, $T=\ell(g)$, $\theta=\theta_n$ and $\lambda(u)=u-\theta(u)$. For the true clock let us first prove the bound on $\|r_{n,t}-\chi_t\|_1$ used in the proof of \eqref{eq:bernstein-operator}. Fix $0\le t\le L$ and let $U\equiv U_J$ be the random time in \eqref{eq:mean-stop}. Comparing $U\wedge T$ with the deterministic stop $t\wedge T$ in \eqref{eq:transport-stops} then gives
\begin{equation}\label{subsec:thm:finite-inverse:pf:aux1} 
\|r_{n,t}(\tau)\nu_g-\nu_{\bar c_g(t)}\|_{\TV} =\E\big|U\wedge T - t\wedge T\big|\le\E|U-t|\,;
\end{equation}
in fact the last expectation is the area between the graphs of $r_{n,t}$ and $\chi_t$ over $[0,L]$. (Figure \ref{fig:one-cutoff}\,(a) shows this area for $n=129$ and $t=2\pi$, where $e_{129}(2\pi)\approx0.3114$.) Indeed, for each fixed $u>0$ the difference $\bmind_{\{u\le U\}}-\bmind_{\{u\le t\}}$ is nonpositive if $u\le t$ and nonnegative otherwise, whence by Fubini and \eqref{eq:random-grid:aux1} we have that
\begin{equation}\label{eq:mean-miss}
e_n(t)\coloneqq\int_0^L\!\big|r_{n,t}(u)-\bmind_{\{u\le t\}}\big|\,\dd u =\E\!\left[\int_0^L\!\big|\bmind_{\{u\le U\}}-\bmind_{\{u\le t\}}\big|\,\dd u\right] =\E|U-t|\le\frac{L}{2\sqrt n}.
\end{equation}
To see the inequality, take $0<i<n$. Differentiating the survival function of $U_i/L$ in \eqref{eq:random-grid} then gives a telescoping sum, whence the $i^{\mathrm{th}}$ order statistic, rescaled to $[0,1]$, has the $\mathrm{Beta}(i,n-i)$ density
\begin{equation}
-\frac{\dd}{\dd v}r_{n,t_i}(Lv)= \frac{(n-1)!}{(i-1)!(n-i-1)!}\,v^{i-1}(1-v)^{n-i-1} \qquad(0<v<1).
\end{equation} 
Hence $\E[U_i]=t_i$ and $\operatorname{Var}(U_i)=t_i(L-t_i)/(n+1)$, also for $U_0=0$ and $U_n=L$. Since $J$ is independent of the sample and $\E[t_J]=t$, conditioning on $J$ gives $\E U=t$ and
\begin{equation}
\operatorname{Var}(U)=\frac{\E[t_J(L-t_J)]}{n+1}+\operatorname{Var}(t_J)=\frac{t(L-t)+n\operatorname{Var}(t_J)}{n+1}\le\frac{L^2}{4n}.
\end{equation}
Indeed, for $t_j\le t\le t_{j+1}$ the interpolation in \eqref{eq:random-grid:aux1} gives
$\operatorname{Var}(t_J)=(t-t_j)(t_{j+1}-t)\le L^2/(4n^2)$. The required estimate \eqref{eq:mean-miss} now follows from Cauchy-Schwarz. 

Next we investigate how much replacing the true clock $\tau$ by $P_n$ increases the $L^1$-error in approximating $\chi_t$.

\noindent
By \eqref{eq:clock-variation}, $\dd\lambda$ is positive of mass $\Delta_n(g)$. Split $\dd u=\dd\theta+\dd\lambda$ on $[0,a]$, for $0\le a\le T$ and note that, as in the proof of Lemma\ref{lem:mass-at-height}, every descent of the clock cancels the corresponding ascent when we integrate against $\dd\theta$. Indeed: For $p\in C([0,L])$ the chain rule for an antiderivative of $p$ and $\theta(0)=0$ gives
\begin{equation}\label{eq:lag-decomposition}
\int_0^a\!p(\theta(u))\,\dd u =\int_0^{\theta(a)}\!\!\!p(s)\,\dd s+\int_0^a\!p(\theta(u))\,\lambda(\dd u).
\end{equation}
Recording each $u\in[0,a]$ at its clock reading $\theta(u)$ thus turns Lebesgue measure on $[0,a]$ into Lebesgue measure on $[0,\theta(a)]$ plus the positive measure $\theta_\#(\dd\lambda|_{[0,a]})$ of mass $\lambda(a)$. Thus $\theta_\#(\dd u|_{[0,a]})-\bmind_{[0,a]}\,\dd s$ is the difference of two positive measures of mass $\lambda(a)$ each and hence has total variation at most $2\lambda(a)$.

Take $p=r_{n,t}$ and $a=T$. Since $p$ is nonincreasing and $\theta(u)\le u$, we have $p(\theta(u))\ge p(u)$ for $0\le u\le T$. Hence and since $0\le p\le1$, the decomposition \eqref{eq:lag-decomposition} gives that
\begin{equation}
\int_0^T\!\!|p(\theta(u))-p(u)|\,\dd u =\int_0^T\!\!p(\theta(u))\,\lambda(\dd u)-\int_{\theta(T)}^T\!\! p(s)\,\dd s \le\Delta_n(g),
\end{equation}
which via \eqref{thm:embedding:eq2} and \eqref{thm:embedding:eq4} implies that
\begin{equation}\label{eq:area-lag}
\begin{aligned}
\|R_{b,t}\nu_g-\nu_{\bar c_g(t)}\|_{\TV}&=\int_0^T\!\!|r_{n,t}(\theta(u))-\bmind_{\{u\le t\}}|\,\dd u \le e_n(t)+\Delta_n(g)\le L/(2\sqrt n)+\Delta_n(g).
\end{aligned}
\end{equation}
Together with \eqref{eq:mean-miss} and $\Delta_n(g)\to0$ this proves \eqref{eq:running-bound}, since $R_{b,t}F\in\mathcal V_{N-1}$ for $F\in\mathcal V_{m-1}$ by the shuffle identity and the error on $F$ is bounded by $\|F\|_\infty$ times this total variation. Taking both suprema in \eqref{eq:running-bound} now proves \ref{thm:finite-inverse:it1}, since the bound in \eqref{eq:area-lag} is independent of $t$ and goes to zero as $n=j(b)\to\infty$. 

In particular for $R_{b,t}=\sum_{|v|\le b}a_v(t)p_v$, testing against $p_we_i^\ast$ gives that, for each $w\in[d]^\ast$ with $|w|<m$,
\begin{equation}\label{eq:recover-each-column}
\left|\sum_{|v|\le b}\!a_v(t)\!\!\!\sum_{u\in v\sha w}\!\!g^{ui}-\bar c_g(t)^{wi}\right| \le\frac{L^{|w|}}{|w|!}E_b(g)
\end{equation}
by the simplex bound on $p_w$. Note that the empty word gives the linear path formula \eqref{eq:intro-linear-path}. Testing all constant unit covectors implies an error of at most $E_b(g)$ in norm, while for $m,d\ge2$ the field $\tfrac12(p_1e_2^\ast-p_2e_1^\ast)$ gives the signed area of the prefix closed by its chord with error at most $LE_b(g)/2$.\\[-0.5em]

\emph{Variation.} The shaded area \eqref{subsec:thm:finite-inverse:pf:aux1} controls positions, while to control velocities we must follow the redistributed mass through the averaging by $k_n$. Extending $f\in L^1([0,T])$ by zero to $[0,L]$, we claim that
\begin{equation}\label{thm:finite-inverse:aux1}
(\Phi_n f)(t)\coloneqq\int_0^T\!\!k_n(t,\theta(u))f(u)\,\dd u
 \qquad\text{satisfies}\qquad \|\Phi_n f-f\|_1\longrightarrow0.
\end{equation}
And indeed: $k_n(\cdot,s)$ is a probability density for every $s$ by \eqref{eq:bernstein-operator:aux1}, so $\Phi_n$ is a contraction by Fubini. For $\chi_a=\bmind_{[0,a]}$, $a\le T$, take $p=k_n(t,\cdot)$ in \eqref{eq:lag-decomposition} and note that this gives, for each $0\leq t \leq L$, that
\begin{equation}
(\Phi_n\chi_a)(t)=(T_n\chi_{\theta(a)})(t)+\int_0^a\!\!k_n(t,\theta(u))\,\lambda(\dd u)\,;
\end{equation}
note that the last term is nonnegative and, by Fubini and \eqref{eq:bernstein-operator:aux1}, its integral over $t\in[0,L]$ equals $\lambda(a)$. By the fact that $T_n$ is a contraction, replacing $\chi_{\theta(a)}$ by $\chi_a$ costs at most an additional $\lambda(a)$ in $L^1$, yielding that
\begin{equation}
 \|\Phi_n\chi_a-\chi_a\|_1\le 2\lambda(a)+\|T_n\chi_a-\chi_a\|_1\longrightarrow0
\end{equation}
by $\lambda(a)\le\Delta_n(g)$ and \eqref{eq:bernstein-operator}. The asserted convergence \eqref{thm:finite-inverse:aux1} now follows by the fact that the span of $\{\chi_a \,|\, a\in[0,T]\}$ is dense in $L^1([0,T])$. 

Putting \eqref{thm:finite-inverse:aux1} to use, note that for $f : [0,T]\ni u\coloneqq F(c_g(u))[\dot z_g(u)]$, Fubini and \eqref{eq:exact-stopping} yield
\begin{equation}
I_g(R_{b,t}F)-I_{\bar c_g(t)}(F)=\int_0^t(\Phi_n f-f)(s)\,\dd s, 
\end{equation}
with the variation of the LHS being precisely $\|\Phi_n f-f\|_1$. By \eqref{thm:finite-inverse:aux1} this proves \ref{thm:finite-inverse:it2}. 

Using $F=e_i^\ast$ for $i\in[d]$ gives $\Var(z_{g,b}-\bar z_g;[0,L])\to0$. If $m\to\infty$, then for each fixed $k\ge1$ the finitely many fields $p_we_i^\ast$ with $|w|=k-1$ and $i\in[d]$ eventually belong to $\mathcal V_{m-1}$, whence applying the same argument to these fields implies convergence in variation of the approximants in \eqref{eq:recover-each-column} to the $k^{\mathrm{th}}$ running level.\\[-0.5em]

\emph{Inexact observations.} Since the map $a\mapsto z_a$ is linear by \eqref{eq:observed-path}, taking $a=I_{g,N}$ in \eqref{eq:observed-path} gives $z_{I_{g,N}}=z_{g,b}$ by \eqref{eq:intro-restricted-functional}. For $0=t_0<\cdots<t_k=L$ put $D_j=R_{b,t_j}-R_{b,t_{j-1}}$. Since $D_j\ge0$ and $\sum_jD_j=1$, we have that
\begin{equation}
\sum_j\lambda_j(z_a(t_j)-z_a(t_{j-1}))=a\big(\textstyle{\sum_j}D_j\lambda_j\big)\le\|a\|
\end{equation}
for unit covectors $\lambda_j$. The field in parentheses has supremum norm at most one on $K_L$, and choosing $\lambda_j$ to attain the norm of the $j^{\mathrm{th}}$ increment and taking the supremum over partitions gives $\Var(z_a)\le\|a\|$, while $R_{b,L}=1$ gives the observed displacement exactly. Finally, linearity implies
\begin{equation}\label{eq:recovery-noise}
|\Var(z_{a_N})-\ell(g)|\le\Var(z_{a_N}-\bar z_g) \le\|a_N-I_{g,N}\|+\Var(z_{g,b}-\bar z_g),
\end{equation}
which proves \ref{thm:finite-inverse:it3} via the preceding bound used at $a=a_N-I_{g,N}$.

If $m\to\infty$, we can choose $F_m\in\mathcal V_{m-1}$ with $\|F_m-F\|_\infty\to0$, as the spaces $\mathcal V_{m-1}$ increase and have dense union in $C(K_L;V^\ast)$ (cf.\ the proof of Lemma\ref{lem:clock-lag}). Using signed copies of $F_m$ in the same partition argument, and then $\sum_j D_j=1$ and $\|I_g\|\le L$ for the field error, gives that
\begin{equation}
\Var\big(t\mapsto a_N(R_{b,t}F_m)-I_g(R_{b,t}F)\big)\le\|a_N-I_{g,N}\|\|F_m\|_\infty+L\|F_m-F\|_\infty .
\end{equation}
Hence by \ref{thm:finite-inverse:it2}, $t\mapsto a_N(R_{b,t}F_m)$ converges in variation to $t\mapsto I_{\bar c_g(t)}(F)$ under the hypothesis of \ref{thm:finite-inverse:it3}.
\popQED\endgroup

\subsection{Position and Signed Area}\label{sec:posArea}
The third level $N=3$ already distinguishes the two paths in Figure \ref{fig:stopping-pair}, since $S(x)^{122}=2$ and $S(y)^{122}=-2$. For $z\in\{x,y\}$ and $0\le s\le7$, we approximate both $z(s)$ and $A_z(s)$ (the Lévy area of $z$) by replacing the cutoff $\bmind_{\{u\le s\}}$ in the two integrals
\begin{equation}
z(s)=\int_0^7\!\bmind_{\{u\le s\}}\,\dd z_u \qquad\text{and}\qquad
A_z(s)=\tfrac12\int_0^7\!\bmind_{\{u\le s\}}\bigl(z_u^1\,\dd z_u^2-z_u^2\,\dd z_u^1\bigr)
\end{equation}
by the same polynomial in $u^2$. Writing $R$ for the (word-)polynomial approximant of this cutoff, we approximate $z^i(s)$ by $I_{S(z)}(R e_i^\ast)$ for $i=1,2$ and $A_z(s)$ by $I_{S(z)}\bigl(R\,\tfrac12(p_1e_2^\ast-p_2e_1^\ast)\bigr)$. At $s=5$, for instance, $A_x(5)=2$ and $A_y(5)=-2$, while the signed areas of the full paths vanish, $A_x(7)=A_y(7)=0$.

To construct $R$, we write $\bmind_{\{u\le s\}}=\bmind_{\{u^2\le s^2\}}$ and use the fact that on both $x$ and $y$ the square $u^2$ is given by the same word polynomial in the running signature: with the word polynomial
\begin{equation}\label{eq:figure-clock}
Q(q)\coloneqq 2(q^2+q^{11}+q^{22})-\tfrac12q^{121}-2q^{1212}-11q^{1221}-9q^{2121},
\end{equation}
then $Q(P_x(u))=Q(P_y(u))=u^2$ for $0\le u\le7$.\footnote{To see this, write $(v_1,\ldots,v_7)\coloneqq(e_1,e_2,-e_1,e_2,-e_1,e_2,e_1)$ for the successive increments of $x$. Then $P_x(j+t)=P_x(j)\exp(tv_{j+1})$ for $0\le j<7$ and $0\le t\le1$ by \eqref{eq:chen}, and substitution in \eqref{eq:figure-clock} yields $Q(P_x(j+t))=Q(P_x(j))+2jt+t^2$. 

Indeed: Since each edge is parallel to a coordinate axis, only $11$ and $22$ contribute to the quadratic term $t^2$, and the coefficients of $t$ for $j=0,\ldots,6$ are $0,2,\ldots,12$, respectively. Thus $Q(P_x(u))=u^2$ by induction from $Q(\one)=0$. The same holds for $y$ by reflection, since each word in $Q$ contains an even number of ones.} Thus for $s\in[0,7]$ we can choose the polynomial approximant $R$ of $\bmind_{\{Q\le s^2\}}$ as a polynomial in $Q$, and to distinguish this choice from \eqref{eq:cutoff-polynomials} write $r^{\rm fig}_{N,s}(u)\coloneqq R(P_z(u))$. For $r\in\N$ set $k=2(r-1)$ and $N=4k+2$. To obtain a polynomial in $u^2$, we write $u=7|\cos(\theta/2)|$ and average the resulting even periodic indicator over shifts of $\theta$ using a Jackson kernel \cite[\S1.2.4]{temlyakov2018}. In Figure \ref{fig:stopping-pair} we take
\begin{equation}
r^{\rm fig}_{N,s}(u)=\mathbb P(7|\cos((\theta+\xi)/2)|\le s) \qquad\text{and}\qquad
\frac{1+\cos(\theta)}{2}=\frac{Q(P_z(u))}{49}=\frac{u^2}{49},
\end{equation}
where $0\le\theta\le\pi$ and $\xi$ is a $[-\pi,\pi]$-valued random variable with density proportional to $|\sum_{j=0}^{r-1}e^{ijv}|^4$, resulting in a Jackson kernel that is even and has trigonometric degree $k$. The convolution of this kernel with $\theta\mapsto\bmind_{\{7|\cos(\theta/2)|\le s\}}$ is therefore an even trigonometric polynomial of degree at most $k$, hence a polynomial of degree at most $k$ in $\cos(\theta)$. Since $\cos(\theta)=2Q(P_z(u))/49-1$, we can take $R$ of degree at most $k$ in $Q$ and hence of word degree at most $4k$. Thus by \eqref{eq:shuffle} the first $4k+1$ terminal levels suffice for recovery of position and the first $4k+2$ for recovery of signed area.\\[-0.5em]

Since $\theta\mapsto7|\cos(\theta/2)|$ is $7/2$-Lipschitz, translation by $\xi$ can change the indicator only if $|u-s|\le7|\xi|/2$, whence by Fubini the shaded area in Figure \ref{fig:stopping-pair} satisfies
\begin{equation}
\sup_{0\le s\le7}\int_0^7\!|r^{\rm fig}_{N,s}(u)-\bmind_{\{u\le s\}}|\,\dd u
 \le 7\E|\xi|=O(1/r),
\end{equation}
where for the last estimate we refer to \cite[proof of Theorem I]{jackson1912} and \cite[\S1.2.4, (1.2.16)-(1.2.19)]{temlyakov2018}.\footnote{Indeed, by the sine quotient the geometric sum has modulus at most $\min(r,\pi/|v|)$ for $0<|v|\le\pi$ and at least $2r/\pi$ for $|v|\le1/r$. Its fourth power thus has integral at least a constant times $r^3$ and first absolute moment $O(r^2)$ before normalization. Since the fields above are bounded on $K_7$, both approximations converge uniformly in $s$.}\\[-0.5em]

For comparison, take $L=7$ and $N=2$. Then $\xi$ is uniform on $[-\pi,\pi]$, whence $r^{\rm fig}_{2,s}(u)=(2/\pi)\arcsin(s/7)$, while \eqref{eq:cutoff-polynomials} gives $R_{0,s}=s/7$. Both approximations trace the chord from $(0,0)$ to $(0,3)$, and at $s=5$ their respective heights are approximately $1.52$ and $2.14$. 

\begin{remark}[Three Random Stops]
Consider the three stops $U$ from the beginning of Section \ref{sec:weights}. Figure \ref{fig:four-weights}\,(a)-(c) shows the three weights for $x$. We choose either endpoint with equal probability, stop at $7/2$, or stop uniformly on $[0,7]$; in each case, $U$ and $7-U$ have the same law. Since $z(u)+z(7-u)=(0,3)$ for $z=x,y$, we have $\E U=7/2$ and $\E z(U)=(0,3/2)$ in all three cases. Since the signed area $A_x$ is affine on each edge of $x$, with successive vertex values $0,0,\tfrac12,1,1,2,\tfrac32,0$, we then find that
\begin{equation}
\E[A_x(U)]=
 \begin{cases}
  0 & \text{for the fair choice of endpoints},\\
  1 & \text{for the stop at }7/2,\\
  \tfrac{6}{7} & \text{for the uniform stop}.
 \end{cases}
\end{equation}
Indeed, for the uniform stop, $\tfrac17\int_0^7 A_x(u)\,\dd u=\tfrac1{14}\sum_{j=0}^6(A_x(j)+A_x(j+1))$. Reflection gives $A_y=-A_x$. \hfill $\bdiam$
\end{remark}

\begin{remark}[Stopping a Shuffle]
If time is recorded as an extra coordinate, we can read each mean stopped column in \eqref{eq:mean-stop} at a grid point from a single level of the augmented signature. For $L>0$ and $g\in K_L$ set
\begin{equation}
\hat{g}\coloneqq S\big([0,L]\ni u\mapsto(u,\bar z_g(u))\big),
\end{equation}
so that time continues to run after $\ell(g)$ while the spatial path remains constant.

Fix $n\ge1$, $0\le j\le n$, $w\in[d]^\ast$ and $i\in[d]$. In the shuffle of $wi$ with $0^{n-1}$, let $D_j$ consist of the terms with fewer than $j$ time letters before the last spatial letter $i$, counted with multiplicity. Then for $t_j=jL/n$,
\begin{equation}\label{eq:time-shuffle}
\frac{\sum_{v\in D_j}\hat g^v}{\hat g^{0^{n-1}}}=\int_0^L\!\!r_{n,t_j}(u)p_w(\bar c_g(u))\,\dd\bar z_g^i(u) =\E\big[\bar c_g(U_j)^{wi}\big].
\end{equation}
Indeed: Fix the time $u$ of $i$ and the number $a$ of time letters preceding it, then summing over their interleavings with $w$ gives the product of the two iterated integrals on $[0,u]$ by \eqref{eq:shuffle}. The remaining $n-1-a$ time letters lie in $[u,L]$. Thus by Fubini the factor multiplying $\dd\bar z_g^i(u)$ is $p_w(\bar c_g(u))\,\frac{u^a}{a!}\,\frac{(L-u)^{n-1-a}}{(n-1-a)!}$, 
cf.\ \cite[Proposition\,2.2]{liuwang2026}. Dividing by $\hat g^{0^{n-1}}=L^{n-1}/(n-1)!$ and summing over $0\le a<j$ gives the first equality in \eqref{eq:time-shuffle} by \eqref{eq:random-grid}, while the second follows from \eqref{eq:mean-stop}. The numerator in \eqref{eq:time-shuffle} uses only level $n+|w|$, and for $n=2$ and $j=1$ the stop $U_1$ is uniform on $[0,L]$. Taking $w=\emptyset$ and integrating by parts gives $\frac1L\int_0^L\!\bar z_g^i(u)\,\dd u =\frac{\hat g^{i0}}L=g^i-\frac{S^+(g)^{0i}}L$, 
since $\dd\bar z_g^i$ vanishes beyond $\ell(g)$. For either path $z= x,y$ in Figure \ref{fig:stopping-pair}, taking $L=7$, $g=S(z)$ and $wi=12,21$ gives $\E[A_z(U_1)]=(\hat g^{120}-\hat g^{210})/14$. \hfill $\bdiam$
\end{remark}

\noindent
In \eqref{eq:time-shuffle} we approximate a stop at $jL/n$ by counting the time letters that precede the last spatial letter. The observed signature $g$, however, contains only spatial letters. This prompts the question whether the relative position of a marked letter in a spatial word can tell us what fraction of the path has been traversed.\\[-0.5em]

Consider, for instance, the work of $p_1e_2^\ast$ along $z_g$. To express the total work $g^{12}$ as a scalar coefficient, we shuffle $12$ with each word $v$ of length $n-2$, for each $n\ge2$. By \eqref{eq:shuffle} the resulting sums $g^{12}g^v$ then form the tensor $g^{12}g^{(n-2)}$. To estimate the work up to arclength $\ell(g)m/n$ $(0\le m\le n)$, we retain only those shuffles in which both letters of $12$ occur among the first $m$ positions. The array of partial sums are then no longer a multiple of $g^{(n-2)}$ in general, so we take the closest such multiple in Euclidean norm. For each fixed $g\ne\one$ its coefficient is unique for all sufficiently large $n$ by Corollary\,\ref{cor:length-limit}. Since the spatial differentials are signed, the order statistic argument no longer justifies this stopping rule. In Section\,\ref{sec:two-main} we nevertheless show that the coefficient approximates $c_g(\ell(g)m/n)^{12}$ with an error tending to zero uniformly in $0\le m\le n$ as $n\to\infty$.

\subsection{Can Two Levels Suffice?}\label{sec:two-main}
In order to recover position by the construction at the end of Section \ref{sec:posArea}, we replace $p_1e_2^\ast$ by the constant field $e_j^\ast$, which corresponds to replacing the word $12$ by $j$ and leads us to shuffle $j$ with each word of length $n-1$. Increasing the number of admissible positions from $i-1$ to $i$ adds precisely the terms $g^{ujw}$ with $|u|=i-1$ and $|w|=n-i$, and projecting this increment onto the line spanned by $g^{(n-1)}\ne0$ and dividing the resulting coefficient by the grid spacing $1/n$ gives the slope $v_n(i) \equiv(v_n(i)^1, \ldots, v_n(i)^d)$ of the linear interpolant on $J_{n,i}=((i-1)/n,i/n]$, namely
\begin{equation}\label{eq:slot-insert}
v_n(i)^j=n\,\frac{\sum_{|u|=i-1,\,|w|=n-i}g^{uw}g^{ujw}}{\|g^{(n-1)}\|^2} \qquad(1\le i\le n,\ 1\le j\le d).
\end{equation}
Fix $i$ and apply the construction of Figure \ref{fig:extremal-words}\,(a) to each coordinate word $uw$ with $|u|=i-1$ and $|w|=n-i$ and $g^{uw}\ne0$; its $i^{\mathrm{th}}$ increment is $(g^{ujw}/g^{uw})_{j=1}^d$, and by \eqref{eq:slot-insert} the weighted mean of these increments is $v_n(i)/n$ with weights $(g^{uw})^2/\|g^{(n-1)}\|^2$. Equivalently, let $B_i\colon V\to V^{\otimes n}$ insert $h$ at position $i$ in $g^{(n-1)}$, so that $(B_i h)^{ujw}=g^{uw}h^j$. Since $B_i^\ast B_i=\|g^{(n-1)}\|^2\id$, the vector $v_n(i)$ uniquely minimizes $\|B_i h-ng^{(n)}\|^2$ over $h\in V$. This is the rule and grid of \cite[Proposition 6 $\&$ Algorithm 1]{fermanian2024insertion}. The following result shows that the same two consecutive levels suffice to recover both the path at constant speed as well as its length as $n\to\infty$.

\begin{theorem}[Recovery from Two Consecutive Levels]\label{th:two}
Let $g\in G\setminus\{\one\}$ and $T\coloneqq\ell(g)$, and endow the tensor powers of $V$ with their Euclidean norms. For all sufficiently large $n$ let $x_n\colon[0,1]\to V$ be the polygon starting at zero with slope $v_n(i)$ given by \eqref{eq:slot-insert} on each $J_{n,i}$, $1\le i\le n$. Then, along the full sequence as $n\to\infty$,
\begin{equation}\label{eq:two-levels}
n\,\frac{\|g^{(n)}\|}{\|g^{(n-1)}\|}\longrightarrow T \qquad\text{and}\qquad
\|\dot x_n-T\dot z_g(T\,\cdot\,)\|_{L^2(0,1;V)}\longrightarrow0.
\end{equation}
In particular, $x_n$ converges to $t\mapsto z_g(Tt)$ in variation on $[0,1]$. All of these conclusions remain valid if in \eqref{eq:slot-insert} and in the ratio in \eqref{eq:two-levels} we replace $g^{(n-1)}$ and $g^{(n)}$ by tensors $T_{n,k}\in V^{\otimes k}$ for $k\in\{n-1, n\}$ such that $\max_{k\in\{n-1,n\}}\|T_{n,k}-g^{(k)}\|/\|g^{(k)}\|\to0$. Neither reconstruction requires an a priori bound on $T$.
\end{theorem}

The use of insertion into normalized signature tensors to recover paths goes back to \cite[Definition 4.2.3 and p.\,108]{chang2018thesis} and \cite[Definition 3.3]{chang2019insertion}. See \cite[Algorithm 2]{fermanian2021thesis} for the increments and \cite[Theorem 2 and Remark 1]{fermanian2024insertion} for a projective-norm bound at prescribed positions of certain polygons at some order in a window about $n$. For $C^3$-paths in arclength the ratio follows from \cite[Theorem 8]{hambly2010uniqueness}; the root limit alone does not imply it.

\begin{proof}
We can assume $T=1$ without loss of generality, since dilation scales the ratio and slopes linearly. Denote $H_n\coloneqq(\mathbb C^d)^{\otimes n}$, with $H_0\coloneqq\mathbb C$, $b_n\coloneqq n!\|g^{(n)}\|$ and $\psi_n\coloneqq g^{(n)}/\|g^{(n)}\|$. Corollary \ref{cor:length-limit} guarantees that, eventually, $b_n>0$ and $\log(b_n)\in o(n)$. Let us begin by clarifying why relative position measures arclength. 

To recover integration against $\tau_\#\nu_g=\dd z_g$ as in \eqref{rem:sigclock:eq1}, we apply the insertion construction of \eqref{eq:insert-time} to all words $u\in[d]^m$ at once. For $m$ sufficiently large, we for this collect the resulting numerators as the coordinates of a tensor in $H_m$ and divide these coordinates by the common factor $\|g^{(m)}\|$.

More precisely, recall that $\mathcal T_k$ denotes the space of timed tests of degree $k$ defined just before \eqref{eq:timed-tests}, and let $fw\in\mathcal T_k$ with $w=w_1\cdots w_k$ and put $n=m+k$. Then for $I\coloneqq(i_1<\cdots<i_k)\subseteq[n]$ let the map $C_I(w) : H_n\to H_m$ contract the slots $i_a$ against $w_a$ while leaving the remaining factors in order; its adjoint inserts the corresponding vectors. Since $i_a-a$ letters of $u$ come before $w_a$, the respective insertion times are $t_I\coloneqq((i_a-a+1)/(m+1))_{a=1}^k$, with ties treated as in \eqref{eq:insert-time}. Write $(n)_k\coloneqq n!/m!$ and define
\begin{equation}
D_n(fw)\coloneqq\frac{1}{(n)_k}\sum_{|I|=k}f(t_I)C_I(w) \qquad\text{and}\qquad
E_m(fw)\coloneqq\frac{\sum_{|I|=k}f(t_I)C_I(w)g^{(n)}}{\|g^{(m)}\|}=\frac{b_n}{b_m}D_n(fw)\psi_n,
\end{equation}
and note that both these maps extend linearly to $\mathcal T_k$. Since the range of $E_m$ lies in $H_m$ for every $k$, we in fact obtain a linear map $E_m\colon\mathcal T\to H_m$ such that, for $P\in\mathcal T$ and every word $v$ of constant weight one,
\begin{equation}
E_m(1)=\psi_m \quad\text{and}\quad E_m(P\sha v)=g^v E_m(P).
\end{equation}
Indeed: For $P=fw$ fix a shuffle of $u$ and $w$ and note that inserting the letters of $v$ leaves the positions of $w$ relative to $u$ unchanged, hence also the weight $f(t_I)$. Summing over these insertions gives the factor $g^v$ by \eqref{eq:shuffle}, exactly as after \eqref{eq:insert-time}, which shows that $E_m$ vanishes on the ideal $\mathcal I$ defined in the proof of Theorem\,\ref{th:wordimage}.

For fixed timed tests $P,Q$ of degrees $k,l$, respectively, we have in operator norm that
\begin{equation}\label{eq:deletion-rules}
D_{n-l}(P)D_n(Q)=D_n(P\sha Q)+O(n^{-1}) \quad\text{and}\quad
D_{n+k}(P)D_{n+k}(P)^\ast=D_n(P)^\ast D_n(P)+O(n^{-1});
\end{equation}
two deletions choose disjoint sets of slots, equivalently their union and a shuffle, with $(n)_l(n-l)_k=(n)_{k+l}$. The second identity follows by expanding in pairs of elementary tests and conjugating the inserted weight. To match each term on the right, align the $n-k$ surviving factors of input and output. Then in each gap, including the ends, put the deleted factors followed by the inserted vectors, keeping each list in order; this list of length $n+k$ then gives the same map with insertion first. Erasing either set of marks recovers the marked input or output, so the matching is injective. Only $\binom{n+k}k^2-\binom nk^2=O(n^{2k-1})$ many terms are missed.

In either comparison with $r$ marks, ranks change by $O(1)$ and times by $O(1/n)$. Only $O(n^{r-1})$ weights can change, since fixing the other marks leaves $O(1)$ slots near each partition cut. All summands before normalization are bounded in norm and both prefactors are $n^{-r}(1+O(1/n))$. This proves \eqref{eq:deletion-rules}. Replacing $t_I$ by $I/n$ likewise costs $O(1/n)$ in $D_n$. For single slots see \cite[Lemmas 3.2-3.3, on admissible slots]{shibayama2021equivalence}.

Next for $|w|=k\ge1$, take $P=1$ and $v=w$ in the identity for $E_m$. Then
\begin{equation}\label{eq:delete-constant}
D_n(w)\psi_n=g^w r_n\psi_{n-k} \quad\text{and}\quad r_n=b_{n-k}/b_n,
\end{equation}
and if $g^w\ne0$ define $L_n\coloneqq D_n(w)/g^w$. Pairing \eqref{eq:delete-constant} at $n+k$ with $\psi_n$ and using \eqref{eq:deletion-rules} then gives
\begin{equation}
r_{n+k}^2\le\|L_{n+k}^\ast\psi_n\|^2=\|L_n\psi_n\|^2+O(n^{-1})\le r_n^2+C/n .
\end{equation}
For $1\le j\le q=\lfloor\varepsilon n\rfloor$ with $0<\varepsilon<1/(2k)$, summing at indices $\ge n/2$ gives $r_{n+jk}^2\le r_n^2+2C\varepsilon$ and $r_{n-jk}^2\ge r_n^2-2C\varepsilon$. Noting that both geometric means over $j$ converge to one since their products telescope to $(b_n/b_{n+qk})^2$ and $(b_{n-(q+1)k}/b_{n-k})^2$ and $\log(b_n)\in o(n)$, we can conclude that $\limsup_n|r_n^2-1|\le2C\varepsilon$; letting $\varepsilon\downarrow0$ gives $r_n\rightarrow1$. Dividing the ratios for consecutive nonzero degrees $k,k+1$ (Corollary \ref{cor:length-limit}) allows us to get $b_{n-k}/b_{n-k-1}\to1$ even for loops. 

We now use the ratio limit just proved to show that, up to an error going to zero in norm, $E_m(P)$ is $\psi_m$ multiplied by the integral of the timed test $P$ along $z_g$. Since for unit letters, $C_I(w)^\ast$ inserts unit vectors and is therefore an isometry for the Euclidean tensor norms (cf.\ the identity just before \eqref{eq:adjacent-pairs}), we have $\|C_I(w)\|=\|C_I(w)^\ast\|=1$ and, hence, $\limsup_n\|D_n(fw)\|\le\int_{\Delta_k}|f|$ by Riemann summation. Further, since $b_{m+k}/b_m\to1$ and $E_m(\mathcal I)=0$, taking the infimum over representations and then over the ideal gives, for the completed quotient of Theorem \ref{th:wordimage},
\begin{equation}
a(P)\coloneqq\limsup_m\|E_m(P)\|\,\le\,\inf_{R\in\mathcal I}\|P+R\|_{\mathcal T}=\|\pi P\|_A
\end{equation}
(recalling from said proof that $A$ is the completion of $\mathcal T/\overline{\mathcal I}$ in the quotient norm and $\pi\colon\mathcal T\to A$ is the canonical map).
Every character of $A$ pulls back to a solution of \eqref{eq:timed-tests}, and this solution is unique by \eqref{eq:time-measure} and \eqref{eq:time-agreement} since $T(g)=1$. By shuffle and unit speed this solution is $\chi_g(fw)=\int_{\Delta_k}fU_w$, where $U_w(t)=\prod_a w_a[\dot z_g(t_a)]$.

We now use uniqueness of the character to sharpen the bound $a(P)\le\|\pi P\|_A$ to $a(P)\le|\chi_g(P)|$ for homogeneous $P$. For $P\in\mathcal T_k$ set $\xi\coloneqq D_n(P)\psi_n$, so $a(P)=\limsup_n\|\xi\|$ since $b_n/b_{n-k}\to1$. Applying Cauchy-Schwarz first, then the second rule of \eqref{eq:deletion-rules} at $n-k$ and then the first at $n$, we obtain that
\begin{equation}
\|\xi\|^4 =|\langle\psi_n,D_n(P)^\ast\xi\rangle|^2\le\|D_n(P)^\ast\xi\|^2 =\|D_{n-k}(P)\xi\|^2+o(1) =\|D_n(P\sha P)\psi_n\|^2+o(1)
\end{equation}
and, thus, $a(P)^2\le a(P\sha P)$. Iterating the above for $p=2^j$ gives $a(P)\le\|(\pi P)^p\|_A^{1/p}\to|\chi_g(P)|$ by the spectral radius formula \cite[Theorems\,2.6\,(b) and 3.1\,(2)-(3)]{williams2018spectral}.

To centre $P$ while preserving homogeneity, we can choose untimed words $v,w$ of lengths $l,l+k$ with $g^vg^w\ne0$ by Corollary \ref{cor:length-limit}. Then the polynomial $Q\coloneqq(P\sha v)/g^v-\chi_g(P)w/g^w$ is homogeneous of degree $l+k$ and $\chi_g(Q)=0$, whence $\|E_m(Q)\|\to0$. Moreover, since $E_m(Q)=E_m(P)-\chi_g(P)\psi_m$ by the identity for untimed words, we get from its linearity across degrees that
\begin{equation}\label{eq:timed-deletion}
\|E_m(P)-\chi_g(P)\psi_m\|\longrightarrow0\qquad(P\in\mathcal T).
\end{equation}

Finally, we can now pass from the weighted averages in \eqref{eq:timed-deletion} to an $L^2$ estimate for the individual contractions. For $w\in[d]^k$ and $t\in\Delta_k$ set $R_{n,w}(t)\coloneqq C_{\lceil nt\rceil}(w)\psi_n$, where ceilings are taken coordinatewise and we set $R_{n,w}(t)\coloneqq 0$ on repeated indices. By \eqref{eq:timed-deletion} with $m=n-k$, we have $\int_{\Delta_k} fR_{n,w}=(\int_{\Delta_k}\!fU_w)\psi_{n-k}+o(1)$ for step functions $f$. Indeed, $t_I=I/n+O(1/n)$ and $(n)_k\sim n^k$ and the cells meeting partition cuts or diagonals have total volume $O(1/n)$. Since both densities have norm at most one, the formula extends by density to all $f\in L^1(\Delta_k)$. 

Take now $f=U_w$, pair it with $\psi_{n-k}$ and sum over $w\in[d]^k$. The integrated inner product then goes to $\int_{\Delta_k}\sum_w U_w^2=1/k!$ by unit speed, and from an expansion in the marked slots we see that $\sum_w\|R_{n,w}\|^2$ is one for distinct indices and zero otherwise. Thus $\int_{\Delta_k}\sum_w\|R_{n,w}\|^2\to1/k!$ as well, since those cells whose indices repeat have total volume $O(1/n)$. Expanding the square now implies that
\begin{equation}\label{eq:individual-slots}
\sum_{w\in[d]^k}\|R_{n,w}-U_w\psi_{n-k}\|_{L^2(\Delta_k)}^2\longrightarrow0 \quad(n\rightarrow\infty).
\end{equation}
For $k=1$ and $t\in J_{n,i}$ we have $v_n(i)^j=(b_n/b_{n-1})\langle\psi_{n-1},R_{n,j}(t)\rangle$, where the pairing is as in \eqref{eq:adjacent-pairs} at every slot. Thus \eqref{eq:individual-slots} and the ratio limit give \eqref{eq:two-levels} and, hence, the desired convergence in variation by Cauchy-Schwarz. Relative errors in $o(1)$ change the ratio and both unit tensors by $o(1)$, hence also the slopes uniformly in $i$, since each single-slot contraction has norm one ($\|C_{\{i\}}(j)\|=1$ for every $i,j$) as observed above.
\end{proof}

\begin{figure}[!ht]
\centering
\includegraphics[width=\linewidth]{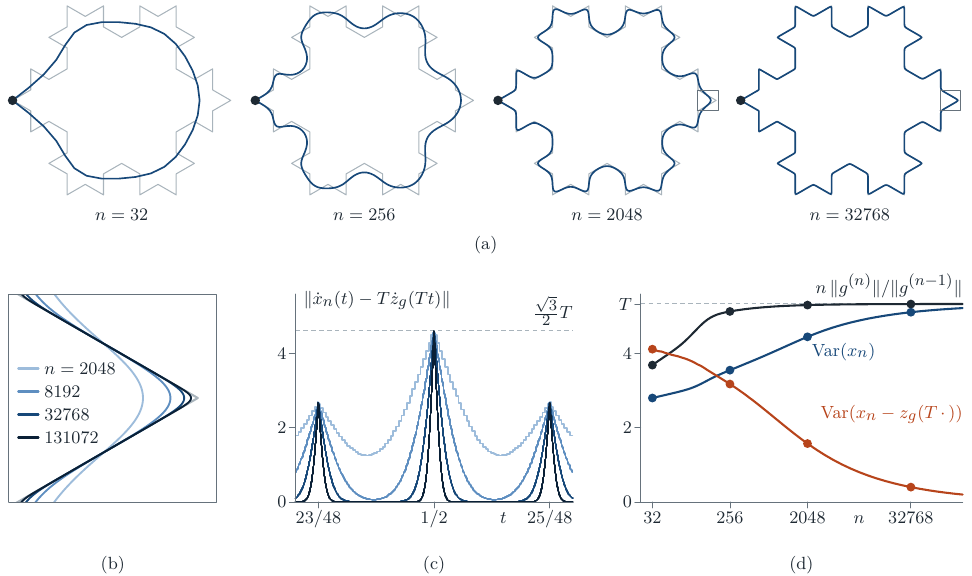}
\caption[Recovering the length and corners of a snowflake]{\small\itshape
Recovering the length and corners of a snowflake.
\emph{(a)} The grey path $z_g$ starts at the dot and has $48$ edges of total length $T=16/3$.
The blue polygons $x_n$ use levels $n-1$ and $n$ of $g$ as in Theorem~\ref{th:two}.
\emph{(b)} The framed tip, enlarged tenfold.
From $n=2048$ to $n=131072$ the position error at $t=1/2$ falls from $0.0290$ to $0.0036$.
\emph{(c)} For the four values of $n$ in \emph{(b)}, the peak in the velocity error near the tip narrows but stays close to half the jump in velocity, $\sqrt3\,T/2$ (dashed).
\emph{(d)} The ratio in \eqref{eq:two-levels} (black) is within $4\%$ of $T$ at $n=256$.
The polygon length (blue) is still more than $4\%$ short at $n=32768$.
The variation of $x_n-z_g(T\,\cdot\,)$ (red) is the integral of the velocity error over $[0,1]$ and tends to zero by Theorem~\ref{th:two}.
Dots mark the values of $n$ in \emph{(a)}.}
\label{fig:two-levels}
\end{figure}

Figure \ref{fig:two-levels} compares the length estimate in \eqref{eq:two-levels} with the length of its reconstructed polygon. (At a corner the velocity error can remain large on a shrinking interval, even as its $L^2$ norm tends to zero.)\\[-0.5em]

\noindent
We now return to the partial shuffle sums of Section\,\ref{sec:posArea}. For any fixed word $w=vi\in[d]^k$, $k\ge1$, we will recover the running coordinate $c_g(Ts)^w$ from levels $n-k$ and $n$ alone, where $T=\ell(g)>0$ and $0\le s\le1$.\\[-0.5em]

For $I\subseteq[n]$ of cardinality $k$, the $u$-coordinate of $C_I(w)g^{(n)}$ is the signature coordinate obtained by placing $w$ in the slots $I$ and $u\in[d]^{n-k}$ in the remaining slots, both in order. To keep only those shuffles in which $w$ falls among the first $j$ slots, define $H_{n,w} : [0,1]\rightarrow V^{\otimes(n-k)}$ by linear interpolation of
\begin{equation}\label{eq:local-shuffle}
H_{n,w}(j/n)\coloneqq\frac{1}{\|g^{(n-k)}\|}\sum_{\substack{I\subseteq[j] : |I|=k}}\!\!\!C_I(w)g^{(n)} \qquad(0\le j\le n).
\end{equation}
Here and below, $n$ is sufficiently large for the denominator to be nonzero (Corollary \ref{cor:length-limit}). For each $s\in[0,1]$, we pair $H_{n,w}(s)$ with $\psi_{n-k}=g^{(n-k)}/\|g^{(n-k)}\|$ by taking their Euclidean inner product, which at $s=j/n$ gives precisely the least-squares coefficient of Section\,\ref{sec:posArea}. At $j=n$ the shuffle identity gives $H_{n,w}(1)=g^w\psi_{n-k}$.\\[-0.5em]

To control the error at intermediate times, set $U_w(t)\coloneqq\prod_{a=1}^k\dot z_g^{w_a}(Tt_a)$ for $t\in\Delta_k$. By dilation, \eqref{eq:individual-slots} holds with this choice of $U_w$, since dilation leaves the unit tensors $\psi_n$ unchanged. To express the sum in \eqref{eq:local-shuffle} as an integral of $R_{n,w}$, we use the factor
\begin{equation}
\alpha_n\coloneqq n^k\frac{\|g^{(n)}\|}{\|g^{(n-k)}\|}\longrightarrow T^k \qquad(n\rightarrow\infty),
\end{equation}
where the limit follows by multiplying $k$ consecutive ratios in \eqref{eq:two-levels} and using $(n)_k\sim n^k$. Indeed, for $I=(i_1<\cdots<i_k)\subseteq[n]$ the box $B_I\coloneqq J_{n,i_1}\times\cdots\times J_{n,i_k}$ has volume $n^{-k}$ and $R_{n,w}=C_I(w)\psi_n$ on $B_I$, thus
\begin{equation}
\alpha_n\!\int_{B_I}\!R_{n,w}(t)\,\dd t =\alpha_n n^{-k}C_I(w)\psi_n =\frac{C_I(w)g^{(n)}}{\|g^{(n-k)}\|}.
\end{equation}
At $s=j/n$ the condition $t_k\le s$ selects precisely the boxes with $i_k\le j$, and between grid points it gives linear interpolation. Hence, rescaling arclength by $T$ in \eqref{eq:sig-simplex-def} and using \eqref{eq:exact-stopping}, we obtain that
\begin{equation}
H_{n,w}(s)=\alpha_n\!\int_{\Delta_k\cap\{t_k\le s\}}\!R_{n,w}(t)\,\dd t \quad\text{and}\quad 
c_g(Ts)^w=T^k\!\int_{\Delta_k\cap\{t_k\le s\}}\!U_w(t)\,\dd t =I_g(\bmind_{\{\tau\le Ts\}}p_v e_i^\ast).
\end{equation}
For any partition $0=s_0<\cdots<s_r=1$, subtracting the two identities at $s_{j-1}$ from those at $s_j$ restricts both integrals to $\{t\in\Delta_k\,|\, s_{j-1}<t_k\le s_j\}$. These sets are pairwise disjoint, whence by \eqref{eq:individual-slots} and Cauchy-Schwarz,
\begin{equation*}
 \Var(H_{n,w}-c_g(T\,\cdot\,)^w\psi_{n-k};[0,1])
 \le\|\alpha_n R_{n,w}-T^k U_w\psi_{n-k}\|_{L^1(\Delta_k)}
 \longrightarrow0.
\end{equation*}
Pairing with $\psi_{n-k}$ gives convergence of the least-squares coefficient to $s\mapsto c_g(Ts)^w$ in variation, hence uniformly since both paths start at zero. Since $I_{c_g(Ts)}(p_v e_i^\ast)=c_g(Ts)^{vi}$, linearity in $F$ gives recovery of $s\mapsto I_{c_g(Ts)}(F)$ in variation on $[0,1]$ from levels $n-k$ and $n$ as $n\to\infty$, for each fixed $k\ge1$ and every $F\in\operatorname{span}\{p_v e_i^\ast\,|\, v\in[d]^{k-1},\ i\in[d]\}$. In particular, for $d\ge2$ the half-difference $[0,1]\ni s \mapsto \tfrac12\langle H_{n,12}(s)-H_{n,21}(s),\psi_{n-2}\rangle$ of the least-squares coefficients for $12$ and $21$ converges in variation to the signed area $s\mapsto\tfrac12(c_g(Ts)^{12}-c_g(Ts)^{21})$ in the first two coordinates.

\begin{remark}[Recovery of the Mean Reduced Path]
Let $X$ be a random path of length at most $L$ and let $g\coloneqq S(X)$. The mean reduced path of $X$ is then the map $[0,L]\ni t\mapsto\E[\bar z_g(t)]$, where each reduced path is parametrized by arclength and extended constantly beyond its length. The reconstruction in Theorem\,\ref{th:two} is nonlinear, so to recover the mean reduced path from $\E[S(X)]$ we may instead use the linear map $a\mapsto z_a$ of Theorem \ref{thm:finite-inverse}\,\ref{thm:finite-inverse:it3}. Indeed, let $0\le b_N<N$ with $b_N\to\infty$. The first $N$ levels of $\E[S(X)]$ determine $\E[I_{g,N}]$ by \eqref{eq:intro-restricted-functional}, and linearity gives $z_{\E[I_{g,N}]}=\E[z_{g,b_N}]$. The reconstruction error is therefore $\E[e_N]$, where $e_N\coloneqq z_{g,b_N}-\bar z_g$. Now by Theorem\,\ref{thm:finite-inverse}\,\ref{thm:finite-inverse:it2}, $\Var(e_N;[0,L])\to0$ almost surely, while part \ref{thm:finite-inverse:it3} gives $\Var(z_{g,b_N};[0,L])\le\|I_{g,N}\|\le\ell(g)$ and hence $\Var(e_N;[0,L])\le2\ell(g)\le2L$. Applying the triangle inequality on each partition and then taking the supremum over partitions therefore gives
\begin{equation}
\Var(\E e_N;[0,L])\le\E\Var(e_N;[0,L])\longrightarrow0\qquad\text{by dominated convergence}.\tag*{\bdiam}
\end{equation}
\end{remark}

\subsection{How Fast Can We Recover a Regular Path?}\label{sec:short-rates}
We return to linear recovery from $I_{g,N}$ in \eqref{eq:intro-restricted-functional}. Fix $H>0$ and $0<\alpha\le1$, and put $\rho\coloneqq 4\alpha$. Consider based unit-speed paths $z\in C^{1,\alpha}([0,1];V)$ whose unit tangent $u\coloneqq\dot z$ satisfies $\|u(t)-u(s)\|\le H|t-s|^\alpha$ for all $s,t\in[0,1]$; we write $\mathcal{Z}_{\alpha, H}$ for the set of all such paths. We assume that we know the length and the exact spatial levels of $g=S(z)$ through level $N$.

\begin{theorem}[Linear Recovery of Position and Velocity]\label{thm:short-rates}
For $\alpha>1/4$ there exist linear maps
\begin{equation}\label{eq:short-reconstruction}
\mathcal R_N : \bigoplus_{\substack{1\le k\le N :\,k\,\mathrm{odd}}} V^{\otimes k} \longrightarrow C^1([0,1];V) \qquad(N\ge1)
\end{equation}
such that their output path $Z_{N,z}\coloneqq\mathcal R_N((S(z)^{(k)})_{1\le k\le N :\,k\,\mathrm{odd}})$ satisfies
\begin{equation}
\sup_{z\in\mathcal Z_{\alpha,H}}\|\dot Z_{N,z}-\dot z\|_\infty\le C N^{-\alpha} \qquad\text{and}\qquad
\sup_{z\in\mathcal Z_{\alpha,H}}\|Z_{N,z}-z\|_\infty\le C N^{-\min(1+\alpha,\rho)}.
\end{equation}
Moreover, for $d\ge2$ and $0<\alpha\le1$ and with $S_{\le N}(z)\coloneqq(S(z)^{(k)})_{k=1}^N$, we have
\begin{equation}
\begin{aligned}\label{thm:short-rates:lower}
\inf_A\sup_{z\in\mathcal Z_{\alpha,H}}\|A(S_{\le N}(z))-\dot z\|_\infty \ge cN^{-\alpha} \qquad\text{and}\qquad
\inf_A\sup_{z\in\mathcal Z_{\alpha,H}}\|A(S_{\le N}(z))-z\|_\infty\ge cN^{-1-\alpha},
\end{aligned}
\end{equation}
where each infimum ranges over all maps
$A\colon\bigoplus_{k=1}^N V^{\otimes k}\to\mathcal{B}([0,1];V)$.
Thus for $d\ge2$ the velocity rate is sharp for $\alpha>1/4$ and the position rate is sharp for $\alpha\ge1/3$.
\end{theorem}
The same construction preserves the position bound of Theorem\,\ref{thm:short-rates} also for $0<\alpha\le1/4$ yet yields a weaker velocity estimate.
\begin{proposition}[Less Regular Tangents]\label{prop:less-regular}
In the notation of Theorem\,\ref{thm:short-rates}, for each $0<\alpha\le1/4$ there exist linear maps $\mathcal R_N$ as in \eqref{eq:short-reconstruction} such that
\begin{equation}
\sup_{z\in\mathcal Z_{\alpha,H}}\|Z_{N,z}-z\|_\infty\le C N^{-\rho} \quad\text{and}\quad \sup_{z\in\mathcal Z_{\alpha,H}}\|\dot Z_{N,z}-\dot z\|_\infty\le C
\begin{cases}
N^{-4\alpha^2}, & \!\!\alpha\in(0,1/4),\\
(N^{-1}\log(2N))^{1/4}, & \!\!\alpha=1/4.
\end{cases}
\end{equation}
\end{proposition}
\noindent
In Theorem\,\ref{thm:short-rates} and Proposition\,\ref{prop:less-regular}, the maps $\mathcal R_N$ depend only on $(d,H,\alpha,N)$, and the constants $c,C$ depend only on $(d,H,\alpha)$. The above bounds quantify the recovery error in terms of the truncation level $N$, yet they give no estimate of computational cost or sensitivity to noise.

\begin{remark} For comparison, the method of \cite[Theorem 1.4 and Remark 1.5]{lyons2018inverting} also estimate the length, which we assume known here. For a $C^{1,\alpha}$ path $z$ parametrized at constant $\ell^1$ speed, it uses the first $N$ signature levels, where $N$ of order $k^3\log(k)$ for fixed $d$, to construct a polygon with $k$ segments whose velocity (wherever defined) approximates $\dot z$ with uniform error $O_z(k^{-\alpha^2/2})$. \hfill $\bdiam$
\end{remark}

\begin{proof}[Proof of the Upper Bounds]
Our strategy is to reverse \eqref{eq:poly-direction}, using direction to measure length. 

Fix $z\in\mathcal Z_{\alpha,H}$ and let $u\coloneqq\dot z$ and $q_s\coloneqq P_z(s)$ and $g\coloneqq q_1$. We can allow the integrand to depend polynomially on both the running and the terminal signature $q_t$ and $g$. Indeed, holding $g$ fixed gives
\begin{equation}\label{eq:freeze-clock}
\int_0^s\!q_t^w g^v\,\dd z_t^i=I_{q_s}(g^v p_w e_i^\ast)= \int\!q^w g^v\,\nu_{q_s}^i(\dd q)=q_s^{wi}g^v.
\end{equation}
At $s=1$, the shuffle identity \eqref{eq:shuffle} gives $g^{wi}g^v=\sum_{a\in wi\sha v}g^a$. Thus, for every monomial $q_t^w g^v$ of even total word degree $|w|+|v|<N$, the integral in $\eqref{eq:freeze-clock}|_{s=1}$ is a sum of coordinates of the single odd level $g^{(|w|+|v|+1)}$.

To approximate $u(s)$ uniformly by a polynomial in $(q_s,g)$, we first show that this pair determines $(z,s)$. For $s\le t$ we have $d_\nu(q_s,q_t)=\ell(q_s^{-1}q_t)\le\Var(z;[s,t])=t-s$ by \eqref{eq:chen} and \eqref{cor:signatureTree:eq2}.
Moreover, $s\mapsto q_s$ is locally injective since its first level $z$ has continuous, nowhere vanishing derivative. Thus, if $q_a=q_b$ for some $a<b$, compactness and local injectivity allow us to choose such a pair with $b-a$ minimal. But then $q$ traces a simple closed curve on $[a,b]$, which is impossible in the $\R$-tree of Proposition \ref{cor:signatureTree}. Hence $z=z_g$ and $s=\tau(q_s)$ by Theorem\,\ref{thm:embedding}, cf.\ \cite[Theorem 11]{hambly2010uniqueness}. 

Since $\mathcal Z_{\alpha,H}$ is compact in $C^1$ by Arzelà-Ascoli, the injection $(z,s)\mapsto(q_s,g)$ is continuous in the signature coordinates by Lemma \ref{lem:gl-is-compact} and hence has continuous inverse on its image. On this image the tangent $u(s) = \dot z(s)$ is therefore a continuous function of $(q_s,g)$, which Stone-Weierstrass then allows us to approximate by a single polynomial $B$ in these coordinates with $\|B(q_s,g)-u(s)\|\le1/4$ uniformly in $z,s$. Antisymmetrizing under $z\mapsto-z$ allows us to assume that every monomial of $B$ has odd total word degree. 

Next, identifying vectors with covectors, let $r(s)\coloneqq I_{q_s}(B(\cdot,g))$. Then by \eqref{eq:freeze-clock}, $r$ is a polynomial in $(q_s,g)$ of even total word parity, and $\tfrac34\le r'(s)=B(q_s,g)\cdot u(s)\le\tfrac54$. The velocity $w\coloneqq(z\circ r^{-1})'$ in clock time satisfies $w(r(s))=u(s)/r'(s)$. Hence $r'=B(q_\cdot,g)\cdot u$ is uniformly $\alpha$-Hölder, since $s\mapsto B(q_s,g)$ is uniformly Lipschitz by the signature recursion. But since $r'\ge3/4$, both $u/r'$ and its composition with the $4/3$-Lipschitz map $r^{-1}$ are uniformly $\alpha$-Hölder and thus $\|w(a)-w(b)\|\le C|a-b|^\alpha$ for each $a,b\in[0,r(1)]$ and a constant $C$ independent of $z\in\mathcal Z_{\alpha,H}$. 

For $f$ denoting $z$ or any of the clocks, extend $f$ to $[-1,2]$ by setting $f(-s)=-f(s)$ and $f(2-s)=2f(1)-f(s)$ for $0\le s\le1$. Then $f'(-s)=f'(s)=f'(2-s)$, and in particular $w(-a)=w(a)$ for $0\le a\le r(1)$, which allows us to integrate $w(a)$ over $[-r(1),r(s)]$ with a weight that depends only on the lag $r(s)-a$, even at $s=0$, when the interval is $[-r(1),0]$. For $j\ge1$ define the kernel $K_j\colon[0,4]\to[0,\infty)$ and the approximation $W_j\colon[0,1]\to V$ of the clock-time velocity $w\circ r$ by 
\begin{equation} 
K_j(2-2\cos(\theta))\coloneqq a_j \left|j^{-1}\sum_{k=0}^{j-1}e^{\mathrm i k\theta}\right|^6 \qquad\text{and}\qquad
W_j(s)\coloneqq\int_{-1}^s\!K_j(r(s)-r(t))\,\dd z_t\quad(0\le s\le1),
\end{equation}
where $a_j$ is chosen such that $\int_0^4 K_j(v)\,\dd v=1$. Note that $ J_j : \theta\mapsto\left|\sum_{k=0}^{j-1}e^{\mathrm i k\theta}/j\right|^6$ is, up to normalization, the Jackson kernel \cite[\S1.2.4]{temlyakov2018}, which is even in $\theta$ and of trigonometric degree $3(j-1)$, so $K_j$ is a polynomial of the same degree. Geometric summation gives $J_j(\theta)\in O((1+j\theta)^{-6})$ on $[0,\pi]$, while taking real parts gives $J_j(\theta)\ge\cos(1)^6$ on $[0,1/j]$. The substitution $v=2-2\cos(\theta)$, with $\dd v=2\sin(\theta)\,\dd\theta$, shows that $a_j^{-1}=2\int_0^\pi\! J_j(\theta)\sin(\theta)\,\dd\theta$ is of order $j^{-2}$, and since $v\le\theta^2$ and $\sin(\theta)\le\theta$ we further obtain $\int_0^4 vK_j(v)\,\dd v\le 2a_j\int_0^\pi\theta^3J_j(\theta)\,\dd\theta\in O(j^{-2})$. Substituting $v=r(s)-r(t)$ gives $W_j(s)=\int_0^{r(s)+r(1)}w(r(s)-v)K_j(v)\,\dd v$, and as $r(s)+r(1)\in[3/4,5/2]$, the first moment bound implies $\int_{r(s)+r(1)}^4 K_j(v)\,\dd v=O(j^{-2})$. Hence 
\begin{equation}\label{eq:uniform-W-approximation}
\sup_{z\in\mathcal Z_{\alpha,H}}\sup_{s\in[0,1]}\|W_{j,z}(s)-w_z(r_z(s))\|\le C_{d,H,\alpha}\,j^{-2\alpha}
\end{equation}
by the uniform Hölder bound on $w$ and Jensen's inequality $\int v^\alpha K_j\le(\int vK_j)^\alpha$. To determine the polynomial dependence of $W_j(s)$ on $(q_s,g)$, note that since $r(-t)=-r(t)$ and $\dot z(-t)=\dot z(t)$, substituting $t\mapsto-t$ in the integral over $[-1,0]$ gives an integral over $[0,1]$ with kernel $K_j(r(s)+r(t))$. Since $r$ is even of fixed word degree and $\deg(K_j)=3(j-1)$, both this kernel and $K_j(r(s)-r(t))$ are even polynomials in $(q_s,q_t,g)$ of total word degree $O(j)$. Holding $r(s)$ fixed, integration against $\dd z_t$ then adds one letter to each monomial by \eqref{eq:freeze-clock}, whence $W_j(s)$ is an odd polynomial in $(q_s,g)$ of word degree $O(j)$. 

Since $w(r(s))/\|w(r(s))\|=u(s)$, it remains to normalize $W_j$ while keeping the word degree $O(j)$. Let to this end $X\coloneqq\|W_j\|^2$ and $Y\coloneqq\|W_{\lceil\sqrt j\rceil}\|^2$, and note that, by \eqref{eq:uniform-W-approximation}, $X$ and $Y$ differ from $\|w(r(s))\|^2$ by $O(j^{-2\alpha})$ and $O(j^{-\alpha})$, respectively. Hence $X-Y=O(j^{-\alpha})$ and, since $4/5\le\|w\|\le4/3$, we will have that $X, Y\in [1/2,2]$ for all sufficiently large $j$. Since the map $x\mapsto x^{-1/2}$ has bounded fourth derivative on this interval, we can Taylor this map, expanded at $Y$ and evaluated at $X$, to obtain $X^{-1/2}=\sum_{\ell=0}^3\binom{-1/2}{\ell}Y^{-1/2-\ell}(X-Y)^\ell+O(|X-Y|^4)$; as $X-Y=O(j^{-\alpha})$, the remainder is $O(j^{-4\alpha})=O(j^{-\rho})$. 

To approximate the coefficients of this Taylor sum by polynomials in $Y$, we can write $Y=2(1-t)$ for $t\coloneqq1-Y/2\in[0,3/4]$ and apply the generalized binomial theorem to $(1-t)^{-1/2-\ell}$. Truncating the resulting series at order $M\coloneqq\lceil C\log j\rceil$ then gives the polynomial
\begin{equation}
P_j(X,Y)\coloneqq\sum_{\ell=0}^3\binom{-1/2}{\ell}\frac{(X-Y)^\ell}{2^{1/2+\ell}}\sum_{m=0}^M\binom{m+\ell-1/2}{m}(1-Y/2)^m.
\end{equation}
Since $0\le t\le3/4$, the binomial tails decay geometrically in $M$ and hence, for sufficiently large $C$, are $O(j^{-\rho})$, as is the Taylor remainder. Thus $P_j(X,Y)=X^{-1/2}+O(j^{-\rho})$. Since $X-Y$ and $Y$ have word degrees $O(j)$ and $O(\sqrt j)$, respectively, the polynomial $P_j(X,Y)$ has word degree $O(j+\sqrt j\log j)=O(j)$.

Multiplying $W_j$ by it gives an odd polynomial $F_j\coloneqq P_j(X,Y) W_j$ of word degree $O(j)$. Moreover, $F_j=W_j/\|W_j\|+O(j^{-\rho})=u+O(j^{-2\alpha})$ and $\|F_j\|=1+O(j^{-\rho})$ and hence
\begin{equation}
2(1-F_j\cdot u)=1-\|F_j\|^2+\|F_j-u\|^2=O(j^{-\rho}),
\end{equation}
recalling that $\rho=4\alpha$. By \eqref{eq:freeze-clock}, $c_j(s)\coloneqq I_{q_s}(F_j(\cdot,g))$ is an even polynomial in $(q_s,g)$ of word degree $O(j)$. Since $c_j(0)=0$ and $c_j'=F_j\cdot u$ on $[0,1]$, reflection gives 
\begin{equation}\label{eq:uniform-W-approximation3}
\|c_j-\id\|_{C^1([-1,2])}\in O(j^{-\rho}).
\end{equation}
For the finitely many remaining $j$ set $c_j\coloneqq 0$. As in \eqref{eq:bernstein-operator:aux1}, we now distribute each increment $\dd z_s$ over time. 

For sufficiently large dyadic $n$ let $m\coloneqq n/\sum_j j^{1-\rho}$, where the sum is over $j\in\{2^\nu\,|\,\nu\in\{0\}\cup[\log_2(n)]\}\,(=\{1,2,4,\ldots,n\})$. This choice allows us to distribute each increment over a time interval of scale $1/m$ while keeping the word degree to $O(n)$. Indeed: Applied to the above clocks $c_j$, Lemma\,\ref{lem:clock-redistribution} in the appendix gives a real signed kernel $k : \R\times[-1,2]\rightarrow\R$ with the property that the signed measure $k(t,s) \dd t$ has density $p_s(v)\coloneqq m^{-1}k(s+v/m,s)$ in the rescaled time variable $v=m(t-s)$ such that
\begin{equation}\label{eq:uniform-W-approximation2}
\int_\R p_s(v)\,\dd v=1\quad\text{and}\quad\int_\R\!v p_s(v)\,\dd v=m(c_n(s)-s)\quad\text{and}\quad\|p_\cdot(v)\|_{C^1([-1,2])}\le C(1+|v|)^{-4},
\end{equation}
uniformly in $n, z$. We use the first identity to estimate the velocity and the second to estimate the position.

Writing $Z_N=Z_{N,z}$, set $Z_N(0)=0$ and $\dot Z_N(t)\coloneqq\int_{-1}^2 k(t,s)\,\dd z_s$. Then by reflection,
\begin{equation} 
\dot Z_N(t)=\int_0^1\!k(t,-s)+k(t,s)+k(t,2-s)\,\dd z_s,
\end{equation}
where by Lemma\,\ref{lem:clock-redistribution} the integrand is an even polynomial in $(q_s,g)$ of word degree $d_n\in O(n)$ with coefficients continuous in $t$ and independent of $z$. Let $D>0$ be such that $d_n\leq Dn$, uniformly in $z$ and $t$, and for sufficiently large $N$, choose the largest dyadic $n$ with $Dn\le N-1$, so that $n$ is of order $N$. Then $\eqref{eq:freeze-clock}|_{s=1}$ and the shuffle identity \eqref{eq:shuffle} express $\dot Z_N$, hence also $Z_N$, as a linear function of the odd signature levels through $N$; for the finitely many remaining $N$ we set $Z_N\coloneqq 0$.\\[-0.5em] 

With $u$ reflected evenly, define $G_v : [-1,2]\ni s\mapsto p_s(v)u(s)$ and extend this map constantly beyond either interval endpoint. By \eqref{eq:uniform-W-approximation2} and the uniform Hölder bound on $u$, both the supremum norm and the $\alpha$-Hölder seminorm of $G_v$ are in $O((1+|v|)^{-4})$. Substituting $v=m(t-s)$ in the integral defining $\dot Z_N(t)$ gives $\dot Z_N(t)=\int_{m(t-2)}^{m(t+1)}G_v(t-v/m)\,\dd v$, and since $0\le t\le1$ we have $m(t-2)\le-m$ and $m(t+1)\ge m$, so the integration domain contains $[-m,m]$, which implies that extending the integral to $\R$ results in an error $O(m^{-3})$. Hence and by the Hölder bound on $G_v$ and the mass identity $\int_\R p_s(v)\,\dd v=1$ in \eqref{eq:uniform-W-approximation2},
\begin{equation}\label{eq:short-velocity-error} 
\dot Z_N(t)=\int_\R\!G_v(t-v/m)\,\dd v+O(m^{-3})=\int_\R\!G_v(t)\,\dd v+O(m^{-\alpha})=u(t)+O(m^{-\alpha}).
\end{equation}
To estimate the position error in Theorem \ref{thm:short-rates} and Proposition \ref{prop:less-regular}, we integrate $G_v(s-v/m)-G_v(s)$ from $0$ to $t$ before applying the Hölder bound. Then by translation, only the two boundary terms remain, and
\begin{equation}\label{eq:short-position-error0} 
\int_{-v/m}^0\!G_v(s)\,\dd s-\int_{t-v/m}^t\!G_v(s)\,\dd s =\frac vm\big(G_v(0)-G_v(t)\big) + O\big((1+|v|)^{-4}|v/m|^{1+\alpha}\big).
\end{equation}
Since $\int_\R vG_v(s)\,\dd v=m(c_n(s)-s)u(s)$ by the first moment identity in \eqref{eq:uniform-W-approximation2}, and as $c_n(0)=0$, integration of \eqref{eq:short-position-error0} in $v$ and the estimate \eqref{eq:uniform-W-approximation3} give that
\begin{equation}\label{eq:short-position-error}
Z_N(t)-z(t)=(t-c_n(t))u(t)+O(m^{-1-\alpha})\in O(n^{-\rho}+m^{-1-\alpha}).
\end{equation}
On evaluating the $m$-defining dyadic sum, we find that $m\in O(n^{\min(1,\rho)})$ for $\rho\ne1$ and $m\in O(n/\log(2n))$ for $\rho=1$; in the latter case $\alpha=1/4$, whence $m^{-1-\alpha}\in O(n^{-1})$. Recalling that $\rho=4\alpha$ and that $n\in O(N)$, substitution into the velocity and position estimates \eqref{eq:short-velocity-error} and \eqref{eq:short-position-error} gives the upper bounds of Theorem \ref{thm:short-rates} for $\alpha>1/4$ and of Proposition \ref{prop:less-regular} for $0<\alpha\le1/4$.
\end{proof}

\begin{proof}[Proof of the Lower Bounds]
For $d\ge2$ we construct two paths in $\mathcal Z_{\alpha,H}$ whose signatures agree up to level $N$, but whose positions and velocities differ at a common arclength. Set $M\coloneqq8N$ and, for an $0<\varepsilon\le1$ to be fixed below, consider the two based planar paths $\gamma_\pm\coloneqq(x,\pm y) : [0,\pi]\rightarrow\R^2$ given by
\begin{equation} 
\dd x\coloneqq\sin(\theta)\,\dd\theta \qquad\text{and}\qquad \dd y\coloneqq\varepsilon M^{-\alpha}\sin(\theta)^4\cos(M\theta)\,\dd\theta.
\end{equation}
Since reflection $(x,y)\mapsto (x,-y)$ across the horizontal axis multiplies each signature coordinate by $(-1)^b$, for $b : [2]^\ast\ni w \mapsto b(w)\coloneqq\#\{a\in[|w|]\mid w_a=2\}$ the number of vertical letters in the corresponding word, it suffices to show that all signature coordinates of $\gamma_+$ of degree at most $N$ with odd $b$ vanish at $\theta=\pi$, i.e.\ that
\begin{equation}\label{eq:odd-coordinate-cancellation}
P_{\gamma_+}(\pi)^w=0\qquad\text{for all }w\in[2]^k,\quad 1\le k\le N,\quad b(w)\text{ odd}.
\end{equation}
More precisely, we claim that for $w\in[2]^k$, $k\le N$, the map $\theta\mapsto P_{\gamma_+}(\theta)^w$ is a linear combination of cosines if $b(w)$ is even and of sines if $b(w)$ is odd, at frequencies $rM+\ell$ with $r,\ell\in\mathbb Z$, $r\equiv b(w)\pmod 2$ and $|\ell|\le4k$. Proceeding by induction on $k$, note that $w=\emptyset$ has constant coordinate $1$. For $k\ge1$ write $w=vi$, $i\in[2]$. By the signature recursion \eqref{eq:sig-recursion-def} we have $P_{\gamma_+}(\theta)^w=\int_0^\theta P_{\gamma_+}(\varphi)^v\,\dot\gamma_+^i(\varphi)\,\dd\varphi$, where $\dot\gamma_+^1(\varphi)=\sin(\varphi)$ while $\dot\gamma_+^2(\varphi)$ is a linear combination of cosines at frequencies $M+\ell$ with $|\ell|\le4$. Hence by the induction hypothesis and the standard `product-to-sum' trigonometric identities, the integrand is a linear combination of sines if $b(w)$ is even and of cosines if $b(w)$ is odd, with frequencies of the asserted form. In the latter case no frequency vanishes, since $r$ is odd and $|\ell|\le4k<M$. The claimed representation then holds by integration, with a possible constant term only for $b(w)$ that are even, cf.\ \cite[(12)-(14)]{yang2008universality}. Since all frequencies are integers, we get $P_{\gamma_+}(\pi)^w=0$ whenever $b(w)$ is odd.

Since $x\colon[0,\pi]\to[0,2]$, $\theta\mapsto1-\cos\theta$, is strictly increasing, we have $\gamma_\pm(x^{-1}(a))=(a,\pm h(a))$ on $a\in [0,2]$ for $h\coloneqq y\circ x^{-1}$, with $p(x(\theta))\coloneqq h'(x(\theta)) =\frac{\dot y(\theta)}{\dot x(\theta)} =\varepsilon M^{-\alpha}\sin(\theta)^3\cos(M\theta)$ for $(0<\theta<\pi)$, where $p$ extends continuously to $[0,2]$ with $p(0)=p(2)=0$. Hence $\|p'\|_\infty\le(3+M)\varepsilon M^{-\alpha}$, and interpolating with $\|p\|_\infty\le\varepsilon M^{-\alpha}$ yields $[p]_\alpha\le(2\|p\|_\infty)^{1-\alpha}\|p'\|_\infty^\alpha\le C\varepsilon$.
Dividing both paths $\gamma_{\pm}$ by their common length $L=\int_0^2\sqrt{1+p(x)^2}\,\dd x\in[2,2\sqrt2]$ and parametrizing them by arclength $t$ gives paths $z_\pm$ which still have the same signatures as $\gamma_\pm$ up to level $N$ (since dilation multiplies each level by the same factor for both paths). In terms of the original horizontal coordinate $x$ we have
\begin{equation}\label{eq:graph-unit-tangents} 
t(x)=\frac1L\int_0^x\!\!\sqrt{1+p(a)^2}\,\dd a \quad\text{and}\quad \dot z_\pm(t(x))=\frac{(1,\pm p(x))}{\sqrt{1+p(x)^2}},
\end{equation}
and since $t^{-1}$ is $L$-Lipschitz and $a\mapsto(1,\pm a)/\sqrt{1+a^2}$ is $1$-Lipschitz we get $[\dot z_\pm]_\alpha\le L^\alpha[p]_\alpha\le CL^\alpha\varepsilon$. If we now fix $\varepsilon>0$ independently of $N$ such that $C(2\sqrt2)^\alpha\varepsilon\le H$, then $z_\pm\in\mathcal Z_{\alpha,H}$.

Symmetry of $\dd y/\dd\theta$ about $\pi/2$ and $y(\pi)=0$ gives $y(\pi/2)=0$, and on $[\pi/2,\pi/2+\pi/(3M)]$ both $\sin(\theta)$ and $\cos(M\theta)$ are above $1/2$. Hence $p\ge\varepsilon M^{-\alpha}/16$ on an $x$-interval of length at least $\pi/(6M)$. At its right endpoint, corresponding to the same arclength $t_\ast$ on both paths, the tangent formula \eqref{eq:graph-unit-tangents} and integration of the slopes give, respectively, that $\|\dot z_+(t_\ast)-\dot z_-(t_\ast)\|\ge cM^{-\alpha}$ and $\|z_+(t_\ast)-z_-(t_\ast)\|\ge cM^{-1-\alpha}$. 

Now for $w\in[2]^k$ ($1\le k\le N$), reflection and \eqref{eq:odd-coordinate-cancellation} give $S(\gamma_-)^w=(-1)^{b(w)}S(\gamma_+)^w=S(\gamma_+)^w$ and hence, since the common dilation and reparametrization preserve these equalities, $S_{\le N}(z_+)=S_{\le N}(z_-)$. Thus every recovery rule $A$ in Theorem \ref{thm:short-rates} gives the same output for both paths. Hence for $f_\pm\coloneqq z_\pm$ or $f_\pm\coloneqq\dot z_\pm$,
\begin{equation}
\max_{\sigma\in\{+,-\}}\|A(S_{\le N}(z_\sigma))-f_\sigma\|_\infty \ge \tfrac12\|f_+(t_\ast)-f_-(t_\ast)\|
\end{equation}
by the triangle inequality, and taking the infimum over $A$ (and recalling that $M=8N$) proves both lower bounds \eqref{thm:short-rates:lower} of Theorem \ref{thm:short-rates}.
\end{proof}

\section{Determinacy of Path Functionals from Truncated Signatures}\label{sec:allpast}
\noindent
Fix $d\ge2$ and $L>0$. By Theorem \ref{thm:finite-inverse}, successive signature truncations recover each fixed reduced path in variation, hence also its length. Yet even when the first $N\geq 1$ signature levels vanish, there still exists for every $T\in[0,L]$ a reduced path of length $T$ with exactly those observed signature levels, however large $N$ is (Proposition \ref{prop:compatible-lengths}). What accuracy can thus be guaranteed from the finitely many levels already observed?\\[-0.5em]

Many path statistics are obtained by weighting the distance travelled along a path. E.g.\ for length, while every kilometre counts equally, in assessing the difficulty of a route one might give more weight to an ascent than to a descent, and more to the same climb after ten kilometres than after one. The signature coordinates $g = (g^{wi})$ themselves have this form, with weights that may be either positive or negative: For $g^{wi}$ the weight at arclength $s$ is the product of the $w$-coordinate of the running signature at $s$ and the $i^{\mathrm{th}}$ component of the unit tangent there. So here the past (of a path) enters through its signature.

More generally, we can allow the weight $\varphi$ to depend continuously on the distance travelled as well as on the entire path so far and the present direction. A portion of the path on which the weight is constant contributes its length multiplied by that weight, and when the weight varies along the path we obtain the corresponding total by integrating along $z_g$ with respect to arclength, as in \eqref{eq:A_z},
\begin{equation}
A_\varphi(g)=\int_0^{\ell(g)}\!\!\!\varphi(s,z_g|_{[0,s]},\dot z_g(s))\,\dd s.
\end{equation}
On the timed pasts of \eqref{eq:timed-pasts}, such integrals over elapsed time, including waits, approximate every continuous function uniformly up to a constant (using backward difference quotients as direction-independent weights).\\[-0.5em]

For each fixed $g$, successive signature truncations recover $A_\varphi(g)$ (Lemma \ref{lem:pointwise-recovery}). A very well-known application of Stone-Weierstrass gives that finite linear combinations of signature coordinates uniformly approximate every continuous function on $K_L$. But which continuous integrands $\varphi$ make $A_\varphi$ continuous in the signature coordinates? And if this continuity fails, can a nonlinear reconstruction rule, or estimator, $R_N$ still recover $A_\varphi(g)$ uniformly from the truncated signature $\pi_N(g)$? The discontinuous statistic $g\mapsto\sgn(g^1)$, for instance, is determined by the first level alone.\\[-0.5em]

By \eqref{eq:intro-restricted-functional}, $\pi_N(g)$ and $I_{g,N}$ determine each other. Every reconstruction rule based on these data gives the same estimate on the fibre $K_{L,N}(g)\coloneqq\{h\in K_L\mid I_{h,N}=I_{g,N}\}$. For bounded $A\colon K_L\to\R$ with infimum $m$ and supremum $M$ there, the midpoint $(m+M)/2$ minimizes the worst-case absolute error. The minimum is half the oscillation $\operatorname{osc}_{K_{L,N}(g)}A=M-m$, and uniform recovery is equivalent to this oscillation converging to zero uniformly in $g$. The possible limits of $A_\varphi(h_N)$ with $h_N\in K_{L,N}(g)$ form a closed interval whose length is the limiting oscillation (see \eqref{eq:limiting-oscillation} and Proposition \ref{prop:compatible-limits}).

For the length $A(g)=\ell(g)=\|I_g\|$, the oscillation on $K_{L,N}(\one)$ is $L$ at every truncation depth $N$, so the optimal error there remains $L/2$ (Example~\ref{ex:vanishing-observations}). The same error occurs for the midpoint coordinate $\bar z_g^i(L/2)$ (see Proposition \ref{prop:time-uncertainty} for general time weights). What happens if we evaluate $I_g$ on a fixed field $F\in C(K_L;V^\ast)$? For $h,k$ in the same fibre, $I_h$ and $I_k$ agree on $\mathcal V_{N-1}$ and have norm at most $L$. Hence by density, uniformly in $g$,
\begin{equation}\label{eq:fibre-field-bound}
\operatorname{osc}_{K_{L,N}(g)}I_{\cdot}(F)\le 2L\!\inf_{P\in\mathcal V_{N-1}}\!\|F-P\|_\infty\longrightarrow0.
\end{equation}
Theorem \ref{th:whichintegrals} gives the converse. If the oscillation of $A_\varphi$ on $K_{L,N}(g)$ goes to zero for each $g$, then necessarily $\varphi(s,x,u)=F(S(x))[u]$ for some $F\in C(K_L;V^\ast)$; the past enters only through its signature and the direction enters linearly. Thus $A_\varphi(g)=I_g(F)$ and the oscillation goes to zero uniformly in $g$. This criterion also characterizes uniform recovery of $\E[A_\varphi]$ from truncated expected signatures (Proposition \ref{prop:mean-signature-recovery}).\\[-0.5em]

For $\ell(g)<L$, we characterize all weak limits of the joint measures of history and direction along reduced paths of length $L$ that agree with $g$ through successively higher levels (Theorem \ref{th:joint}). For integrands depending only on direction, the optimal worst-case error on $K_L$ is the same at every finite depth $N\ge1$ (Proposition \ref{prop:direction-error}). The cubic $u\mapsto(u^1)^3$, for instance, cancels on opposite directions, so its arclength integral vanishes on every path of length $L$ with signature $\one$ (Corollary \ref{th:onecost}). Yet at each depth $N$ this integral can approach $L/4$ on reduced paths of length $L$ whose first $N$ levels vanish (Example \ref{ex:cubic-integral}). Lemma \ref{lem:correct-levels} allows the limiting direction law to be uniform on the three oriented unit tangents of an equilateral triangle. With one side directed along $e_1$, the cubic has mean $1/4$. For an odd function of direction, cancellation on all triangles implies additivity in the displacement.\\[-0.5em]

Nonlinear rules can save on signature levels and thus be more efficient, as $g^{11}=(g^1)^2/2$ illustrates (Example \ref{ex:squared-displacement}), yet they cannot enlarge the class of recoverable integrals $A_\varphi$: By Theorem \ref{th:whichintegrals}, either linear rules suffice for uniform recovery of $A_\varphi$ on $K_L$ or there is a fixed $\varepsilon>0$ such that no rule (linear or nonlinear) at any finite depth can guarantee an error below $\varepsilon$.

\subsection{Which Directions Can the Observations Distinguish?}
For each of the above paths $x_\pm$, the two passes cancel in the history measure and add in length. Now divide $[0,L]$ into $m$ equal-length intervals and walk out and back at unit speed along $e_1$ on each. Then as $m\to\infty$ the paths converge uniformly to the constant path, while on every fixed time interval the proportions of time spent moving in the directions $\pm e_1$ converge to $1/2$. To keep this information in the limit, we allow a distribution of unit directions at each time.\\[-0.5em]

Write $\Sigma\coloneqq\sn^{d-1}$ and let $\mathscr D\coloneqq \{\gamma\in\mathcal M_+([0,L]\times\Sigma)\mid (\operatorname{pr}_1)_\#\gamma=\dd t|_{[0,T]}\text{ for some }T=T_\gamma\in[0,L]\}$ consist of the positive Borel measures on $[0,L]\times\Sigma$ with time marginal $\dd t|_{[0,T]}$. For $\gamma\in\mathscr D$ and $g\in K_L$, set
\begin{equation}\label{eq:mean-walk}
x_\gamma(t)\coloneqq\int_{[0,t]\times\Sigma}\!u\,\dd\gamma(s,u) \quad\text{and}\quad Q\gamma\coloneqq S(x_\gamma) \quad\text{and}\quad
\gamma_g\coloneqq(t\mapsto(t,\dot z_g(t)))_\#(\dd t|_{[0,\ell(g)]}).
\end{equation}
Thus $x_{\gamma_g}=\bar z_g$, and disintegrating $\gamma$ as $\dd t\,\rho_t(\dd u)$ on $[0,T]\times\Sigma$ gives $\dot x_\gamma(t)=\int_\Sigma u\,\rho_t(\dd u)$ for a.e.\ $t\in[0,T]$. Hence $x_\gamma$ is based, $1$-Lipschitz and constant after $T$. Conversely, every such path $x$ is a mean path (i.e.\ such that $x=x_\gamma$ for some $\gamma\in\mathscr D$ with $T_\gamma=T$). For $v=\dot x(t)\ne0$ we weight the directions $\pm v/\|v\|$ by $(1\pm\|v\|)/2$, respectively, and for $v=0$ give both $\pm e_1$ equal weights.\\[-0.5em]

Applying \eqref{eq:fvIntrinsicIntegrationFunctional} to $x_\gamma$ up to time $t$ gives, for $F\in C(K_L;V^\ast)$,
\begin{equation}\label{eq:direction-moment}
I_{P_{x_\gamma}(t)}(F)=\int_0^{t\wedge T}\!\!F(P_{x_\gamma}(s))[\dot x_\gamma(s)]\,\dd s =\int_{[0,t]\times\Sigma}\!F(P_{x_\gamma}(s))[u]\,\dd\gamma(s,u),
\end{equation}
hence the running signature sees only the mean of the directions at each time.\\[-0.5em]

The set $\mathscr D$ is compact metrizable in the weak topology, since its underlying space is compact metric, the measures' total masses are bounded by $L$ and the allowed time marginals form a closed set. If $\gamma_j\rightharpoonup\gamma$ weakly, then $x_{\gamma_j}(t)\to x_\gamma(t)$ for every $t$ by \eqref{eq:mean-walk}, since $\gamma(\{t\}\times\Sigma)=0$. The common Lipschitz bound makes this convergence uniform, whence the running signatures thus converge uniformly in each word coordinate by Lemma\,\ref{lem:gl-is-compact}; in particular, $Q$ is continuous.\\[-0.5em]

The following lemma approximates $\gamma$ weakly by the direction graphs of reduced paths while keeping both the duration $T_\gamma$ and the first $N$ levels of $Q\gamma$ fixed.

\begin{lemma}[Exact Agreement Through Finitely Many Levels]\label{lem:correct-levels}
For every $\gamma\in\mathscr D$ and $N\ge1$, there is a sequence $(h_j)_{j\ge1}\subset K_L$ such that $(I_{h_j,N}, \ell(h_j)) = (I_{Q\gamma,N}, T_\gamma)$ and $\lim_{j\rightarrow\infty}\gamma_{h_j}=\gamma$ weakly.
If $T_\gamma>\ell(Q\gamma)$, the sequence $(h_j)$ can be chosen so that the shortest representatives $z_{h_j}$ are real analytic in arclength.
\end{lemma}
\begin{proof}
Set $x\coloneqq x_\gamma$, $T\coloneqq T_\gamma$, and $g\coloneqq Q\gamma$. If $\ell(g)=T$, equality throughout $\ell(g)\le\Var(x;[0,T])\le T$ implies unit speed a.e.\ on $[0,T]$ and $x=\bar z_g$ by Theorem\,\ref{thm:embedding}. Then $\gamma=\gamma_g$ since by \eqref{eq:mean-walk}
\begin{equation}
\int\!\|u-\dot x(t)\|^2\,\dd\gamma(t,u)=T-\int_0^T\!\!\|\dot x(t)\|^2\,\dd t=0.
\end{equation}
Suppose hence that $\ell(g)<T$, reserving some time for a correction to offset the error in the first $N$ levels introduced by approximation. By \eqref{cor:signatureTree:eq2} and \eqref{eq:chen} we have $ d_\nu(P_x(a),P_x(b))=\ell(P_x(a)^{-1}P_x(b))\le\Var(x;[a,b])\le b-a$, and we observe that for every $\varepsilon>0$ there is an interval $J=[a,b]\subset[0,T]$ such that
\begin{equation}\label{lem:correct-levels:aux1}
d_\nu(P_x(a),P_x(b))<b-a<\varepsilon.
\end{equation}
Otherwise, for some $\varepsilon>0$ we would have $d_\nu(P_x(a),P_x(b))=b-a$ whenever $0<b-a<\varepsilon$, whence $P_x$ would be locally isometric, so that if $P_x(s)=P_x(t)$ for some $s<t$ then we could choose such a pair with $t-s$ minimal by compactness, since necessarily $t-s\ge\varepsilon$. But then $P_x$ would trace a simple closed curve on $[s,t]$, which is impossible in the $\R$-tree of Proposition\,\ref{cor:signatureTree}. Hence $P_x$ would traverse the unique arc from $\one$ to $g$ at unit speed, implying $T=d_\nu(\one,g)=\ell(g)$ in contradiction to our assumption. Fix $J$ as in \eqref{lem:correct-levels:aux1}. Replacing this piece by a translate of $z_q$ for $q\coloneqq P_x(a)^{-1}P_x(b)$ preserves its signature and saves time $r\coloneqq b-a-\ell(q)>0$.

Let $G_N\coloneqq\exp(\mathfrak g_N)$ be the free step-$N$ nilpotent group over $V$, cf.\ \cite[Definition\,7.25 $\&$ Theorem\,7.30]{friz2010multidimensional}, and write $\pi_N\colon\mathcal G_\infty\ni q\mapsto(1,q^{(1)},\ldots,q^{(N)})\in G_N$ for the truncation map. We will use the time $r$ which we saved on $J$ to append to $z_q$ a unit-speed polygonal path whose truncated signature can be chosen arbitrarily in a neighbourhood of $\one$ in $G_N$. To construct such a path we concatenate finitely many excursions of the following form: Fix a polygonal path $\eta$, put $p\coloneqq\pi_N(S(\eta))$ and choose $c>0$ and $u\in\Sigma$. For $|s|<c$, traverse $\eta$, take two steps of increments $(c+s)u$ and $-(c-s)u$, and then traverse $\eta$ in reverse, all at unit speed. The duration $2\Var(\eta)+2c$ of traversal is independent of $s$, while by \eqref{eq:chen} the truncated signature varies with $s$ as
\begin{equation}\label{lem:correct-levels:aux2} 
p\exp((c+s)u)\exp(-(c-s)u)p^{-1}=p\exp(2su)p^{-1}.
\end{equation}
Differentiating \eqref{lem:correct-levels:aux2} with respect to $s$ at zero gives $2pup^{-1}$, and we claim that for every $\varepsilon>0$ these derivatives span $\mathfrak g_N$ as $u$ ranges over $\Sigma$ and $\eta$ ranges over polygonal paths of length less than $\varepsilon$. Indeed: For $v_1,\ldots,v_k\in V$ let $p(t_1,\ldots,t_k)\coloneqq\prod_{i=1}^k\exp(t_iv_i)$, which is the level-$N$-truncated signature of the polygonal path with successive increments $(t_iv_i)$ of length $\sum_{i=1}^k|t_i|\|v_i\| < \varepsilon$ for $t\coloneqq(t_1,\ldots,t_k)$ sufficiently close to zero. The span, being finite-dimensional and hence closed, thus contains the limits of the mixed difference quotients
\begin{equation}\label{lem:correct-levels:aux3}
\left.\partial_{t_1}\cdots\partial_{t_k}\big(p(t)up(t)^{-1}\big)\right|_{t=0}=[v_1,[\ldots,[v_k,u]\ldots]].
\end{equation}
Since $\Sigma$ spans $V$ and $V$ generates $\mathfrak g_N$ as a Lie algebra, the claim follows by repeated application of the Jacobi identity $[[v,A],B]=[v,[A,B]]-[A,[v,B]]$, which expresses every iterated bracket of generators as a linear combination of the right-nested brackets in \eqref{lem:correct-levels:aux3}.

Let us now choose a basis $(p_iu_ip_i^{-1})_{i\in[D]}$ of $\mathfrak g_N$ ($D\coloneqq \dim(\mathfrak g_N)$) using paths of combined length $\lambda<r/2$. With $c\coloneqq(r-2\lambda)/(2D)$, we for this concatenate the $D$ excursions described above, taking $(\eta,u,s)=(\eta_i,u_i,s_i)$ in the $i^{\mathrm{th}}$ excursion, where $\pi_N(S(\eta_i))=p_i$ and $|s_i|<c$. At unit speed the resulting path has duration $2\lambda+2Dc=r$ and the truncated signature $H(s)\coloneqq\prod_{i=1}^D p_i\exp(2s_i u_i)p_i^{-1}$, with $H(0)=\one$ and $\partial_{s_i}H(0)=2p_iu_ip_i^{-1}$. 
Since the differential of $\log(H)\colon(-c,c)^D\to\mathfrak g_N$ at zero maps the standard basis of $\R^D$ to a basis of $\mathfrak g_N$, the inverse function theorem yields a continuous map $s\colon B_\delta\to(-c,c)^D$ on some closed ball $B_\delta\coloneqq\{y\in\mathfrak g_N\,|\,\|y\|\le\delta\}$, $\delta>0$, such that
\begin{equation}\label{lem:correct-levels:aux4}
H(s(y))=\exp(y) \quad\text{for each } \ y\in B_\delta.
\end{equation}
Hence every $\exp(y)$ with $y\in B_\delta$ is realized by a polygonal path of length $r$ with fixed directions and positive step durations depending continuously on $y$. Since this construction works for every $r>0$, this shows that any sequence of truncated signatures which converge to $\one$ in $G_N$ can be realized by \mbox{paths whose lengths go to zero.}

For a unit-speed path $w\colon[0,\lambda]\to V$ let us denote by 
\begin{equation}
\mu_{w,c}\coloneqq(t\mapsto(c+t,\dot w(t)))_\#(\dd t|_{[0,\lambda]})
\end{equation}
the graph measure of its velocity when the traversal starts at time $c$, and for $y\in B_\delta$ let $w_y\colon[0,r]\to V$ be the polygonal path obtained by concatenating at unit speed the $D$ excursions above with parameters $(s_1,\ldots,s_D)=s(y)$. Then $\pi_N(S(w_y))=H(s(y))=\exp(y)$ by \eqref{lem:correct-levels:aux4}. Since $\ell(q)+r=b-a$, we can traverse $z_q$ on $[a,b-r]$ and $w_y$ on $[b-r,b]$, both at unit speed, and accordingly put
\begin{equation} 
\gamma_y\coloneqq\gamma|_{([0,T]\setminus J)\times\Sigma} +\mu_{z_q,a}+\mu_{w_y,b-r}\in\mathscr D.
\end{equation} 
(Indeed, $\gamma_y$ is a positive Borel measure with time marginal $(\operatorname{pr}_1)_\#\gamma_y =\dd t|_{[0,T]\setminus J}+\dd t|_{[a,b-r]}+\dd t|_{[b-r,b]} =\dd t|_{[0,T]}$, so $\gamma_y\in\mathscr D$ with $T_{\gamma_y}=T$.) Since $P_x(a)q=P_x(b)$, Chen's identity \eqref{eq:chen} then gives that
\begin{equation}
\pi_N(Q\gamma_y)=A\exp(y)B \quad\text{and}\quad A\coloneqq\pi_N(P_x(b)) \quad\text{and}\quad B\coloneqq\pi_N(P_x(b)^{-1}g) \quad\text{and}\quad AB=\pi_N(g).
\end{equation}
Hence at $y=0$, the modified mean path $x_{\gamma_0}$ and the original mean path $x_\gamma$ have identical signatures $\pi_N(S(x_{\gamma_0}))=AB=\pi_N(S(x_\gamma))$ through level $N$. To restore this agreement after approximation, we keep $J$ and $B_\delta$ fixed and uniformly-in-$[y\in B_\delta]$ approximate the measures $\gamma_y$ weakly, choosing $y$ only afterwards to restore exact agreement with $\pi_N(g)$. To this end, we first approximate $\gamma_y$ by the graph measure of a piecewise constant unit velocity $u_{j,y}\colon[0,T]\to\Sigma$: on $[b-r,b]$ we simply set $u_{j,y}(t)\coloneqq\dot w_y(t-b+r)$ a.e., while on the remaining two intervals $[0,b-r]$ and $[b,T]$ the measure $\gamma_y$ is independent of $y$ whence we can define $u_{j,y}$ there by choosing the same velocity simultaneously for all $y\in B_\delta$ as follows: 

Partition the intervals $[0,b-r]$ and $[b,T]$ into subintervals $I$, and partition $\Sigma$ into Borel sets $C$, such that each rectangle $I\times C$ has diameter at most $1/j$, then choose a direction $u_C\in C$ for each $C$. Since
\begin{equation} 
\sum_C\gamma_y(I\times C)=\gamma_y(I\times\Sigma)=|I|,
\end{equation}
we can then divide each $I$ into consecutive intervals $I_C$ of lengths $\gamma_y(I\times C)$ and set $u_{j,y}\coloneqq u_C$ on $I_C$. The graph measure $\eta_{j,y}\coloneqq(t\mapsto(t,u_{j,y}(t)))_\#(\dd t|_{[0,T]})$ of $u_{j,y}$ then agrees with $\gamma_y$ on $[b-r,b]\times\Sigma$ and satisfies
\begin{equation} 
\eta_{j,y}(I\times C)=|\{t\in I\mid u_{j,y}(t)\in C\}|=|I_C|=\gamma_y(I\times C)
\end{equation}
for every rectangle $I\times C$ of the partition. Hence for every $f\in C([0,L]\times\Sigma)$ with modulus of continuity $\omega_f$,
\begin{equation}\label{lem:correct-levels:aux6} 
\sup_{y\in B_\delta}\left|\int\!f\,\dd\eta_{j,y}-\int\!f\,\dd\gamma_y\right|\le T\,\omega_f(1/j)\longrightarrow0,
\end{equation}
implying that $\eta_{j,y}\rightharpoonup \gamma_y$, uniformly in $y$. Note, however, that the polygonal paths obtained by integrating $u_{j,y}$ do not need to be reduced. To remedy this, we approximate $u_{j,y}$ in $L^1([0,T];V)$ by analytic unit velocities, uniformly in $y$ and with continuous dependence on $y$. 

Fix $j$. In subdividing each $I$ we need to consider only those $C$ for which $|I_C|=\gamma_y(I\times C)>0$; note that this choice is independent of $y$, and the step durations of $w_y$ are strictly positive by construction. Combining consecutive intervals on which $u_{j,y}$ takes the same value gives a subdivision $0=t_0(y)<t_1(y)<\cdots<t_m(y)=T$ with $u_{j,y}(t)=\xi_k$ for $t_{k-1}(y)<t<t_k(y)$, for $\xi_1,\ldots,\xi_m\in\Sigma$ independent of $y$. Since the step durations depend continuously on $y$, so do the jump times $t_k(y)$, and by compactness we have that
\begin{equation} 
\lambda_\ast\coloneqq\min_{1\le k\le m}\min_{y\in B_\delta}\big(t_k(y)-t_{k-1}(y)\big)>0.
\end{equation}
Choosing $0<\varepsilon_j<\tfrac12\min\{\lambda_\ast,1/(jm)\}$, then for every $y\in B_\delta$ the intervals $J_k(y)\coloneqq[t_k(y)-\varepsilon_j,t_k(y)+\varepsilon_j]$ $(1\le k<m)$ are disjoint, contained in $[0,T]$ and of total length $2(m-1)\varepsilon_j<1/j$. Since $d\ge2$, we can for each $1\le k<m$ choose a continuous arc $\alpha_k\colon[-1,1]\to\Sigma$ to join $\xi_k$ to $\xi_{k+1}$. Interpolating across each jump by setting $\tilde u_j(t,y)\coloneqq\alpha_k\big((t-t_k(y))/\varepsilon_j\big)$ if $t\in J_k(y)$ and $\tilde u_j(t,y)\coloneqq u_{j,y}(t)$ otherwise, then gives a jointly continuous velocity on $[0,T]\times B_\delta$ by continuity of the jump times. We can then choose a vector polynomial $p_j$ in $(t,y)$ with $\|p_j-\tilde u_j\|_\infty<1/(2j)$ by Stone-Weierstrass, and, to obtain real analytic arclength paths, set
\begin{equation}
v_j(t,y)\coloneqq\frac{p_j(t,y)}{\|p_j(t,y)\|} \quad\text{and}\quad x_{j,y}(t)\coloneqq\int_0^t\!v_j(s,y)\,\dd s \quad\text{and}\quad h_j(y)\coloneqq S(x_{j,y}).
\end{equation}
Since $\|\tilde u_j(t,y)\|=1$, the polynomial $p_j$ is nowhere zero and $\|v_j-\tilde u_j\|_\infty\le2\|p_j-\tilde u_j\|_\infty<1/j$. Moreover, $\tilde u_j(\cdot,y)$ differs from $u_{j,y}$ by at most $2$ on the intervals $J_k(y)$ and agrees with it elsewhere. Hence
\begin{equation}\label{lem:correct-levels:aux5}
\sup_{y\in B_\delta}\int_0^T\!\!\|v_j(t,y)-u_{j,y}(t)\|\,\dd t \le\frac{T+2}{j}\longrightarrow0.
\end{equation}
Since $p_j(\cdot,y)$ is polynomial and nowhere zero, its normalization $v_j(\cdot,y)$ is real analytic and of unit norm, so its antiderivative $x_{j,y}$ is real analytic and of unit speed. In particular, for every $t_0\in[0,T]$ the map $t\mapsto\langle x_{j,y}(t),v_j(t_0,y)\rangle$ has derivative one at $t_0$ and is therefore strictly increasing in a neighbourhood of $t_0$. Thus $x_{j,y}$, and hence its running signature, is locally injective. The same tree argument shows that the running signature is globally injective, implying that $x_{j,y}=z_{h_j(y)}$ by Theorem\,\ref{thm:embedding}.

But since $x_{j,y}=z_{h_j(y)}$, the measure $\gamma_{h_j(y)}$ is precisely the graph measure of $v_j(\cdot,y)$, cf.\ \eqref{eq:mean-walk}. Thus, writing $d_{\rm BL}$ for the bounded Lipschitz metric,\footnote{That is, $\mathscr{D}^{\times 2}\ni (\gamma, \eta)\mapsto d_{\rm BL}(\gamma,\eta)\coloneqq\sup_{f\in\mathcal F_{\rm BL}}\!\left|\int\!f\,\dd\gamma-\int\!f\,\dd\eta\right|$  for $\mathcal F_{\rm BL}\coloneqq\{f\colon[0,L]\times\Sigma\to\R\mid\|f\|_\infty\le1,\ \Lip(f)\le1\}$.} the above estimates \eqref{lem:correct-levels:aux5} and \eqref{lem:correct-levels:aux6} give that
\begin{equation}\label{lem:correct-levels:aux7}
d_{\rm BL}(\gamma_{h_j(y)},\gamma_y) \le\int_0^T\!\|v_j(t,y)-u_{j,y}(t)\|\,\dd t +d_{\rm BL}(\eta_{j,y},\gamma_y) \le\frac{T+2}{j}+\frac{T}{j}\longrightarrow0
\end{equation}
uniformly in $y\in B_\delta$. Since $d_{\rm BL}$ metrizes weak convergence on $\mathscr D$, the continuous map $\pi_N\circ Q$ is uniformly continuous on the compact metric space $(\mathscr D,d_{\rm BL})$. Hence, and on recalling from \eqref{eq:mean-walk} that $Q\gamma_h=S(x_{\gamma_h})=S(\bar z_h)=h$ for every $h\in K_L$, the uniform estimate \eqref{lem:correct-levels:aux7} implies that
\begin{equation} 
\pi_N(h_j(y))=\pi_N(Q\gamma_{h_j(y)})\longrightarrow\pi_N(Q\gamma_y)=A\exp(y)B \qquad\text{uniformly in }y\in B_\delta
\end{equation}
as $j\rightarrow\infty$. Equivalently, the continuous maps $F_j\colon B_\delta\to\mathfrak g_N$ defined by
\begin{equation}
F_j(y)\coloneqq\log\big(A^{-1}(\pi_N(h_j(y)))B^{-1}\big)
\end{equation}
converge uniformly to the identity. We now return to the choice of $y$ that we left open before the approximation \eqref{lem:correct-levels:aux7}. At $y=0$ we had $\pi_N(Q\gamma_0)=\pi_N(g)$, while for the approximating paths we have so far only that $\pi_N(h_j(0))\to\pi_N(g)$. Obtaining the exact agreement $\pi_N(h_j(y))= \pi_N(g)=AB$ that the lemma requires means finding a zero of $F_j$, or equivalently a fixed point $y_j$ of $\phi_j : y\mapsto y-F_j(y)$. But since $F_j\rightarrow \mathrm{id}_{B_\delta}$ uniformly, the map $\phi_j$ sends $B_\delta$ into itself for all sufficiently large $j$, the existence of such a $y_j$ is guaranteed by Brouwer's fixed point theorem. Setting $h\coloneqq h_j(y_j)$, we consequently have $\pi_N(h)=\pi_N(g)$ and $\ell(h)=T$ and
\begin{equation} 
d_{\rm BL}(\gamma_h,\gamma) \le d_{\rm BL}(\gamma_h,\gamma_{y_j}) +d_{\rm BL}(\gamma_{y_j},\gamma) \le |J|+\|\gamma_{y_j}-\gamma\|_{\TV} \le |J|+\gamma_{y_j}(J\times\Sigma)+\gamma(J\times\Sigma) =3|J|,
\end{equation}
where we used the triangle inequality, the choice of $j$ in \eqref{lem:correct-levels:aux7} and the bound $d_{\rm BL}\le\|\cdot\|_{\TV}$, together with the fact that $\gamma_{y_j}$ and $\gamma$ agree outside $J\times\Sigma$ and both assign mass $|J|$ there by their common time marginal. Since we can choose intervals $J_n=[a_n,b_n]\subset[0,T]$ with $d_\nu(P_x(a_n),P_x(b_n))<b_n-a_n<1/n$ by \eqref{lem:correct-levels:aux1}, the above construction gives $h_n\in K_{L,N}(g)$ with $\ell(h_n)=T$ and $d_{\rm BL}(\gamma_{h_n},\gamma)\le3|J_n|\to0$, proving the lemma.
\end{proof}

\noindent
We can now finally describe the range of values compatible with the first $N$ levels of a given signature: 

For $\Phi\in C(\mathscr D;\R)$, let $A(g)\coloneqq\Phi(\gamma_g)$. Then
\begin{equation}\label{eq:compatible-values}
\overline{A(K_{L,N}(g))}=\Phi(Q^{-1}(K_{L,N}(g))) \quad\text{and}\quad \bigcap_{N\ge1}\overline{A(K_{L,N}(g))}=\Phi(Q^{-1}(g)).
\end{equation}
Indeed: Since $Q\gamma_h=h$, the right-hand side of the first equality is a compact set containing $A(K_{L,N}(g))$. Conversely, for every $\gamma$ with $Q\gamma\in K_{L,N}(g)$, Lemma\,\ref{lem:correct-levels} gives $h_j\in K_{L,N}(g)$ with $\gamma_{h_j}\rightharpoonup\gamma$, hence $A(h_j)\to\Phi(\gamma)$. Since the sets $Q^{-1}(K_{L,N}(g))$ decrease to $Q^{-1}(g)$, the second equality follows by compactness.\\[-0.5em]

In fact, $\Phi(Q^{-1}(g))$ consists of precisely the limits of convergent sequences $(A(h_j))$ with $h_j\to g$. Indeed, by compactness of $\mathscr D$ the sequence $(\gamma_{h_j})$ has a weak accumulation point $\gamma$, which satisfies $Q\gamma=g$ by continuity of $Q$ and $\Phi(\gamma)=\lim_j A(h_j)$ by continuity of $\Phi$. Conversely, given $\gamma\in Q^{-1}(g)$ we can find for each $j$ some $h_j\in K_{L,j}(g)$ with $d_{\rm BL}(\gamma_{h_j},\gamma)<1/j$ by Lemma \ref{lem:correct-levels}, for which then $h_j\to g$ since each signature level eventually agrees with that of $g$, and $A(h_j)\to\Phi(\gamma)$. Consequently,
\begin{equation}\label{eq:limiting-oscillation}
\operatorname{osc}_{h\in K_{L,N}(g)}A(h) \,\downarrow\,\operatorname{osc}_{Q\gamma=g}\Phi(\gamma)\,\big(\!=\operatorname{diam}\Phi(Q^{-1}(g))\big)\qquad(N\to\infty),
\end{equation}
with limit zero precisely when $A$ is continuous at $g$.\\[-0.5em]

By the argument preceding \eqref{eq:fibre-field-bound}, the midpoint between the least and greatest compatible limits minimizes the worst-case absolute error over those limits. We show that every value between these extremes is itself a compatible limit. The same holds at any given reduced length $T$, with both extremes then taken under the constraint $\ell(h)=T$.

\begin{proposition}[The Interval of Compatible Limits]\label{prop:compatible-limits}
Let $g\in K_L$, $\Phi\in C(\mathscr D;\R)$ and $A(h)\coloneqq\Phi(\gamma_h)$, and for every $T\in[\ell(g),L]$ define $\mathscr D_T(g)\coloneqq\{\gamma\in Q^{-1}(g)\mid T_\gamma=T\}$.
Then the limiting range $\Phi(Q^{-1}(g))$ in \eqref{eq:compatible-values} and its fixed-length counterpart $\bigcap_{N\ge1}\overline{\{A(h)\mid h\in K_{L,N}(g),\ \ell(h)=T\}}=\Phi(\mathscr D_T(g))$ are nonempty closed intervals. Moreover, the sets $Q^{-1}(g)$ and each $\mathscr D_T(g)$ are path connected.
\end{proposition}
\begin{proof}
A number $a\in\R$ belongs to the proposition's intersection precisely when there is $(h_N)\subset K_L$ such that
\begin{equation} 
\pi_N(h_N)=\pi_N(g) \qquad\text{and}\qquad \ell(h_N)=T\quad(N\ge1)\qquad\text{and}\qquad A(h_N)\longrightarrow a.
\end{equation}
Indeed, at each depth $N$ we may choose $h_N$ with $|A(h_N)-a|<1/N$, and the converse follows since the fibres $K_{L,N}(g)$ decrease with $N$. By compactness of $\mathscr D$, some subsequence of $(\gamma_{h_N})$ converges weakly to a measure $\gamma$, and since $Q\gamma_{h_N}=h_N$ agrees with $g$ eventually at every level, continuity of $Q$, total mass and $\Phi$ thus gives $Q\gamma=g$ and $T_\gamma=T$ as well as $\Phi(\gamma)=a$. Conversely, given $\gamma\in\mathscr D_T(g)$, we can apply Lemma \ref{lem:correct-levels} at each depth $N$ to choose $h_N\in K_{L,N}(g)$ with $\ell(h_N)=T$ and $d_{\rm BL}(\gamma_{h_N},\gamma)<1/N$, from where $A(h_N)\to\Phi(\gamma)$, proving the fixed-length identity. 

To prove path connectedness we use the tree structure of the signature space (Proposition \ref{cor:signatureTree}, see also \cite{ledonne2021space}). Fix $\gamma\in\mathscr D_T(g)$. The idea is to replace successively longer terminal portions of the mean path by the shortest continuation to $g$, followed by a waiting period. For $s\in[0,T]$ put $q_s\coloneqq P_{x_\gamma}(s)^{-1}g$. Since $P_{x_\gamma}$ is $1$-Lipschitz in $d_\nu$ and $P_{x_\gamma}(T)=g$, then $\ell(q_s)=d_\nu(P_{x_\gamma}(s),g)\le T-s$, whence we can follow $\gamma$ up to time $s$, traverse $z_{q_s}$ at unit speed and spend the remaining time at rest. Assigning equal weights to $\pm e_1$ during the wait, set
\begin{equation}
\gamma^{(s)}\coloneqq\gamma|_{[0,s]\times\Sigma}+\mu_{z_{q_s},s}+\dd t|_{[s+\ell(q_s),T]}\otimes\rho\qquad\text{for}\quad \rho\coloneqq\tfrac12(\delta_{e_1}+\delta_{-e_1}).
\end{equation}
Since the three time marginals sum to $\dd t|_{[0,T]}$ and \eqref{eq:chen} gives $Q\gamma^{(s)}=P_{x_\gamma}(s)q_s=g$, we have $\gamma^{(s)}\in\mathscr D_T(g)$.

To verify weak continuity in $s$, let $s_j\to s$. Then $q_{s_j}\to q_s$ coordinatewise and $\ell(q_{s_j})\to\ell(q_s)$ by the distance formula above, which implies that every weak accumulation point $\eta$ of $(\gamma_{q_{s_j}})$ satisfies $Q\eta=q_s$ and $T_\eta=\ell(q_s)$. 
The equality case in the proof of Lemma \ref{lem:correct-levels} gives $\eta=\gamma_{q_s}$, and by compactness of $\mathscr D$ we have the weak convergence $\gamma_{q_{s_j}}\!\rightharpoonup\gamma_{q_s}$. Uniform continuity of the test functions gives the same convergence after shifting the time origins from $0$ to $s_j$ and $s$, respectively; continuity for the other two terms in $\gamma^{(s)}$ holds since their interval endpoints vary continuously and their time marginals are atomless. 

As $s$ decreases from $T$ to zero, the measures $\gamma^{(s)}$ thus trace a continuous path in $\mathscr D_T(g)$ from
\begin{equation} 
\gamma^{(T)}=\gamma\quad\text{to}\quad \gamma^{(0)}=\gamma_g+\dd t|_{[\ell(g),T]}\otimes\rho.
\end{equation}
Since the latter measure belongs to $\mathscr D_T(g)$ for every $T\in[\ell(g),L]$ and is independent of the initial choice of $\gamma$, each set $\mathscr D_T(g)$ is therefore nonempty and path connected. As the duration $\tau$ of the final wait decreases from $T-\ell(g)$ to zero, the measure $\gamma_g+\dd t|_{[\ell(g),\ell(g)+\tau]}\otimes\rho$ traces a continuous path in $Q^{-1}(g)$ from $\gamma^{(0)}$ to $\gamma_g$.

Finally, $Q^{-1}(g)$ and $\mathscr D_T(g)$ are closed in the compact space $\mathscr D$ by continuity of $Q$ and of the map $\gamma\mapsto T_\gamma=\gamma([0,L]\times\Sigma)$, whence their images under $\Phi$ are nonempty compact connected subsets of $\R$, hence closed intervals.
\end{proof}

\noindent
Prescribing the length can narrow the limiting range. For $\Phi(\gamma)=T_\gamma$ we have $A(h)=\ell(h)$, and its compatible limits fill the interval $[\ell(g),L]$ when the reduced length of the compatible paths may vary, and they reduce to $\{T\}$ when that reduced length is prescribed as $\ell(h)=T$ at every level $N$.\\[-0.5em]

While in Proposition \ref{prop:compatible-limits} we took limits of $A(h_N)$ with $h_N\in K_{L,N}(g)$ allowed to vary with $N$, we can also recover $A(g)$ itself from the successive truncations $I_{g,N}$ of the same $g$.

\begin{lemma}[Pointwise Recovery]\label{lem:pointwise-recovery}
Let $\Phi\in C(\mathscr D;\R)$ and $A(g)\coloneqq\Phi(\gamma_g)$. There exist polynomials $\mathfrak{p}_N\colon\mathcal V_{N-1}^\ast\to\R$ such that for every $g\in K_L$ and every sequence $(a_N)\subset\mathcal V_{N-1}^\ast$ we have, as $N\rightarrow\infty$, that
\begin{equation}
\|a_N-I_{g,N}\|\rightarrow0\quad\text{implies}\quad p_N(a_N)\rightarrow A(g).
\end{equation}
In particular, $A$ is Borel measurable as a pointwise limit of word polynomials.
\end{lemma}
\begin{proof}
Theorem \ref{thm:finite-inverse} recovers the velocity $\dot{\bar z}_g$ in $L^1([0,L];V)$, including zero velocity after stopping. Let us first recover the graph measure of this velocity on $[0,L]$. Writing $\bar B=\{v\in V\,|\,\|v\|\le1\}$ for the closed unit ball, note that positive measures on $[0,L]\times\bar B$ with time marginal $\dd t$ form a compact space $\mathscr M$ under $d_{\rm BL}$. Padding by zero embeds $\mathscr D$ in $\mathscr M$ by $\gamma\mapsto\hat\gamma$, where
\begin{equation}
\hat\gamma\coloneqq\gamma+\dd t|_{(T_\gamma,L]}\otimes\delta_0,\qquad
\text{in particular}\quad \hat\gamma_g=(t\mapsto(t,\dot{\bar z}_g(t)))_\#\dd t.
\end{equation}
This map is continuous since $T_\gamma$ is the total mass, and on its image restriction to unit velocities recovers $\gamma$.

For $a\in\mathcal V_{N-1}^\ast$ take $z_a$ from \eqref{eq:observed-path} with $b=N-1$, where $z_a$ is then polygonal by \eqref{eq:random-grid:aux1} and \eqref{eq:cutoff-polynomials}. With $\Pi$ the nearest-point projection onto $\bar B$, let $\mathcal G_N(a)=(t\mapsto(t,\Pi\dot z_a(t)))_\#\dd t$. Then since $\Pi$ is $1$-Lipschitz and fixes $\dot{\bar z}_g$ a.e., comparing $1$-Lipschitz tests at equal times and using \eqref{eq:recovery-noise} gives that
\begin{equation}\label{lem:pointwise-recovery:aux1}
d_{\rm BL}(\mathcal G_N(a),\hat\gamma_g) \le\int_0^L\!\!\|\dot z_a-\dot{\bar z}_g\|\,\dd t =\Var(z_a-\bar z_g) \le\|a-I_{g,N}\|+\Var(z_{g,N-1}-\bar z_g),
\end{equation}
where $\Var(z_{g,N-1}-\bar z_g)\to0$ by Theorem \ref{thm:finite-inverse}\,\ref{thm:finite-inverse:it2}. Likewise $d_{\rm BL}(\mathcal G_N(a),\mathcal G_N(a'))\le\Var(z_a-z_{a'})\le\|a-a'\|$.

Restriction to unit velocities need not preserve weak convergence on $\mathscr M$. For instance, it sends the graph measure of $(1-1/n)e_1$ to zero for every $n\ge1$ but leaves the weak limit, the graph measure of $e_1$, unchanged.

To recover $A(g)$, however, it suffices to extend the scalar function $\hat\gamma\mapsto\Phi(\gamma)$ continuously to $\mathscr M$. Since $\mathscr D$ is compact, the embedding $\gamma\mapsto\hat\gamma$ is a homeomorphism onto a closed subset of $\mathscr M$. Tietze's extension theorem therefore gives $\tilde\Phi\in C(\mathscr M;\R)$ with $\tilde\Phi(\hat\gamma)=\Phi(\gamma)$ for every $\gamma\in\mathscr D$.

Choosing a polynomial $p_N$ to approximate the continuous function $\widetilde\Phi\circ\mathcal G_N$ within $1/N$ on the compact ball $\|a\|\le L+1$ (Stone-Weierstrass), we see that: if $\|a_N-I_{g,N}\|\to0$, then $a_N$ eventually lies in this ball since $\|I_{g,N}\|\le L$. The estimate \eqref{lem:pointwise-recovery:aux1} then gives $\mathcal G_N(a_N)\rightharpoonup\hat\gamma_g$ and thus $\lim_{N\rightarrow\infty}p_N(a_N)=\tilde\Phi(\hat\gamma_g)=\Phi(\gamma_g)=A(g)$; the same polynomials work for every $g$. Since $\mathfrak{p}_N(g)\coloneqq p_N(I_{g,N})$ is a word polynomial -- possibly of degree greater than $N$ -- by the shuffle identity, $A$ is Borel measurable.
\end{proof}

\subsection{Length, Stopping, and the First Time Moment}\label{sec:compatible-lengths}
Theorem \ref{thm:finite-inverse} recovers $\bar z_g$ in variation for each fixed $g\in K_L$ as $N\to\infty$. We now ask what accuracy the first $N$ levels guarantee uniformly over $K_L$. 

The following example shows that knowing the first $N$ levels gives the same optimal worst-case error as knowing only the bound $\ell(g)\le L$, whether we estimate $\ell(g)$ or $\bar z_g^i(L/2)$ or the path $\bar z_g$ in variation.

\begin{example}[Sharp Errors for Vanishing Observations]\label{ex:vanishing-observations}
Fix $N\ge1$ and $i\in[d]$, and consider first the fibre $K_{L,N}(\one)$, on which the first $N$ signature levels vanish. Recall the paths $x_\pm : [0,L]\ni t \mapsto \pm\min\{t,L-t\}e_i$ introduced just after \eqref{eq:fibre-field-bound}, which each retrace their outward segment and hence has signature $\one$. Applying Lemma \ref{lem:correct-levels} to their velocity graphs and using \eqref{eq:mean-walk} yields, for each sign, a sequence of signatures $(h_j^\pm)_j$ with
\begin{equation}
h_j^\pm\in K_{L,N}(\one) \quad\text{and}\quad \ell(h_j^\pm)=L \qquad\text{and}\qquad z_{h_j^\pm}\rightarrow x_\pm\quad\text{uniformly on }[0,L].
\end{equation}
Since $\ell(\one)=0$, the least and greatest reduced lengths on this fibre are $0$ and $L$, and the optimal length estimate is therefore $L/2$ with worst-case error $L/2$.

The same paths give sharp error bounds for the $i^{\mathrm{th}}$ path coordinate at time $L/2$ and for the entire reduced path: defining $w_j\coloneqq z_{h_j^+}-z_{h_j^-}$, then since $w_j(0)=w_j(L)=0$, the partition $\{0,L/2,L\}$ of $[0,L]$ gives
\begin{equation}
|w_j^i(L/2)|\rightarrow L \qquad\text{and}\qquad \Var(w_j)\ge 2\|w_j(L/2)\|\longrightarrow 2L\,;
\end{equation}
every rule based on the first $N$ levels gives the same answer for $h_j^+$ and $h_j^-$. By the triangle inequality its error on at least one of the two paths is at least half the distance between the two target values, whence the worst-case error is at least $L/2$ for the $i^{\mathrm{th}}$ coordinate at time $L/2$ and at least $L$ for the path in variation. Since $|\bar z_h^i(L/2)|\le L/2$ and $\Var(\bar z_h)\le L$, reporting zero in the first case and the constant zero path in the second case attains these bounds on all of $K_L$. \hfill $\bdiam$
\end{example}

\begin{figure}[!t]
\includegraphics[width=\linewidth]{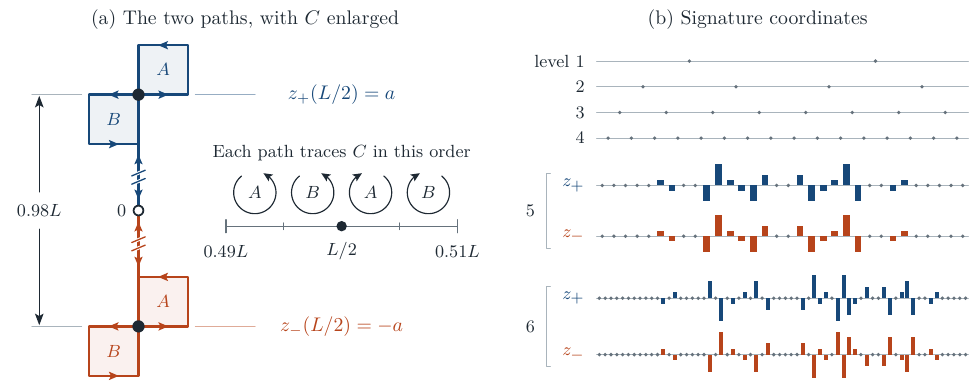}
\caption[Equal levels and distant midpoints]{\small\itshape
Two reduced paths of length $L$ agree through level five but have midpoints $0.98L$ apart.
\emph{(a)} From $0$ the blue path goes up to $a=0.49L\,e_2$ and the red path down to $-a$. At the black dots both paths go around $A$ then $B$ anticlockwise, as shown. Each side has length $L/800$, so both paths are back at their dots at $t=0.49L+8\tfrac{L}{800}=L/2$. They now go around $A$ then $B$ clockwise to complete $C$ (Figure~\ref{fig:three-records}), then retrace their straight segments to $0$.
\emph{(b)} Signature coordinates in lexicographic order, one scale per level. Dots mark zeros. Levels one to four vanish. Level five agrees and level six changes sign.
Any midpoint estimate from the first five levels errs by at least $0.49L$ on one path.}
\label{fig:shared-levels}
\end{figure}

In Figure \ref{fig:shared-levels} we place the same loop $C$ at $a=0.49L\,e_2$ and at $-a$. The two square loops which form the commutator $C$ have zero first level and the same second level, and their signatures therefore commute through level four. By \eqref{eq:chen}, $S(z_\pm)=\exp(\pm a)S(C)\exp(\mp a)$, so the fifth level of both paths is that of $C$; for instance, the common coordinate of the word $11212$ is $(L/800)^5$.\\[-0.5em]

For general data $I_{g,N}$, the greatest compatible length is still $L$. Now to study the least compatible length, we compare the minimum norm among all extensions of $I_{g,N}$ to $C(K_L;V^\ast)$ with the minimum norm among extensions of the form $I_h$ with $h\in K_L$.
\begin{proposition}[Compatible Lengths]\label{prop:compatible-lengths}
For $m_N(g)\coloneqq\min_{h\in K_{L,N}(g)}\ell(h)$, we have $\{\ell(h)\mid h\in K_{L,N}(g)\}=[m_N(g),L]$ and $\tau_N(g)\le m_N(g)\le\ell(g)$.
Moreover, for all $g\in K_L$ the oscillation of the reduced length satisfies
\begin{equation}
\operatorname{osc}_{h\in K_{L,N}(g)}\ell(h)=L-m_N(g)\,\downarrow\, L-\ell(g)\quad(N\to\infty).
\end{equation}
\end{proposition}
\begin{proof}
Among vector measures extending $I_{g,N}$ the least variation is $\tau_N(g)=\|I_{g,N}\|$ by Hahn-Banach and Singer, and among history measures it is $m_N(g)$ by lower semicontinuity of $\ell(h)=\|I_h\|$ on the compact fibre.

At a minimizer $h$, append to $\gamma_h$ a wait of any duration up to $L-\ell(h)$ with equal weights on $\pm e_1$. Since this preserves the mean path, then Lemma \ref{lem:correct-levels} realizes every such length. By nesting and $\tau_N(g)\uparrow\ell(g)$ from Lemma \ref{lem:clock-lag}, we get $m_N(g)\uparrow\ell(g)$ and the asserted limit.
\end{proof}
\noindent 
Replacing a path $x$ by its reduced representative $z_{S(x)}$ (thus removing any tree-like `detours' of the path) preserves its full signature and cannot increase its length. Thus $m_N(g)$ is the least length of any path whose signature agrees with $g$ through level $N$, i.e.\ the Carnot-Carathéodory norm of $\pi_N(g)$ \cite[Theorem~7.32]{friz2010multidimensional}.

A brief example shows that even for $N=2$ the least norm $\tau_N(g)$ of an extension of $I_{g,N}$ can be strictly smaller than the least compatible path length $m_N(g)$.
\begin{example}[Minimum Variation and Minimum Length]\label{ex:square-minima}
Let $g$ be the signature of a positively oriented square of side $a=L/4$ in the plane spanned by $e_1$ and $e_2$. Then among the vector measures extending $I_{g,2}$ a measure supported on four points minimizes total variation, while among the paths with the same first two signature levels a circle minimizes length. Indeed: Identify $V^\ast\cong V$ and let $J\colon V\to V$ be the positive quarter turn in this plane, set to zero on its orthogonal complement (i.e., $J=\bigl(\begin{smallmatrix}0&-1\\1&0\end{smallmatrix}\bigr)\oplus 0_{d-2}$ in the standard basis).

The fields in $\mathcal V_1$ are precisely the affine tests $F(q)=Aq^{(1)}+b$. So $I_{g,2}(F)=a^2(A_{21}-A_{12})$, since for our square example we have $\int x^1\,\dd x^2=-\int x^2\,\dd x^1=a^2$. The same value is obtained by integrating $F$ against
\begin{equation}
\mu_\ast\coloneqq\frac{a^2}{2L}\sum_{i=1}^2 Je_i\big(\delta_{\exp(Le_i)}-\delta_{\exp(-Le_i)}\big).
\end{equation}
Indeed, since $F(\exp(Le_i))-F(\exp(-Le_i))=2LAe_i$ and $Je_1=e_2$, $Je_2=-e_1$ we have that $\int F\,\dd\mu_\ast =\frac{a^2}{2L}\sum_{i=1}^2\langle 2LAe_i,Je_i\rangle
=a^2\big(\langle Ae_1,e_2\rangle-\langle Ae_2,e_1\rangle\big) =a^2(A_{21}-A_{12})=I_{g,2}(F)$. Now for $F_\ast(q)=Jq^{(1)}/L$ we have $\|F_\ast\|_\infty=1$, whence $\frac{2a^2}{L}=I_{g,2}(F_\ast)\le\tau_2(g)\le\|\mu_\ast\|_{\TV}=\frac{2a^2}{L}$ and thus $\tau_2(g)=L/8$.

Let now $x\colon[0,T]\to V$ be a unit-speed path with the same first two signature levels as the square. The first level gives $x(T)=x(0)$ and the nonzero second level implies $T>0$, and subtracting the mean of $x$ gives $y(t)\coloneqq x(t)-T^{-1}\int_0^T x(s)\,\dd s$. Since $x$ is closed, $\int\langle Jy,\dd y\rangle=\int\langle Jx,\dd x\rangle$, so by Cauchy-Schwarz and Parseval,
\begin{equation}
2a^2=L I_g(F_\ast)=\int_0^T\!\!\langle Jy,\dot y\rangle\,\dd t\le\|y\|_2\|\dot y\|_2
\le \frac{T}{2\pi}\|\dot y\|_2^2=\frac{T^2}{2\pi}.
\end{equation}
The second inequality follows by Parseval since $y$ has mean zero and every nonzero frequency of its $T$-periodic extension has modulus at least $2\pi/T$, implying that every compatible path has length $T\ge 2\sqrt\pi\,a$. A counterclockwise circle of radius $a/\sqrt\pi$ based at zero in the same plane attains this bound, and like the square, it is closed and encloses signed area $a^2$, hence has the same first two signature levels. Thus $m_2(g)=2\sqrt\pi\,a>\tau_2(g)$. \hfill $\bdiam$
\end{example}

\noindent
With Section \ref{sec:inversion} approximating a time cutoff along each fixed path, we now seek the smallest worst-case error over $K_L$ that can be achieved from the first $N$ signature levels in estimating the corresponding stopped integral or, more generally, an integral with a given time weight.\\[-0.5em]

For a real time weight $a\in L^1(0,L)$, we recall $c\in\R$ to be called a \emph{median} of $a$ under $\dd t/L$ if
\begin{equation}
\big|\{t\in(0,L):a(t)<c\}\big|\le L/2 \qquad\text{and}\qquad
\big|\{t\in(0,L):a(t)>c\}\big|\le L/2,
\end{equation}
where $|\cdot|$ denotes Lebesgue measure. We shall see that replacing $a$ by any such constant $c$ gives an optimal rule.\\[-0.5em]

Let $W$ be a finite-dimensional normed space and $A\colon K_L\to W$ a bounded Borel map, and write $\mathcal P(K_L)$ for the set of Borel probability laws on $K_L$. We then consider the two errors
\begin{equation}\label{prop:time-uncertainty:eq0}
\mathcal E_N(A)\coloneqq\inf_R\sup_{g\in K_L}\|A(g)-R(I_{g,N})\| \quad\text{and}\quad
\mathcal E_N^{\rm law}(A)\coloneqq\inf_R\sup_{\lambda\in\mathcal P(K_L)}\big\|\E_\lambda[A(g)]-R(\E_\lambda[I_{g,N}])\big\|,
\end{equation}
where both infima range over all maps $R\colon\mathcal V_{N-1}^\ast\to W$. The second problem estimates the mean of $A$ from the mean observation under the same law $\lambda$. In either case, we speak of uniform recovery when the corresponding error goes to zero as $N\to\infty$.\\[-0.5em]

We use $I_g(F)=\int F\,\dd\nu_g$ also for $F\in L^1(|\nu_g|;V^\ast)$. Since for $\tau(q)=\ell(q)$ we have $\tau_\#|\nu_g|=\dd t|_{[0,\ell(g)]}$ by \eqref{rem:sigclock:eq1}, changing a time weight $a\in L^1(0,L)$ on a Lebesgue null set changes $a\circ\tau$ only on a $|\nu_g|$-null set.

\begin{proposition}[Time Weights and Stopping]\label{prop:time-uncertainty}
For $a\in L^1([0,L])$ and $m\in[N]$ define $T_{a,m}(g)\in\mathcal V_{m-1}^\ast$ by
\begin{equation}
T_{a,m}(g)(F)\coloneqq I_g((a\circ\tau)F)=\int_0^{\ell(g)}\!\!a(t)F(c_g(t))[\dd z_g(t)]\qquad(F\in\mathcal V_{m-1}).
\end{equation}
Any median $c$ of $a$ under $\dd t/L$ gives optimal rules $cI_{g,m}$ and $c\,\E I_{g,m}$; in operator norm,
\begin{equation}
\mathcal E_N(T_{a,m})=\mathcal E_N^{\rm law}(T_{a,m})=\|a-c\|_1=\min_{b\in\R}\|a-b\|_1,
\end{equation}
where $\|\cdot\|_1$ uses $\dd t$. The errors stay the same if we just test $T_{a,m}(g)(\xi)$ (resp.\ its mean) for a single unit covector $\xi\in V^\ast$.
\end{proposition}
\begin{proof}
Fix a Borel version of $a$. For $\|F\|_\infty\le1$ set $\Phi_{a,F}(\gamma)\coloneqq\int a(t)F(P_{x_\gamma}(t))[u]\,\dd\gamma(t,u)$. This assignment is continuous for continuous $a$ by uniform convergence of histories, hence for $a\in L^1$ by density since replacing $a$ by $a_j$ costs at most $\|a-a_j\|_1$. Thus $T_{a,m}(g)(F)=\Phi_{a,F}(\gamma_g)$ is Borel by pointwise recovery, and testing on a normalized basis implies the measurability of $T_{a,m}$.

For any constant $c$ the error of $cI_{g,m}$ is bounded by the variation $\int_0^{\ell(g)}|a(t)-c|\,\dd t$ of $(a\circ\tau-c)\nu_g$.

A median $c$ lets us follow the sign of $a-c$ and still return to the origin. Since both $\{a<c\}$ and $\{a>c\}$ have measure at most $L/2$, we may set $w=\sgn(a-c)$ off $\{a=c\}$ and choose a constant in $[-1,1]$ there so that $\int_0^L w=0$. For $v\in\bar B$ take $\gamma$ of duration $L$ and mean velocity $w(t)v$ as after \eqref{eq:mean-walk}. Its mean path is closed and collinear, so $Q\gamma=\one$. By Lemma~\ref{lem:correct-levels} take $h_j\in K_{L,N}(\one)$ of length $L$ with $z_{h_j}$ analytic and $\gamma_{h_j}\rightharpoonup\gamma$. Then for any unit covector $\xi$ we have that $\lim_{j\rightarrow\infty}T_{a,m}(h_j)(\xi)=\Phi_{a,\xi}(\gamma)=\xi[v]\int_0^L(a-c)w\,\dd t=\xi[v]\|a-c\|_1$, and taking $\xi[v]=\pm1$ implies an error greater than $\|a-c\|_1$. The proposition follows from the fact that point masses and averaging give the same bounds for means.
\end{proof}

Hence it is precisely the a.e.\ constant weights that admit uniform recovery.\\[-0.5em]

Let $U$ be a random time in $[0,L]$ whose law is independent of the path, and set $H_U(t)\coloneqq\mathbb P(U\ge t)$. Applying \eqref{eq:random-prefix} at $U\wedge\ell(g)$ then gives $T_{H_U,m}(g)=\E[I_{\bar c_g(U),m}]$, and since $H_U$ is nonincreasing we have that $c\coloneqq H_U(L/2)$ is a median of $H_U$ under $\dd t/L$. Thus by Proposition~\ref{prop:time-uncertainty} the optimal estimate $cI_{g,m}$ is obtained by rounding $U$ to the nearer endpoint, with ties resolved in favour of $L$. (Indeed, the rounded time equals $L$ with probability $\mathbb P(U\ge L/2)=c$ and zero otherwise.)\\[-0.5em]

Splitting the integral of $|H_U-c|$ at $L/2$ and applying Fubini gives us
\begin{equation}\label{eq:stop-risk}
\mathcal E_N(T_{H_U,m})=\int_0^{L/2}\!\!H_U(t)\,\dd t-\int_{L/2}^L\!H_U(t)\,\dd t=\E[\min\{U,L-U\}],
\end{equation}
whence the least area between the graph of $H_U$ and a horizontal line is the mean distance of $U$ to $\{0,L\}$; this area vanishes precisely when $U\in\{0,L\}$ almost surely. 

For instance, on $K_7$ the three stops of Section \ref{sec:posArea} give optimal worst-case errors of $0$ for the fair choice of endpoints, $7/2$ for the stop at $7/2$ and $7/4$ for the uniform stop, even when we estimate only $\E[\bar z_g^i(U)]$.\\[-0.5em]

For the recovery of $t\mapsto I_{\bar c_g(t),m}$ in \eqref{eq:running-bound} with the supremum norm, taking $U=L/2$ in \eqref{eq:stop-risk} implies a worst-case error of at least $L/2$. The estimate for constant weights in the proof of Proposition \ref{prop:time-uncertainty} give that this bound is attained by the rule $t\mapsto(t/L)I_{g,m}$, since $\|\bmind_{[0,t]}-t/L\|_1=2t(1-t/L)\le L/2$.

\begin{example}[Time Moments]
For the moment function $a(t)=t^k/k!$ $(k\ge1)$, the median is $a(L/2)$. Hence by \eqref{eq:intro-clock-moment}, the median rule estimates $S^+(g)^{0^ki}$ by $(L/2)^kg^i/k!$ with worst-case error $\|a-a(L/2)\|_1=L^{k+1}(1-2^{-k})/(k+1)!$. We can also express this moment by random stopping. If $U$ is the maximum of $k$ independent uniform points on $[0,L]$, then $1-H_U(t)=(t/L)^k$, whence $S^+(g)^{0^ki}=L^k(g^i-\E[\bar z_g^i(U)])/k!$.

For $k=1$ we can also determine the exact range of the first time moment on the fibre $K_{L,N}(\one)$: Writing $M_i(g)\coloneqq S^+(g)^{0i}$ for the first time moment of the $i^{\mathrm{th}}$ coordinate of $g$, we have for every $N\ge1$ that
\begin{equation}\label{eq:time-uncertainty}
\{M_i(h)\mid h\in K_{L,N}(\one)\}=(-L^2/4,L^2/4),
\end{equation}
and the construction in the proof of Proposition~\ref{prop:time-uncertainty} with $a(t)=t$, $c=L/2$ and $v=\pm e_i$ gives values of $M_i$ arbitrarily close to both endpoints. Yet neither endpoint is attained: Since $h^i=0$ on this fibre, we have $M_i(h)=\int_0^{\ell(h)}(t-L/2)\,\dd z_h^i(t)$, and equality in $|M_i(h)|\le\int_0^L|t-L/2|\,\dd t=L^2/4$ would imply $\ell(h)=L$ and $\dot z_h(t)=\pm\sgn(t-L/2)e_i$ a.e.\ with a fixed choice of sign, in which case the second half of $z_h$ would retrace the first, contradicting the reducedness of $z_h$. Dilating $z_h$ by $\lambda\in(0,1]$ preserves its reducedness and the vanishing of the first $N$ signature levels, and scales $M_i$ by $\lambda^2$, thus giving every nonzero value in the interval. Finally, $M_i(\one)=0$. \hfill $\bdiam$
\end{example}

To see why the first time moment of the reduced path $z_g$ can vary even when the first $N$ spatial levels vanish, compare $M_i(g)$ with $g^{ji}$: Marking the first letter of each of the words $ji$ and $0i$ in \eqref{eq:heat-mark}, we have
\begin{equation}\label{eq:two-readings}
g^{ji}=\int(g^i-q^i)\,\dd\nu_g^j(q) \quad\text{and}\quad M_i(g)=\int(g^i-q^i)\,\dd|\nu_g|(q)=I_g(\tau e_i^\ast) \qquad (i,j\in[d]),
\end{equation}
recalling that $\nu_g^0=|\nu_g|$. By Lemma \ref{lem:correct-levels} we can choose $h_N\in K_{L,N}(\one)$ of length $L$ with $\|z_{h_N}-x_+\|_\infty<1/N$, and since each word moment of $\nu_{h_N}$ eventually vanishes and $\|\nu_{h_N}\|_{\TV}=L$, we obtain that  $\nu_{h_N}\rightharpoonup 0$ weakly-$\ast$, by the density of the word polynomials. Yet $|\nu_{h_N}|$ has mass $L$ and, since $h_N^i=0$, the second identity in \eqref{eq:two-readings} gives $M_i(h_N)=-\int_0^L z_{h_N}^i(t)\,\dd t\to-\int_0^L x_+^i(t)\,\dd t=-L^2/4$. Indeed, the two passes along $x_+$ cancel in the total displacement, but each contributes $-L^2/8$ to the last integral since $\dd t$ measures arclength.

\subsection{Which Integrals Do the Observed Columns Determine?}\label{sec:integrals}
The estimate \eqref{eq:fibre-field-bound} does not apply to $I_g(\tau e_i^\ast)$ in \eqref{eq:two-readings}, since the intrinsic clock $\tau$ is discontinuous at $\one$ in the coordinatewise signature topology. Indeed, the sequence $(h_N)$ constructed above converges coordinatewise to $\one$, yet $\tau(h_N)=L$ for every $N$ while $\tau(\one)=0$. (This discontinuity is also witnessed by the reduced loops of \cite[Example 2.15]{cass2024topologies}, rescaled to length $L$, since the first $N$ signature levels of the $N^{\mathrm{th}}$ loop vanish.)\\[-0.5em] 

Expressed as an integral of the form \eqref{eq:A_z}, however, the same first time moment $M_i(g)$ has the continuous integrand $\varphi(s,x,u)=s u^i$ by \eqref{eq:intro-clock-moment} with $k=1$. Yet by \eqref{eq:time-uncertainty} the oscillation of $M_i$ on $K_{L,N}(\one)$ is $L^2/2$ for every $N$. This motivates us to ask what further condition on a continuous integrand $\varphi$ is necessary and sufficient for the limiting oscillation in \eqref{eq:limiting-oscillation} to vanish for every $g\in K_L$.\\[-0.5em]

\noindent
To apply \eqref{eq:limiting-oscillation} to the integrals in \eqref{eq:A_z}, we first extend them from the velocity graphs $\gamma_g$ to all of $\mathscr D$. To this end, we must record the elapsed time $s$ for a mean path $x_\gamma$ separately from the path stopped at $s$, since the latter remains unchanged during a waiting period. Let $\mathfrak L_1$ be the compact space of based $1$-Lipschitz paths on $[0,L]$ with the uniform topology and define
\begin{equation}\label{eq:timed-pasts}
\mathscr P_L\coloneqq\{(s,x)\in[0,L]\times\mathfrak L_1\mid x=x^{[s]}\}\qquad\text{for}\quad x^{[s]}\coloneqq x(\cdot\wedge s)\,;
\end{equation}
since the map $(s,x)\mapsto x^{[s]}$ is continuous, $\mathscr P_L$ is closed in $[0,L]\times\mathfrak L_1$ and hence compact.\\[-0.5em]

We require $\varphi$ to be jointly continuous in the elapsed time, the stopped path and the present direction, including for pasts that may have waits and retracings. To evaluate the integral for $\gamma\in\mathscr D$, we take the past from the mean path $x_\gamma$ and average over the unit directions recorded by $\gamma$. Thus for $\varphi\in C(\mathscr P_L\times\Sigma;\R)$, let
\begin{equation}\label{eq:path-cost}
\Phi_\varphi(\gamma)\coloneqq\int\varphi(t,x_\gamma^{[t]},u)\,\dd\gamma(t,u)
\quad\text{and}\quad
A_\varphi(g)\coloneqq\Phi_\varphi(\gamma_g)=\int_0^{\ell(g)}\!\!\varphi(t,\bar z_g^{[t]},\dot z_g(t))\,\dd t .
\end{equation}
If $\gamma_j\rightharpoonup\gamma$ then $\sup_{t\le L}\|x_{\gamma_j}^{[t]}-x_\gamma^{[t]}\|_\infty\le\|x_{\gamma_j}-x_\gamma\|_\infty\to0$, whence by uniform continuity of $\varphi$ the integrands in $\Phi_\varphi(\gamma_j)$ converge uniformly to the integrand in $\Phi_\varphi(\gamma)$, which, together with weak convergence of the measures, proves continuity of $\Phi_\varphi$ on $\mathscr D$.\\[-0.5em] 

Hence by \eqref{eq:limiting-oscillation}, the oscillation of $A_\varphi$ on $K_{L,N}(g)$ goes to zero for every $g\in K_L$ if and only if $\Phi_\varphi$ is constant on each fibre of $Q$. The following theorem shows that this condition on the integral necessitates its integrand to depend on the past only through its signature and linearly on the path's present direction.

\begin{theorem}[Characterization of Uniformly Recoverable Path Integrals]\label{th:whichintegrals}
For $\varphi\in C(\mathscr P_L\times\Sigma)$, let $A_\varphi$ be the path integral defined in \eqref{eq:path-cost}. Then the following are equivalent.
\begin{enumerate}[label=\textup{(\roman*)}]
\item\label{th:whichintegrals:it1} For each $g\in K_L$ we have $\lim_{N\rightarrow\infty}\operatorname{osc}_{h\in K_{L,N}(g)}A_\varphi(h)=0$.
\item\label{th:whichintegrals:it2} $A_\varphi$ is continuous on $K_L$, or equivalently: the map $\nu_g\mapsto A_\varphi(g)$ is continuous on $\{\nu_g \,|\, g\in K_L\}$ in the weak-$\ast$ topology.
\item\label{th:whichintegrals:it3} There exists $F\in C(K_L;V^\ast)$ such that $\varphi(s,x,u)=F(S(x))[u]$ for every $(s,x,u)\in\mathscr P_L\times\Sigma$.
\item\label{th:whichintegrals:it4} $A_\varphi$ is a uniform limit of word polynomials on $K_L$.
\end{enumerate}
In this case $A_\varphi(g)=I_g(F)$ for every $g\in K_L$, with $F$ as in \ref{th:whichintegrals:it3}, and the convergence in \ref{th:whichintegrals:it1} is uniform in $g$.
\end{theorem}
\begin{proof}
By \eqref{eq:limiting-oscillation}, for each $g\in K_L$ the limit in \ref{th:whichintegrals:it1} equals $\operatorname{osc}_{Q^{-1}(g)}\Phi_\varphi$ and vanishes if and only if $A_\varphi$ is continuous at $g$. Since $Q\gamma_g=g$ and $\Phi_\varphi(\gamma_g)=A_\varphi(g)$, conditions \ref{th:whichintegrals:it1} and \ref{th:whichintegrals:it2} are thus both equivalent to $\Phi_\varphi=A_\varphi\circ Q$ on $\mathscr D$. To recover the integrand, we append a short continuation.

Fix $(s,x)\in\mathscr P_L$ with $s<L$. As after \eqref{eq:mean-walk}, choose $\gamma\in\mathscr D$ with $T_\gamma=s$ and $x_\gamma=x$. For a probability measure $\rho$ on $\Sigma$ of mean $v\coloneqq\int_\Sigma u\,\dd\rho(u)$ and $0<r\le L-s$ put $\gamma_r\coloneqq\gamma+\dd t|_{(s,s+r]}\otimes\rho$. The contributions up to time $s$ agree, while for $s\le t\le s+r$ we have $x_{\gamma_r}(t)=x(s)+(t-s)v$ and hence $\|x_{\gamma_r}^{[t]}-x\|_\infty\le r$. Thus by uniform continuity of $\varphi$,
\begin{equation}
\lim_{r\downarrow0}\frac{\Phi_\varphi(\gamma_r)-\Phi_\varphi(\gamma)}r =\lim_{r\downarrow0}\frac1r\int_s^{s+r}\!\!\!\int_\Sigma\varphi(t,x_{\gamma_r}^{[t]},u)\,\dd\rho(u)\,\dd t
 =\int_\Sigma\varphi(s,x,u)\,\dd\rho(u).
\end{equation}
Assume now that $\Phi_\varphi=A_\varphi\circ Q$. For $q\coloneqq S(x)=Q\gamma$, Chen's identity \eqref{eq:chen} gives $Q\gamma_r=q\exp(rv)$, whence
\begin{equation}
\int_\Sigma\varphi(s,x,u)\,\dd\rho(u) =\lim_{r\downarrow0}\frac{A_\varphi(q\exp(rv))-A_\varphi(q)}{r}.
\end{equation}

For $\rho=\delta_u$ the left-hand side is $\varphi(s,x,u)$ and the right-hand side depends only on $q$ and $u$. Thus pasts of duration less than $L$ with the same signature give the same value in direction $u$, even if their durations differ.

For centred $\rho$ we have $v=0$, so the right-hand side vanishes. For each $(s,x)\in\mathscr P_L$ define $H_{s,x}\colon V\to\R$ by $H_{s,x}(au)\coloneqq a\varphi(s,x,u)$ for $a\ge0$ and $u\in\Sigma$. Write $H=H_{s,x}$ for the fixed past with $s<L$. If $v_1,\ldots,v_k\in V\setminus\{0\}$ sum to zero, then $\rho\coloneqq(\sum_i\|v_i\|)^{-1}\sum_i\|v_i\|\delta_{v_i/\|v_i\|}$ is centred, whence $\sum_iH(v_i)=0$. Since $H(0)=0$, we obtain in particular, for all $v,w\in V$, that
\begin{equation}
H(v)+H(-v)=0, \quad\text{and}\quad H(v)+H(w)+H(-v-w)=0.
\end{equation}
The first identity gives oddness and the second then gives additivity. Together with positive homogeneity this yields $H\in V^\ast$. Thus $H_{s,x}$ is a covector depending only on $S(x)$.

To include pasts of duration $L$, put $x_\lambda(t)\coloneqq\lambda x(t/\lambda\wedge s)$ for $0<\lambda<1$. Then $(\lambda s,x_\lambda)\in\mathscr P_L$ and $S(x_\lambda)^{(k)}=\lambda^k S(x)^{(k)}$ for every $k\ge1$. Applying the same dilation to two pasts of equal signature thus preserves equality of their signatures. Since $(\lambda s,x_\lambda)\to(s,x)$ as $\lambda\uparrow1$, continuity of $\varphi$ gives $H_{\lambda s,x_\lambda}(v)\to H_{s,x}(v)$ for every $v\in V$. Both linearity and dependence only on the signature therefore extend to all of $\mathscr P_L$.

The continuous surjection $(s,x)\mapsto S(x)$ from $\mathscr P_L$ onto $K_L$ is a quotient map by compactness. Hence the continuous $(s,x)\mapsto H_{s,x}=\sum_{i=1}^d\varphi(s,x,e_i)e_i^\ast$ descends to a continuous covector field $F$ on $K_L$, proving \ref{th:whichintegrals:it3}.

Conversely, \ref{th:whichintegrals:it3} gives $A_\varphi(g)=I_g(F)$ by \eqref{eq:direction-moment}, and \eqref{eq:fibre-field-bound} gives \ref{th:whichintegrals:it1} uniformly in $g$.

The two formulations of \ref{th:whichintegrals:it2} are equivalent since $g\mapsto\nu_g$ is weak-$\ast$ continuous by Proposition~\ref{prop:fvFixedDomainDetermination} and injective by \eqref{eq:history-column}, hence a homeomorphism onto its image by compactness. Finally, the word polynomials form a unital point-separating algebra on $K_L$ by \eqref{eq:shuffle}, so the Stone-Weierstrass theorem gives \ref{th:whichintegrals:it2} iff \ref{th:whichintegrals:it4}.
\end{proof}

We introduced the history measure $\nu_g$ to express the signature coordinates $g^{wi}$ as values of a single linear functional $I_g$ on polynomial covector fields. Theorem \ref{th:whichintegrals} brings us back to the same functional: every uniformly recoverable path integral of the form \eqref{eq:path-cost} is given by $A_\varphi(g)=I_g(F)$ for some $F\in C(K_L;V^\ast)$.

\begin{figure}[!t]
\centering
\includegraphics[width=\linewidth]{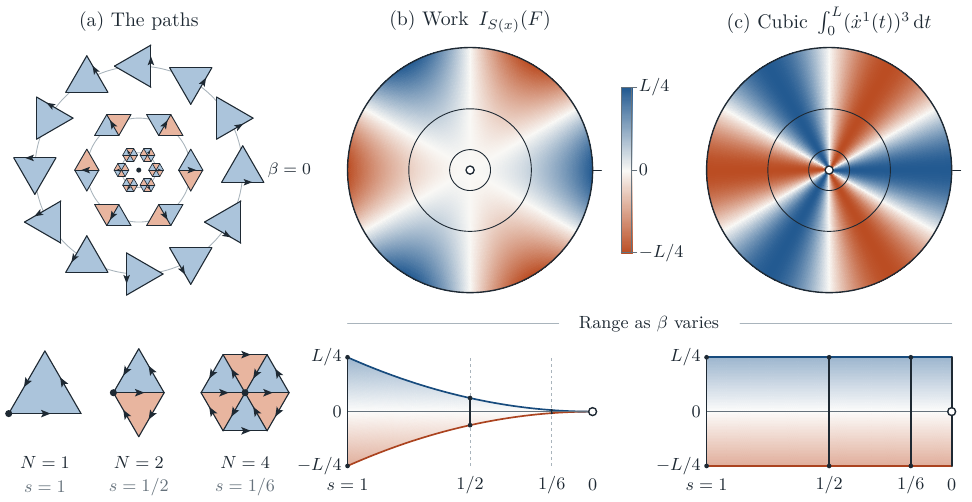}
\caption[Work and the cubic integral near the constant path]{\small\itshape
As the paths shrink towards the origin with $\beta$ fixed, the work tends to zero while the cubic integral remains unchanged. \emph{(a)} Each path has length $L$. We place it at radius $s=3h/L$ and angle $\beta$, the direction of its first step measured anticlockwise from the positive horizontal axis. From the outermost circle inwards, the first $1$, $2$ and $4$ signature levels vanish, respectively. The paths at $\beta=0$ are enlarged below, with dots marking their starting points. Blue denotes anticlockwise winding and red clockwise winding. \emph{(b),\,(c):} The colours give the values of the two integrals at the same $(s,\beta)$, with shading interpolated between circles. Along the ray $\beta=0$, the work decreases from $L/4$ to $L/16$ to $L/144$, while the cubic integral remains $L/4$. The plots below show the ranges as $\beta$ varies. At $s=0$ the black segment in \emph{(c)} shows the possible limiting values of the cubic integral. Open circles mark the value zero at the constant path.}
\label{fig:two-integrals}
\end{figure}

\begin{example}[Work and the Cubic Integral near the Constant Path]\label{ex:two-integrals}
In Figure \ref{fig:two-integrals} we compare two integrands, both odd in the direction but only one linear in the direction. Take unit vectors $a,b$ and $c$ at angles $\beta,\beta+2\pi/3$ and $\beta+4\pi/3$ in the $(e_1,e_2)$-plane, respectively. For each of the words
\begin{equation}
abc,\quad abcacb,\quad abcacb\,bcabac\,cabcba,
\end{equation}
form a polygonal path that starts at the origin and takes one step of length $h$ in the direction of each successive letter. In each case choose $h$ so that the path has length $L$ and parametrize it by arclength. Note that these paths are reduced since no two successive steps have opposite directions. By \eqref{eq:chen}, multiplying the factors $\exp(hu)$ in the indicated order with $c=-a-b$ gives vanishing signature levels through orders $1,2,4$, respectively. Now for $(q^1,q^2)=r(\cos(\vartheta),\sin(\vartheta))$ with $r>0$, let
\begin{equation}
F(q)=\frac{3\sqrt3\,r\sin(3\vartheta)}{(2\pi/3-\sqrt3)L^2}\,(q^1e_2^\ast-q^2e_1^\ast),
\end{equation}
and set $F(q)\coloneqq 0$ for $r=0$. On each triangle only the side opposite the origin contributes to the work. For perimeter $L$, integration along this side gives $(L/4)\cos(3\beta)$, and scaling the triangle by $s=3h/L$ multiplies the work by $s^3$ since $F$ is $2$-homogeneous in the position. Each path then comprises $1/s$ such triangles and spends a third of its time in each direction. Hence, using $4\cos(\beta)^3=3\cos(\beta)+\cos(3\beta)$, we obtain that
\begin{equation}
I_{S(x)}(F)=s^2\frac L4\cos(3\beta)
\quad\text{and}\quad
\int_0^L\!\dot x^1(t)^3\,\dd t=\frac L4\cos(3\beta).
\end{equation}
Both formulae hold for $m$ traversals of $abc$ with $s=1/m$. As $m\to\infty$, these paths converge uniformly to zero and, since their lengths are bounded by $L$, their signatures thus converge coordinatewise to $\one$. The work goes to zero, while for each fixed $\beta$ the cubic integral is independent of $m$. In particular, for $\beta=0$ it equals $L/4$ for every $m$, proving discontinuity at $\one$ in the signature coordinate

Example~\ref{ex:cubic-integral} shows that the cubic integral can come arbitrarily close to either $L/4$ or $-L/4$ even when the first $N$ signature levels vanish exactly, however large $N$ is. \hfill $\bdiam$
\end{example}

Let us emphasize that the choice of topology matters here. The sequence $(h_N)$ constructed after \eqref{eq:two-readings} converges coordinatewise to $\one$, yet $d_\nu(h_N,\one)=L$ for every $N$, and in the tree metric every $A_\varphi$ is Lipschitz even when it fails to be continuous in the signature coordinates.

\begin{proposition}[The Lipschitz Constant in the Tree Metric]
For every $\varphi\in C(\mathscr P_L\times\Sigma)$ we have that
\begin{equation}\label{eq:cost-lipschitz}
\Lip_{d_\nu}\!(A_\varphi)=\|\varphi\|_\infty.
\end{equation}
\end{proposition}
\begin{proof}
The reduced paths $z_g$ and $z_h$ agree up to their last common history. Their contributions to $A_\varphi(g)-A_\varphi(h)$ therefore cancel on this initial segment. By \eqref{cor:signatureTree:eq2} the remaining lengths sum to $d_\nu(g,h)$, giving the upper bound.

For the reverse inequality we must recover the value of $\varphi$ even at pasts with waits or retracings. Fix $(s,x)\in\mathscr P_L$ with $s<L$ and $u\in\Sigma$. As in the proof of Theorem~\ref{th:whichintegrals}, choose $\gamma\in\mathscr D$ of duration $s$ with $x_\gamma=x$ and append a straight segment in direction $u$ by putting
\begin{equation}
\gamma_r\coloneqq\gamma+\dd t|_{(s,s+r]}\otimes\delta_u,\qquad 0<r\le L-s.
\end{equation}
For fixed $r$, Lemma~\ref{lem:correct-levels} gives $h_j\in K_L$ with $\ell(h_j)=s+r$ and $\gamma_{h_j}\rightharpoonup\gamma_r$. Since $\gamma_r$ assigns no mass to $\{s\}\times\Sigma$, the restrictions of $\gamma_{h_j}$ to $[0,s]\times\Sigma$ converge weakly to $\gamma$. Each prefix of $z_{h_j}$ is reduced, so these restrictions are precisely $\gamma_{c_{h_j}(s)}$. By continuity of $\Phi_\varphi$,
\begin{equation}
A_\varphi(h_j)-A_\varphi(c_{h_j}(s))\longrightarrow\Phi_\varphi(\gamma_r)-\Phi_\varphi(\gamma).
\end{equation}
Since $d_\nu(c_{h_j}(s),h_j)=r$, the absolute value of the left-hand side is at most $r\Lip_{d_\nu}A_\varphi$. Passing to the limit and using the first difference quotient in the proof of Theorem \ref{th:whichintegrals} gives that
\begin{equation}
|\varphi(s,x,u)|=\lim_{r\downarrow0}\frac{|\Phi_\varphi(\gamma_r)-\Phi_\varphi(\gamma)|}{r}\le\Lip_{d_\nu}A_\varphi.
\end{equation}
For $s=L$ the same bound follows by continuity along $(t,x^{[t]},u)$ as $t\uparrow L$.
\end{proof}

By Theorem~\ref{th:whichintegrals}\,\ref{th:whichintegrals:it3} we have $A_\varphi=I_{\cdot}(F)$ and hence $\sH A_\varphi=F$ by \eqref{eq:primitive}. If polynomial fields $P_n$ converge uniformly to $F$, then applying \eqref{eq:cost-lipschitz} to the integrand $(s,x,u)\mapsto(P_n-F)(S(x))[u]$ gives that
\begin{equation}
\Lip_{d_\nu}\!(I_{\cdot}(P_n)-A_\varphi)=\|P_n-F\|_\infty\longrightarrow0.
\end{equation}

While Proposition~\ref{prop:primitive} characterizes the primitive of $F$ by its increments along all paths of length at most $L$, it is in fact enough to describe its derivatives along straight continuations.

\begin{corollary}\label{cor:primitive-straight-continuations}
Let $F\in C(K_L;V^\ast)$ and $f\in C(K_L)$ with $f(\one)=0$. We then have that:
\begin{equation}\label{cor:primitive-straight-continuations:eq1}
\text{if}\qquad\lim_{r\downarrow0}\frac{f(q\exp(rv))-f(q)}r=F(q)[v]\quad(\ell(q)<L,\ v\in V), \qquad\text{then}\qquad f=I_{\cdot}(F).
\end{equation}
\end{corollary}
\begin{proof}
Let $x$ be a based polygonal path of length at most $L$. At every interior point $t$ of a nonconstant segment with velocity $v$, the length travelled up to $t$ is strictly less than $L$, so $\ell(P_x(t))<L$. Applying the hypothesis to $v$ and $-v$ gives the same right and left derivative $F(P_x(t))[v]$ for $t\mapsto f(P_x(t))$. By \eqref{eq:primitive} this is also the derivative of $t\mapsto I_{P_x(t)}(F)$. The difference is therefore constant on each segment and, by continuity, on the whole path. It vanishes at the starting point. For arbitrary $g\in K_L$, apply this identity to inscribed polygons of $z_g$ and pass to the limit by Lemma~\ref{lem:gl-is-compact} and continuity of $f$ and $I_{\cdot}(F)$.
\end{proof}

Note that the existence alone of the right derivatives in \eqref{cor:primitive-straight-continuations:eq1} does not suffice. E.g., for $f(q)=\|q^{(1)}\|$ they exist at every $q$ with $\ell(q)<L$, but at $\one$ the derivative in direction $v$ is $\|v\|$, which is nonlinear in $v$.\\

\noindent
We now turn from estimating $A(g)$ from $I_{g,N}$ to estimating $\E[A(g)]$ from $\E[I_{g,N}]$. At a fixed depth, these two problems can have different optimal errors since the means of the observed coordinates does not generally determine the means of their products. 

\begin{example}[The Square of a Displacement]\label{ex:squared-displacement}
At $N=1$, the displacement $g^{(1)}$ determines $(g^1)^2$ exactly, while the mean displacement does not need to determine $\E[(g^1)^2]$. Indeed, the law concentrated on the zero path and the equal mixture of the two straight paths with displacements $\pm Le_1$ both have mean displacement zero, yet $\E[(g^1)^2]=2\E g^{11}$ equals $0$ under the first law and $L^2$ under the second. Any rule $R$ which is based on the mean displacement must therefore give the same estimate $R(0)$ under both laws and hence be wrong by at least $L^2/2$ under one of them. Since $0\le(g^1)^2\le L^2$, this worst-case bound is attained by the constant estimate $L^2/2$. \hfill $\bdiam$ 
\end{example}

To determine the optimal worst-case error in estimating the mean of a scalar target from the means of finitely many observations, we first relate the largest difference between target means under laws with the same observation means to the best uniform approximation of the target by affine functions of the observations.

\begin{lemma}[Estimation from Mean Observations]\label{lem:mean-observations}
Let $X$ be nonempty compact Hausdorff space, $B\in C(X;\R)$ and $\mathcal F\subset C(X;\R)$. Write $\Delta$ for the uniform-norm distance from $B$ to $\operatorname{span}(\{1\}\cup\mathcal F)$. Then
\begin{equation}\label{eq:mean-gap}
2\Delta=\max_{\alpha,\beta}\left\{\int\!B\,\dd(\alpha-\beta)\ \middle|\ \int\! H\,\dd\alpha=\int\!H\,\dd\beta\ \text{for all }H\in\mathcal F\right\},
\end{equation}
where $\alpha,\beta$ range over Radon probability laws on $X$. If $\mathcal F=\{Y_1,\ldots,Y_n\}$, let $Y\coloneqq (Y_1,\ldots,Y_n)$. Then the optimal worst-case error in estimating $\E_\alpha[B]$ from $\E_\alpha[Y]$ over all Radon probability laws $\alpha : \mathcal{B}(X)\rightarrow[0,1]$ is $\Delta$, and it is attained by an affine map $R\colon\R^n\to\R$. In this case the maximum in \eqref{eq:mean-gap} is attained by a pair of finitely supported laws.
\end{lemma}
\begin{proof}
Suppose first that $\mathcal F$ is finite. By Carath\'eodory's theorem the convex hull $C$ of the range of $(Y,B)$ is compact. It therefore contains every pair $(\E Y,\E B)$, and each point of $C$ is realized by a finitely supported law.

For a given observation $y=\E Y$, the possible values of $\E B$ form the interval $\{b:(y,b)\in C\}$. Its midpoint minimizes the worst-case error at $y$. Thus the optimal error over all observations is half the length of the longest vertical chord of $C$,
\begin{equation}\label{eq:vertical-chord}
D\coloneqq\tfrac12\max\{b_+-b_-:(y,b_-),(y,b_+)\in C\}.
\end{equation}
The midpoints need not depend affinely on $y$. Nevertheless, a single affine rule attains the error $D$.

Indeed, for any affine $a\colon\R^n\to\R$ we have $a(\E Y)=\E a(Y)$. Averaging gives an upper bound of $\|B-a\circ Y\|_\infty$ for its worst-case error, and point masses give equality. Hence $D\le\Delta$.

Conversely, for $r>D$ the sets $C$ and $C+(0,2r)$ are disjoint. A strictly separating hyperplane is the graph of an affine function $a_r$, since the two sets have the same projection onto $\R^n$. For every $(y,b)\in C$ we thus have
\begin{equation}
b<a_r(y)<b+2r,\qquad |b-(a_r(y)-r)|<r.
\end{equation}
The affine rule $a_r-r$ therefore gives $\Delta\le r$. Letting $r\downarrow D$ yields $\Delta=D$, and the minimum is attained since $\operatorname{span}\{1,Y_1,\ldots,Y_n\}$ is finite-dimensional. The endpoints of a longest vertical chord now give \eqref{eq:mean-gap}.

For arbitrary $\mathcal F$, consider the weak-$\ast$ compact space of pairs of Radon probability laws on $X$. Impose the closed conditions
\begin{equation}
\int\!H\,\dd\alpha=\int\!H\,\dd\beta\quad(H\in\mathcal F),\qquad \int\! B\,\dd(\alpha-\beta)\ge2\Delta.
\end{equation}
Every finite subfamily of these conditions is satisfied by some pair of laws, since restricting the set of tests can only increase the approximation error. Compactness gives a pair satisfying all the conditions. Conversely, for any pair agreeing on $\mathcal F$, subtracting any element of $\operatorname{span}(\{1\}\cup\mathcal F)$ from $B$ leaves the difference of the two means unchanged and bounds it by twice the uniform approximation error. This proves \eqref{eq:mean-gap}.
\end{proof}

We apply this lemma on $\mathscr D$ with target $\Phi$ and observation $\gamma\mapsto I_{Q\gamma,N}$. To pass this back to laws on $K_L$, we use Lemma \ref{lem:correct-levels} to approximate each atom $\gamma$ of the two finitely supported laws in Lemma \ref{lem:mean-observations} by graphs $\gamma_h$ with $I_{h,N}=I_{Q\gamma,N}$. The two resulting laws on $K_L$ thus have the same mean observation at every stage.

\begin{proposition}[Recovery from Expected Truncated Signatures]\label{prop:mean-signature-recovery}
Let $\Phi\in C(\mathscr D)$ and set $A(g)\coloneqq\Phi(\gamma_g)$ for $g\in K_L$. For each $N\ge1$, the optimal worst-case error \eqref{prop:time-uncertainty:eq0} in estimating $\E_\lambda[A(g)]$ from $y=\E_\lambda[I_{g,N}]$ over all $\lambda\in\mathcal P(K_L)$ is
\begin{equation}\label{eq:mean-signature-error}
\mathcal E_N^{\rm law}(A)=\min_{(c,P)\in\R\times\mathcal V_{N-1}}\sup_{\gamma\in\mathscr D}|\Phi(\gamma)-c-I_{Q\gamma}(P)|,
\end{equation}
and each minimizing pair $(c,P)$ defines an optimal affine rule $R(y)=c+y(P)$. As $N\to\infty$, the error in \eqref{eq:mean-signature-error} and the optimal worst-case error \eqref{prop:time-uncertainty:eq0} in estimating $A(g)$ from $I_{g,N}$ converge to the same limit,
\begin{equation}\label{eq:limiting-mean-error}
\lim_{N\to\infty}\mathcal E_N^{\rm law}(A)=\lim_{N\to\infty}\mathcal E_N(A)=\tfrac12\max_{Q\gamma=Q\eta}|\Phi(\gamma)-\Phi(\eta)|.
\end{equation}
\end{proposition}
\begin{proof}
Take $X=\mathscr D$, $B=\Phi$ and $Y(\gamma)=I_{Q\gamma,N}$ in Lemma~\ref{lem:mean-observations}. Since $\mathcal V_{N-1}$ is finite-dimensional, every affine function of $Y$ has the form $c+Y(P)$ with $P\in\mathcal V_{N-1}$. On the graph $\gamma_g$ we have $Q\gamma_g=g$. Restricting to these graphs and averaging over $g$ gives the upper bound in \eqref{eq:mean-signature-error}.

For the reverse bound, choose finitely supported laws on $\mathscr D$ realizing the endpoints of a longest vertical chord in \eqref{eq:vertical-chord}. For each atom $\gamma$, Lemma~\ref{lem:correct-levels} gives a sequence of graphs $\gamma_{h_j}\rightharpoonup\gamma$ with $I_{h_j,N}=I_{Q\gamma,N}$ for every $j$. Replacing each atom $\gamma$ by the corresponding $h_j$ and keeping its weight fixed gives two laws on $K_L$ with identical mean observations at every $j$. Their means of $A$ converge to the two endpoint heights by continuity of $\Phi$. Any rule must give the same estimate for both laws, so its worst-case error is at least half the chord length. This proves \eqref{eq:mean-signature-error}.

By \eqref{eq:history-column}, the functions $\gamma\mapsto c+I_{Q\gamma}(P)$ in \eqref{eq:mean-signature-error} span precisely the word coordinates $p_w\circ Q$ of degrees $|w|\le N$, including the constant. Thus $\mathcal E_N^{\rm law}(A)$ decreases to the distance from $\Phi$ to the span of all $p_w\circ Q$. By \eqref{eq:mean-gap}, twice this distance is the largest difference of $\Phi$-means between laws $\alpha,\beta$ on $\mathscr D$ agreeing on all these coordinates. By shuffle and Stone-Weierstrass the word polynomials are dense in $C(K_L;\R)$, so such laws have the same pushforward $\lambda=Q_\#\alpha=Q_\#\beta$.

For $g\in K_L$ let $M(g)$ and $m(g)$ be the maximum and minimum of $\Phi$ on $Q^{-1}(g)$. Since $Q$ maps compact sets to closed sets, $M$ is upper semicontinuous and $m$ is lower semicontinuous. Integrating the bounds $m\circ Q\le\Phi\le M\circ Q$ against the two laws gives
\begin{equation}
\int\Phi\,\dd(\alpha-\beta)\le\int_{K_L}(M-m)\,\dd\lambda\le\max_{g\in K_L}(M(g)-m(g)).
\end{equation}
Conversely, by \eqref{eq:compatible-values}, both $M(g)$ and $m(g)$ lie in the closure of $A(K_{L,N}(g))$ for every $N$. Since every rule gives one answer on this fibre, and point masses are admissible laws,
\begin{equation}
\tfrac12\max_{g\in K_L}(M(g)-m(g))\le\mathcal E_N(A)\le\mathcal E_N^{\rm law}(A).
\end{equation}
Together these bounds prove \eqref{eq:limiting-mean-error}.
\end{proof}

In particular, Theorem \ref{th:whichintegrals} also characterizes uniform recovery of the mean: the error in estimating $\E[A_\varphi(g)]$ from $\E [I_{g,N}]$ tends to zero if and only if $\varphi(s,x,u)=F(S(x))[u]$ for some $F\in C(K_L;V^\ast)$. 

\subsection{History and Direction at Fixed Length}\label{sec:joint}
Fix $g\in K_L$ with $\ell(g)<L$. Every path of length $L$ with signature $g$ therefore contains a nontrivial tree-like excursion. For each finite $N$, however, Proposition~\ref{prop:compatible-lengths} supplies reduced paths of length $L$ whose signatures agree with $g$ through level $N$.\\[-0.5em]

An excursion followed by its reversal visits the same histories in reverse order with opposite directions. The contributions of the two traversals therefore cancel for every continuous test function $H\colon K_L\times\Sigma\to\R$ that is \emph{odd in $u$}, i.e.\ satisfies $H(q,-u)=-H(q,u)$ for all $(q,u)\in K_L\times\Sigma$. If only the first $N$ signature levels are fixed, this cancellation can fail even in the limit as $N\to\infty$: Choosing $\gamma\in\mathscr D$ so that its mean path $x_\gamma$ waits at the origin for the time $L-\ell(g)$ before following $z_g$ at unit speed, then during that wait the direction law need only be centered, so an odd test may have nonzero mean, which by Lemma \ref{lem:correct-levels} implies that $\gamma$ is a weak limit of velocity graphs of reduced paths of length $L$ that agree with $g$ through successively higher levels.\\[-0.5em]

To study cancellation at each history, we record history and direction jointly: For a based path $x$ parametrized by arclength on $[0,T]$ with $T\le L$, and for $\gamma\in\mathscr D$, resp., define the measures on $K_L\times\Sigma\rightarrow\R_+$
\begin{equation}\label{eq:joint-lifts}
\Gamma_x\coloneqq(P_x,\dot x)_\#(\dd t|_{[0,T]}) \qquad\text{and}\qquad
\Gamma[\gamma]\coloneqq\big((t,u)\mapsto(P_{x_\gamma}(t),u)\big)_\#\gamma,
\end{equation}
whence $\Gamma_x=\Gamma[\mu_{x,0}]$ for $\mu_{x,0}$ the graph measure of $\dot x$; set $\Gamma_0\coloneqq\Gamma_{z_g}$.\\[-0.5em]

For a finite Borel measure $\Gamma : K_L\times\Sigma\rightarrow\R_+$ and Borel set $E\in\mathcal{B}(K_L)$, write $\Gamma|_E$ for the restriction of $\Gamma$ to $E\times\Sigma$. We define the vector moment of $\Gamma$ to be the vector measure $\mathsf m\Gamma : \mathcal{B}(K_L)\rightarrow V$ given by
\begin{equation}
(\mathsf m\Gamma)(E)\coloneqq\int_{E\times\Sigma}\!u\,\dd\Gamma.
\end{equation}
By \eqref{eq:direction-moment}, the vector moments of \eqref{eq:joint-lifts} are their corresp.\ history measures, $\mathsf m\Gamma_x=\nu_{S(x)}$ and $\mathsf m\Gamma[\gamma]=\nu_{Q\gamma}$. 

We call $\Gamma$ symmetric if $R_\#\Gamma=\Gamma$ for $R(q,u)=(q,-u)$.\\[-0.5em]

Suppose that $S(x)=g$ and $P_x(s)=q$. Splitting $[0,T]$ at $s$ decomposes $\Gamma_x$ into two measures $\Gamma^-$ and $\Gamma^+$ with vector moments $\nu_q$ and $\nu_g-\nu_q$, respectively; their difference hence represents the functional $2I_q-I_g$,
\begin{equation}
(2I_q-I_g)(F)=\int\!F(p)[u]\,\dd(\Gamma^--\Gamma^+)(p,u) \qquad(F\in C(K_L;V^\ast)).
\end{equation}
Since $|\Gamma^- -\Gamma^+|\le\Gamma_x$, each visit to $q$ implies the bound in part \ref{th:joint:it1} of the following theorem. Conversely, for a measure $\Gamma$ of mass $L$ and vector moment $\nu_g$, assuming this bound separately at every point in the support of its history marginal is sufficient to realize the measure as a single weak limit $\Gamma = \lim_{N\rightarrow\infty}\Gamma_{x_N}$ of reduced paths $x_N : [0,L]\rightarrow V$ with $S(x_N)\in K_{L,N}(g)$.

\begin{theorem}[Limits of History and Direction]\label{th:joint}
Let $g\in K_L$ with $\ell(g)<L$. All paths below are assumed based and parametrized by arclength on $[0,L]$. Let $\Gamma : \mathcal{B}(K_L\times\Sigma)\rightarrow\R_+$ be a finite Borel measure. Then:
\begin{enumerate}[label=\textup{(\roman*)}]
\item\label{th:joint:it1} There exists a sequence $(x_N)_{N\ge1}$ of reduced paths $x_N\colon[0,L]\to V$ with $S(x_N)\in K_{L,N}(g)$ and $\Gamma = \lim_{N\rightarrow\infty}\Gamma_{x_N}$ weakly if and only if $\Gamma(K_L\times\Sigma)=L$ and $\mathsf m\Gamma=\nu_g$ and
\begin{equation}\label{eq:split}
|2I_q(F)-I_g(F)|\le\int\!|F(p)[u]|\,\dd\Gamma(p,u)
\end{equation}
for every $F\in C(K_L;V^\ast)$ and every $q\in\supp\!\big(\Gamma(\,\cdot\,\times\Sigma)\big)$. When these conditions hold, the paths $x_N$ may each be chosen real analytic.
\item\label{th:joint:it2} The measure $\Gamma$ lies in the weak closure of $\{\Gamma_x\mid x\in\mathfrak L_1,\, \Var(x;[0,L])=L,\ S(x)=g\}$ if and only if: $\Gamma$ satisfies the conditions in \ref{th:joint:it1} and: $\Gamma=\Gamma_0+\Xi$ for some $\Xi\ge0$ with $R_\#\Xi=\Xi$, or equivalently
\begin{equation}
\int\!H\,\dd\Gamma=\int\!H\,\dd\Gamma_0\qquad\text{for every } \ H\in C(K_L\times\Sigma)\text{ with } \ H\circ R=-H.
\end{equation}
\end{enumerate}
\end{theorem}
Note that even for $g=\one$, symmetry and the prescribed mass and vector moment do not imply \eqref{eq:split}. Indeed: Denoting $q\coloneqq\exp(Le_1/2)$ and $\Gamma\coloneqq|\nu_q|\otimes(\delta_{e_2}+\delta_{-e_2})$, then $\Gamma$ is symmetric, has mass $L$, satisfies $\mathsf m\Gamma=0=\nu_{\one}$, and its history marginal $2|\nu_q|$ has $q$ in its support. Yet for the constant field $F=e_1^\ast$ the left-hand side of \eqref{eq:split} at $q$ is $2I_q(F)=L$, while the right-hand side vanishes since $F[\pm e_2]=0$.
\begin{proof}
Proving \ref{th:joint:it1} first, fix a metric $d_0$ inducing the coordinate topology on $K_L$. If $\gamma_j\rightharpoonup\gamma$ in $\mathscr D$, then $P_{x_{\gamma_j}}\to P_{x_\gamma}$ uniformly in every word coordinate, hence uniformly in $d_0$. By uniform continuity of each $H\in C(K_L\times\Sigma)$ and weak convergence of the measures, we thus have $\Gamma[\gamma_j]\rightharpoonup\Gamma[\gamma]$.

The weak limits in \ref{th:joint:it1} therefore form precisely the compact set $\{\Gamma[\gamma]\mid\gamma\in\mathscr D_L(g)\}$. Indeed, by compactness of $\mathscr D$, the measures $\gamma_{S(x_N)}$ admit a weakly convergent subsequence. Its limit $\gamma$ has mass $L$ and satisfies $Q\gamma=g$ by continuity of $Q$ and eventual agreement at every level. Conversely, given $\gamma\in\mathscr D_L(g)$, Lemma~\ref{lem:correct-levels} gives for each $N\ge1$ an $h_N\in K_{L,N}(g)$ with $\ell(h_N)=L$ and $d_{\rm BL}(\gamma_{h_N},\gamma)<1/N$. Since $\ell(g)<L$, the paths $x_N\coloneqq z_{h_N}$ may be chosen real analytic. Let now $\Gamma=\Gamma[\gamma]$ with $\gamma\in\mathscr D_L(g)$. Then $\Gamma$ has mass $L$ and vector moment $\nu_g$. Every $q$ in the support of its history marginal is visited by $P_{x_\gamma}$ since the latter has compact range. Choose $t$ with $P_{x_\gamma}(t)=q$ and let $\beta_q$ be the image of $\gamma|_{[0,t]\times\Sigma}$ under $(s,u)\mapsto(P_{x_\gamma}(s),u)$. Then $0\le\beta_q\le\Gamma$ and $\mathsf m\beta_q=\nu_q$ by \eqref{eq:direction-moment}. Hence $|2\beta_q-\Gamma|\le\Gamma$ gives \eqref{eq:split}. Conversely, suppose that $\Gamma$ satisfies the conditions in \ref{th:joint:it1}. For each $q\in\supp(\Gamma(\,\cdot\,\times\Sigma))$, \eqref{eq:split} makes the linear functional
\begin{equation}
\big((p,u)\mapsto F(p)[u]\big)\longmapsto 2I_q(F)-I_g(F)
\quad \big(F\in C(K_L;V^\ast)\big),
\end{equation}
well-defined and of norm at most one on its domain in $L^1(\Gamma)$. By Hahn-Banach and $L^1$ duality it admits a representing density $b_q\in L^\infty(\Gamma)$ with $\|b_q\|_\infty\le1$. Thus $\beta_q\coloneqq\tfrac12(1+b_q)\Gamma$ satisfies $0\le\beta_q\le\Gamma$ and $\mathsf m\beta_q=\nu_q$.

The measures $\beta_q$ need not be nested. We shall use only their restrictions to disjoint open edges of a finite subtree, choosing one such measure for each edge off $C_g$. Fix $\varepsilon>0$ and choose a finite $\varepsilon$-net $(q_i)_{i=1}^m$ in the support of the history marginal with respect to $d_0$. Split the tree $\mathcal T\coloneqq C_g\cup\bigcup_{i=1}^m C_{q_i}$ at $\one,g,q_1,\ldots,q_m$ and its branch points. Traverse $C_g$ once from $\one$ to $g$. At each vertex, including $g$, traverse all its side branches, returning along each edge after visiting its descendants. Next, orient the edges away from $\one$. On an open edge $E=(a,b)$ of $C_g$ use $\Gamma|_E$, whose vector moment is $\nu_g|_E=\nu_b-\nu_a$ by \eqref{thm:embedding:eq4}, since the history measures have no atoms by \eqref{thm:embedding:eq2}. On a side edge $E=(a,b)$ choose any $q_i$ with $E\subset C_{q_i}$. Use $\beta_{q_i}|_E$ on the outward traversal and $(\Gamma-\beta_{q_i})|_E$ on the return. Since $\nu_{q_i}|_E=\nu_b-\nu_a$ and $\nu_g|_E=0$, their respective vector moments are $\nu_b-\nu_a$ and $\nu_a-\nu_b$.

Consider any one of these traversals, writing $a,b$ for its initial and terminal vertices, respectively, and $\alpha$ for the measure assigned to it. Thus $\mathsf m\alpha=\nu_b-\nu_a$. We use the history marginal of $\alpha$ to determine the time spent on each part of the edge. Denote $\ell_E\coloneqq d_\nu(a,b)$ and $z\coloneqq z_{a^{-1}b}$, and recall from Proposition~\ref{cor:signatureTree} that the arc from $a$ to $b$ is parametrized by $p(s)\coloneqq a c_{a^{-1}b}(s)$ for $0\le s\le\ell_E$. By compactness this continuous injection has a continuous inverse in the coordinate topology. By \eqref{eq:between} and \eqref{thm:embedding:eq2} we have $\nu_b-\nu_a=p_\#(\dot z\,\dd s)$. Disintegrate $(p^{-1}\times\mathrm{id})_\#\alpha$ as $\lambda(\dd s)\rho_s(\dd u)$, where $\lambda$ is its first marginal and each $\rho_s$ a probability measure on $\Sigma$. Since $\alpha$ is supported on the open edge, $\lambda$ gives no mass to the endpoints. The vector moment identity gives that
\begin{equation}
v(s)\lambda(\dd s)=\dot z(s)\,\dd s \qquad\text{for}\quad
v(s)\coloneqq\int_\Sigma u\,\dd\rho_s(u),\qquad
\lambda\ge\dd s,
\end{equation}
where the inequality follows by taking variations, since $\|\dot z\|=1$ a.e.\ and $\|v\|\le1$. To traverse the edge in the given order, let
\begin{equation}
A(s)\coloneqq\lambda([0,s])\quad\text{and}
\quad r(t)\coloneqq\inf\{s\in[0,\ell_E]\mid A(s)\ge t\}\quad
(0\le t\le\|\alpha\|_{\TV}).
\end{equation}
Since $r(t)\le s$ if and only if $t\le A(s)$, we have $r_\#\dd t=\lambda$. Moreover, $r$ is nondecreasing, continuous and onto, since every nonempty open subinterval of $[0,\ell_E]$ has positive $\lambda$-mass. At time $t$ we can use the direction law $\rho_{r(t)}$ and set $s_t\coloneqq r(t)$. By monotonicity of $r$, the mass used up to time $t$ comprises all the mass below $s_t$ and none above it. Hence
\begin{equation}
r_\#\big(\dd w|_{[0,t]}\big)
=\lambda|_{[0,s_t)}+\big(t-\lambda([0,s_t))\big)\delta_{s_t}.
\end{equation}
The coefficient of $\delta_{s_t}$ belongs to $[0,\lambda(\{s_t\})]$. If it is positive, then $s_t$ is an atom of $\lambda$, whence $v(s_t)=0$ by $v\lambda=\dot z\,\dd s$. Thus even during a wait we have, for every $F\in C(K_L;V^\ast)$,
\begin{equation}
\int_0^t F(p(r(w)))[v(r(w))]\,\dd w
=\int_0^{r(t)}\!\!\!F(p(s))[\dot z(s)]\,\dd s
=(I_{p(r(t))}-I_a)(F).
\end{equation}
Taking constant fields shows that the mean displacement up to time $t$ is $z(r(t))$. Hence, starting at history $a$, reparametrization invariance and Chen's identity give the history $a c_{a^{-1}b}(r(t))=p(r(t))$. Since $r_\#\dd t=\lambda$, the resulting joint measure is precisely $\alpha$. It remains to account for the mass at the vertices and off $\mathcal T$. 

Assign each history outside $\mathcal T$ to a nearest $q_i$ in $d_0$, breaking ties by index and leaving the direction unchanged. For the Borel set $B_i\subset K_L\setminus\mathcal T$ of histories assigned to $q_i$, the transferred mass has vector moment $\nu_g(B_i)=0$ since $C_g\subset\mathcal T$. At each vertex combine its original mass, also of zero vector moment, with any transferred mass. If the resulting mass is positive, use its normalized direction law for a wait of the corresponding duration upon first arrival at the vertex. Concatenating the edge traversals and waits gives $\gamma^\varepsilon\in\mathscr D_L(g)$ since their durations sum to $L$ and the mean path ends at history $g$. Only histories outside $\mathcal T$ have been moved, by at most $\varepsilon$ almost everywhere. Thus for every $H\in C(K_L\times\Sigma)$, we have that
$\left|\int\!H\,\dd\Gamma[\gamma^\varepsilon]-\int\!H\,\dd\Gamma\right|
\le L\omega_H(\varepsilon)$, where $\omega_H$ is the modulus of continuity of $H$ in its first variable, uniformly in its second. Letting $\varepsilon\downarrow0$ and using compactness of the image of $\mathscr D_L(g)$ proves \ref{th:joint:it1}.

Next we prove \ref{th:joint:it2} Every representative $x$ of $g$ of length $L$ has velocity graph $\mu_{x,0}\in\mathscr D_L(g)$. Hence by \ref{th:joint:it1} every weak limit of the corresponding $\Gamma_x$ satisfies the conditions therein.

For $h\coloneqq\tau\circ P_x$, \eqref{eq:height-loss} and \eqref{eq:signed-direction} give $|\dot h|=1$ and $\dot x=\dot h\,\sigma(P_x)$ a.e. We may thus set $\sigma=e_1$ wherever the arrival direction has norm different from one. Write $\Gamma_\pm$ for the images under $(P_x,\dot x)$ of $\dd t$ restricted to $\{\dot h=\pm1\}$, respectively. Reflecting the directions on the descending part and applying \eqref{eq:height-distribution} gives
\begin{equation}
\Gamma_+-R_\#\Gamma_-
=(\mathrm{id},\sigma)_\#(P_x)_\#\dd h
=(\mathrm{id},\sigma)_\#|\nu_g|
=\Gamma_0.
\end{equation}
Thus $\Gamma_x-\Gamma_0=\Gamma_-+R_\#\Gamma_-$ is positive and symmetric. Both properties persist under weak convergence and imply agreement with $\Gamma_0$ on every continuous odd test.

Conversely, applying this agreement to $H-H\circ R$ for arbitrary $H\in C(K_L\times\Sigma)$ gives $\Gamma-R_\#\Gamma=\Gamma_0-R_\#\Gamma_0$. By \eqref{eq:direction}, $\Gamma_0$ and $R_\#\Gamma_0$ are carried by the disjoint graphs $u=\sigma(q)$ and $u=-\sigma(q)$, respectively. Hence $\Gamma_0=(\Gamma-R_\#\Gamma)^+\le\Gamma$, and $\Gamma-\Gamma_0$ is symmetric. Suppose for sufficiency  that $\Gamma$ satisfies the conditions in \ref{th:joint:it1} and write $\Gamma=\Gamma_0+\Xi$ with $\Xi\ge0$ and $R_\#\Xi=\Xi$. We modify the construction in \ref{th:joint:it1} so that each excursion returns along the path taken out. Keep $z_g$ unchanged on $C_g$. On a side edge $E=(a,b)$ let $\beta,\eta$ be the measures assigned in \ref{th:joint:it1} to the outward and return traversals, respectively. They have opposite vector moments and symmetric sum $\Gamma|_E=\Xi|_E$. Hence for $\alpha\coloneqq\tfrac12(\beta+R_\#\eta)$, we have that
\begin{equation}
\mathsf m\alpha=\nu_b-\nu_a \qquad\text{and}\qquad
\alpha+R_\#\alpha=\Gamma|_E.
\end{equation}
Realize $\alpha$ on the outward traversal using the clock constructed in \ref{th:joint:it1}. For the return, push its time-direction measure forward by $(t,u)\mapsto(\|\alpha\|_{\TV}-t,-u)$ in local time. Move the remaining mass of $\Xi$, including its restriction to $C_g$, to nearest net vertices as above. Since the assignment depends only on history, the direction law of each resulting wait is symmetric. Use this law for half the duration of the wait, then reverse the first half. This gives $\gamma^\varepsilon\in\mathscr D_L(g)$ with histories moved by at most $\varepsilon$ almost everywhere.

We now approximate each outward traversal, including its waits, and the first half of each vertex wait by a unit-speed polygonal path. As in the proof of Lemma~\ref{lem:correct-levels}, partition the corresponding time-direction domain into rectangles of diameter at most $\delta$. Within each time interval, spend the mass of each rectangle at a fixed velocity chosen from its direction cell, then follow each approximated half-wait immediately by its reversal. At the terminal vertex of each outward polygon, translate the excursions based there to the actual endpoint of the polygon and, upon completing them, traverse that same polygon in reverse. Proceeding from the leaves inwards, Chen's identity shows that every excursion has signature $\one$. Since $z_g$ is unchanged and all durations are preserved, the resulting path $x_{\varepsilon,\delta}$ has signature $g$ and length $L$. Coupling equal masses within each rectangle and using that reversal preserves distances gives $d_{\rm BL}(\mu_{x_{\varepsilon,\delta},0},\gamma^\varepsilon)\le L\delta$. Hence by continuity of the joint lift, $\Gamma_{x_{\varepsilon,\delta}}\rightharpoonup\Gamma[\gamma^\varepsilon]$ as $\delta\downarrow0$. Since $\Gamma[\gamma^\varepsilon]\rightharpoonup\Gamma$ as $\varepsilon\downarrow0$, a diagonal choice proves \ref{th:joint:it2}.
\end{proof}

\begin{figure}[!t]
\includegraphics[width=\linewidth]{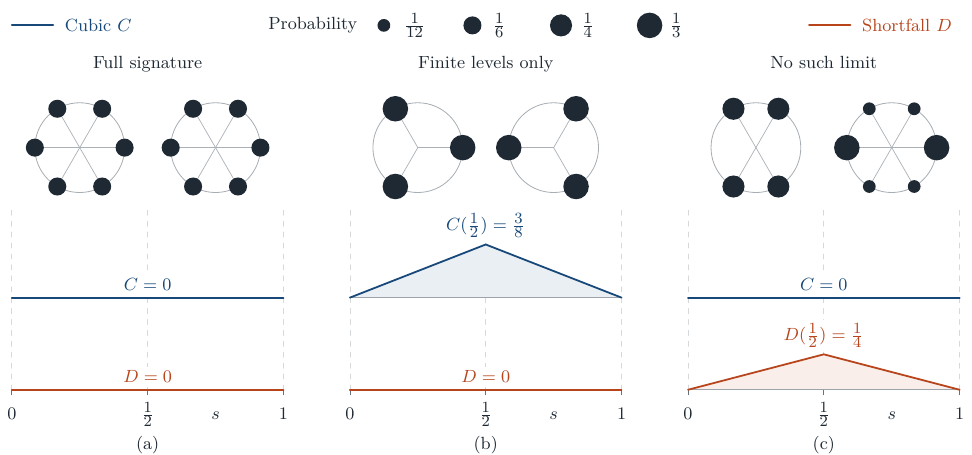}
\caption[Three joint measures with the same marginals]{\small\itshape
Three joint measures with the same marginals. In each panel the history marginal is $3\dd r$ along the arc $q_r=\exp(r e_1)$, $0\le r\le1$. The direction law on each half of the arc is shown above it, with disc areas proportional to probabilities. Both laws are centred and their average is uniform on the six directions. The curves show the accumulated cubic integral $C(s)=\int_{q^1\le s}(u^1)^3\,\dd\Gamma$ (blue) and the shortfall in horizontal variation $D(s)=2s-\int_{q^1\le s}|u^1|\,\dd\Gamma$ (red). \emph{(a)} $\Gamma$ is a weak limit of the joint measures of paths with signature $\one$. \emph{(b)} Such a limit is possible only under finite-level agreement. The cubic cancels over the whole arc but on neither half separately. \emph{(c)} Neither limit is possible. The first half of the arc has insufficient horizontal variation to be traversed twice.}
\label{fig:six-joint}
\end{figure}

\begin{example}[Symmetry and the Splitting Inequality]\label{ex:six-joint}
In Figure \ref{fig:six-joint} take $g=\one$, $L=3$ and $q_r=\exp(r e_1)$ for $0\le r\le1$. The three measures have the same marginals and hence the same total horizontal variation $\int |u^1|\,\dd\Gamma=2$, just enough to go from $0$ to $1$ and back. Theorem \ref{th:joint} distinguishes these measures by how the directions are distributed along the arc. In (a) and (b), assign directions with $u^1>0$ to the outward journey and those with $u^1<0$ to the return. Their respective vector moments are $e_1\dd r$ and $-e_1\dd r$, so splitting at each outward visit gives \eqref{eq:split}. In (a) the measure is symmetric, while in (b) symmetry fails since the odd test $(1-2q^1)(u^1)^3$ has integral $3/8$. In (c) symmetry holds, but the first half of the arc accounts for only $3/4$ of the unit of horizontal variation needed to traverse it twice. At $q_1$ the field $F(q)=(1/2-q^1)_+e_1^\ast$ gives $1/4>3/16$ in \eqref{eq:split}. \hfill $\bdiam$
\end{example}

For a single integral the theorem's criteria simplify: The shortest route from $\one$ to $g$ through $q$ has length
\begin{equation}\label{eq:visit-length-identity}
\ell(q)+\ell(q^{-1}g)=\ell(g)+2\min_{p\in C_g}d_\nu(q,p)=\|2I_q-I_g\|.
\end{equation}
Indeed: The detour from $C_g$ to $q$ is travelled twice, which proves the first equality via \eqref{cor:signatureTree:eq2}. For the second equality, let $b$ be the last common history of $z_q$ and $z_g$, so that $C_q\cap C_g=C_b$. By \eqref{thm:embedding:eq4}, both $\nu_q$ and $\nu_g$ restrict to $\nu_b$ on $C_b$, whence $2\nu_q-\nu_g$ agrees with $2\nu_b-\nu_b=\nu_b$ on $C_b$, with $2\nu_q$ on $C_q\setminus C_b$ and with $-\nu_g$ on $C_g\setminus C_b$. Since these three sets are disjoint, the total variations of the restrictions add, implying that
\begin{equation}
\|2I_q-I_g\|=\|2\nu_q-\nu_g\|_{\TV} =\ell(b)+2d_\nu(b,q)+d_\nu(b,g) =\ell(g)+2d_\nu(q,b).
\end{equation} 
Since the unique arc from $q$ to any $p\in C_g$ goes through $b$, we have $d_\nu(q,p)=d_\nu(q,b)+d_\nu(b,p)$ and, hence, find that $b$ attains the minimum over $C_g$.

Now taking the supremum in \eqref{eq:split} over $\|F\|_\infty\le1$ gives $\|2I_q-I_g\|\le L$, as $\Gamma$ has mass $L$. By the length identity \eqref{eq:visit-length-identity}, the support of the history marginal of $\Gamma$ therefore is in $D_g\coloneqq\{q\in K_L \,|\, \ell(q)+\ell(q^{-1}g)\le L\}$. Conversely, every $q\in D_g$ is visited by the running signature of some path of length $L$ and signature $g$; e.g.\ concatenate $z_q$ and $z_{q^{-1}g}$ and use any remaining length to traverse a segment and retrace it.

\begin{corollary}\label{th:onecost}
Let $g\in K_L$ with $\ell(g)<L$. All paths below are assumed based and parametrized by arclength on $[0,L]$. For $f\in C(K_L\times\Sigma)$ set $c\coloneqq(f(\one,e_1)+f(\one,-e_1))/2$. Then $\int\!f\,\dd\Gamma_x$ is constant over all paths $x$ with $S(x)=g$ if and only if $f(q,\cdot)-c$ is odd for every $q\in D_g$. Moreover, the oscillation of $\int\!f\,\dd\Gamma_x$ over all reduced paths $x$ with $S(x)\in K_{L,N}(g)$ goes to zero as $N\to\infty$ iff there exists $F\in C(K_L;V^\ast)$ such that
\begin{equation}\label{eq:affinecost}
f(q,u)=c+F(q)[u]\qquad(q\in D_g,\, u\in\Sigma)\,;
\end{equation}
the same equivalence holds if the reduced paths are required to be real analytic.
Under \eqref{eq:affinecost}, it holds that $\int\!f\,\dd\Gamma_x=cL+I_g(F)$ for every path $x$ with $S(x)=g$. Moreover, $\lim_{N\rightarrow\infty}\int\!f\,\dd\Gamma_{x_N}=cL+I_g(F)$ along every sequence of reduced paths $x_N$ with $S(x_N)\in K_{L,N}(g)$.
\end{corollary}
\begin{proof}
Each limit in Theorem~\ref{th:joint}(i) occurs along all depths, so vanishing oscillation implies constancy on the limits. Conversely any persistent gap survives on a converging subsequence of pairs by compactness. In (ii) use the weak closure.

Oddness of $f-c$ suffices in (ii) since the surplus is symmetric, giving $cL+\int(f-c)\,\dd\Gamma_0$. Under \eqref{eq:affinecost} every limit in (i) gives $cL+I_g(F)$ by its mass, moment and support.

For necessity let $r=L-\ell(q)-\ell(q^{-1}g)>0$. The shortest arcs from $\one$ through $q$ to $g$ give $\Gamma_0$ plus an out-and-back trip from the branch point to $q$. Spend $r$ at $\one$ with equal weights on $\pm e_1$ or at $q$ with a centred law $\rho$. Both give limits in (i), and for symmetric $\rho$ both belong to (ii).

The two constructions traverse the same arcs. Subtract their common contribution from the equal costs to obtain $r(\int f(q,u)\,\dd\rho(u)-c)=0$. Thus the integral equals $c$. Equal weights on $\pm u$ give oddness of $f(q,\cdot)-c$. In (i) every centred law is allowed, so triangles give linearity as in Theorem~\ref{th:whichintegrals}.

In (i) set $F(q)[e_i]=f(q,e_i)-c$ on $K_L$. This continuous field gives \eqref{eq:affinecost} where $r>0$. If $r=0$, approach $q$ from its branch point on $C_g$ at distance $(L-\ell(g))/2>0$. Earlier points have positive surplus, so both conclusions extend by continuity.
\end{proof}
\begin{remark}
The hypothesis $\ell(g)<L$ in Corollary~\ref{th:onecost} is essential. Indeed: If $\ell(g)=L$, then the equality case in the proof of Lemma \ref{lem:correct-levels} implies $\mathscr D_L(g)=\{\gamma_g\}$. But for $g=\exp(Le_1)$, for instance, the first signature level alone already necessitates the straight path. Indeed, since $x$ has unit speed, $1-\dot x^1(t)=\tfrac12\|\dot x(t)-e_1\|^2\ge0$ a.e., and if $S(x)^{(1)}=Le_1$ then $\int_0^L(1-\dot x^1(t))\,\dd t=L-(x^1(L)-x^1(0))=0$, whence $\dot x=e_1$ a.e. Thus for $f(q,u)\coloneqq(u^1)^2$ we then have $\int\!f\,\dd\Gamma_x=L$ both when $S(x)=g$ and when $S(x)\in K_{L,N}(g)$ for any $N\ge1$, yet $c=1$ and $f(q,e_2)-c=f(q,-e_2)-c=-1$ for every $q\in D_g$, so $u\mapsto f(q,u)-c$ is not odd on $\Sigma$ and hence cannot be the restriction of a linear functional on $V$. \hfill $\bdiam$
\end{remark}

\noindent
We now let $g$ vary over $K_L$. For an integrand depending only on direction, the optimal worst-case error \eqref{prop:time-uncertainty:eq0} can be computed at every depth from the best uniform approximation of the integrand by an affine function.

\begin{proposition}\label{prop:direction-error}
Let $B\in C(\Sigma)$ and set $A_B(g)\coloneqq\int_0^{\ell(g)}\!B(\dot z_g(t))\,\dd t$ for $g\in K_L$. Extend $B$ to $\mathfrak{X}\coloneqq\Sigma\cup\{0\}$ via $B(0)\coloneqq0$, so that $A_B(g)=\int_0^L\!B(\dot{\bar z}_g(t))\,\dd t$. Then for every $N\ge1$, we have
\begin{equation}
\mathcal E_N(A_B)=\mathcal E_N^{\rm law}(A_B)
=L\min_{(c,\lambda)\in\R\times V^\ast}\max_{u\in \mathfrak{X}}\big|B(u)-c-\lambda[u]\big|.
\end{equation}
Moreover, for each minimizing pair $(c,\lambda)$, an optimal estimate of $A_B(g)$ from $I_{g,N}$ is $Lc+\lambda[g^{(1)}]$, and an optimal estimate of $\E[A_B(g)]$ from $\E[I_{g,N}]$ is $Lc+\lambda[\E[g^{(1)}]]$. \mbox{If $B$ is odd, there is a minimizing pair with $c=0$.}
\end{proposition}
\begin{proof}
Write $D$ for the minimum on the right. Since $\dot{\bar z}_g$ vanishes after time $\ell(g)$, we have that
\begin{equation}
A_B(g)=\int_0^L B(\dot{\bar z}_g(t))\,\dd t \quad\text{and}\qquad
\int_0^L\big(c+\lambda[\dot{\bar z}_g(t)]\big)\,\dd t=Lc+\lambda[g^{(1)}].
\end{equation}
For a minimizing pair the two integrals differ by at most $LD$. Averaging gives the same upper bound for the error in estimating the mean.

For the reverse bound, Lemma~\ref{lem:mean-observations} applied on $X$ with $Y(u)=u$ gives probability laws $\rho_\pm$ with common mean $v$ and $\int B\,\dd(\rho_+-\rho_-)=2D$. We shall realize their $B$-means, multiplied by $L$, as compatible limits for the same signature. For either law $\rho$ let $p\coloneqq\rho(\Sigma)$. If $p>0$, set $\gamma_\rho\coloneqq\dd t|_{[0,Lp]}\otimes(\rho|_\Sigma/p)$. Its mean path has velocity $v/p$ for time $Lp$ and hence displacement $Lv$. If $p=0$, put $\gamma_\rho=0$, in which case $v=0$. Thus in both cases
\begin{equation}
Q\gamma_\rho=\exp(Lv) \qquad\text{and}\qquad \int B(u)\,\dd\gamma_\rho(t,u)=L\int_X B\,\dd\rho.
\end{equation}
By \eqref{eq:compatible-values}, the closure of $A_B(K_{L,N}(\exp(Lv)))$ therefore contains two values differing by $2LD$. Any rule gives the same estimate throughout this fibre, so its worst-case error is at least $LD$. Taking point masses gives the same lower bound for laws.

If $B$ is odd, replacing an affine approximant by its odd part $u\mapsto\lambda[u]$ cannot increase the error. In this case the gap of $2LD$ already occurs in the closure of $A_B(K_{L,N}(\one))$. Indeed, averaging $\rho_+$ with the reflection of $\rho_-$ under $u\mapsto-u$ gives a centred law of $B$-mean $D$. This law and its reflection have $B$-means $D$ and $-D$ and both give the signature $\one$ in the preceding construction.
\end{proof}

We conclude by returning to the cubic integral from the beginning of Section \ref{sec:allpast}. Here we can determine the exact range on the fibre $K_{L,N}(\one)$ even when the reduced paths are required to be analytic and of length $L$.

\begin{example}[The Cubic Integral]\label{ex:cubic-integral}
For $B(u)\coloneqq(u^1)^3$ the rule $3g^1/4$ has optimal worst-case error $L/4$ at every depth $N\ge1$. Indeed, $|t^3-3t/4|\le1/4$ on $[-1,1]$, so Proposition~\ref{prop:direction-error} gives the upper bound.

To see that the bound is sharp, let $\rho$ be the uniform law on the directions $e_1$, $\frac{-e_1+\sqrt3\,e_2}{2}$, and $\frac{-e_1-\sqrt3\,e_2}{2}$.
Both $\rho$ and its reflection under $u\mapsto-u$ are centred, with cubic means $1/4$ and $-1/4$, respectively, and using either law throughout $[0,L]$ gives the constant mean path at zero. Hence for each $N$ there are real analytic reduced paths $x$ of length $L$ with $S(x)\in K_{L,N}(\one)$ for which $\int_0^L\!\dot x^1(t)^3\,\dd t$ comes arbitrarily close to either $L/4$ or $-L/4$ (Lemma \ref{lem:correct-levels}). Since every rule gives the same estimate throughout this fibre, its worst-case error is at least half the separation between the two limiting values, hence at least $L/4$, while on every arclength path of length $L$ with signature $\one$ the cubic integral vanishes by Corollary \ref{th:onecost}. 

The distinction here is that the cubic cancels on each pair of opposite directions but has mean $1/4$ on the three oriented unit tangents of the equilateral triangle above. \hfill $\bdiam$
\end{example}

\noindent
At fixed length $L>\ell(g)$, Theorem \ref{th:joint} and Corollary \ref{th:onecost} explain the contrast illustrated by the cubic. Oddness of $u\mapsto f(q,u)-c$ at every $q\in D_g$ suffices for the integral to have the same value on all paths of length $L$ with signature $g$, while vanishing oscillation as $N\to\infty$ requires this map to be linear in $u$ at every such $q$. The decisive step in the proof is cancellation of $f-c$ on every oriented triangle, with each direction weighted by the corresponding side length (see Figure \ref{fig:triangles}).

For uniform recovery on $K_L$, Theorem \ref{th:whichintegrals} shows that the resulting covector $F(q)$ must depend continuously on the signature $q$ of the past. Thus both the signature coordinates and every uniformly recoverable path integral of the form \eqref{eq:path-cost} are given by the same functional $I_g$,
\begin{equation}
g^{wi}=I_g(p_w e_i^\ast) \quad\text{and}\quad A_\varphi(g)=I_g(F).
\end{equation}
Thus whenever $A_\varphi$ can be recovered uniformly on $K_L$ from successive signature truncations, then finite linear combinations of signature coordinates suffice. Otherwise there necessarily exist $g\in K_L$ and $\varepsilon>0$ such that, at every depth $N$, some $h\in K_{L,N}(g)$ satisfies $|A_\varphi(h)-A_\varphi(g)|\ge\varepsilon$. So in short, either linear methods suffice, or finite observations have irreducible ambiguity.

\section*{Acknowledgements} The author thanks Rima Alaifari, Aras Bacho, Frank Filbir, Jochen Glück, Markus Kunze, Christian Kühn, Mitchell Taylor, and Josef Teichmann for helpful discussions. The author acknowledges funding from the Bavarian State Ministry of Sciences and the Arts through the bidt Graduate Center for Postdocs.

\subsection*{Use of Generative AI and AI-Assisted Technologies:}
During the preparation of this manuscript, the author used ChatGPT (OpenAI) iteratively to design and refine all figures and the underlying numerical simulations. Under the author's direction and in response to successive rounds of feedback, ChatGPT wrote and revised the simulations and plotting code, carried out all numerical computations, and generated the figures. ChatGPT further assisted with language editing and the restructuring of explanatory passages. All AI-assisted output was reviewed, edited, and independently checked by the author.

\appendix
\section{A Signed Kernel with a Given First Moment}
\begin{lemma}\label{lem:clock-redistribution}
Let $J\coloneqq\{2^k\mid k\in\N_0\}$ and $J_n\coloneqq J\cap[1,n]$ and, for $M\ge0$, define the set
\begin{equation}
\mathfrak P_M^{\mathrm{ev}}\coloneqq
\operatorname{span}_{\R}\bigl\{(q,g)\mapsto q^w g^v\mid w,v\in[d]^\ast,\ |w|+|v|\in 2\N_0\cap[0,M]\bigr\}\subseteq C(\mathcal G_\infty^2)
\end{equation}
of polynomials containing only monomials of even total word degree at most $M$. Fix $\rho,B>0$ and let $\mathcal Z$ be a family of continuous paths $z : [0,1]\rightarrow V$ of bounded variation. Let $C_j\in\mathfrak P_{Bj}^{\mathrm{ev}}$ for each $j\in J$, and for each $z\in\mathcal Z$ denote $q_s\coloneqq P_z(s)$ and $g\coloneqq q_1=S(z)$ and $c_{j,z}(s)\coloneqq C_j(q_s,g)$, for all $0\le s\le1$. Suppose $c_{j,z}(0)=0$ and extend $c_{j,z}$ to $[-1,2]$ by $c_{j,z}(-s)=-c_{j,z}(s)$ and $c_{j,z}(2-s)=2c_{j,z}(1)-c_{j,z}(s)$ $(0\le s\le 1)$. 
For $n\in J$ let $m\coloneqq n/\sum_{j\in J_n} j^{1-\rho}$ and assume there is some $A>0$ such that
\begin{equation}
\sup_{z\in\mathcal Z}\|c_{j,z}-\id\|_{C^1([-1,2])}\le A j^{-\rho} \quad (j\in J).
\end{equation}
Then there is a $B'>0$ such that: for each $n\in J$ there is
$Q_n\in C(\R;\mathfrak P_{B'n}^{\mathrm{ev}})$ together with, for each $z\in\mathcal Z$, a real signed kernel $k=k_{n,z}\colon\R\times[-1,2]\to\R$ with $k(t,s)\eqqcolon m p_s(m(t-s))$ $($i.e., $p_s(v)\coloneqq m^{-1}k(s+v/m,s))$, such that $\int_\R p_s(v)\,\dd v=1$ and $\int_\R v p_s(v)\,\dd v=m(c_{n,z}(s)-s)$ for $s\in[-1,2]$ and
\begin{equation}
\|p_\cdot(v)\|_{C^1([-1,2])}\lesssim(1+|v|)^{-4} \quad (v\in\R),
\end{equation}
uniformly in $n$ and $z$, and $k(t,-s)+k(t,s)+k(t,2-s)=Q_n(t)(q_s,g)$ for each $t\in\R$ and $0\le s\le1$.
\end{lemma}

\begin{proof}
Fix $n\in J$. For $z\in\mathcal Z$ write $c_j=c_{j,z}$ and set $C_{1/2}=0$ and $c_{1/2}=0$ and denote 
\begin{equation}
(E_j, D_j, x_j)\coloneqq (C_j-C_{j/2}, c_j-c_{j/2},mj^{-\rho})
\end{equation}
for each $j\in J_n$, and write $C^1_s=C^1([-1,2])$. Then we have that
\begin{equation}
\sum_{j\in J_n}D_j=c_n \quad\text{and} \quad 2m\|D_j\|_{C^1_s}\le Cx_j \quad\text{and}\quad m\|c_n-\id\|_{C^1_s}\le Ax_n\le A,
\end{equation}
with $C$ independent of $j,n,z$. Indeed, for $j>1$ we have $D_j=(c_j-\id)-(c_{j/2}-\id)$, while $D_1=c_1$ and $x_n=n^{1-\rho}/\sum_{j\in J_n}j^{1-\rho}\le1$.

The following choices of $H$ and $\phi$ are all independent of $n$ and $z$:
Choose $H\ge2$ so large that $H\log(H/(eC))\ge C+1$ as well as $L_j\coloneqq\lceil H(1+x_j)\rceil$ and $T_L(a)\coloneqq\sum_{k=0}^{L-1}a^k/k!$. Fix a real even $\phi\in C_c^\infty(-1,1)$ with $\phi(0)=1$ and set
\begin{equation}
k(t,s)\coloneqq\frac m{2\pi}\int_\R\!e^{\mathrm i\lambda mt}\phi(\lambda)
\!\prod_{j\in J_n}\!T_{L_j}(-\mathrm i\lambda mD_j(s))\,\dd\lambda;
\end{equation}
this kernel is real by conjugate symmetry. For $0\le s\le1$ the values of $D_j$ at $-s,s,2-s$ are, respectively,
\begin{equation}
-E_j(q_s,g) \quad\text{and}\quad E_j(q_s,g) \quad\text{and}\quad 2E_j(g,g)-E_j(q_s,g).
\end{equation}
Next define $Q_n(t)(q,g)$ by summing the three copies of the preceding integral obtained by substituting these expressions, with $q_s$ replaced by $q$, for $D_j(s)$,
\begin{equation}
\begin{aligned}
Q_n(t)(q,g)\coloneqq\frac m{2\pi}\int_\R e^{\mathrm i\lambda mt}\phi(\lambda)\Biggl[\prod_{j\in J_n}T_{L_j}\!\bigl(\mathrm i\lambda mE_j(q,g)\bigr) +\prod_{j\in J_n}T_{L_j}\!\bigl(-\mathrm i\lambda mE_j(q,g)\bigr) + \pi(\lambda,q,g)\Biggr]\,\dd\lambda .
\end{aligned}
\end{equation}
for $\pi(\lambda,q,g)\coloneqq \prod_{j\in J_n}T_{L_j}(-\mathrm i\lambda m\bigl(2E_j(g,g)-E_j(q,g)\bigr))$.
Thus $Q_n$ is independent of $z$ and we have
\begin{equation}
k(t,-s)+k(t,s)+k(t,2-s)=Q_n(t)(q_s,g)
\end{equation}
by construction. By shuffle in each variable, also on the diagonal $(g,g)$, all monomials have even total word degree at most
\begin{equation}
B\sum_{j\in J_n}j(L_j-1)\le BH\Bigl(\sum_{j\in J_n}j+m\sum_{j\in J_n}j^{1-\rho}\Bigr) =BH(3n-1),
\end{equation}
where the finitely many coefficients are real by conjugate symmetry and continuous in $t$ by dominated convergence. Hence $Q_n\in C(\R;\mathfrak P_{B'n}^{\mathrm{ev}})$ with $B'=3BH$. Let now $p_s(v)=m^{-1}k(s+v/m,s)$ and $R_L(a)\coloneqq e^{-a}T_L(a)$. By construction $p_s$ is the inverse Fourier transform of a smooth compactly supported function, hence is Schwartz, and since $\sum_{j\in J_n}D_j=c_n$, Fourier inversion gives
\begin{equation}
\hat p_s(\lambda)\coloneqq\int_\R e^{-\mathrm i\lambda v}p_s(v)\,\dd v
=\phi(\lambda)e^{\mathrm i\lambda m(s-c_n(s))}\!\prod_{j\in J_n}R_{L_j}(-\mathrm i\lambda mD_j(s))\eqqcolon \phi(\lambda)G_s(\lambda).
\end{equation}
We have $R_L(0)=1$ and $R_L'(a)=\frac{-e^{-a}a^{L-1}}{(L-1)!}$, and as $L_j\ge2$ and $\phi$ is even also $R_{L_j}'(0)=\phi'(0)=0$. Hence
\begin{equation}
\int_\R p_s(v)\,\dd v=\hat p_s(0)=1\quad\text{and}\quad
\int_\R v p_s(v)\,\dd v=\mathrm i\hat p_s'(0)=m(c_n(s)-s).
\end{equation}
For $\lambda\in\mathbb C$ with $|\lambda|\le2$, the exponential in $G_s$ is uniformly bounded in $C^1_s$ and $a_j(s)\coloneqq-\mathrm i\lambda mD_j(s)$ satisfies $\|a_j\|_{C^1_s}\le Cx_j$. Hence for $|a|\le Cx_j$, the factorial bound combiined with $L_j-1\ge Hx_j$ give
\begin{equation}
|R_{L_j}'(a)|\le e^{Cx_j}\left(\frac{eCx_j}{L_j-1}\right)^{L_j-1}
\!\!\!\!\!\!\!\le \exp\bigl((C-H\log(H/(eC)))x_j\bigr)\le e^{-x_j},
\end{equation}
whence by integration from $0$ to $a_j(s)$ and the chain rule $\|R_{L_j}(a_j)-1\|_{C^1_s}\lesssim x_je^{-x_j}$. Since $x_{2j}=2^{-\rho}x_j$ then
\begin{equation}
\sum_{j\in J_n}x_je^{-x_j}\lesssim\sum_{j\in J_n}\min\{x_j,x_j^{-1}\}\lesssim_\rho1 
\end{equation}
by summing the two geometric series on either side of $1$, and hence $\sup_{|\lambda|\le2}\|G_\cdot(\lambda)\|_{C^1_s}\lesssim1$ uniformly in $n,z$.

Now since $G_s$ and $\partial_sG_s$ are entire in $\lambda$, Cauchy's estimates on the unit disc about each $\lambda\in[-1,1]$ give
\begin{equation}
\|\partial_\lambda^k G_\cdot(\lambda)\|_{C^1_s}
\le k!\sup\nolimits_{|\zeta|\le2}\|G_\cdot(\zeta)\|_{C^1_s}
\lesssim1\qquad\text{for each}\quad 0\le k\le 4,
\end{equation}
from which multiplying by $\phi$ and fourfold integrating by parts in the inverse transform give that
\begin{equation}
(1+v^4)\|p_\cdot(v)\|_{C^1_s} \le \frac1{2\pi}\int_{-1}^1\!\|\hat p_\cdot(\lambda)\|_{C^1_s} +\|\partial_\lambda^4\hat p_\cdot(\lambda)\|_{C^1_s}\,\dd\lambda \lesssim 1,
\end{equation}
as required.
\end{proof}

\IfFileExists{histories.bst}{\bibliographystyle{histories}}{\bibliographystyle{abbrv}}
\bibliography{references}
\end{document}